\documentclass[12pt,reqno]{amsart}
\usepackage[utf8]{inputenc}
\usepackage[T1]{fontenc}
\usepackage{lmodern}
\usepackage[margin=0.75in,top=0.78in]{geometry}
\usepackage{amsmath,amssymb,amsthm,mathtools}
\usepackage{microtype}
\usepackage{enumitem}
\usepackage{placeins}
\usepackage{float}
\usepackage{booktabs,array}
\usepackage{xcolor}
\usepackage{tikz}
\usetikzlibrary{arrows.meta,positioning,calc,decorations.pathreplacing,shapes.geometric}
\usepackage[most]{tcolorbox}
\usepackage{needspace}
\usepackage[colorlinks=true,linkcolor=blue!55!black,citecolor=green!35!black,urlcolor=blue!55!black,pdftitle={Joint Fourier coefficients and the bilinear Hilbert transform. The LGC method in the purely resonant setting},pdfauthor={Victor Lie}]{hyperref}
\usepackage[all]{hypcap}

\numberwithin{equation}{section}
\makeatletter
\def\section{\@startsection{section}{1}%
  \z@{-.65\linespacing\@plus-\linespacing\@minus-.2\linespacing}{.42\linespacing}%
  {\normalfont\scshape\centering}}
\def\subsection{\@startsection{subsection}{2}%
  \z@{-.72\linespacing\@plus-.5\linespacing\@minus-.25\linespacing}{.36\linespacing}%
  {\normalfont\bfseries}}
\def\subsubsection{\@startsection{subsubsection}{3}%
  \z@{-.6\linespacing\@plus-.4\linespacing\@minus-.2\linespacing}{.26\linespacing}%
  {\normalfont\bfseries\itshape}}
\makeatother
\makeatletter\@secpenalty=0\makeatother
\setlist{beginpenalty=150,midpenalty=0,endpenalty=0}
\makeatletter\@beginparpenalty=150 \@endparpenalty=0 \@itempenalty=0 \makeatother
\makeatletter
\def\thm@label#1{\orig@label{#1}\ifvmode\nobreak\fi}
\AtBeginDocument{\let\orig@label\label \let\orig@thm\@thm \def\@thm{\@beginparpenalty=-1 \let\label\thm@label \orig@thm}}
\makeatother
\AtBeginDocument{\clubpenalty=300 \widowpenalty=300 }
\skip\footins=7pt plus 11pt minus 2pt 
\makeatletter
\AtBeginDocument{\let\orig@makecaption\@makecaption
  \long\def\@makecaption#1#2{\@tempcnta=\z@{\small\orig@makecaption{#1}{#2}}}}
\makeatother
\newtheorem{theorem}{Theorem}[section]
\newtheorem{proposition}[theorem]{Proposition}
\newtheorem{lemma}[theorem]{Lemma}
\newtheorem{corollary}[theorem]{Corollary}
\newtheorem*{maintheorem}{Main Theorem}
\theoremstyle{definition}
\newtheorem{definition}[theorem]{Definition}
\newtheorem{observation}[theorem]{Observation}

\newcounter{keyh}
\newtcolorbox{keyh}[2][]{enhanced,colback=white,colframe=black!60,boxrule=0.6pt,arc=1.5pt,
  left=7pt,right=7pt,top=4pt,bottom=4pt,before skip=6pt plus 2pt minus 2pt,after skip=6pt plus 2pt minus 2pt,
  title={\refstepcounter{keyh}\if\relax\detokenize{#1}\relax\else\label{#1}\fi Key Heuristic \thekeyh. #2},fonttitle=\bfseries\small,coltitle=black,colbacktitle=black!8,
  fontupper=\small}
\newtcolorbox{leitbox}[1]{enhanced,colback=white,colframe=blue!45!black,boxrule=0.6pt,arc=1.5pt,
  left=7pt,right=7pt,top=4pt,bottom=4pt,before skip=6pt plus 2pt minus 2pt,after skip=6pt plus 2pt minus 2pt,
  title={#1},fonttitle=\bfseries\small,coltitle=black,colbacktitle=blue!8,fontupper=\small}
\newtcolorbox{keyline}{enhanced,colback=blue!4,colframe=blue!40!black,boxrule=0.5pt,arc=1.5pt,
  left=8pt,right=8pt,top=4pt,bottom=4pt,before skip=5pt plus 2pt minus 1pt,after skip=5pt plus 2pt minus 1pt,
  halign=center,fontupper=\itshape}
\newtcolorbox{goal}{enhanced,colback=blue!3,colframe=blue!35!black,boxrule=0.4pt,arc=1.5pt,
  left=7pt,right=7pt,top=3.5pt,bottom=3.5pt,before skip=5pt plus 2pt minus 1pt,after skip=6pt plus 2pt minus 2pt,fontupper=\small}
\newtcolorbox{readerbox}{enhanced,colback=white,colframe=blue!35!black,boxrule=0.8pt,arc=2pt,
  borderline={0.35pt}{2.6pt}{blue!35!black},
  left skip=0pt,right skip=0pt,
  left=22pt,right=22pt,top=20pt,bottom=21pt,before skip=0pt,after skip=0pt,
  before upper={\hyphenpenalty=4000\exhyphenpenalty=4000}}
\newtcolorbox{picturebox}{enhanced,colback=white,colframe=blue!35!black,boxrule=0.8pt,arc=2pt,
  borderline={0.35pt}{2.6pt}{blue!35!black},left skip=0pt,right skip=0pt,
  left=15pt,right=15pt,top=16pt,bottom=15pt,before skip=0pt,after skip=0pt}
\newtcolorbox{factbox}{enhanced,colback=white,colframe=black!65,boxrule=0.6pt,arc=1.5pt,
  left=7pt,right=7pt,top=0pt,bottom=5pt,before skip=8pt plus 2pt minus 2pt,after skip=8pt plus 2pt minus 2pt}

\newcommand{\partheading}[3]{\par\needspace{9\baselineskip}\vspace{16pt plus 6pt minus 4pt}\phantomsection\addcontentsline{toc}{part}{#1. #3}%
  \begin{center}{\Large\bfseries #1}\\[5pt]{\large\bfseries #2}\end{center}\vspace{2pt}}
\newcommand{\R}{\mathbb{R}}
\newcommand{\Z}{\mathbb{Z}}
\newcommand{\BHT}{\mathrm{BHT}}
\newcommand{\vP}{\vec P}
\newcommand{\one}{\mathbf{1}}

\newcommand{\step}[2]{\emph{\underline{Step~#1:} #2}}
\newcommand{\leads}[1]{{\unskip\nobreak\hfil\penalty50\hskip1.2em\hbox{}\nobreak\hfil$\longrightarrow$\ \emph{#1}\parfillskip=0pt\finalhyphendemerits=0\par}}
\newcommand{\khfoot}[2]{\par\vspace{2pt}\noindent\emph{In Part~II:} #1.\leads{#2}}
\newcommand{\norm}[1]{\lVert #1\rVert}
\newcommand{\abs}[1]{\lvert #1\rvert}
\newcommand{\ip}[2]{\langle #1,#2\rangle}
\newcommand{\wh}{\widehat}
\newcommand{\pv}{\operatorname{p.v.}}
\newcommand{\cE}{\mathcal{E}}
\newcommand{\cC}{\mathcal{C}}
\newcommand{\cK}{\mathcal{K}}
\newcommand{\cM}{\mathcal{M}}
\newcommand{\cT}{\mathcal{T}}
\newcommand{\cI}{\mathcal{I}}
\newcommand{\cF}{\mathcal{F}}

\newcommand{\cL}{\mathcal{L}}

\newcommand{\size}{\operatorname{size}}
\newcommand{\dist}{\operatorname{dist}}
\newcommand{\supp}{\operatorname{supp}}
\newcommand{\sgn}{\operatorname{sgn}}
\newcommand{\mm}{m_1m_2}

\makeatletter
\newcommand{\frontsizes}{\def\@typesizes{\or{7}{8}\or{8}{10}\or{9}{11}\or{10}{12}\or{\@xipt}{13}\or{\@xiipt}{14}\or{\@xivpt}{17}\or{\@xviipt}{20}\or{\@xxpt}{24}\or{\@xxvpt}{30}\or{\@xxvpt}{30}}\normalsize}
\newcommand{\bodysizes}{\gdef\@typesizes{\or{6}{7}\or{7}{8}\or{8}{10}\or{9}{11}\or{10}{12}\or{\@xipt}{13}\or{\@xiipt}{14}\or{\@xivpt}{17}\or{\@xviipt}{20}\or{\@xxpt}{24}\or{\@xxvpt}{30}}\normalsize
  \global\linespacing=\baselineskip \global\settoheight{\footnotesep}{\footnotesize M$^1$}}
\makeatother

\begin{document}
\markboth{\MakeUppercase{Victor Lie}}{\MakeUppercase{Joint Fourier coefficients and the bilinear Hilbert transform}}
\pagenumbering{roman}
\thispagestyle{empty}
\vspace*{\stretch{2}}
\begin{center}
{\LARGE\bfseries JOINT FOURIER COEFFICIENTS\par\vspace{8.5pt}{\Large AND THE\par}\vspace{6pt}BILINEAR HILBERT TRANSFORM\par}
\vspace{1.6cm}
{\Large\bfseries THE LGC METHOD\par\vspace{7pt} IN THE PURELY RESONANT SETTING\par}
\vspace{1.6cm}
\rule{2.4cm}{0.5pt}\par
\vspace{1.85cm}
{\Large\scshape Victor Lie\par}
\vspace{2.9cm}
{\large\itshape To Christoph Thiele\par}
\end{center}
\vspace*{\stretch{3}}

\newpage
\thispagestyle{empty}
\begin{center}{\scshape Abstract}\end{center}
\vspace{10pt}
\noindent\begin{minipage}{\textwidth}\footnotesize
\abovedisplayskip=5pt plus 1pt minus 1pt \belowdisplayskip=5pt plus 1pt minus 1pt
\abovedisplayshortskip=3pt plus 1pt \belowdisplayshortskip=5pt plus 1pt minus 1pt
\noindent In this paper it is proved that the bilinear Hilbert transform
\[
\BHT(f,g)(x):=\pv\!\int_{\R} f(x-t)\,g(x+t)\,\frac{dt}t
\]
is bounded from $L^{p_1}(\R)\times L^{p_2}(\R)$ into $L^r(\R)$ for all $1<p_1,p_2<\infty$ with $\frac1r=\frac1{p_1}+\frac1{p_2}$. The result covers the range $\frac12<r\le\frac23$ left open by the theorem of Lacey and Thiele.

\medskip\noindent The estimate is only the surface. The purpose of this paper lies underneath: to \emph{explain} the reason for the $\frac23$ barrier, and the overarching philosophy that overcomes it. The barrier is not a technicality: one deep root creates it, one mechanism removes it. This mechanism is not a refinement of the classical theory.

\medskip\noindent The philosophy is that of the LGC method; the proof is the first realization of this method in the purely resonant (zero curvature) setting. With no curvature to tie a time to a frequency, the time--frequency correlations on which the method rests decouple into two relations, the two faces of the modulation invariance of the operator:
\begin{itemize}[leftmargin=1.4em,itemsep=1.5pt,topsep=3pt]
\item \emph{The frequency correlation:} the symbol of the operator depends only on the difference of the two input frequencies; their sum, which is the frequency of the output, is free.
\item \emph{The time correlation:} the output point is the midpoint of the two input points; their difference, over which the kernel integrates, is free.
\end{itemize}
\noindent The root of the barrier is the \emph{loss} of the time correlation; the mechanism is the \emph{recovery} of this correlation.

\smallskip\noindent The story line of the proof is the contrast between the two ranks of the method:
\begin{itemize}[leftmargin=1.4em,itemsep=1.5pt,topsep=3pt]
\item \emph{Rank~I and the root of the $\frac23$ barrier:} each input is decomposed into wave packets separately, as in the classical model. Each term of this model captures the frequency correlation, whereas the time correlation is recorded only in the interference between the terms, and is lost once absolute values are taken. Below $\frac23$ this loss is decisive: the model admits no uniform absolute bound.
\item \emph{Rank~II and the joint Fourier coefficient, the unifying theme of the proof:} the two inputs are grouped, before any absolute value is taken, inside their joint Fourier coefficient
\[
J_\tau(f,g)(x):=\int_{\R}f(x-t)\,g(x+t)\,e^{-2\pi i\tau t}\,dt ,
\]
the one object that holds both correlations mentioned above: $x$ is the midpoint of the two input points, and $\tau$ is the difference of the two input frequencies. This concept, together with the $L^4$-norm measurement below, originates in the LGC treatment of the non-zero curvature problems.
\item \emph{The sparse--uniform dichotomy, in its two manifestations:} on an interval, whose length fixes the resolution, an input is \emph{uniform} if its energy is dispersed among many frequencies, and \emph{sparse} if this energy is concentrated on a few. One quantity tells the two cases apart: the $L^4$ norm of the Fourier transform of the input. This norm can be read in frequency and in space, and each reading settles one of the two cases:
  \begin{itemize}[leftmargin=1.3em,itemsep=1pt,topsep=2pt,label=--]
  \item \emph{In frequency:} for a given energy of the input, the more the energy is dispersed among the frequencies, the smaller the $L^4$ norm. The classical theory organizes the wave packets into trees, which are counted by the energy alone; counted by the $L^4$ norm instead, the trees of a uniform input are few.
  \item \emph{In space:} since $\|\wh f\|_{L^4}^4=2\,\|J_0(f,f)\|_{L^2}^2$, the same norm measures how the pairs of points of the input $f$ concentrate on common midpoints: this is the time correlation, read on a single input. Equivalently, the norm measures how strongly the input correlates with its own translates. A sparse input does so along a whole set of translations, and on this set a pair of functions is built that localizes, inside the joint Fourier coefficient, $f$ near a point $a_1$, $g$ near a point $a_2$ and the output near the midpoint $\frac{a_1+a_2}2$. This \emph{joint space-localizing pair} imposes the time correlation on the inputs themselves.
  \end{itemize}
\item \emph{The resolution, selected by the inputs themselves:} with curvature, the phase of the operator dictates the resolution; without curvature, each point of an input has a stopping scale, above which the point lies in a uniform part of the input and below which it lies in a sparse one.
\item \emph{From Rank~II back to Rank~I:} the wave packets exploit the frequency correlation, the joint space-localizing pair the time correlation, and the Rank~I model of the localized inputs is again absolutely summable.
\end{itemize}
\end{minipage}

\newpage
\thispagestyle{empty}\phantomsection\label{note:reader}
\vspace*{\stretch{0.6}}
\begin{readerbox}
\begin{center}{\large\scshape To the reader}\\[5pt]\rule{2.4cm}{0.5pt}\end{center}
\vspace{4pt}

Research mathematics has entered a new age. In dialogue with an artificial intelligence (AI), one can now make progress on, and in some cases even settle, an open question of considerable interest. The gain is evident; the challenge that comes with it is subtler: \emph{\mbox{a proof may arrive before genuine understanding.}} This does not lighten the responsibility of an author, but heightens it. More than ever, the task is to grasp the deep ideas of the subject, through a patient effort to assimilate, reinterpret and recompose all the pieces of the puzzle, and to find the way to reveal them to the reader.

\medskip
What this asks of an author is for each of us to decide. A standard worth aiming for: a work that is not only correct, but internalized by its author, clear about its deep meaning, and transparent about the original human ideas and the contribution of the AI.

\medskip
This principle has guided the author throughout the present work. The two ideas that are the pillars of the proof~--- the \emph{joint Fourier coefficient}, and the \emph{\mbox{sparse--uniform} dichotomy} analyzed via $L^4$ estimates~--- belong, as concepts, to the LGC program, which he initiated in~\cite{Lie24} and has since developed step by step, alone and with coauthors, in~\cite{BBLV24,HL23,BHL25,LieLGC}; the present paper is its latest stage. That the joint Fourier coefficient could bear on the full range of the bilinear Hilbert transform was pointed out explicitly in~\cite{HL23}, following a first parallel drawn in~\cite{BBLV24} (see \S\ref{ss:outlook}). The Main Theorem shows that it does. The use of AI was instrumental in finding the path from concept to proof, through a sustained dialogue with the author. The closing \hyperref[sec:AI]{disclosure section} sets out the part of each.

\medskip
The exposition is a reflection of the beliefs expressed above, in three components:
\begin{itemize}[leftmargin=1.5em,itemsep=3pt,topsep=4pt]
\item \emph{The Introduction} explains the historical context, and the overarching philosophy within which the approach took shape.
\item \emph{Part~I} sets the classical theory against the new ideas: it examines the main obstacles, develops the intuition, and gives the picture from above. It is meant as a story line for the newcomer, for the reader who might want to avoid the technical details, or simply as a first glance at the whole.
\item \emph{Part~II}, which can be read on its own, presents the full proof in about forty pages, striving to preserve clarity, internal logic and the natural development of the subject.
\end{itemize}

\smallskip
To understand is also to see. In time--frequency analysis this is almost literal: much of the reasoning unfolds in a plane, where visualization and geometric intuition often reveal what a proof later confirms. Hence the pictures that accompany the main steps, more than forty-five in all, each meant to capture, in a single view, the essence of an argument.
\end{readerbox}
\vspace*{\stretch{1.4}}

\newpage
\thispagestyle{empty}\phantomsection\label{front:picture}
\vspace*{\stretch{1}}
\begin{picturebox}
\begin{center}{\large\scshape A picture proof of the Main Theorem}\\[5pt]\rule{2.4cm}{0.5pt}\\[8pt]
$\displaystyle\BHT(f,g)(x)\;=\;\pv\!\int f(x-t)\,g(x+t)\,\frac{dt}t$
\end{center}
\vspace{1pt}
{\small\noindent
\begin{tabular}{@{}>{\raggedright\arraybackslash}p{0.41\linewidth}@{\hspace{0.05\linewidth}}>{\raggedright\arraybackslash}p{0.54\linewidth}@{}}
\textbf{The frequency correlation:} the operator sees only the \emph{difference} of the two input frequencies. &
\textbf{The time correlation:} the output point $x$ is the \emph{midpoint} of the two input points $x-t$ and $x+t$.\\[3pt]
\emph{Left pictures:} a wave packet is a tile, with its location and its frequency. &
\emph{Right pictures:} $f$ lives on the upper line, $g$ on the lower one, and the output halfway between them.
\end{tabular}\par}
\vspace{5pt}
\centering
\begin{tikzpicture}[x=0.975cm,y=1cm,>=Stealth,
  fcol/.style={blue!65!black},gcol/.style={violet!75!black},ocol/.style={orange!85!black},
  ttl/.style={font=\large\bfseries,anchor=base west,inner sep=0pt},
  sub/.style={font=\normalsize\itshape,anchor=base west,inner sep=0pt},
  ctl/.style={font=\small\itshape,anchor=south,inner sep=1pt},
  lab/.style={font=\small,inner sep=2pt},
  sm/.style={font=\footnotesize,inner sep=1.5pt},
  yes/.style={font=\small\bfseries,blue!55!black,inner sep=1.5pt,anchor=north},
  no/.style={font=\small\bfseries,red!65!black,inner sep=1.5pt,anchor=north}]
\def\yf{1.3}\def\yg{-1.3}\def\w{0.42}
\newcommand{\rows}{%
  \foreach \yy in {\yf,0,\yg}{\draw[black!40,line width=0.5pt] (7.3,\yy)--(16.2,\yy);}
  \fill[blue!65!black] (11.75-\w,\yf-0.18) rectangle (11.75+\w,\yf+0.18);
  \foreach \b in {8.75,14.75}{\fill[violet!75!black] (\b-\w,\yg-0.18) rectangle (\b+\w,\yg+0.18);}
  \node[font=\normalsize,fcol,anchor=east] at (7.2,\yf) {$f$};
  \node[font=\small,black!85,anchor=east] at (7.2,0) {output};
  \node[font=\normalsize,gcol,anchor=east] at (7.2,\yg) {$g$};}
\newcommand{\plane}{%
  \draw[->,black!55,line width=0.4pt] (0.6,-1.6)--(0.6,1.8);
  \draw[->,black!55,line width=0.4pt] (0.5,-1.5)--(5.45,-1.5);
  \node[sm,black!65,rotate=90,anchor=south] at (0.55,0.15) {frequency};
  \node[sm,black!65,anchor=south east] at (5.45,-1.47) {space};}
\begin{scope}[yshift=7.1cm]
\node[ttl] (r1) at (0,2.6) {Rank I};
\node[sub] at ([xshift=9pt]r1.base east) {the classical approach: it captures the frequency correlation \textbf{only}};
\node[ctl] at (3.0,1.88) {three wave packets above one cell};
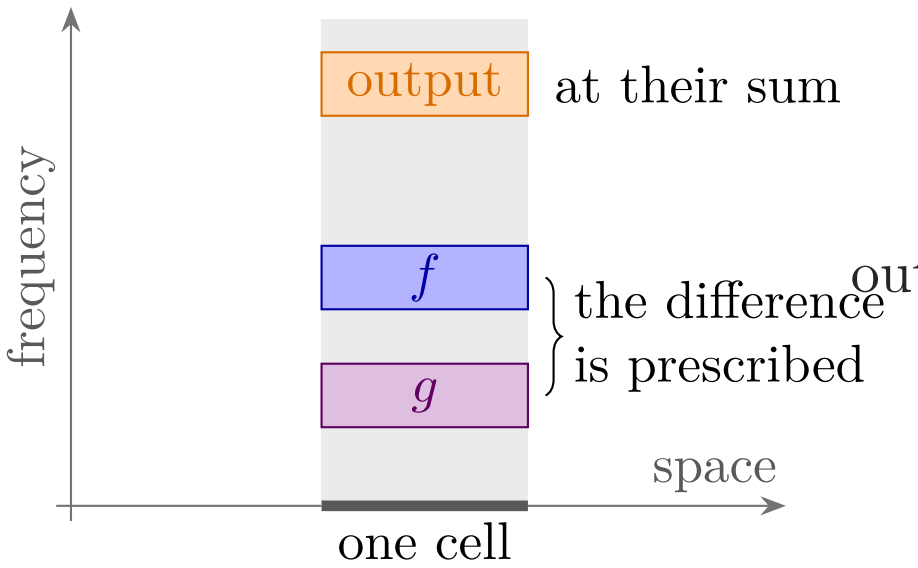
\node[ctl] at (11.75,1.88) {three points in one cell};
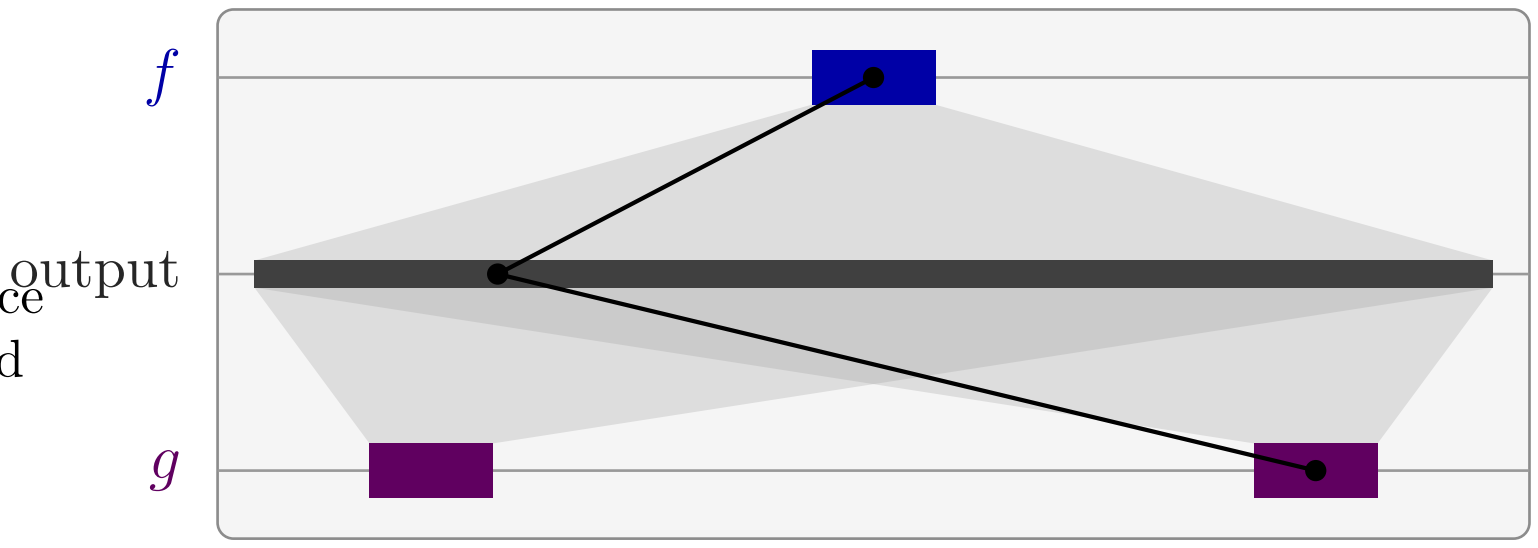
\plane
\fill[black!8] (2.3,-1.5) rectangle (3.7,1.72);
\draw[line width=2pt,black!65] (2.3,-1.5)--(3.7,-1.5);
\node[sm,anchor=north] at (3.0,-1.55) {one cell};
\draw[orange!85!black,fill=orange!30] (2.3,1.08) rectangle (3.7,1.5); \node[sm,ocol] at (3.0,1.29) {output};
\draw[blue!65!black,fill=blue!30] (2.3,-0.2) rectangle (3.7,0.22); \node[sm,fcol] at (3.0,0.01) {$f$};
\draw[violet!75!black,fill=violet!25] (2.3,-0.98) rectangle (3.7,-0.56); \node[sm,gcol] at (3.0,-0.77) {$g$};
\draw[decorate,decoration={brace,amplitude=3pt}] (3.82,0.01)--(3.82,-0.77);
\node[sm,anchor=west,align=left] at (3.95,-0.38) {the difference\\ is prescribed};
\node[sm,anchor=west,align=left] at (3.82,1.29) {at their sum};
\draw[black!45,rounded corners=3pt,line width=0.5pt,fill=black!4] (7.3,-1.75) rectangle (16.2,1.75);
\fill[black!40,fill opacity=0.26] (11.75-\w,\yf-0.18)--(11.75+\w,\yf-0.18)--(15.95,0.09)--(7.55,0.09)--cycle;
\foreach \b in {8.75,14.75}{\fill[black!40,fill opacity=0.26] (\b-\w,\yg+0.18)--(\b+\w,\yg+0.18)--(15.95,-0.09)--(7.55,-0.09)--cycle;}
\rows
\fill[black!75] (7.55,-0.09) rectangle (15.95,0.09);
\draw[black,line width=0.8pt] (11.75,\yf)--(9.2,0)--(14.75,\yg);
\foreach \p/\q in {11.75/\yf,9.2/0,14.75/\yg}{\fill[black] (\p,\q) circle (2pt);}
\node[yes] at (3.0,-1.93) {$\checkmark$\ \ frequency correlation: captured};
\node[no] at (11.75,-1.93) {$\boldsymbol\times$\ \ time correlation: lost};
\end{scope}
\draw[black!30,line width=0.4pt] (0,4.62)--(16.2,4.62);
\begin{scope}
\node[ttl] (r2) at (0,4.0) {Rank II};
\node[sub] at ([xshift=9pt]r2.base east) {the new approach: through the joint Fourier coefficient, it captures \textbf{both}};
\node[font=\normalsize,anchor=center,inner sep=0pt] at (8.1,3.22) {$\displaystyle J_{\tau}(f,g)(x)\;=\;\int f(x-t)\,g(x+t)\,e^{-2\pi i\tau t}\,dt$};
\node[sm,anchor=center,blue!55!black] at (3.0,2.55) {$\tau$: the difference of the two frequencies};
\node[sm,anchor=center,blue!55!black] at (11.75,2.55) {$x$: the midpoint of the two points};
\node[ctl] at (3.0,1.88) {three wave packets, placed in space too};
\node[ctl] at (11.75,1.88) {two points and their midpoint};
\plane
\draw[dotted,black!50] (1.55,-1.5)--(1.55,-0.2); \draw[dotted,black!50] (3.0,-1.5)--(3.0,1.08); \draw[dotted,black!50] (4.45,-1.5)--(4.45,-0.98);
\draw[blue!65!black,fill=blue!30] (1.1,-0.2) rectangle (2.0,0.22); \node[sm,fcol] at (1.55,0.01) {$f$};
\draw[violet!75!black,fill=violet!25] (4.0,-0.98) rectangle (4.9,-0.56); \node[sm,gcol] at (4.45,-0.77) {$g$};
\draw[orange!85!black,fill=orange!30] (2.4,1.08) rectangle (3.6,1.5); \node[sm,ocol] at (3.0,1.29) {output};
\draw[densely dashed,black!45] (2.0,0.01)--(2.85,0.01); \draw[densely dashed,black!45] (3.15,0.01)--(5.2,0.01); \draw[densely dashed,black!45] (4.9,-0.77)--(5.2,-0.77);
\draw[<->,black!70,line width=0.4pt] (5.12,0.01)--(5.12,-0.77); \node[sm,anchor=west,blue!55!black] at (5.14,-0.38) {$\tau$};
\fill[fcol] (1.55,-1.5) circle (1.6pt); \fill[ocol] (3.0,-1.5) circle (1.8pt); \fill[gcol] (4.45,-1.5) circle (1.6pt);
\node[sm,anchor=north] at (1.55,-1.58) {$x-t$}; \node[sm,anchor=north,blue!55!black] at (3.0,-1.58) {$x$}; \node[sm,anchor=north] at (4.45,-1.58) {$x+t$};
\foreach \b in {8.75,14.75}{\fill[orange!45,fill opacity=0.6] (11.75-\w,\yf-0.18)--(11.75+\w,\yf-0.18)--(\b+\w,\yg+0.18)--(\b-\w,\yg+0.18)--cycle;}
\rows
\foreach \c in {10.25,13.25}{\fill[orange!90!black] (\c-\w,-0.14) rectangle (\c+\w,0.14);}
\draw[black,line width=0.8pt] (11.75,\yf)--(14.75,\yg);
\foreach \p/\q in {11.75/\yf,13.25/0,14.75/\yg}{\fill[black] (\p,\q) circle (2pt);}
\node[lab,anchor=south west] at (12.2,\yf-0.08) {$x-t$};
\node[lab,anchor=south west,blue!55!black] at (13.7,0.1) {$x$};
\node[lab,anchor=north] at (14.75,\yg-0.2) {$x+t$};
\node[yes] at (3.0,-1.93) {$\checkmark$\ \ frequency correlation: captured};
\node[yes] at (11.75,-1.93) {$\checkmark$\ \ time correlation: captured};
\end{scope}
\end{tikzpicture}

\vspace{5pt}
{\small\raggedright\noindent
\textbf{Rank~I.} Each input is analyzed alone. The frequencies of its wave packets are tied to those of the other input; their locations are not. So a piece of $f$ and a piece of $g$ are paired with the \emph{whole} output. \emph{This gives the exponents $r>\frac23$ of the output space $L^r$.}\par
\vspace{4pt}\noindent
\textbf{Rank~II.} The two inputs are kept together, inside their joint Fourier coefficient, and both relations are in force: a piece of $f$ and a piece of $g$ are paired with the output \emph{at their midpoint}, and nowhere else. \emph{This gives all the exponents $r>\frac12$: the Main Theorem.}\par}
\vspace{4pt}
\begin{center}\rule{2.4cm}{0.5pt}\\[4pt]
{\large\itshape The $\frac23$ barrier: the time correlation, \textbf{lost} in Rank~I, is \textbf{recovered} in Rank~II.}\end{center}
\end{picturebox}

\vspace*{\stretch{1.3}}

\newpage
\thispagestyle{empty}
\setcounter{tocdepth}{1}
\tableofcontents

\vfill
{\footnotesize\noindent\emph{2020 Mathematics Subject Classification.} Primary 42B20; Secondary 42A45, 42A50.\\
\emph{Key words and phrases.} Bilinear Hilbert transform, LGC method, non-resonant--resonant paradigm, time and frequency correlations, Rank~I and Rank~II, joint Fourier coefficients, sparse--uniform dichotomy, concentration--dispersion dichotomy, fourth power, wave packets, trees.\par}
\newpage
\pagenumbering{arabic}

\addtocontents{toc}{\protect\setcounter{tocdepth}{2}}
\newgeometry{left=0.75in,right=0.75in,top=0.78in,bottom=0.728in}
\bodysizes
\flushbottom
\section{Introduction}\label{sec:intro}

This paper is devoted to the bilinear Hilbert transform
\begin{equation}\label{eq:BHT}
\BHT(f,g)(x):=\pv\!\int_{\R}f(x-t)\,g(x+t)\,\frac{dt}{t} .
\end{equation}

\begin{maintheorem}
Let $1<p_1,p_2<\infty$ and $\frac1r=\frac1{p_1}+\frac1{p_2}$. Then the operator \eqref{eq:BHT}, defined for Schwartz functions $f$ and $g$, extends to a bounded bilinear operator from $L^{p_1}(\R)\times L^{p_2}(\R)$ into $L^r(\R)$:
\[
\norm{\BHT(f,g)}_{L^r(\R)}\le C_{p_1,p_2}\norm f_{L^{p_1}(\R)}\norm g_{L^{p_2}(\R)} .
\]
\end{maintheorem}

\noindent The range $\frac12<r\le\frac23$ lies beyond the theorem of Lacey and Thiele \cite{LT97,LT99}, which requires $r>\frac23$.

The proof of the Main Theorem is the first realization of the LGC method in the \emph{purely resonant} setting, and it grows out of the program that the author has developed around this method, alone and with coauthors \cite{Lie24,GL20,BBLV24,HL23,GL25,HsL24,BHL25,HL25,BBL26,HsL26,Lie26,LieLGC}. The paper tells one story, which \hyperref[front:picture]{the opening picture} shows in a single view; three pairs of notions tell it.
\begin{itemize}[leftmargin=1.6em,itemsep=2pt,topsep=4pt]
\item \textbf{Two correlations} (\S\ref{ss:main}), which are one symmetry of the operator, seen from two sides: the \emph{time correlation} ties its three points, the \emph{frequency correlation} its three frequencies.
\item \textbf{Two ranks} (\S\ref{ss:outlook}) of the LGC method. \emph{Rank~I}, the classical approach, treats each input alone: it captures the frequency correlation and loses the time correlation, and this loss is the $\frac23$ barrier. \emph{Rank~II} keeps the two inputs together, inside their \emph{joint Fourier coefficient}, and captures \emph{both}.
\item \textbf{Two pillars} (\S\ref{ss:pillars}): the \emph{correlations}, which concern the operator, and the \emph{sparse--uniform dichotomy}, which concerns the inputs. Both were born in the presence of curvature; the task is to say what they become in its absence.
\end{itemize}

\subsection{The main result and its historical background}\label{ss:main}
\noindent\emph{The origin: a symmetry.} The bilinear Hilbert transform arose in Calder\'on's study of the Cauchy integral on Lipschitz curves \cite{Cal77}, which led him to ask whether this operator maps $L^2\times L^\infty$ into $L^2$. The difficulty is a symmetry, the \emph{modulation invariance}\footnote{\label{fn:e}Here $e(u):=e^{2\pi iu}$, and $M_bf(y):=e(by)f(y)$ is the modulation by the frequency $b$.}
\begin{equation}\label{eq:modinv}
\BHT(M_bf,M_bg)=M_{2b}\,\BHT(f,g)\qquad(b\in\R) :
\end{equation}
no frequency plays a distinguished role, and the operator lies beyond the Calder\'on--Zygmund and Littlewood--Paley theories, both of which single out the zero frequency.

\begin{figure}[!ht]
\centering
\resizebox{\textwidth}{!}{\frontsizes%
\begin{tikzpicture}[x=1cm,y=0.95cm,>=Stealth,lab/.style={font=\footnotesize,align=left,anchor=north west,text width=7.55cm},ttl/.style={font=\bfseries\small,align=center}]
\node[ttl] at (3.95,4.1) {(a) in space: the time correlation \eqref{eq:timecorr}};
\draw[black!60,->] (0.2,2.2)--(7.7,2.2);
\node[font=\scriptsize,black!65,anchor=south east] at (7.75,2.22) {space};
\fill (1.3,2.2) circle (2pt) node[below=3pt,font=\footnotesize]{$x-t$};
\fill (6.5,2.2) circle (2pt) node[below=3pt,font=\footnotesize]{$x+t$};
\fill[orange!85!black] (3.9,2.2) circle (2.5pt) node[below=3pt,font=\footnotesize]{$x$};
\draw[black!70] (1.3,2.3) .. controls (2.4,3.1) and (5.4,3.1) .. (6.5,2.3);
\node[font=\scriptsize,black!75] at (3.9,3.3) {the output point is the midpoint of the two input points};
\draw[->,blue!45!black,thick] (1.55,1.22)--(0.8,1.22); \draw[->,blue!45!black,thick] (6.25,1.22)--(7.0,1.22);
\node[font=\scriptsize,blue!45!black,align=center] at (3.9,0.72) {opposite translations of the inputs:\\[-1pt] the midpoint does not move};
\node[lab] at (0.15,0.22) {\textbf{prescribed:} the \emph{sum} of the two input points, by the output point: $(x-t)+(x+t)=2x$\\[2pt]
\textbf{free:} their \emph{difference} $2t$; the kernel integrates over it};
\draw[black!30,densely dashed] (8.25,-1.6)--(8.25,4.35);
\begin{scope}[xshift=8.75cm]
\node[ttl] at (3.95,4.1) {(b) in frequency: the frequency correlation \eqref{eq:freqcorr}};
\draw[black!60,->] (0.2,2.2)--(7.7,2.2);
\node[font=\scriptsize,black!65,anchor=south east] at (7.75,2.22) {frequency};
\draw[black!55] (0.7,2.12)--(0.7,2.28); \node[font=\scriptsize,black!60] at (0.7,1.9) {$0$};
\fill[blue!60!black] (2.0,2.2) circle (2pt) node[below=3pt,font=\footnotesize]{$\xi_2$};
\fill[blue!60!black] (3.3,2.2) circle (2pt) node[below=3pt,font=\footnotesize]{$\xi_1$};
\draw[decorate,decoration={brace,amplitude=3.5pt}] (2.0,2.37)--(3.3,2.37);
\node[font=\scriptsize,black!75,align=center] at (2.65,3.12) {the kernel acts on\\[-1pt] the difference $\xi_1-\xi_2$};
\fill[orange!85!black] (5.3,2.2) circle (2.5pt) node[below=3pt,font=\footnotesize]{$\xi_1+\xi_2$};
\node[font=\scriptsize,orange!85!black,align=center] at (5.95,3.12) {the output oscillates\\[-1pt] at the sum};
\draw[->,orange!85!black] (5.55,2.78)--(5.35,2.4);
\draw[->,blue!45!black,thick] (1.75,1.22)--(2.25,1.22); \draw[->,blue!45!black,thick] (3.05,1.22)--(3.55,1.22);
\draw[->,blue!45!black,thick] (4.8,1.22)--(5.8,1.22);
\node[font=\scriptsize,blue!45!black,anchor=west] at (2.27,1.22) {$b$}; \node[font=\scriptsize,blue!45!black,anchor=west] at (3.57,1.22) {$b$};
\node[font=\scriptsize,blue!45!black,anchor=west] at (5.82,1.22) {$2b$};
\node[font=\scriptsize,blue!45!black,align=center] at (3.95,0.72) {a common modulation of the inputs:\\[-1pt] the difference does not move};
\node[lab] at (0.15,0.22) {\textbf{prescribed:} the \emph{difference} $\xi_1-\xi_2$ of the two input frequencies, by the kernel\\[2pt]
\textbf{free:} their \emph{sum} $\xi_1+\xi_2$; it is the frequency of the output};
\end{scope}
\draw[<->,black!70,thick] (7.75,-2.0)--(8.75,-2.0);
\node[font=\footnotesize\bfseries,anchor=east] at (7.65,-2.0) {sum prescribed, difference free};
\node[font=\footnotesize\bfseries,anchor=west] at (8.85,-2.0) {difference prescribed, sum free};
\path (0,-2.3);
\end{tikzpicture}
\vspace{3pt}%
}
\caption{\textbf{One symmetry, two faces:} the modulation invariance \eqref{eq:modinv}, read (a) among the spatial (time) locations and (b) among the frequency locations. What is prescribed in one is free in the other.}\label{fig:twofaces}
\end{figure}
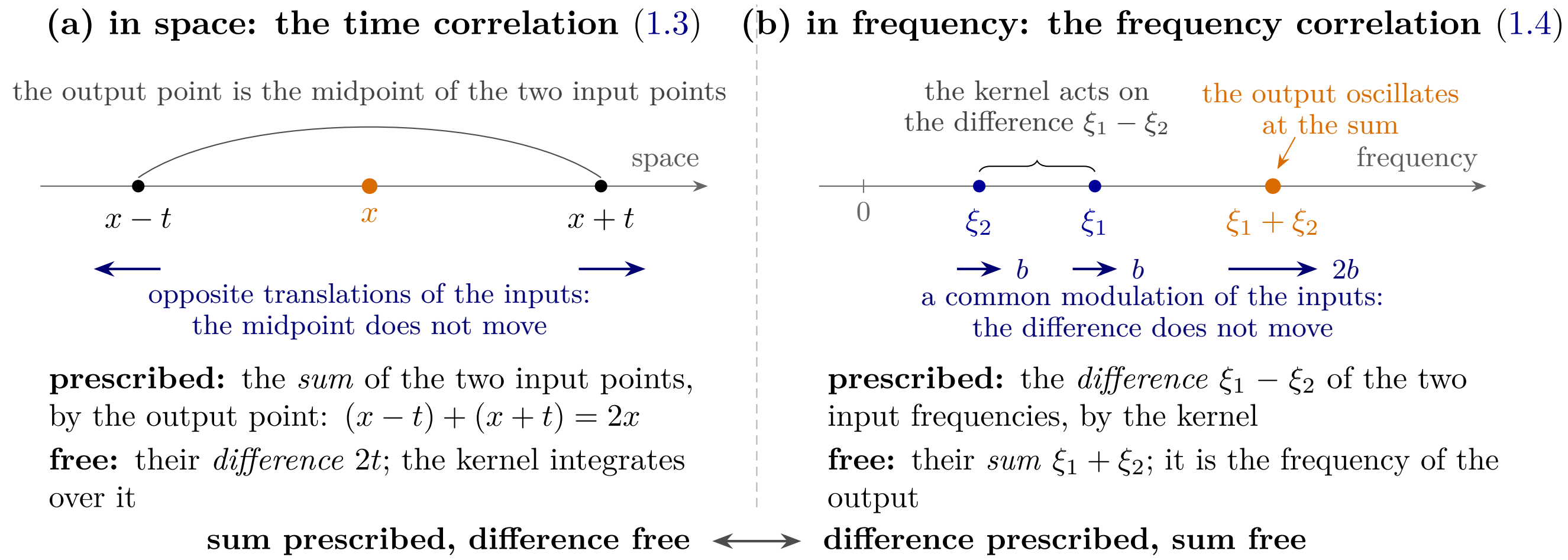

\smallskip\noindent\emph{The two faces of the symmetry} are the protagonists of this paper.
\begin{itemize}[leftmargin=1.6em,itemsep=3pt,topsep=3pt]
\item \textbf{In space: the time correlation.} The three spatial (time) locations of the operator --- the two input points $x-t$, $x+t$ and the output point $x$ --- satisfy
\begin{equation}\label{eq:timecorr}
(x-t)+(x+t)=2x :
\end{equation}
\emph{the output point is the midpoint of the two input points.} The output point prescribes the \emph{sum} of the two input points; their \emph{difference} is free, and the kernel integrates over it.
\item \textbf{In frequency: the frequency correlation.} With $\xi_1,\xi_2$ the two input frequencies,\footnote{\label{fn:hat}$\wh f(\xi):=\int f(x)\,e(-x\xi)\,dx$.}
\begin{equation}\label{eq:freqcorr}
\BHT(f,g)(x)=\iint\wh f(\xi_1)\,\wh g(\xi_2)\,\big(-i\pi\sgn(\xi_1-\xi_2)\big)\,e\big((\xi_1+\xi_2)x\big)\,d\xi_1\,d\xi_2 :
\end{equation}
\emph{the symbol depends only on the difference of the two input frequencies.} The kernel prescribes the \emph{difference} $\xi_1-\xi_2$; the \emph{sum} $\xi_1+\xi_2$ is free, and it is the output frequency.
\item \textbf{Each of the two is the symmetry \eqref{eq:modinv}.} In space, \emph{because of} \eqref{eq:timecorr}, $M_bf(x-t)\,M_bg(x+t)=e(2bx)\,f(x-t)\,g(x+t)$; in frequency, a common modulation moves $\xi_1$ and $\xi_2$ by $b$, and changes neither their difference nor the symbol. Conversely, a continuous bilinear operator from Schwartz functions to tempered distributions that commutes with translations satisfies \eqref{eq:modinv} if and only if it has the form $(f,g)\mapsto\int f(x-t)\,g(x+t)\,k(t)\,dt$: its kernel, a distribution, lives on the pairs with midpoint $x$, and its symbol is $\wh k(\xi_1-\xi_2)$ (Figure~\ref{fig:twofaces}).
\end{itemize}

\noindent The two correlations are thus \emph{one symmetry, read on the two sides of the Fourier transform}, and antithetical images of each other: sum against difference, prescribed against free. The realization on which this paper rests is that they are nevertheless \emph{not interchangeable in the analysis of the operator}: the classical theory is built on the frequency correlation alone (\S\ref{ss:crux}).

\smallskip\noindent\emph{The theorem of Lacey and Thiele: the frequency correlation.} Calder\'on's question was settled by Lacey and Thiele \cite{LT97,LT99}, who proved the boundedness from $L^{p_1}\times L^{p_2}$ into $L^r$ for $1<p_1,p_2\le\infty$ and $\frac23<r<\infty$. Their proof belongs to the world of Carleson and Fefferman \cite{Ca66,Fe73}: the inputs are decomposed into wave packets, whose frequencies are placed by \eqref{eq:freqcorr}; the wave packets are organized into trees; and the trees are measured by a size. The bilinear maximal function \cite{La00}, uniform estimates \cite{GLi04} and a whole class of bilinear multipliers singular along a line \cite{MTT02} followed.

\begin{figure}[!ht]
\centering
\resizebox{\textwidth}{!}{\frontsizes%
\begin{tikzpicture}[x=4.3cm,y=4.3cm,>=Stealth,leg/.style={font=\footnotesize,align=left,anchor=west,text width=8.6cm}]
\fill[blue!9] (0,0)--(1,0)--(1,0.5)--(0.5,1)--(0,1)--cycle;
\fill[orange!22] (1,0.5)--(1,1)--(0.5,1)--cycle;
\draw[->,black!60] (0,0)--(1.13,0) node[right]{\small $\frac1{p_1}$};
\draw[->,black!60] (0,0)--(0,1.13) node[above]{\small $\frac1{p_2}$};
\draw[black!50] (1,0)--(1,1)--(0,1);
\draw[dashed,black!55] (1,0)--(0,1);
\draw[thick,blue!60!black] (1,0.5)--(0.5,1);
\node[font=\small,align=center] at (0.27,0.3) {Lacey--Thiele\\ $r>\frac23$};
\node[font=\footnotesize,black!70,rotate=-45] at (0.39,0.69) {$r=1$};
\node[font=\footnotesize,orange!50!black,align=center] at (0.845,0.845) {beyond\\[-2pt] \cite{LT97,LT99}};
\draw[black!80,fill=white] (1,1) circle (1.6pt);
\node[font=\footnotesize] at (1,-0.06) {$1$}; \node[font=\footnotesize] at (-0.05,1) {$1$};
\node[leg] (l1) at (1.36,1.0) {\textbf{the corner} $p_1=p_2=1$: even the restricted weak type estimate fails \cite{AG26}};
\draw[->,black!55] (l1.west)--(1.02,1.0);
\node[leg] (l2) at (1.36,0.76) {\textbf{\cite{AG26b,CYYZ26} and this paper:} the triangle $\frac12<r\le\frac23$, between the critical line and the corner};
\draw[->,black!55] (l2.west)--(0.96,0.7);
\node[leg] (l3) at (1.36,0.5) {\textbf{the critical line} $r=\frac23$: endpoint and weak type bounds \cite{DPT16,DP26,Hu26}};
\draw[->,blue!60!black] (l3.west)--(1.02,0.5);
\node[leg] (l4) at (1.36,0.24) {\textbf{the theorem of Lacey and Thiele} \cite{LT97,LT99}: $r>\frac23$, the limit of the method that rests on the frequency correlation alone};
\draw[->,black!55] (l4.west)--(0.62,0.24);
\end{tikzpicture}%
}
\caption{The exponents of the Main Theorem: the open square of the pairs $(\frac1{p_1},\frac1{p_2})$.}\label{fig:landscape}
\end{figure}
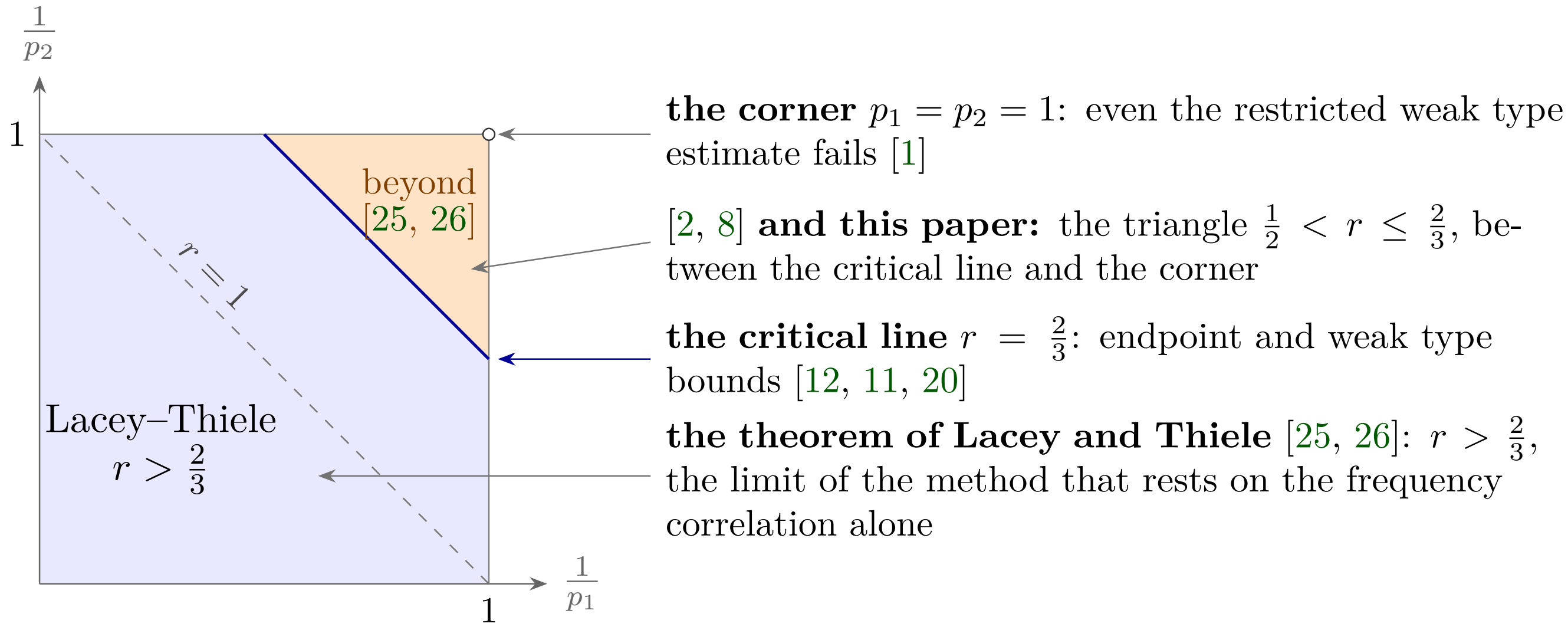

\smallskip\noindent\emph{The exponent $\frac23$.} The condition $r>\frac23$ is suggested by no symmetry of the operator: scaling and H\"older's inequality only require $r>\frac12$. It appears in \cite{LT99} as the limit of the method.
\begin{itemize}[leftmargin=1.6em,itemsep=1pt,topsep=3pt]
\item \emph{On the critical line $r=\frac23$:} endpoint estimates with a doubly logarithmic loss \cite{DPT16} and, recently, weak type bounds \cite{DP26,Hu26}.
\item \emph{For the class of multipliers of \cite{MTT02}:} the weak type bound on the critical line holds for the whole class, and no estimate below $\frac23$ holds uniformly over it \cite{DP26}.
\item \emph{Below the critical line:} two recent preprints \cite{AG26b,CYYZ26} obtain the bounds in the range $\frac12<r\le\frac23$; at the corner $p_1=p_2=1$, where $r=\frac12$, even the restricted weak type estimate fails \cite{AG26}.
\end{itemize}
\smallskip\noindent\emph{The relation to \cite{AG26b,CYYZ26}.} The present work is independent of both, in its origin and in its approach.
\begin{itemize}[leftmargin=1.6em,itemsep=1pt,topsep=3pt]
\item \emph{Chronology:} the results of this paper were obtained in the week before the release of \cite{AG26b,CYYZ26}; no result of either enters the proof. The time since then was devoted to a complete, carefully explained account, whose purpose is to tell a \emph{revealing} story within the Rank~II LGC paradigm.
\item \emph{Approach:} all three proofs exploit the time correlation \eqref{eq:timecorr}: \cite{AG26b} by an averaging identity for pairs of sets of large convolution energy, \cite{CYYZ26} by Gaussian localizations on compact Abelian groups, this paper by the joint Fourier coefficient and the sparse--uniform dichotomy of the LGC method.
\item \emph{Additive combinatorics:} the scheme of \cite{KM23,BS23,CS10}, common to \cite{CYYZ26} and to Appendix~\ref{app:sparse}, entered the present work at the suggestion of the AI; see \ref{disc:proof} in the closing \hyperref[sec:AI]{AI disclosure}.
\end{itemize}
\noindent Figure~\ref{fig:landscape} shows all these ranges in the square of the exponents.

\noindent\emph{What the history dictates: the time correlation.} The class of \cite{MTT02} has in common with the bilinear Hilbert transform a symbol that is singular along the line $\xi_1=\xi_2$, and estimates that are invariant under the common modulations of the two inputs: this is the frequency correlation, in the form in which the classical proof uses it. It does \emph{not} have the time correlation: for a general symbol of the class the kernel does not live on the pairs of input points with midpoint $x$. A proof that uses only what the class possesses cannot pass below $\frac23$. Below $\frac23$ a proof must therefore use something that the class lacks; and what the bilinear Hilbert transform has beyond the class is the \emph{exact} relation \eqref{eq:timecorr}, at every scale. \emph{How to exploit the time correlation} is the question that the classical theory leaves open, and it is the subject of this paper.

\subsection{A philosophical outlook: the non-resonant--resonant paradigm and the LGC method}\label{ss:outlook}

\noindent\textbf{The paradigm.} What organizes the multilinear singular integrals and the maximal oscillatory operators is the \emph{curvature} \cite{SW78}, as detected by a linear test: modulate the inputs and ask whether the operator can absorb the resulting phase \cite{LieLGC}. Two worlds emerge, with a territory between them.
\begin{itemize}[leftmargin=1.6em,itemsep=2pt,topsep=3pt]
\item \textbf{Non-resonant (non-zero curvature):} there is no modulation invariance; the zero frequency plays a distinguished role, and \emph{each piece} of the operator \emph{decays} at a single scale, with a decay dictated by the height of the phase of the multiplier \cite{Li13,Lie15,Lie24,HsL24,HL23}.
\item \textbf{Resonant (zero curvature):} the operator is modulation invariant; all the frequencies are on an equal footing, \emph{no piece of it is small}, and all the scales and all the frequencies must be treated at once. This is the world of Carleson's theorem and of the bilinear Hilbert transform \cite{Ca66,Fe73,LT97,LT99,LT00,MTT02}, and, with symmetries of higher order, of the quadratic and the polynomial Carleson operators \cite{Lie09,Lie20}.
\item \textbf{Hybrid:} a modulation invariant structure coexists with a curved one \cite{BBLV24,GL25,BBL26,HsL26,Lie26}.
\end{itemize}
\noindent The two worlds were long approached in two languages that do not communicate: wave packets and trees in the resonant one; oscillatory integrals, stationary phase and $TT^*$ in the non-resonant one.

\smallskip\noindent\textbf{The LGC method: one language for the two worlds.} The method was introduced in \cite{Lie24}, on the basis of the wave packet analysis of the curved bilinear Hilbert transform in \cite{Lie15}, in order to bridge this gap \cite{LieLGC}. Its starting observation is that \emph{a curved problem is, locally, a flat one}: on a short time interval the phase is linear, up to a negligible error, and there the operator acts on a wave packet as a zero curvature operator would. The curvature is then encoded in the way this linear phase changes from one time interval to the next. The name of the method records its three steps:
\begin{itemize}[leftmargin=2.6em,itemsep=1pt,topsep=3pt]
\item[\textbf{(L)}] phase \textbf{L}inearization: the time interval is divided into pieces on which the phase is linear; their length, dictated by the scale of the kernel and by the height of the phase of the multiplier, is the \emph{resolution} of the analysis;
\item[\textbf{(G)}] adapted \textbf{G}abor (wave packet) decomposition of the inputs at this resolution; it displays how each input distributes its energy in the time--frequency plane;
\item[\textbf{(C)}] extraction of the \textbf{C}ancellation via time--frequency \textbf{C}orrelations.
\end{itemize}

\smallskip\noindent\textbf{From Rank~I to Rank~II: two ideas that come from the non-zero curvature side.} The method has grown in stages, of which the present paper is the latest.
\begin{itemize}[leftmargin=1.6em,itemsep=2pt,topsep=3pt]
\item \emph{Rank~I.} The method appeared in this form, in \cite{Lie24} (on arXiv since 2019): every input is decomposed into wave packets separately, and the model is \emph{absolutely summable}: it satisfies the required bounds even after absolute values are placed on its terms \cite{GL20,HsL24,GL25}.
\item \emph{The roots of Rank~II.} They lie in the study of the bilinear Hilbert--Carleson operator \cite{BBLV24} (on arXiv since 2021),\footnote{Sections and equations of \cite{BBLV24} are quoted from its unabridged version, arXiv:2106.09697.} in which the modulation invariance of the bilinear Hilbert transform coexists with a curved phase. There the model of Rank~I retains the decay given by the curvature only \emph{conditionally}: under absolute values it is lost. The remedy is not to separate the two inputs: sums of products of their Gabor coefficients are returned to an integral of $f(x-t)\,g(x+t)$ against a linear phase in $t$, in which the pair is a single entity, and there the cancellation is extracted \cite[\S2.5.3, \S4.3, (112)]{BBLV24}. A sparse--uniform dichotomy of the inputs appears with it.
\item \emph{Rank~II.} With the curved trilinear Hilbert transform \cite{HL23} (on arXiv since 2023) the remedy becomes a method, and the object receives its name: one input is decomposed into wave packets, and the others are kept together, before any absolute value is taken, inside a (maximal) \emph{joint Fourier coefficient} \cite[\S1.2.1]{HL23}, \cite{LieLGC}. The model is absolutely summable again, and the method extends to further curved multilinear and maximal oscillatory singular integrals \cite{HL25,BHL25,BBL26,LieLGC}.
\end{itemize}
\noindent The two key ideas of this paper were born along the way.
\begin{enumerate}[label=\textbf{(\arabic*)},leftmargin=2.2em,itemsep=3pt,topsep=3pt]
\item \textbf{The joint Fourier coefficient,} born in \cite{BBLV24} and named in \cite{HL23}. From its first appearance it was set beside the open range $\frac12<r\le\frac23$ of the bilinear Hilbert transform: \cite[\S2.5.2]{BBLV24} puts the conditional summability of its model in parallel with the failure of the absolute summability of the wave packet model of the bilinear Hilbert transform below $\frac23$; \cite[Remark~1.9 and \S3.3]{HL23} trace the restriction $r>\frac23$ to this failure; and \cite[Observation~3.3]{HL23} indicates, as a natural direction of investigation, a correlative time--frequency model for the bilinear Hilbert transform built on the joint coefficients of the pair (see also \cite[Remark~1.6]{BHL25}). This is what the present paper does. Here the coefficient is no longer maximal: the kernel prescribes its frequency, and what the grouping retains is the time correlation (\S\ref{ss:pillar1}).
\item \textbf{The fourth power.} In Rank~II a uniform input is controlled through the \emph{square} of the joint Fourier coefficient in which it stands: once the square is opened and the inputs are separated, each of them enters to the fourth order, through its products with its own translates, in a form that is small exactly when the input is uniform. This mechanism is implicit in all the works above,\footnote{In the $TT^*$ argument for the uniform parts in \cite[\S5.3--\S5.4, (157)]{BBLV24}; in the treatment of the uniform component in \cite[\S4.3, (4.21), Propositions~4.7, 4.9]{HL23} and \cite[\S3.4--\S3.6]{BHL25}; band by band in frequency in \cite[\S9.3--\S9.4]{BBL26}; for the resonant Carleson--Radon transform, as an $L^4$ norm, in frequency, of the wave packet coefficients \cite[(5.14), (5.25)]{HsL26}.} and in \cite{LieLGC} it is isolated as the \emph{two-point reduction}: for $f=\sum_\ell a_\ell\,e(\ell\,\cdot)$ on the circle,
\begin{equation}\label{eq:twopointorigin}
\int_0^1\Big|\int_0^1f(y)\,\overline{f(y+h)}\,dy\Big|^2dh=\sum_\ell\abs{a_\ell}^4\le\eta\,\Big(\sum_\ell\abs{a_\ell}^2\Big)^2
\end{equation}
whenever no frequency holds more than the proportion $\eta$ of the energy: \emph{on average, a uniform function does not correlate with its own translates.} In the present paper the fourth power is no longer a step of an argument: it becomes the measure of dispersion (\S\ref{ss:norm}).
\end{enumerate}
With curvature each of the two is converted into decay at a single scale. Without it no single scale of the operator decays: the first must \emph{retain the time correlation}, and the second must \emph{measure} the dispersion over all the scales at once.

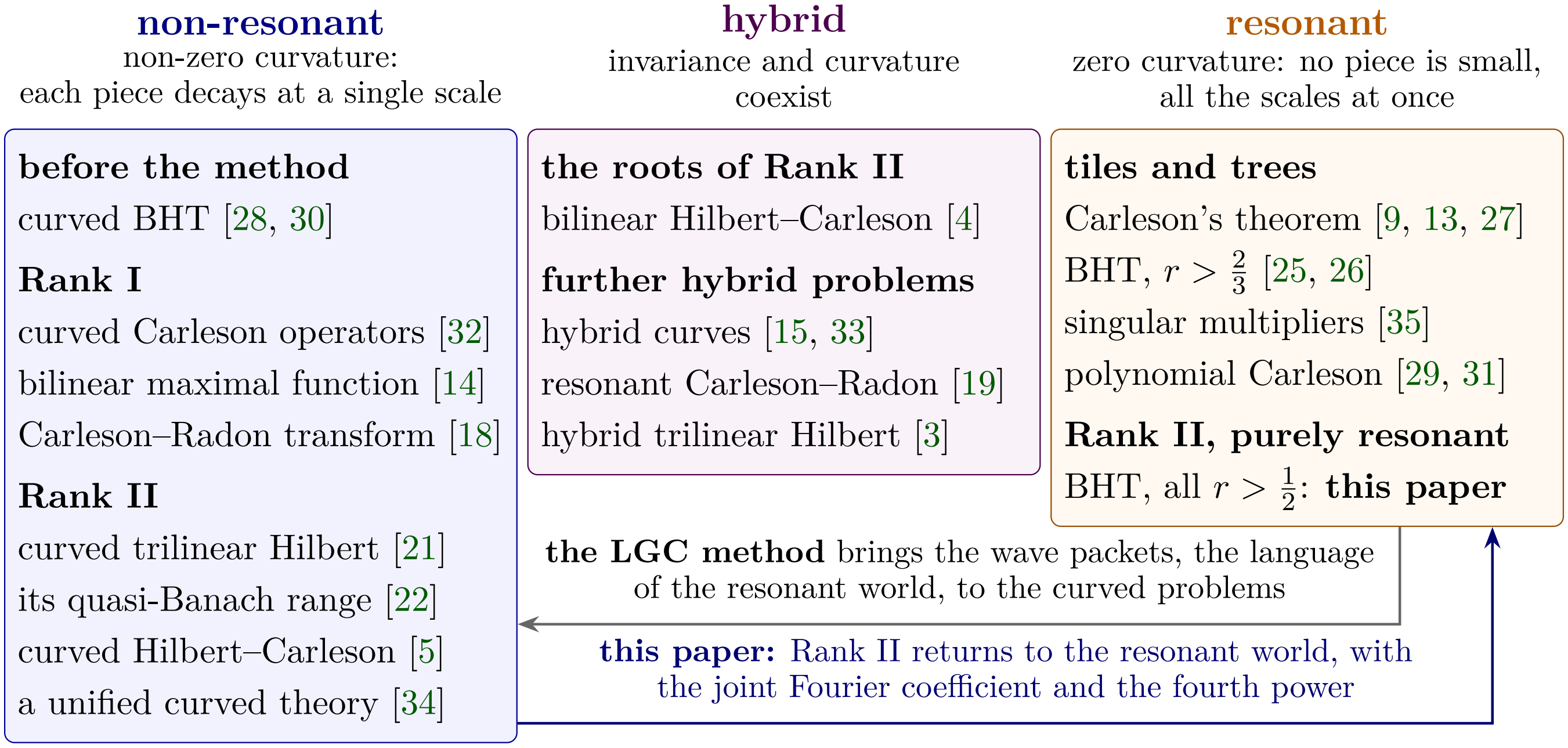
\begin{figure}[!ht]
\centering
\resizebox{\textwidth}{!}{\frontsizes%
\begin{tikzpicture}[x=1cm,y=1cm,>=Stealth,
 col/.style={draw=#1!60!black,rounded corners=3pt,fill=#1!5,font=\small,inner sep=4pt,anchor=north}]
\node[font=\bfseries,blue!50!black] at (0,7.0) {non-resonant};
\node[font=\footnotesize,align=center] at (0,6.4) {non-zero curvature:\\[-1pt] each piece decays at a single scale};
\node[font=\bfseries,violet!60!black] at (5.65,7.0) {hybrid};
\node[font=\footnotesize,align=center] at (5.65,6.4) {invariance and curvature\\[-1pt] coexist};
\node[font=\bfseries,orange!70!black] at (11.3,7.0) {resonant};
\node[font=\footnotesize,align=center] at (11.3,6.4) {zero curvature: no piece is small,\\[-1pt] all the scales at once};
\node[col=blue] (nr) at (0,5.85) {\renewcommand{\arraystretch}{1.22}\begin{tabular}{@{}>{\raggedright\hangindent=0.8em\hangafter=1\arraybackslash}p{5.25cm}@{}}
\textbf{before the method}\\
curved BHT~\cite{Li13,Lie15}\\[3pt]
\textbf{Rank I}\\
curved Carleson operators~\cite{Lie24}\\
bilinear maximal function~\cite{GL20}\\
Carleson--Radon transform~\cite{HsL24}\\[3pt]
\textbf{Rank II}\\
curved trilinear Hilbert~\cite{HL23}\\
its quasi-Banach range~\cite{HL25}\\
curved Hilbert--Carleson~\cite{BHL25}\\
a unified curved theory~\cite{LieLGC}
\end{tabular}};
\node[col=violet] (hy) at (5.65,5.85) {\renewcommand{\arraystretch}{1.22}\begin{tabular}{@{}>{\raggedright\hangindent=0.8em\hangafter=1\arraybackslash}p{5.25cm}@{}}
\textbf{the roots of Rank II}\\
bilinear Hilbert--Carleson~\cite{BBLV24}\\[3pt]
\textbf{further hybrid problems}\\
hybrid curves~\cite{GL25,Lie26}\\
resonant Carleson--Radon~\cite{HsL26}\\
hybrid trilinear Hilbert~\cite{BBL26}
\end{tabular}};
\node[col=orange] (re) at (11.3,5.85) {\renewcommand{\arraystretch}{1.22}\begin{tabular}{@{}>{\raggedright\hangindent=0.8em\hangafter=1\arraybackslash}p{5.25cm}@{}}
\textbf{tiles and trees}\\
Carleson's theorem~\cite{Ca66,Fe73,LT00}\\
BHT, $r>\frac23$~\cite{LT97,LT99}\\
singular multipliers~\cite{MTT02}\\
polynomial Carleson~\cite{Lie09,Lie20}\\[3pt]
\textbf{Rank II, purely resonant}\\
BHT, all $r>\frac12$: \textbf{this paper}
\end{tabular}};
\coordinate (Y1) at ([yshift=-1.05cm]re.south);
\coordinate (Y2) at ([yshift=-2.12cm]re.south);
\draw[->,thick,black!60] ([xshift=1.0cm]re.south) |- (nr.east |- Y1);
\node[font=\footnotesize,anchor=south,align=center] at ([yshift=2pt]7.55,0 |- Y1) {\textbf{the LGC method} brings the wave packets, the language\\[-1pt] of the resonant world, to the curved problems};
\draw[->,thick,blue!45!black] (nr.east |- Y2) -| ([xshift=2.0cm]re.south);
\node[font=\footnotesize,anchor=south,align=center,text=blue!45!black] at ([yshift=2pt]8.05,0 |- Y2) {\textbf{this paper:} Rank~II returns to the resonant world, with\\[-1pt] the joint Fourier coefficient and the fourth power};
\end{tikzpicture}%
}
\caption{\textbf{The paradigm and the program.} The three settings, with the works on which the LGC method rests and those that rely on it. The two arrows are the original direction of the method and the direction of the present paper.}\label{fig:spectrum}
\end{figure}

\smallskip\noindent\textbf{The purely resonant end.} The present paper thus travels in the direction opposite to the original one: the method that brought the language of the resonant world to the curved problems returns to the resonant world, with what it has learned on the way. Figure~\ref{fig:spectrum} gathers the paradigm, the program and the two directions.

\noindent Each step of the method must then be interpreted \emph{in the absence of curvature}:
\begin{itemize}[leftmargin=2.6em,itemsep=1pt,topsep=3pt,beginpenalty=10000]
\item[\textbf{(L)}] there is no phase to linearize: \emph{what selects the resolution?}
\item[\textbf{(G)}] the wave packets remain: \emph{what to do with each energy distribution when no single scale decays?}
\item[\textbf{(C)}] no curvature ties a time to a frequency: \emph{what are the correlations, and where is the cancellation?}
\end{itemize}
With curvature the phase comes first: it dictates the resolution, and with it the wave packets and their correlations. Without it the three questions are answered \emph{in the opposite order}, \textup{(C)}, \textup{(G)}, \textup{(L)}, each answer resting on the previous one; this is the order of the whole paper. The answer to \textup{(L)} --- the inputs themselves select the resolution --- has no counterpart in the curved setting.

\subsection{The two pillars within the paradigm}\label{ss:pillars}
The question \textup{(C)} is answered by the first pillar, which concerns the \emph{operator}; the question \textup{(G)} by the second, which concerns the \emph{inputs}; and the answer to \textup{(L)} grows out of the second. Each is described three times: with curvature, where the method was born; without it, in the classical theory; and without it, in the present paper. Their contrast is the case for the new ideas.

\subsubsection{The first pillar: the correlations, and the joint Fourier coefficient}\label{ss:pillar1}

\noindent\emph{With curvature: one time--frequency correlation.} The frequency of the linearized phase depends on the time interval. On each interval an output point is correlated with a single wave packet of each input, located where the argument of the input lies, and oscillating at a frequency \emph{determined by the time}. The curvature thus ties the frequency location to the spatial (time) location; these correlations form the \emph{time--frequency correlation set} of the LGC method \cite{LieLGC}, and the cancellation is extracted on it, at each single scale.

\begin{figure}[!ht]
\centering
\resizebox{\textwidth}{!}{\frontsizes%
\begin{tikzpicture}[x=1cm,y=1.02cm,>=Stealth,ttl/.style={font=\bfseries\small,align=center},
  tc/.style={blue!50!black},fc/.style={orange!80!black}]
\node[ttl] at (2.55,6.4) {(a) with curvature: one\\ time--frequency correlation};
\draw[->,black!60] (0.2,0.9)--(4.95,0.9) node[right,font=\footnotesize]{$t$};
\draw[->,black!60] (0.2,0.9)--(0.2,5.5);
\node[font=\footnotesize,black!65,anchor=west] at (0.25,5.45) {frequency};
\foreach \k/\y in {0/1.35,1/1.65,2/2.05,3/2.55,4/3.15,5/3.85,6/4.65}{
  \draw[black!45] ({0.35+0.6*\k},0.99)--({0.35+0.6*\k},0.81);
  \draw[blue!55!black,fill=blue!30] ({0.38+0.6*\k},\y-0.17) rectangle ({0.92+0.6*\k},\y+0.17);}
\draw[black!45] (4.55,0.99)--(4.55,0.81);
\draw[dashed,orange!85!black,thick] plot[smooth] coordinates {(0.65,1.35) (1.25,1.65) (1.85,2.05) (2.45,2.55) (3.05,3.15) (3.65,3.85) (4.25,4.65)};
\node[font=\scriptsize,black!75] at (2.45,0.52) {(L) time intervals: the phase is linear};
\node[font=\scriptsize,blue!55!black,anchor=west] at (2.55,1.72) {(G) wave packets};
\node[font=\scriptsize,orange!85!black,align=left,anchor=west] at (0.35,4.55) {(C) time--frequency\\[-1pt] correlation set};
\node[font=\footnotesize,align=center] at (2.55,-0.55) {the curvature ties each time\\ to a frequency: \emph{one} correlation,\\ which decays at a single scale};
\draw[black!25] (5.45,-1.25)--(5.45,6.8);
\begin{scope}[xshift=5.85cm]
\node[ttl] at (5.3,6.4) {(b) without curvature: the correlation decouples\\ into two relations, one along each axis};
\draw[->,black!60] (0.9,0.9)--(6.85,0.9); \node[font=\footnotesize,black!65,anchor=south east] at (6.9,0.95) {space};
\draw[->,black!60] (0.9,0.9)--(0.9,5.5); \node[font=\footnotesize,black!65,anchor=west] at (0.95,5.45) {frequency};
\coordinate (A) at (2.0,2.0); \coordinate (B) at (5.6,2.9); \coordinate (O) at (3.8,4.0);
\draw[black!40,densely dotted] (A)--(2.0,0.9) (B)--(5.6,0.9) (O)--(3.8,0.9);
\draw[black!40,densely dotted] (A)--(0.9,2.0) (B)--(0.9,2.9) (O)--(0.9,4.0);
\fill (A) circle (2.2pt); \fill (B) circle (2.2pt); \fill[black!55] (O) circle (2.6pt);
\node[font=\footnotesize,anchor=north west] at (2.05,1.95) {$f$}; \node[font=\footnotesize,anchor=north east] at (5.55,2.85) {$g$};
\node[font=\footnotesize,anchor=south] at (3.8,4.12) {output};
\draw[tc,very thick] (2.0,0.9)--(5.6,0.9);
\fill[tc] (2.0,0.9) circle (1.7pt) (5.6,0.9) circle (1.7pt) (3.8,0.9) circle (2.2pt);
\node[font=\footnotesize,tc] at (2.0,0.55) {$x-t$}; \node[font=\footnotesize,tc] at (3.8,0.55) {$x$}; \node[font=\footnotesize,tc] at (5.6,0.55) {$x+t$};
\draw[->,tc,thick] (1.85,2.0)--(1.25,2.0); \draw[->,tc,thick] (5.75,2.9)--(6.35,2.9);
\draw[fc,very thick] (0.9,2.0)--(0.9,2.9);
\fill[fc] (0.9,2.0) circle (1.7pt) (0.9,2.9) circle (1.7pt) (0.9,4.0) circle (2.2pt);
\node[font=\footnotesize,fc,anchor=east] at (0.82,2.0) {$\xi_1$}; \node[font=\footnotesize,fc,anchor=east] at (0.82,2.9) {$\xi_2$}; \node[font=\footnotesize,fc,anchor=east] at (0.82,4.0) {$\xi_1{+}\xi_2$};
\draw[decorate,decoration={brace,amplitude=3pt},fc] (1.0,2.86)--(1.0,2.04);
\node[font=\footnotesize,fc,anchor=west] at (1.1,2.45) {$\tau$};
\draw[->,fc,thick] (2.0,2.15)--(2.0,2.65); \draw[->,fc,thick] (5.6,3.05)--(5.6,3.55); \draw[->,fc,thick] (3.8,4.55)--(3.8,5.35);
\node[font=\footnotesize,align=left,anchor=north west,text width=3.5cm,execute at begin node={\hyphenpenalty=10000\exhyphenpenalty=10000}] at (7.1,5.75) {\textcolor{blue!50!black}{\textbf{time correlation} \eqref{eq:timecorr}:} on the space axis, $x$ is the midpoint; opposite translations are free\\[4pt]
\textcolor{orange!80!black}{\textbf{frequency correlation} \eqref{eq:freqcorr}:} on the frequency axis, the kernel prescribes $\tau=\xi_2-\xi_1$; common modulations are free\\[4pt]
$J_\tau(f,g)(x)$ of \eqref{eq:J} holds both: its point $x$, its parameter $\tau$};
\node[font=\footnotesize,align=center] at (3.85,-0.55) {nothing ties a time to a frequency:\\ \emph{two} correlations,\\ and no decay at a single scale};
\end{scope}
\end{tikzpicture}%
}
\caption{\textbf{The first pillar, with and without curvature.} (a) With curvature the wave packet correlated with an output point has, on each time interval, a frequency determined by the time. (b) Without curvature the correlation decouples into the two faces of Figure~\ref{fig:twofaces}, one on each axis of the time--frequency plane; the joint Fourier coefficient holds both.}\label{fig:correlations}
\end{figure}
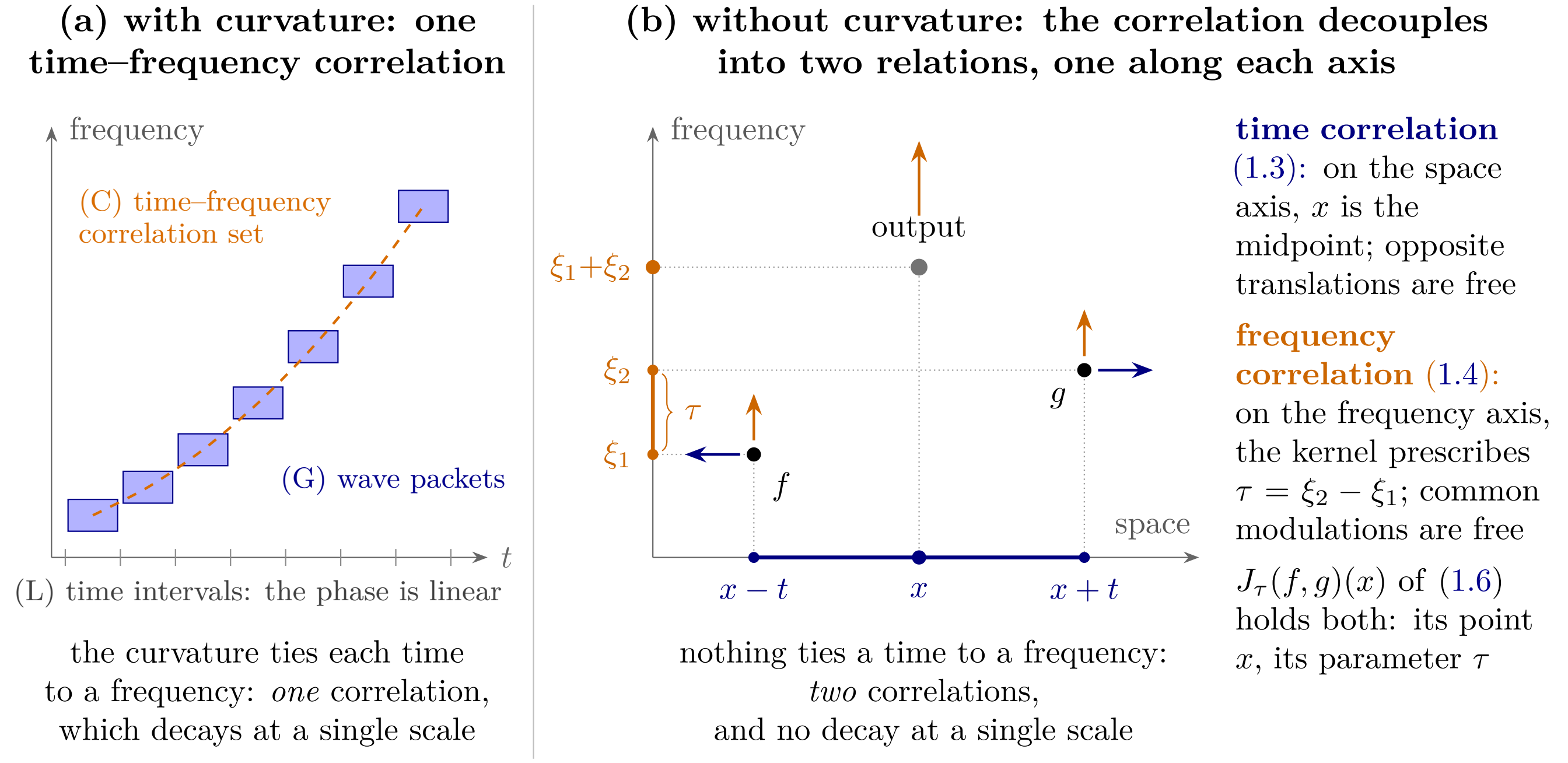

\noindent\emph{Without curvature: the correlation decouples.} Nothing ties a time to a frequency any more, and the correlation \emph{decouples} into the two relations of \S\ref{ss:main}: the time correlation \eqref{eq:timecorr}, among the spatial (time) locations alone, and the frequency correlation \eqref{eq:freqcorr}, among the frequency locations alone. Each leaves one degree of freedom: opposite translations of the two input points, which keep their midpoint, and common modulations, which keep the difference of the two frequencies (Figure~\ref{fig:correlations}).

\noindent\emph{The classical answer: the frequency correlation alone.} Rank~I decomposes each input into wave packets separately. A wave packet resolves the frequencies of its input, and its points only up to the length of its cell. So the resulting model knows the frequency correlation term by term; the time correlation it holds only collectively, as a cancellation among its terms, and the absolute values destroy it (Section~\ref{ss:classic}). Below $\frac23$ this cancellation, within a single scale, is exactly what the model misses (Section~\ref{ss:barrier}).

\noindent\emph{The new answer: the joint Fourier coefficient, both correlations in one object.} For a fixed output point $x$, the \emph{time correlation pairs} are the pairs of input points $(y,z)$ with $y+z=2x$; they form the \emph{line of pairs} of $x$. The joint Fourier coefficient is the Fourier coefficient of $(f,g)$ along this line:
\begin{equation}\label{eq:J}
J_\tau(f,g)(x):=\int_{\R}f(x-t)\,g(x+t)\,e(-\tau t)\,dt ,\qquad J_0(f,g)(x)=(f*g)(2x).
\end{equation}
The change of variables $(y,z)=(x-t,x+t)$ gives, in frequency,
\begin{equation}\label{eq:Jhat}
2\,\wh{J_\tau(f,g)}(2\xi)=\wh f\big(\xi-\tfrac\tau2\big)\,\wh g\big(\xi+\tfrac\tau2\big) :
\end{equation}
$\tau$ is the difference $\xi_2-\xi_1$ of the two input frequencies, and the output oscillates at their sum; in particular $J_\tau(M_bf,M_bg)=M_{2b}J_\tau(f,g)$. \emph{The point $x$ holds the time correlation, and the parameter $\tau$ the frequency correlation.} The operator is the exact superposition
\begin{equation}\label{eq:BHTJ}
\BHT(f,g)=-i\pi\!\int_{\R}\sgn(\tau)\,J_{-\tau}(f,g)\,d\tau ,
\end{equation}
in which the kernel prescribes the frequency $\tau$ and nothing else: there is no maximization in $\tau$, in contrast with the curved Rank~II method. Rank~II keeps $J_\tau(f,g)$ whole: the pair can then be acted upon \emph{before} it is separated, through its spatial degree of freedom, the translations (Section~\ref{ss:new}).

\subsubsection{The second pillar: the sparse--uniform dichotomy}\label{ss:pillar2}
In \cite{LieLGC} the behavior of the curved multilinear and maximal oscillatory singular integrals is shown to be governed by one time--frequency manifestation, the \emph{concentration--dispersion dichotomy}; on the inputs it takes the form of the \emph{sparse--uniform dichotomy}.

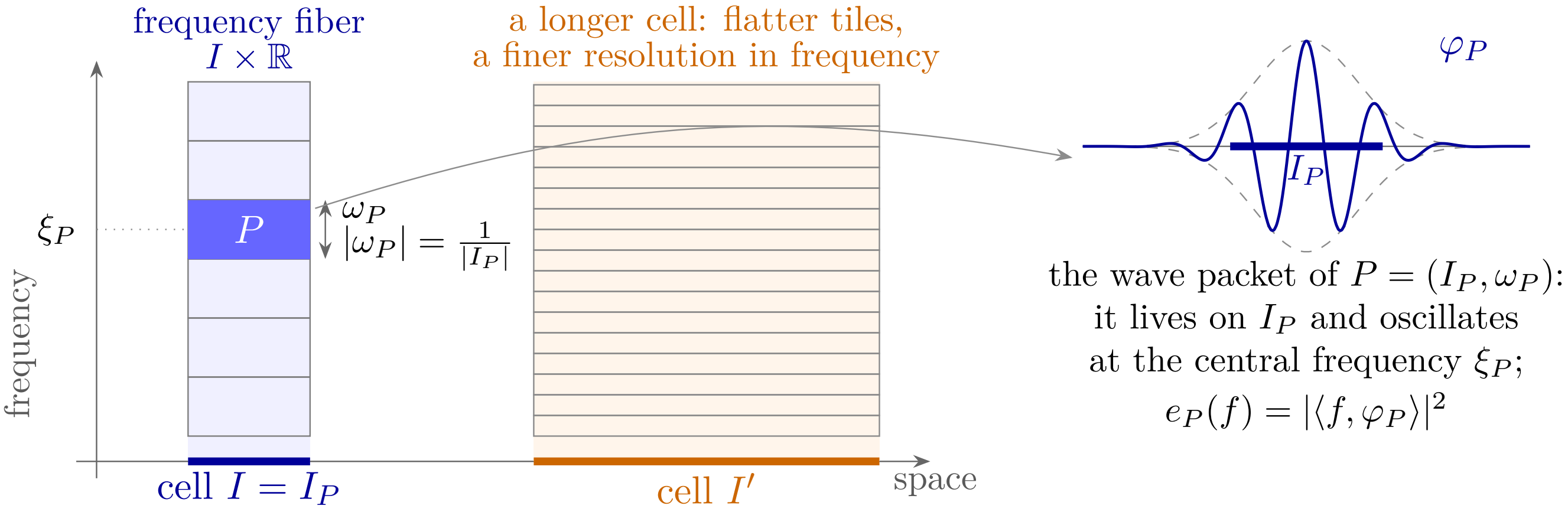
\begin{figure}[!ht]
\centering
\resizebox{\textwidth}{!}{\frontsizes%
\begin{tikzpicture}[x=1cm,y=0.83cm,>=Stealth]
\draw[->,black!60] (-0.2,0)--(8.2,0);
\node[font=\footnotesize,black!65] at (8.25,-0.28) {space};
\draw[->,black!60] (0,-0.2)--(0,4.75);
\node[font=\footnotesize,black!65,rotate=90] at (-0.75,1.4) {frequency};
\fill[blue!6] (0.9,0) rectangle (2.1,4.5);
\foreach \k in {0,...,5}{\draw[black!50] (0.9,0.3+0.7*\k) rectangle (2.1,1.0+0.7*\k);}
\fill[blue!60] (0.9,2.4) rectangle (2.1,3.1);
\node[font=\small,white] at (1.5,2.75) {$P$};
\draw[line width=2.2pt,blue!60!black] (0.9,0)--(2.1,0);
\node[font=\small,blue!60!black] at (1.5,-0.32) {cell $I=I_P$};
\draw[<->,black!60] (2.25,2.4)--(2.25,3.1);
\node[font=\footnotesize,anchor=west] at (2.27,2.95) {$\omega_P$};
\node[font=\footnotesize,anchor=west] at (2.27,2.55) {$\abs{\omega_P}=\frac1{\abs{I_P}}$};
\draw[black!45,dotted] (0,2.75)--(0.9,2.75); \node[font=\footnotesize,anchor=east] at (-0.05,2.75) {$\xi_P$};
\node[font=\footnotesize,blue!60!black,align=center] at (1.5,5.0) {frequency fiber\\[-2pt] $I\times\R$};
\fill[orange!8] (4.3,0) rectangle (7.7,4.5);
\foreach \k in {0,...,16}{\draw[black!45] (4.3,0.3+0.245*\k) rectangle (7.7,0.545+0.245*\k);}
\draw[line width=2.2pt,orange!80!black] (4.3,0)--(7.7,0);
\node[font=\small,orange!80!black] at (6.0,-0.32) {cell $I'$};
\node[font=\footnotesize,orange!80!black,align=center] at (6.0,5.0) {a longer cell: flatter tiles,\\[-2pt] a finer resolution in frequency};
\begin{scope}[xshift=11.9cm,yshift=3.1cm]
\draw[black!55] (-2.2,0)--(2.2,0);
\draw[line width=2.2pt,blue!60!black] (-0.75,0)--(0.75,0);
\node[font=\footnotesize,blue!60!black] at (0,-0.28) {$I_P$};
\draw[black!45,dashed] plot[smooth,domain=-2.2:2.2,samples=50] (\x,{1.25*exp(-(\x/0.72)^2)});
\draw[black!45,dashed] plot[smooth,domain=-2.2:2.2,samples=50] (\x,{-1.25*exp(-(\x/0.72)^2)});
\draw[blue!60!black,thick] plot[smooth,domain=-2.2:2.2,samples=160] (\x,{1.25*exp(-(\x/0.72)^2)*cos(deg(9*\x))});
\node[font=\small,blue!60!black] at (1.55,1.15) {$\varphi_P$};
\node[font=\footnotesize,align=center] at (0,-2.35) {the wave packet of $P=(I_P,\omega_P)$:\\ it lives on $I_P$ and oscillates\\ at the central frequency $\xi_P$;\\[2pt] $e_P(f)=\abs{\ip f{\varphi_P}}^2$};
\end{scope}
\draw[->,black!45] (2.15,3.0) to[bend left=14] (9.6,3.6);
\end{tikzpicture}%
}
\caption{\textbf{Cells, frequency fibers, tiles.} The frequency fiber above a cell $I$ is cut into tiles $P=(I_P,\omega_P)$ with $I_P=I$ and $\abs{\omega_P}=\abs{I_P}^{-1}$, each with its wave packet; the energies of a fiber add up, on average over the translates of the lattice of their frequencies, to the energy of the input above the cell.}\label{fig:cells}
\end{figure}

\smallskip\noindent\emph{Cells, frequency fibers, tiles, energies.} These are the objects on which the concentration--dispersion dichotomy is read (Figure~\ref{fig:cells}).

\noindent A \emph{cell} is a dyadic interval $I$; its length is the resolution at which an input is examined. Above it stands the \emph{frequency fiber} $I\times\R$, measured at the scale $\abs I^{-1}$. A \emph{tile} is a rectangle $P=(I_P,\omega_P)$ of area one: the dyadic interval $I_P$ is its \emph{spatial location}, the interval $\omega_P$ its \emph{frequency location}, and $\abs{\omega_P}=\abs{I_P}^{-1}$. We also write $P=(I_P,\xi_P)$, with $\xi_P:=c(\omega_P)$ the \emph{central frequency} of the tile, which represents all the frequencies of $\omega_P$.\footnote{\label{fn:conv}For an interval $I$, $\abs I$ is its length, $c(I)$ its center and $\lambda I$ its concentric dilate; $\ip uv:=\int u\,\bar v$. Constants $C,c$ are absolute unless indicated and may change from line to line; $A\lesssim B$ means $A\le CB$, and $A\approx B$ means $A\lesssim B\lesssim A$.} To each tile is attached its \emph{wave packet}
\begin{equation}\label{eq:wp}
\varphi_P(y):=\abs{I_P}^{-1/2}\,\varphi\Big(\frac{y-c(I_P)}{\abs{I_P}}\Big)\,e(\xi_P\,y),
\end{equation}
where $\varphi$ is a fixed real bump function with $\wh\varphi$ supported near the origin: the wave packet lives on $I_P$ and oscillates at the frequency $\xi_P$. An input $f$ attaches to each tile the \emph{energy} $e_P(f):=\abs{\ip f{\varphi_P}}^2$, and the energies of the tiles above a cell $I$ add up to the energy of the input on the cell, measured with the bump function of the cell: by Plancherel's theorem, on average over the translates of the lattice of the $\xi_P$,
\[
\sum_{P:\ I_P=I}e_P(f)\;=\;\int_{\R}\abs{f(y)}^2\,\varphi\Big(\frac{y-c(I)}{\abs I}\Big)^2dy .
\]

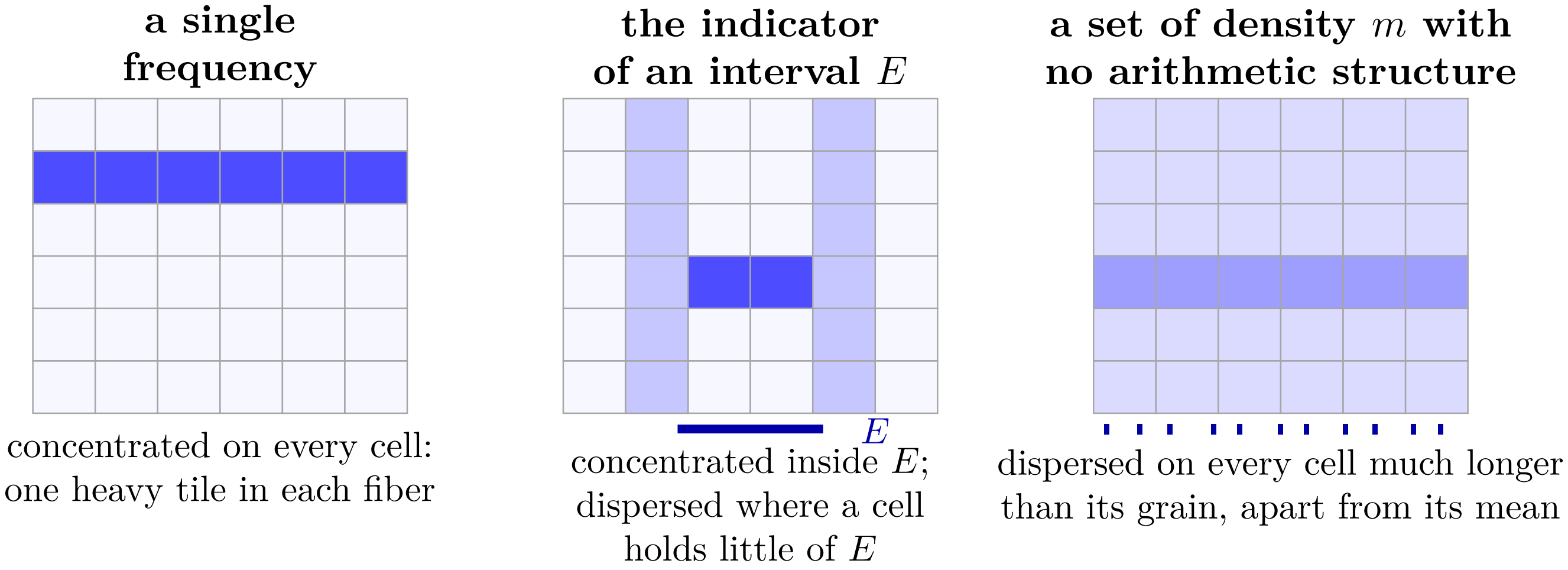
\begin{figure}[!ht]
\centering
\resizebox{\textwidth}{!}{\frontsizes%
\begin{tikzpicture}[x=1cm,y=0.84cm,>=Stealth]
\node[font=\small\bfseries,align=center] at (1.8,4.5) {a single\\ frequency};
\foreach \i in {0,...,5}{\foreach \k in {0,...,5}{\draw[black!35,fill=blue!3] (0.6*\i,0.3+0.6*\k) rectangle (0.6*\i+0.6,0.9+0.6*\k);}}
\foreach \i in {0,...,5}{\draw[black!35,fill=blue!70] (0.6*\i,2.7) rectangle (0.6*\i+0.6,3.3);}
\node[font=\footnotesize,align=center] at (1.8,-0.35) {concentrated on every cell:\\ one heavy tile in each fiber};
\begin{scope}[xshift=5.1cm]
\node[font=\small\bfseries,align=center] at (1.8,4.5) {the indicator\\ of an interval $E$};
\foreach \i in {0,...,5}{\foreach \k in {0,...,5}{\draw[black!35,fill=blue!3] (0.6*\i,0.3+0.6*\k) rectangle (0.6*\i+0.6,0.9+0.6*\k);}}
\foreach \i in {2,3}{\draw[black!35,fill=blue!70] (0.6*\i,1.5) rectangle (0.6*\i+0.6,2.1);}
\foreach \i in {1,4}{\foreach \k in {0,...,5}{\draw[black!35,fill=blue!22] (0.6*\i,0.3+0.6*\k) rectangle (0.6*\i+0.6,0.9+0.6*\k);}}
\draw[line width=2.4pt,blue!65!black] (1.1,0.12)--(2.5,0.12);
\node[font=\footnotesize,blue!65!black] at (3.0,0.1) {$E$};
\node[font=\footnotesize,align=center] at (1.8,-0.74) {concentrated inside $E$;\\ dispersed where a cell\\ holds little of $E$};
\end{scope}
\begin{scope}[xshift=10.2cm]
\node[font=\small\bfseries,align=center] at (1.8,4.5) {a set of density $m$ with\\ no arithmetic structure};
\foreach \i in {0,...,5}{\foreach \k in {0,...,5}{\draw[black!35,fill=blue!14] (0.6*\i,0.3+0.6*\k) rectangle (0.6*\i+0.6,0.9+0.6*\k);}}
\foreach \i in {0,...,5}{\draw[black!35,fill=blue!38] (0.6*\i,1.5) rectangle (0.6*\i+0.6,2.1);}
\foreach \p in {0.1,0.42,0.71,1.13,1.38,1.77,2.02,2.4,2.68,3.05,3.31}{\fill[blue!65!black] (\p,0.06) rectangle (\p+0.05,0.18);}
\node[font=\footnotesize,align=center] at (1.8,-0.55) {dispersed on every cell much longer\\ than its grain, apart from its mean};
\end{scope}
\end{tikzpicture}%
}
\caption{\textbf{Three inputs at one resolution} (dark: heavy tiles; pale: light tiles): a single frequency, the indicator of an interval $E$, and a set of density $m$ with no arithmetic structure.}\label{fig:threeinputs}
\end{figure}

\noindent\emph{The concentration--dispersion dichotomy.} Everything depends on one question, always the same:
\begin{center}
\emph{do a few of the tiles above a cell hold a significant proportion of its energy, or does none?}
\end{center}
\noindent If a few wave packets --- the \emph{heavy} ones --- do, the energy is \emph{concentrated}, and the input is \emph{sparse} on $I$: a significant part of it is, on the cell, a few pure frequencies. If none does, the energy is \emph{dispersed}, and the input is \emph{uniform} on $I$. Three examples fix the ideas (Figure~\ref{fig:threeinputs}): a single frequency; the indicator function of an interval; and that of a set of density $m$ \emph{with no arithmetic structure} --- a union of many very short intervals, whose length we call its \emph{grain}, placed so that, at the scales above the grain, apart from the mean, no wave packet is heavy. The density alone would not be enough: equally spaced short intervals may have the same density, and their energy is concentrated at the multiples of the inverse of the spacing (\S\ref{ss:spread}).

\noindent Whether an input is sparse or uniform thus depends on the cell \emph{and on the resolution}. The three inputs will return: the first is the model of a tree (\S\ref{ss:trees0}), the second shows the root of the barrier (\S\ref{ss:counter}), the third is the input that the classical count misjudges (\S\ref{ss:dictates}).

\smallskip\noindent\emph{With curvature: both cases give decay} at each single scale, dispersion by oscillation and concentration by a level set analysis \cite{LieLGC}; the phase dictates the resolution.

\noindent\emph{The classical answer: concentration is organized, dispersion is measured.} In the absence of curvature no single scale decays, and a concentrated input is not damped at all: if $g=e(b\,\cdot)$, then
\begin{equation}\label{eq:singlefreq}
\BHT(f,e(b\,\cdot))=M_{2b}\,\mathcal H\,M_{-b}f,\qquad\mathcal Hf(x):=\pv\!\int f(x-t)\,\frac{dt}t ,
\end{equation}
a Hilbert transform conjugated by modulations: the frequency passes through the operator. Hence concentration is \emph{organized}, into trees, on each of which the operator acts as a modulated Hilbert transform; and dispersion is \emph{measured}, over all the scales at once, by the sizes of the trees and by their count, which rests on the conservation of energy (Section~\ref{ss:classic}).
\begin{keyline}
In the classical theory the concentration--dispersion dichotomy is only \emph{observed}:\\ the count knows the energy of an input, and not its distribution.
\end{keyline}

\begin{figure}[!ht]
\centering
\resizebox{\textwidth}{!}{\frontsizes%
\begin{tikzpicture}[x=1.08cm,y=1.17cm,>=Stealth]
\node[font=\small\bfseries] at (2.9,4.75) {concentrated: the input is sparse on $I$};
\foreach \k in {0,...,11}{\draw[black!45,fill=blue!3] (0,0.3+0.3*\k) rectangle (1.1,0.6+0.3*\k);}
\draw[black!45,fill=blue!70] (0,2.4) rectangle (1.1,2.7);
\draw[black!45,fill=blue!22] (0,2.1) rectangle (1.1,2.4);
\draw[black!45,fill=blue!14] (0,2.7) rectangle (1.1,3.0);
\draw[line width=2pt,blue!60!black] (0,0.1)--(1.1,0.1); \node[font=\footnotesize] at (0.55,-0.15) {$I$};
\draw[black!50] (1.5,0.3)--(1.5,3.9);
\foreach \k/\w in {0/0.04,1/0.03,2/0.05,3/0.04,4/0.06,5/0.10,6/0.42,7/2.1,8/0.27,9/0.07,10/0.04,11/0.03}{\fill[blue!65] (1.5,0.34+0.3*\k) rectangle (1.5+\w,0.56+0.3*\k);}
\node[font=\footnotesize,anchor=west] at (3.65,2.55) {heavy};
\node[font=\footnotesize] at (2.5,-0.15) {energies $e_P(f)$};
\begin{scope}[xshift=4.9cm,yshift=1.0cm]
\draw[black!50] (-0.1,0)--(1.9,0);
\draw[blue!60!black,thick] plot[smooth,domain=0:1.8,samples=80] (\x,{0.55*cos(deg(17*\x))});
\node[font=\footnotesize,align=center] at (0.9,-1.05) {$f$ on $I$:\\ one frequency};
\end{scope}
\node[font=\footnotesize] at (2.9,4.25) {$\sum e_P^2\approx(\sum e_P)^2$};
\draw[black!25] (7.6,-0.55)--(7.6,4.9);
\begin{scope}[xshift=9.15cm]
\node[font=\small\bfseries] at (2.9,4.75) {dispersed: the input is uniform on $I$};
\foreach \k in {0,...,11}{\draw[black!45,fill=blue!20] (0,0.3+0.3*\k) rectangle (1.1,0.6+0.3*\k);}
\draw[line width=2pt,blue!60!black] (0,0.1)--(1.1,0.1); \node[font=\footnotesize] at (0.55,-0.15) {$I$};
\draw[black!50] (1.5,0.3)--(1.5,3.9);
\foreach \k/\w in {0/0.24,1/0.29,2/0.22,3/0.31,4/0.26,5/0.23,6/0.30,7/0.25,8/0.28,9/0.21,10/0.27,11/0.24}{\fill[blue!65] (1.5,0.34+0.3*\k) rectangle (1.5+\w,0.56+0.3*\k);}
\node[font=\footnotesize,anchor=west] at (1.95,3.75) {$M$ light wave packets};
\node[font=\footnotesize] at (2.5,-0.15) {energies $e_P(f)$};
\begin{scope}[xshift=4.9cm,yshift=1.0cm]
\draw[black!50] (-0.1,0)--(1.9,0);
\draw[blue!60!black,thick] plot[smooth,domain=0:1.8,samples=140] (\x,{0.2*cos(deg(11*\x))+0.19*cos(deg(23*\x+1))+0.2*cos(deg(37*\x+2))+0.18*cos(deg(51*\x+0.5))});
\node[font=\footnotesize,align=center] at (0.8,-1.05) {$f$ on $I$:\\ many frequencies};
\end{scope}
\node[font=\footnotesize] at (2.9,4.25) {$\sum e_P^2\approx\frac1M(\sum e_P)^2$};
\end{scope}
\end{tikzpicture}%
}
\caption{\textbf{The concentration--dispersion dichotomy above one cell.} The sum of the squares of the energies distinguishes the two cases; the sum of the energies does not.}\label{fig:dichotomy}
\end{figure}
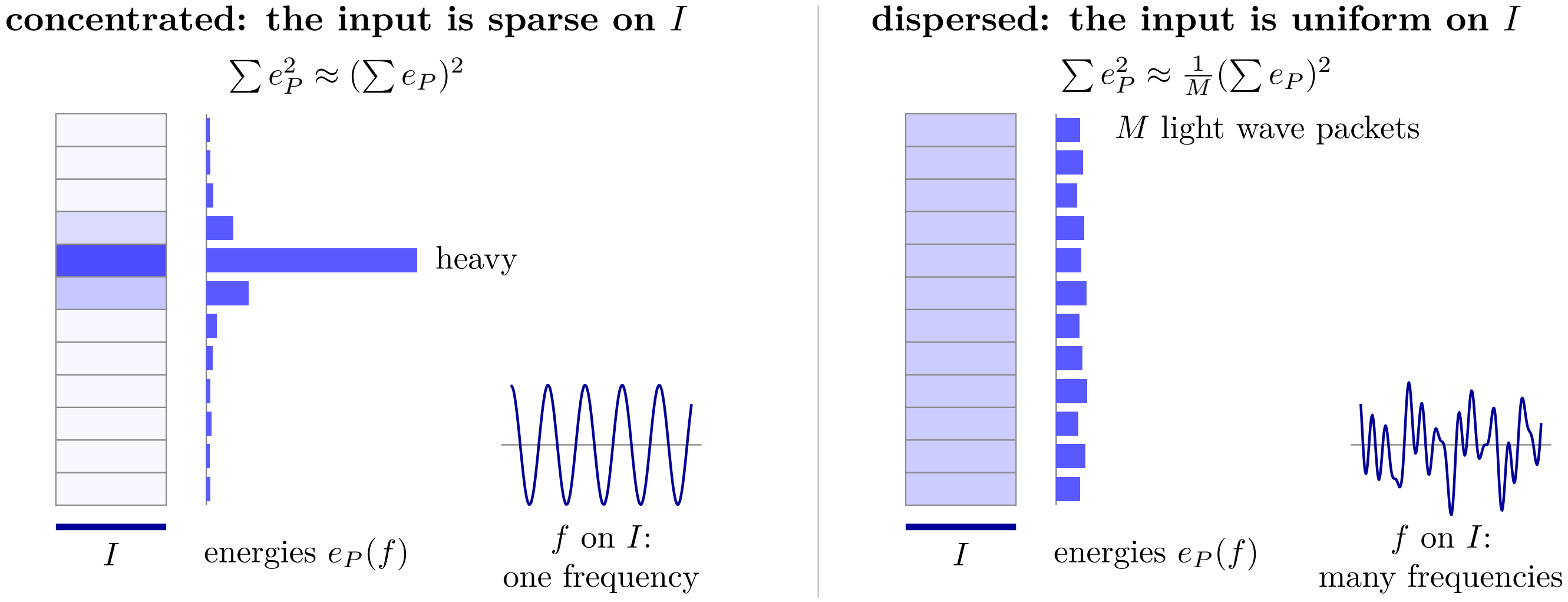

\noindent\emph{The new answer: one dichotomy, two manifestations.} What the count does not know is told by the \emph{sum of the squares of the energies}, as in \eqref{eq:twopointorigin}:
\begin{equation}\label{eq:dispintro}
\sum_{I_P=I}e_P(f)^2\;\le\;\Big(\max_{I_P=I}e_P(f)\Big)\sum_{I_P=I}e_P(f) .
\end{equation}
If $A$ is the energy above the cell, the left side is $A^2$ when one tile holds it --- \emph{concentration} --- and $M\,(A/M)^2=A^2/M$ when $M$ tiles hold $A/M$ each --- \emph{dispersion}. The left side of \eqref{eq:dispintro} is a fourth power of the input; its counterpart for a function $f$ on the line is (\S\ref{ss:norm})
\[
\norm{\wh f}_{L^4}^4\;=\;2\,\norm{J_0(f,f)}_{L^2}^2\;=\;\int_{\R}\abs{\ip f{f(\cdot-t)}}^2\,dt :
\]
one quantity with two readings, in frequency and in space. Figure~\ref{fig:dichotomy} shows the two cases, concentration and dispersion. Each of the two readings has its task.

\begin{itemize}[leftmargin=2.3em,itemsep=2pt,topsep=3pt]
\item[\textbf{(A)}] \emph{In frequency,} the first norm says how the energy of the input is distributed among the frequencies. This reading \emph{measures dispersion}: it replaces the energy in the count of the trees, and a uniform input then has few of them (\S\ref{ss:norm}).
\item[\textbf{(B)}] \emph{In space,} the second norm is that of the joint Fourier coefficient \eqref{eq:J} of the input with itself: it says how the time correlation pairs of the input gather on common midpoints or, equivalently (the last integral), how much of itself the input meets again after a translation. This reading \emph{decides the sparse--uniform dichotomy}: an input is either diluted by the translations, and then small in the fourth power, or contains sparse pieces, which many translations keep in place (\S\ref{ss:spread}). And it \emph{uses concentration}: on these translations lives a pair of functions that localizes the two inputs, and the output at the midpoint, inside the joint Fourier coefficient --- the \emph{joint space-localizing pair}, for short the \emph{localizing pair} (\S\ref{ss:second}).
\end{itemize}
Through (B) the two pillars meet: \emph{the time correlation, which Rank~I loses on the operator, is read on the inputs, via their joint Fourier coefficients, and returned to it by the localizing pair.}

\noindent\emph{The resolution.} The question \textup{(L)} asks what dictates the length of the cells on which an input is read:
\begin{itemize}[leftmargin=1.6em,itemsep=1pt,topsep=2pt]
\item \emph{with curvature, the phase} of the operator, together with the scale of its kernel;
\item \emph{in the classical theory, the kernel} alone, whose scale is transferred to the wave packets;
\item \emph{in the present paper, the inputs themselves:} at each of its points an input has a \emph{stopping scale}, for each density at which it is examined, which separates the scales at which it is uniform around the point from those at which the point belongs to a sparse piece (\S\ref{ss:resolution}).
\end{itemize}

\noindent\emph{The return to Rank~I.} Once the localizing pair has imposed the time correlation, the localized inputs are handed back to the wave packets, which exploit the frequency correlation as before: their model can now be summed in absolute values (\S\ref{ss:return}).

\subsection{Structure of the paper}\label{ss:read}
The rest of the paper tells the story twice, in two parts that answer to each other.
\begin{itemize}[leftmargin=1.6em,itemsep=2pt,topsep=3pt]
\item \emph{Part~I --- the outline} (Sections~\ref{ss:classic}--\ref{ss:new}) tells it through intuition, concepts and pictures. Section~\ref{ss:classic}: what Rank~I captures, and what it loses. Section~\ref{ss:barrier}: why this loss is the root of the barrier, and the five requirements \textup{(R1)--(R5)} that it dictates: to \emph{keep} the inputs together, to \emph{measure} dispersion, to \emph{decide} the dichotomy, to \emph{use} concentration, to \emph{select} the resolution. Section~\ref{ss:new}: how Rank~II meets them, each in a \emph{Key Heuristic} of the same number, and returns to Rank~I.
\item \emph{Part~II --- the proof} (Sections~\ref{sec:strategy}--\ref{sec:main} and the Appendix) follows the same order, with exact estimates: each Key Heuristic becomes a theorem, and what the heuristics leave out is supplied. Each step opens with its heuristic, and closes with the question that the next one answers.
\end{itemize}
\noindent The hinge between the two is Table~\ref{tab:challenges}, which sets each heuristic against its theorem. Table~\ref{tab:dictionary} gathers the Introduction: the two pillars, described three times.
\begin{table}[!ht]\footnotesize\renewcommand{\arraystretch}{1.0}
\begin{tabular}{@{}>{\raggedright\arraybackslash}p{0.123\textwidth}>{\raggedright\arraybackslash}p{0.215\textwidth}>{\raggedright\arraybackslash}p{0.285\textwidth}>{\raggedright\arraybackslash}p{0.30\textwidth}@{}}\toprule
& \emph{with curvature:}\newline\emph{the LGC method} \cite{LieLGC} & \emph{without curvature:}\newline\emph{the classical theory (Rank~I)} & \emph{without curvature:}\newline\emph{the present paper (Rank~II)}\\\midrule
\multicolumn{4}{@{}l}{\emph{Step (C) --- the first pillar: the correlations}}\\
correlations & one, in time--frequency, tied by the curvature & two, decoupled; only the frequency correlation is captured & both, inside the joint Fourier coefficient $J_\tau(f,g)(x)$\\
cancellation & at each single scale & \textbf{none at a single scale}: inside a tree, and between the trees & \textbf{also at a single scale}: the time correlation\\\midrule
\multicolumn{4}{@{}l}{\emph{Step (G) --- the second pillar: the sparse--uniform dichotomy}}\\
dispersion & decays by oscillation & is measured: the trees are counted by the energy & is measured: the trees are counted by the fourth power\\
concentration & decays by a level set analysis & is organized into trees & is organized into trees, and used: the localizing pair\\\midrule
\multicolumn{4}{@{}l}{\emph{Step (L) --- the resolution, and the outcome}}\\
resolution & dictated by the kernel and the phase & dictated by the scale of the kernel alone & selected by the inputs: the stopping scales\\
the model & absolutely summable & absolutely summable for $r>\frac23$ & absolutely summable for $r>\frac12$\\\bottomrule
\end{tabular}
\vspace{2pt}
\caption{\textbf{The case for the new ideas:} the two pillars, described three times.}\label{tab:dictionary}
\end{table}

\FloatBarrier
\partheading{Part I}{From the classical to the new approach:\\[2pt] an outline of the main ideas}{From the classical to the new approach: an outline of the main ideas}

\section{The classical approach: Rank I and the frequency correlation}\label{ss:classic}
The method of Lacey and Thiele \cite{LT97,LT99} is of \emph{Rank~I} \cite{LieLGC}: each input is decomposed into wave packets \emph{separately}, and absolute values are placed on the individual coefficients. We follow it to the end with one question in mind: \emph{what becomes of the time correlation?}

\subsection{The Gabor decomposition: tri-tiles}\label{ss:tritiles0}
For the bilinear Hilbert transform the step (G) is an exact identity (Section~\ref{sec:tiles}). For a scale $s>0$, dyadic or not, let the cells $I$ of length $s$ partition the line, and put $\varphi_I(y):=\varphi((y-c(I))/s)$ for a suitably normalized bump function $\varphi$. For $\epsilon=\pm1$ and $\xi\in\R$, the \emph{tri-tile} $\vP=(P_1,P_2,P_3)$ consists of three tiles with the common spatial location $I_{\vP}:=I$ and the central frequencies
\begin{equation}\label{eq:threewp}
\xi_{P_1}:=\xi+\frac\epsilon s,\qquad\xi_{P_2}:=\xi-\frac\epsilon s,\qquad\xi_{P_3}:=-2\xi ,
\end{equation}
with the wave packets $\varphi_{P_j}(y):=s^{-1/2}\varphi_I(y)\,e(\xi_{P_j}y)$ and the coefficients $a_{P_j}(u):=\ip u{\varphi_{P_j}}$; $\xi$ is the \emph{frequency} of the tri-tile. For the trilinear form $\Lambda(f,g,h):=\int\BHT(f,g)\,h$, with $h$ the \emph{dual function},
\begin{equation}\label{eq:rankImodel}
\Lambda(f,g,h)\;=\;-i\pi\sum_{\epsilon=\pm1}\epsilon\int_0^\infty\sum_{\abs I=s}s^{1/2}\int_{\R}a_{P_1}(f)\,a_{P_2}(g)\,a_{P_3}(h)\;d\xi\;\frac{ds}s .
\end{equation}
All the tri-tiles of the frequency fiber above a cell enter with the same weight: nothing in \eqref{eq:rankImodel} depends on $\xi$ except the coefficients.

\subsection{The crux: a tri-tile captures the frequency correlation, and not the time correlation}\label{ss:crux}
\begin{figure}[!ht]
\centering
\resizebox{\textwidth}{!}{\frontsizes%
\begin{tikzpicture}[x=1cm,y=0.98cm,>=Stealth,every node/.append style={font=\footnotesize},
  verdict/.style={draw=black!45,rounded corners=2pt,align=left,anchor=north,inner sep=5pt}]
\node[font=\bfseries\small,align=center] at (3.2,3.75) {(a) the frequency correlation:\\ captured by every tri-tile $\vP=(P_1,P_2,P_3)$};
\draw[->,black!60] (0,-2.3)--(0,2.6) node[above]{frequency};
\draw[->,black!60] (-0.1,-2.2)--(5.6,-2.2) node[below left]{space};
\fill[black!5] (1.0,-2.2) rectangle (2.3,2.5);
\draw[line width=2.2pt,black!65] (1.0,-2.2)--(2.3,-2.2); \node at (1.65,-2.55) {$I=I_{\vP}$, $\abs I=s$};
\draw[black!40] (-0.08,0)--(0.08,0); \node[anchor=east] at (-0.1,0) {$0$};
\draw[dashed,black!45] (0.95,1.4)--(2.3,1.4); \draw[dotted,black!45] (0,1.4)--(0.3,1.4); \node[anchor=east] at (-0.1,1.4) {$\xi$};
\draw[blue!60!black,fill=blue!30] (1.0,1.67) rectangle (2.3,2.13); \node at (1.65,1.9) {$P_1$};
\draw[blue!60!black,fill=blue!30] (1.0,0.67) rectangle (2.3,1.13); \node at (1.65,0.9) {$P_2$};
\draw[orange!80!black,fill=orange!30] (1.0,-1.83) rectangle (2.3,-1.37); \node at (1.65,-1.6) {$P_3$};
\draw[decorate,decoration={brace,amplitude=3pt}] (2.4,1.9)--(2.4,0.9) node[midway,right=3pt,align=left]{$\xi_{P_1}-\xi_{P_2}=\frac{2\epsilon}s$:\\ the difference that\\ the kernel prescribes};
\node[align=left,anchor=west] at (2.4,-1.6) {$\xi_{P_3}=-(\xi_{P_1}+\xi_{P_2})$:\\ the sum, at the output};
\draw[->,blue!60!black,thick] (0.72,0.67)--(0.72,1.37); \node[blue!60!black,anchor=east] at (0.69,0.98) {$+b$};
\draw[->,orange!80!black,thick] (0.72,-0.93)--(0.72,-1.83); \node[orange!80!black,anchor=east] at (0.69,-1.45) {$-2b$};
\node[verdict,text width=6.6cm,fill=blue!5] at (3.55,-2.95) {\textbf{Captured.} Three \emph{frequency} locations, resolved up to $1/s$: all that the scale $s$ asks. A common modulation $M_b$ moves the tri-tile: the frequency degree of freedom. It survives the absolute values.};
\draw[black!25] (7.2,-5.6)--(7.2,4.1);
\begin{scope}[xshift=8.1cm]
\node[font=\bfseries\small,align=center] at (4.2,3.75) {(b) the time correlation:\\ captured by no tri-tile};
\fill[black!5] (0.6,-2.2) rectangle (7.8,2.5);
\draw[->,black!60] (0,-2.3)--(0,2.6) node[above]{frequency};
\draw[->,black!60] (-0.1,-2.2)--(8.45,-2.2) node[above left]{space};
\draw[line width=2.2pt,black!65] (0.6,-2.2)--(7.8,-2.2);
\node at (4.2,-2.55) {the cell $I$: \emph{one} spatial location for the three tiles of a tri-tile};
\draw[blue!60!black,fill=blue!30] (1.3,1.0) rectangle (2.2,1.5); \node at (1.75,1.25) {$P^1$};
\draw[orange!80!black,fill=orange!30] (3.75,1.0) rectangle (4.65,1.5); \node at (4.2,1.25) {$P^3$};
\draw[blue!60!black,fill=blue!30] (6.2,1.0) rectangle (7.1,1.5); \node at (6.65,1.25) {$P^2$};
\draw[dotted,black!55] (1.75,1.0)--(1.75,-2.2); \draw[dotted,black!55] (4.2,1.0)--(4.2,-2.2); \draw[dotted,black!55] (6.65,1.0)--(6.65,-2.2);
\fill (1.75,-2.2) circle (1.8pt); \fill[orange!85!black] (4.2,-2.2) circle (2pt); \fill (6.65,-2.2) circle (1.8pt);
\node[fill=black!5,inner sep=1pt] at (1.75,-1.85) {$x-t$}; \node[fill=black!5,inner sep=1pt] at (4.2,-1.85) {$x$}; \node[fill=black!5,inner sep=1pt] at (6.65,-1.85) {$x+t$};
\draw[<-,blue!60!black,thick] (1.15,1.78)--(2.3,1.78); \draw[->,blue!60!black,thick] (6.1,1.78)--(7.25,1.78);
\node[align=center,fill=black!5,inner sep=1pt] at (4.2,2.27) {opposite translations: the spatial degree of freedom};
\node[align=center,fill=white,inner sep=2.5pt,draw=black!30,rounded corners=1.5pt] at (4.2,0.1) {the operator asks: $(x-t)+(x+t)=2x$, \emph{exactly}};
\node[align=center,fill=white,inner sep=2.5pt,draw=black!30,rounded corners=1.5pt] at (4.2,-0.95) {a tri-tile above $I$ knows: the three points lie in $I$};
\node[verdict,text width=7.75cm,fill=orange!7] at (4.2,-2.95) {\textbf{Not captured.} The uncertainty principle: space is resolved up to $s$ only. The exact relation is recorded only by the superposition of the tri-tiles above $I$ over their frequency $\xi$, with equal weights \eqref{eq:superp}. The absolute values destroy it.};
\end{scope}
\node[font=\small,align=center] at (8.3,-6.0) {\textbf{Rank I stands on (a) alone:} this is the root of the restriction $r>\frac23$.};
\end{tikzpicture}%
}
\caption{\textbf{What a tri-tile captures, and what it cannot.} (a) Three tiles above one cell, placed by the frequency correlation (lower indices). (b) The time correlation would place three tiles in space (upper indices), the output location at the midpoint of the two input locations; in a tri-tile the three spatial locations coincide.}\label{fig:rankI}
\end{figure}
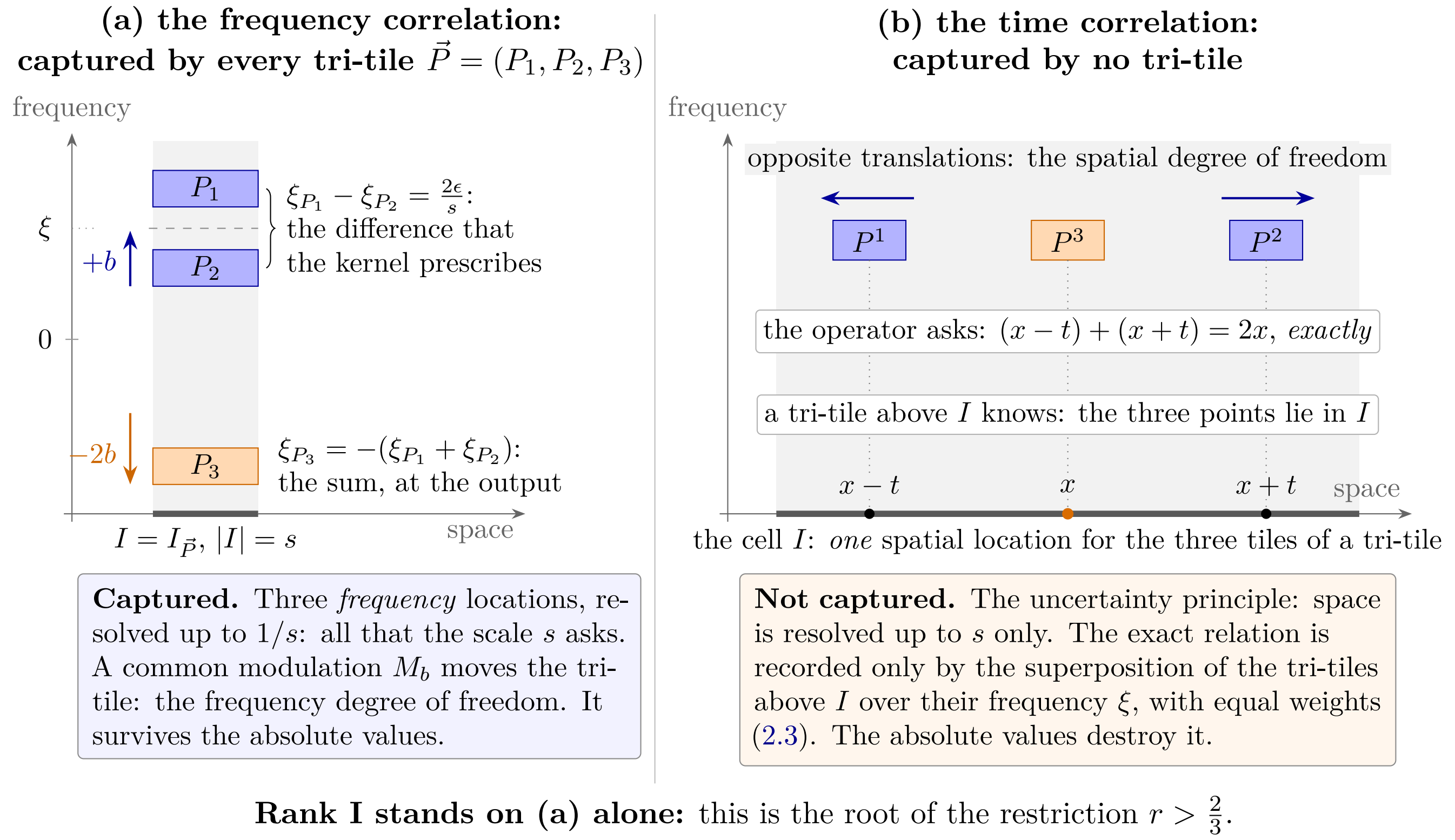

For the operator the two correlations are one symmetry (\S\ref{ss:main}). In the model \eqref{eq:rankImodel} they part ways, and everything that follows comes from this parting (Figure~\ref{fig:rankI}, read by the three items below it).

\begin{itemize}[leftmargin=1.6em,itemsep=3pt,topsep=3pt]
\item \emph{The frequency correlation is captured by every tri-tile.} It places the three tiles, and we mark its effect by \emph{lower} indices: $\xi_{P_1}-\xi_{P_2}=2\epsilon/s$ is the difference that the kernel prescribes at the scale $s$, up to the resolution $1/s$ of a tile, and $\xi_{P_3}=-(\xi_{P_1}+\xi_{P_2})$. A common modulation $M_b$ of the inputs moves $P_1,P_2$ by $b$ and $P_3$ by $-2b$: this is the frequency degree of freedom, and it is why $\xi$ runs over the whole line.
\item \emph{The time correlation is captured by no tri-tile.} It would place three tiles in space, and we mark its effect by \emph{upper} indices: a triple $(P^1,P^2,P^3)$ with $c(I_{P^1})+c(I_{P^2})=2\,c(I_{P^3})$, moved by opposite translations of $P^1$ and $P^2$. In a tri-tile the three spatial locations coincide: of two input points $y,z$ and an output point $x$ it knows only that $\abs{y+z-2x}\lesssim s$, whereas the operator asks for $y+z-2x=0$ \emph{exactly}: \emph{three points in one cell,} the upper half of \hyperref[front:picture]{the opening picture}. The uncertainty principle forbids more: three tiles that resolve the frequencies up to $1/s$ cannot resolve space beyond $s$.
\item \emph{Where the time correlation is recorded.} The product of the three coefficients of the tri-tile of frequency $\xi$ above a cell tests $f(y)\,g(z)\,h(x)$ against the phase $e\big(\xi(2x-y-z)\big)$, times a factor that does not depend on $\xi$, and
\begin{equation}\label{eq:superp}
\int_{\R}e\big(\xi\,(2x-y-z)\big)\,d\xi=\delta(2x-y-z) :
\end{equation}
\emph{the time correlation is the superposition of the tri-tiles of a frequency fiber, with equal weights.} It is a relation among the coefficients of \emph{different} tri-tiles, and a property of none of them.
\end{itemize}

\noindent\emph{Why the frequency correlation does not imply the time correlation.} As exact relations, \eqref{eq:timecorr} and \eqref{eq:freqcorr} are equivalent. But the model holds the frequency correlation only at the resolution of the tiles --- as the \emph{list} of the tri-tiles --- and at this resolution the equivalence is lost. Every sum
\begin{equation}\label{eq:weights}
\sum_{\vP}c_{\vP}\,\abs{I_{\vP}}^{-1/2}\,a_{P_1}(f)\,a_{P_2}(g)\,a_{P_3}(h),\qquad\abs{c_{\vP}}\le1 ,
\end{equation}
--- where $\sum_{\vP}$ stands for the integrals of \eqref{eq:rankImodel} over the scales and over the frequencies, the latter with respect to $\abs{I_{\vP}}\,d\xi$ --- has the same tri-tiles as \eqref{eq:rankImodel}, hence the same frequency correlation; the multipliers of the class of \cite{MTT02} are modeled by such sums, and for general weights the output point is no longer the midpoint of the two input points. It is the \emph{equal} weights of \eqref{eq:rankImodel} that return the time correlation, through \eqref{eq:superp}. The classical theory bounds \eqref{eq:weights} uniformly in the weights: it uses the list, and it does not see the weights. \emph{What kept the range at $r>\frac23$ was therefore not a weakness of the estimates, but the absence of a way to exploit the time correlation}: below $\frac23$ the sums \eqref{eq:weights} admit no bound that is uniform in the weights, in the sense of \S\ref{ss:counter}. Table~\ref{tab:crux} sets the two correlations side by side.
\begin{table}[!ht]\small\renewcommand{\arraystretch}{1.02}
\centering
\begin{tabular}{@{}p{0.215\textwidth}p{0.365\textwidth}p{0.365\textwidth}@{}}
\toprule
 & \textbf{frequency correlation} \eqref{eq:freqcorr} & \textbf{time correlation} \eqref{eq:timecorr}\\
\midrule
the relation & the kernel prescribes $\xi_1-\xi_2$; the output is at the frequency $\xi_1+\xi_2$ & the output point prescribes $y+z=2x$; the kernel integrates over $z-y$\\
its degree of freedom & common modulations of the inputs & opposite translations of the inputs\\
what the scale $s$ asks & the resolution $1/s$ & the exact relation\\
in one tri-tile & \emph{captured}: its three frequency locations (lower indices) & \emph{not captured}: one spatial location for its three tiles\\
in the model \eqref{eq:rankImodel} & the list of the tri-tiles & the equal weights of the tri-tiles of a frequency fiber, through \eqref{eq:superp}\\
under absolute values & survives & is destroyed\\
in the class of \cite{MTT02} & holds: the same list of tri-tiles & fails: the weights are general \eqref{eq:weights}\\
Rank~I (classical) & used completely: tri-tiles and trees & not used\\
Rank~II (this paper) & enclosed in $J_\tau(f,g)(x)$: the parameter $\tau$ & retained in $J_\tau(f,g)(x)$: the point $x$; exploited through the translations of the inputs\\
\bottomrule
\end{tabular}
\caption{\textbf{The two correlations:} one symmetry of the operator, two fates in the model.}\label{tab:crux}
\end{table}

\noindent Rank~I thus stands on one of the two correlations. How far does it go?

\subsection{Rank I: concentration is organized, dispersion is measured}\label{ss:trees0}
What is estimated is no longer \eqref{eq:rankImodel} but the \emph{absolute model}
\begin{equation}\label{eq:absmodel}
\sum_{\vP}\abs{I_{\vP}}^{-1/2}\,\abs{a_{P_1}(f)}\,\abs{a_{P_2}(g)}\,\abs{a_{P_3}(h)} ,
\end{equation}
the sum being read as in \eqref{eq:weights}. From this moment on the three functions are separated: each enters only through the energies $e_{P_j}=\abs{a_{P_j}}^2$ of its own tiles, and these are handled by the second pillar, in its resonant form. \emph{Two inputs with the same energy} accompany this subsection: on the interval $[0,L]$ let $u$ be either one frequency, $u=e(\xi_0\,\cdot)\,\one_{[0,L]}$, or a sum of $M$ distant frequencies $\xi_k\in L^{-1}\Z$, $u=M^{-1/2}\sum_{k=1}^Me(\xi_k\,\cdot)\,\one_{[0,L]}$; in both cases $\norm u_2^2=L$. \emph{They are read in an idealized picture:} at the scales that separate the $M$ frequencies, each frequency with its own tree. The values below only illustrate, up to constants.

\smallskip\noindent\emph{Concentration is organized: trees.} By \eqref{eq:singlefreq}, once one input is a single frequency, the same frequency tells how to read the other input at \emph{every} scale. A \emph{tree} $\cT$ with \emph{top} $(I_\cT,\xi_\cT)$ is a collection of tri-tiles with $I_{\vP}\subset I_\cT$ whose frequency lies within $C\abs{I_{\vP}}^{-1}$ of $\xi_\cT$: all the scales above $I_\cT$, near one frequency. For a function $u$ in the entry $j$, the energy of the tree per unit length of its top is measured by
\begin{equation}\label{eq:size0}
\sigma_j(\cT,u):=\Big(\frac1{\abs{I_\cT}}\sum_{\vP\in\cT}\abs{a_{P_j}(u)}^2\Big)^{1/2}.
\end{equation}
On a tree the operator acts as the modulated Hilbert transform \eqref{eq:singlefreq}; if $\sigma_1,\sigma_2,\sigma_3$ bound the quantities \eqref{eq:size0} for $f,g,h$ on $\cT$ and on its subtrees, then, in a discrete class of tri-tiles (\S\ref{ss:trees}),
\begin{equation}\label{eq:tree0}
\sum_{\vP\in\cT}\abs{I_{\vP}}^{-1/2}\,\abs{a_{P_1}(f)}\,\abs{a_{P_2}(g)}\,\abs{a_{P_3}(h)}\le C\,\abs{I_\cT}\,\sigma_1\sigma_2\sigma_3 .
\end{equation}
This is the \emph{tree estimate}: the heavy tiles at one frequency are treated as a whole, at all scales.

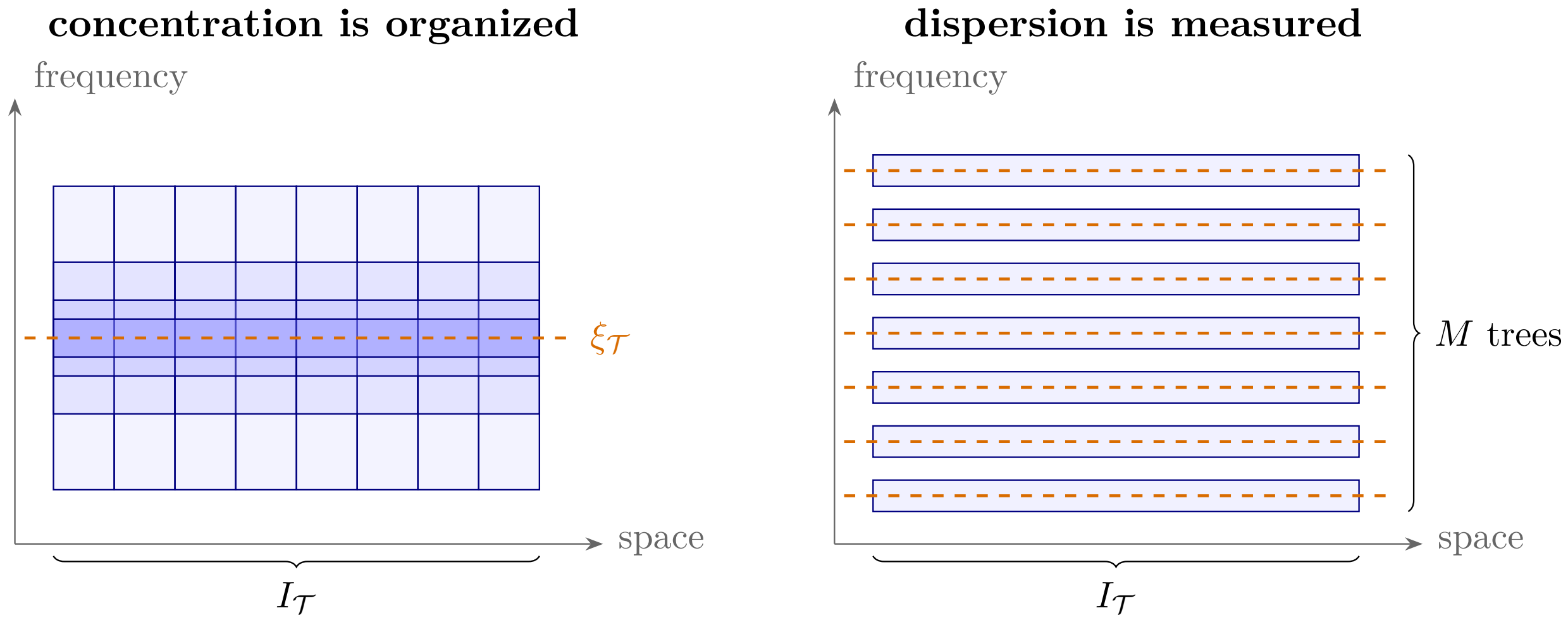
\begin{figure}[!ht]
\centering
\resizebox{\textwidth}{!}{\frontsizes%
\begin{tikzpicture}[scale=0.92,x=1cm,y=1.25cm,>=Stealth]
\node[font=\small\bfseries] at (3.1,4.3) {concentration is organized};
\draw[->,black!60] (0,0)--(6.1,0) node[right]{\footnotesize space};
\draw[->,black!60] (0,0)--(0,3.7) node[above right=-3pt and 1pt]{\footnotesize frequency};
\foreach \a in {0.4,1.03,1.66,2.29,2.92,3.55,4.18,4.81}{\draw[blue!50!black,fill=blue!40,fill opacity=0.12] (\a,0.45) rectangle (\a+0.63,2.97);}
\foreach \a in {0.4,1.66,2.92,4.18}{\draw[blue!50!black,fill=blue!40,fill opacity=0.16] (\a,1.08) rectangle (\a+1.26,2.34);}
\foreach \a in {0.4,2.92}{\draw[blue!50!black,fill=blue!40,fill opacity=0.22] (\a,1.395) rectangle (\a+2.52,2.025);}
\draw[blue!50!black,fill=blue!55,fill opacity=0.35] (0.4,1.5525) rectangle (5.44,1.8675);
\draw[orange!85!black,thick,dashed] (0.1,1.71)--(5.8,1.71) node[right,font=\footnotesize]{$\xi_\cT$};
\draw[decorate,decoration={brace,mirror,amplitude=3pt}] (0.4,-0.1)--(5.44,-0.1) node[midway,below=3pt,font=\footnotesize]{$I_\cT$};
\node[font=\footnotesize,align=center,anchor=north] at (3.1,-0.56) {one frequency: one tree, on which $\BHT$ is a\\ modulated Hilbert transform; $\size=1$, $N_1=L$ \eqref{eq:exconc}};
\begin{scope}[xshift=8.5cm]
\node[font=\small\bfseries] at (3.1,4.3) {dispersion is measured};
\draw[->,black!60] (0,0)--(6.1,0) node[right]{\footnotesize space};
\draw[->,black!60] (0,0)--(0,3.7) node[above right=-3pt and 1pt]{\footnotesize frequency};
\foreach \y in {0.4,0.85,1.3,1.75,2.2,2.65,3.1}{
  \draw[blue!50!black,fill=blue!40,fill opacity=0.13] (0.4,\y-0.13) rectangle (5.44,\y+0.13);
  \draw[orange!85!black,thick,dashed] (0.1,\y)--(5.8,\y);}
\draw[decorate,decoration={brace,amplitude=3pt}] (5.95,3.23)--(5.95,0.27) node[midway,right=3pt,font=\footnotesize]{$M$ trees};
\draw[decorate,decoration={brace,mirror,amplitude=3pt}] (0.4,-0.1)--(5.44,-0.1) node[midway,below=3pt,font=\footnotesize]{$I_\cT$};
\node[font=\footnotesize,align=center,anchor=north] at (3.1,-0.56) {$M$ frequencies: $M$ trees above the same interval;\\ $\size=M^{-1/2}$, $N_{M^{-1/2}}=ML$ \eqref{eq:exdisp}};
\end{scope}
\end{tikzpicture}%
}
\caption{\textbf{Concentration is organized, dispersion is measured.} Two inputs with the same energy $L$ on the interval $I_\cT=[0,L]$: one frequency, and $M$ frequencies. In both $\sigma^2N_\sigma\approx L$, at the scales that separate the frequencies.}\label{fig:orgmeas}
\end{figure}

\smallskip\noindent\emph{Dispersion is measured: sizes and the count of trees.} The \emph{size} of $u$ is $\size(u):=\sup_\cT\sigma_j(\cT,u)$, over the trees lacunary in $j$ (\S\ref{ss:trees}). The trees of $u$ are \emph{selected} size by size: for each dyadic $\sigma$, going down, maximal trees with $\sigma_j(\cT,u)$ about $\sigma$ are removed until the remaining tri-tiles have size at most $\sigma/2$ (Lemma~\ref{lem:selection}). Let $N_\sigma(u):=\sum\abs{I_\cT}$ be the total length of the tops selected at the size $\sigma$. The selected trees hold almost disjoint parts of the energy; this is the classical count, the \emph{conservation of energy}:
\begin{equation}\label{eq:classintro}
\sigma^2N_\sigma(u)\le C\,\norm u_2^2 .
\end{equation}
\noindent\emph{The two inputs} show what this count sees, and what it does not (Figure~\ref{fig:orgmeas}).

\noindent\begin{minipage}[t]{0.47\textwidth}\raggedright
\emph{Concentrated at one frequency:} one tree, with the top $([0,L],\xi_0)$, holds the whole energy $L$:
\begin{equation}\label{eq:exconc}
\size(u)\approx1,\qquad N_1(u)\approx L .
\end{equation}
\end{minipage}\hfill\vrule width 0.5pt\hfill
\begin{minipage}[t]{0.47\textwidth}\raggedright
\emph{Dispersed among $M$ frequencies:} $M$ trees, with the tops $([0,L],\xi_k)$, hold the energy $L/M$ each:
\begin{equation}\label{eq:exdisp}
\size(u)\approx M^{-\frac12},\quad N_{M^{-1/2}}(u)\approx ML .
\end{equation}
\end{minipage}
\smallskip

\noindent In both cases $\sigma^2N_\sigma(u)\approx L=\norm u_2^2$: \emph{the count \eqref{eq:classintro} does not tell the two inputs apart.}

\subsection{The central object, and the numerology of the exponent \texorpdfstring{$\frac23$}{2/3}}\label{ss:X}
\noindent\emph{The target.} For $r<1$ the Main Theorem follows from the \emph{restricted estimate} (Theorem~\ref{thm:restricted}, where $\Lambda$ is truncated to finitely many scales, with uniform bounds): for bounded sets $E_1,E_2$ of measures $m_i:=\abs{E_i}\le1$ and every $\varepsilon>0$ there is a set $G$ with $\abs{\R\setminus G}<\frac18$ such that
\begin{equation}\label{eq:targetintro}
\abs{\Lambda(f_1,f_2,h)}\le C_\varepsilon\,(\mm)^{1-\varepsilon}\qquad\text{whenever }\abs{f_i}\le\one_{E_i},\ \abs h\le\one_G,\ \norm h_2\le1 .
\end{equation}

\begin{leitbox}{The central object: the total count of trees $X(u)$}
\emph{Definition.} For an input $u$, with $N_\sigma(u)$ the total length of the tops of its trees of size $\sigma$,
\begin{equation}\label{eq:Xdef}
X(u):=\sum_{\sigma\ \text{dyadic}}\sigma\,N_\sigma(u)^{1/4}\;=\sum_{\sigma\ \text{dyadic}}\sigma^{1/2}\,\big(\sigma^2N_\sigma(u)\big)^{1/4} .
\end{equation}
The energy $\sigma^2N_\sigma(u)$ of the trees of size $\sigma$ enters with the weight $\sigma^{1/2}$: \emph{$X(u)$ is small when the energy is dispersed.} For the two inputs of Figure~\ref{fig:orgmeas}, which have the same energy $L$,
\[
\underbrace{X(u)\approx1\cdot L^{1/4}}_{\text{\footnotesize concentrated: \eqref{eq:exconc}}}\qquad\qquad\underbrace{X(u)\approx M^{-1/2}\,(ML)^{1/4}=M^{-1/4}\,L^{1/4}}_{\text{\footnotesize dispersed among $M$ frequencies: \eqref{eq:exdisp}}}
\]

\noindent\emph{Why it is central.} Select the trees of the three functions, bound the part of \eqref{eq:absmodel} at the sizes $\sigma_1,\sigma_2,\sigma_3$ by the tree estimate \eqref{eq:tree0}, and add up: the count \eqref{eq:classintro} for $h$ takes care of the sum over $\sigma_3$, the sums over $\sigma_1$ and $\sigma_2$ separate, and \emph{each input enters through one number} (Corollary~\ref{cor:count}):
\begin{equation}\label{eq:Xintro}
\eqref{eq:absmodel}\;\le\;C\,\norm h_2\,X(f)\,X(g) :\qquad\text{\emph{to bound the absolute model is to bound $X$.}}
\end{equation}

\noindent\emph{The classical estimate and the goal.} By \eqref{eq:classintro}, $\sigma N_\sigma(u)^{1/4}\le C\sigma^{1/2}\norm u_2^{1/2}$ for $\sigma\lesssim\size(u)$. For the inputs of \eqref{eq:targetintro}, $\norm{f_i}_2^2\le m_i$, and $\size(f_i)\le Cm_i$ on the tri-tiles that meet a suitable set $G$ \cite{LT99,MTT02}; hence
\begin{equation}\label{eq:Xgoal}
\underbrace{X(f_i)\le C\,\norm{f_i}_2^{1/2}\,\size(f_i)^{1/2}\le C\,m_i^{\frac34}}_{\text{\normalsize\emph{classical} (Rank~I)}}\qquad\longrightarrow\qquad\underbrace{m_i^{1-\varepsilon}\ \text{ in place of }\ m_i^{\frac34}}_{\text{\normalsize\emph{the goal}}}
\end{equation}
\end{leitbox}

\noindent\emph{The whole proof is this gain}, of almost $m_i^{1/4}$ per input. The two cases of the dichotomy show where it is made: for a dispersed input, \emph{on $X$ itself}, by a count that sees how the energy is distributed; for a concentrated one, \emph{before the absolute values}, since there the classical estimate is the truth about $X$.

\noindent\emph{The numerology.} By \eqref{eq:Xintro} and the classical estimate \eqref{eq:Xgoal},
\begin{equation}\label{eq:classnum}
\eqref{eq:absmodel}\le C\,X(f_1)\,X(f_2)\le C\,(\mm)^{\frac34}
\end{equation}
for the tri-tiles whose spatial location meets $G$. The two exponents add up to $\frac32=\frac1r$ for $r=\frac23$: \emph{Rank~I reaches the critical line}, and this is the numerology of the theorem of Lacey and Thiele. The frequency correlation has been used completely, and both cases, concentration and dispersion, have been addressed. And the time correlation? After the absolute values it has not been used at all: in \eqref{eq:Xintro} each input is one number, and the dual function one norm.
\section{The root of the \texorpdfstring{$\frac23$}{2/3} barrier: conditional summability}\label{ss:barrier}
Rank~I has not used the time correlation. Is this a loss? Is the exponent $\frac34$ of the classical estimate \eqref{eq:Xgoal} a weakness of the estimates, or the truth about the absolute model? One cell and one scale suffice to decide.

\subsection{The counterexample to absolute summability}\label{ss:counter}
\begin{figure}[!ht]
\centering
\resizebox{\textwidth}{!}{\frontsizes%
\begin{tikzpicture}[x=1cm,y=1.2cm,>=Stealth,every node/.append style={font=\footnotesize}]
\node[font=\small\bfseries,anchor=west] at (-0.2,4.55) {(a) on the line};
\draw[black!60] (0,2.75)--(4.4,2.75);
\draw[black!60] (0,2.64)--(0,2.86); \draw[black!60] (4.4,2.64)--(4.4,2.86);
\node at (0,2.38) {$0$}; \node at (4.4,2.38) {$1$};
\draw[line width=3pt,blue!65!black] (2.2,2.75)--(2.45,2.75);
\node[blue!65!black] at (2.32,3.17) {$E$, $\ \abs E=\frac1N$};
\draw[line width=3pt,orange!85!black] (3.3,2.75)--(4.4,2.75);
\node[orange!85!black] at (3.95,3.12) {$\supp h$};
\node at (0.7,3.08) {$I$};
\draw[black!35] (2.2,2.64)--(0.8,1.15); \draw[black!35] (2.45,2.64)--(3.6,1.15);
\draw[line width=2.2pt,blue!65!black] (0.8,0.95)--(3.6,0.95);
\fill (1.3,0.95) circle (1.8pt) node[below=2pt]{$x-t$};
\fill (3.1,0.95) circle (1.8pt) node[below=2pt]{$x+t$};
\fill[orange!85!black] (2.2,0.95) circle (1.8pt) node[below=2pt]{$x$};
\draw[black!60] (1.3,1.01) .. controls (1.7,1.45) and (2.7,1.45) .. (3.1,1.01);
\node[align=center] at (2.2,-0.45) {the midpoint of two points\\ of $E$ lies in $E$, where $h=0$:\\ $\Lambda(f,g,h)=0$};
\draw[black!25] (4.95,-1.15)--(4.95,4.75);
\begin{scope}[xshift=5.6cm]
\node[font=\small\bfseries,anchor=west] at (-0.3,4.55) {(b) above the cell $I$};
\foreach \X/\lab/\c in {0/f/blue,1.45/g/blue,2.9/h/orange}{
\begin{scope}[xshift=\X cm]
\foreach \k in {0,...,13}{\draw[black!40,fill=\c!22] (0,0.62+0.235*\k) rectangle (1.0,0.855+0.235*\k);}
\node[font=\small] at (0.5,4.12) {$\lab$};
\draw[line width=2pt,black!65] (0,0.42)--(1.0,0.42);
\end{scope}}
\node at (0.5,0.05) {$\abs{a}\approx\frac1N$};
\node at (1.95,0.05) {$\abs{a}\approx\frac1N$};
\node at (3.4,0.05) {$\abs{a}\approx\frac1{\sqrt N}$};
\draw[decorate,decoration={brace,amplitude=3pt}] (4.0,3.91)--(4.0,0.62) node[midway,right=3pt,align=left]{$N$\\ tiles};
\node[align=center] at (2.05,-0.75) {the three energies are dispersed\\ among the same $N$ tiles};
\end{scope}
\draw[black!25] (10.65,-1.15)--(10.65,4.75);
\begin{scope}[xshift=11.0cm]
\node[font=\small\bfseries,anchor=west] at (-0.2,4.55) {(c) the two sums};
\draw[black!30] (0.75,3.1) circle [radius=0.65cm];
\foreach \a in {0,30,...,330}{\draw[->,blue!65!black] (0.75,3.1)--++(\a:0.62cm);}
\node[align=left,anchor=west,text width=3.6cm] at (1.55,3.1) {signed: the phases\\ $e(\xi(2x-y-z))$ cancel,\\ and the sum is $O(N^{-2})$};
\foreach \k in {0,...,9}{\draw[->,blue!65!black] (0.15+0.125*\k,1.05)--(0.15+0.125*\k,1.95);}
\node[align=left,anchor=west,text width=3.6cm] at (1.55,1.5) {absolute: $N$ terms of\\ size $\frac1N\cdot\frac1N\cdot\frac1{\sqrt N}$ add up\\ to $N^{-\frac32}$};
\node[align=center] at (2.4,-0.45) {required: $\lesssim N^{-1/r}$;\\ false for $r<\frac23$};
\end{scope}
\end{tikzpicture}%
}
\caption{\textbf{The heuristic of the counterexample to absolute summability,} in the three steps (a)--(c). The signed sum of the $N$ products cancels, up to $O(N^{-2})$; with absolute values they add up to $N^{-3/2}=(\mm)^{3/4}$, the classical bound \eqref{eq:classnum}, which exceeds $N^{-1/r}$ exactly when $r<\frac23$.}\label{fig:counter}
\end{figure}
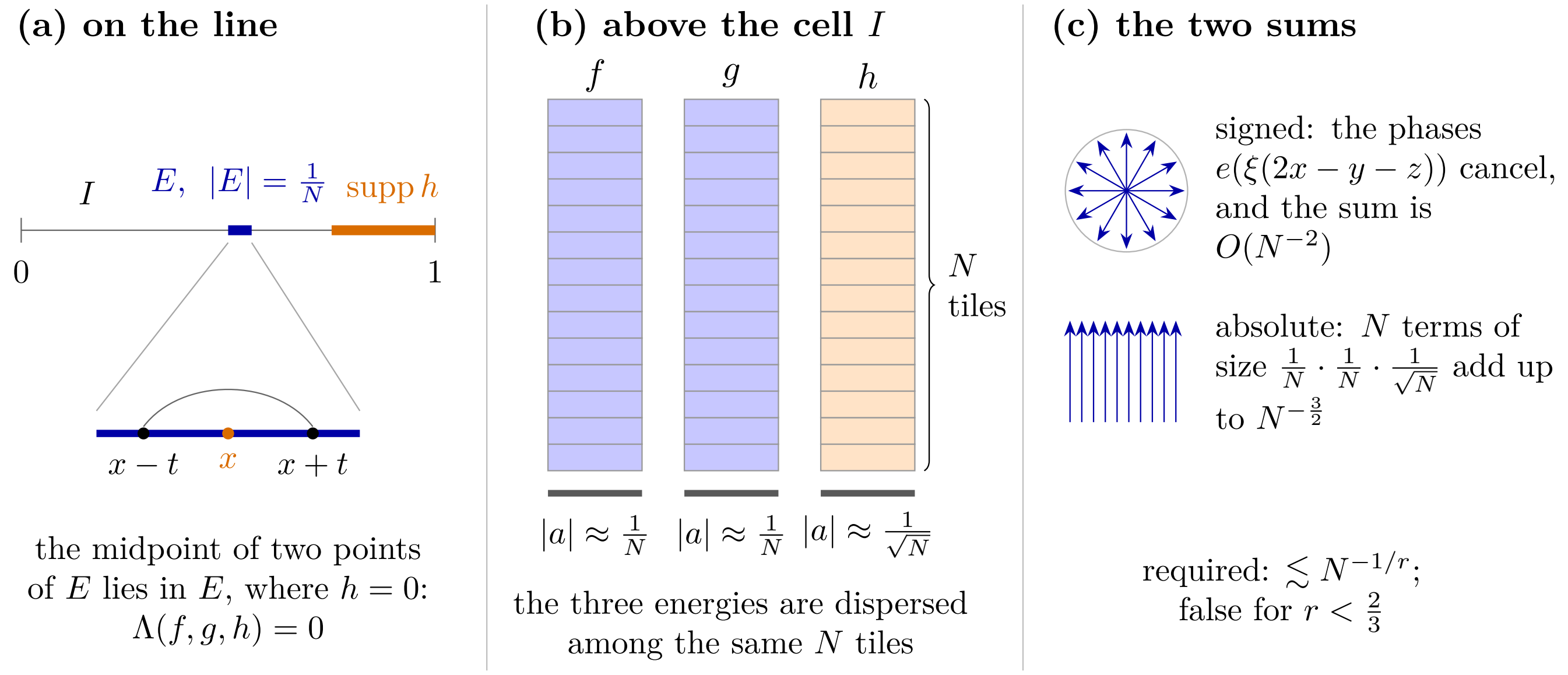

Let $N$ be large, let $I=[0,1)$ and $s=1$, and let $G$ be \emph{any} set with $\abs{\R\setminus G}<\frac18$. Take
\[
E:=\big[\tfrac12,\tfrac12+\tfrac1N\big],\qquad f=g:=\one_E,\qquad h(x):=\one_G(x)\,\eta(x)\,e(-Nx^2/4),
\]
where $0\le\eta\le1$ is smooth, supported in $[\frac58,\frac{15}{16}]$ and equal to one on $[\frac{11}{16},\frac78]$. Thus $m_1=m_2=\frac1N$; the dual function lives at a fixed distance from $E$, on the set $G$ that \eqref{eq:targetintro} allows, and its frequency runs through an interval of length about $N$. The boundedness into $L^r$ requires $\abs{\Lambda(f,g,h)}\lesssim N^{-1/r}$ for a suitable~$G$. We compare the truth with what the absolute model \eqref{eq:absmodel} sees above~$I$ (Figure~\ref{fig:counter}).

\begin{enumerate}[label=(\alph*),leftmargin=2.1em,itemsep=2pt,topsep=3pt]
\item \emph{The truth: the time correlation.} If $f(x-t)\,g(x+t)\ne0$ then $x-t$ and $x+t$ lie in $E$, hence so does their midpoint $x$; but $h$ vanishes on $E$. Therefore $\Lambda(f,g,h)=0$.
\item \emph{What the tri-tiles above $I$ see.} Read at the cell $I$, the short interval $E$ is \emph{dispersed}: for $\frac N8\le\xi\le\frac N4$ the wave packets of $P_1,P_2$ turn by less than a third of a period along $E$, and $\varphi_I>0$ on $I$, so that $\abs{a_{P_1}(f)},\abs{a_{P_2}(g)}\gtrsim\frac1N$. The energy of $h$ is dispersed among the same tri-tiles, with $\abs{a_{P_3}(h)}\approx N^{-1/2}$ on average, whatever the set $G$.\footnote{\rule{0pt}{11pt}That is, $\int_{N/8}^{N/4}\abs{a_{P_3}(h)}\,d\xi=\int_{N/8}^{N/4}\big|\wh{h\varphi_I}(-2\xi)\big|\,d\xi\gtrsim N^{1/2}$ uniformly in $G$. Let $u:=\eta\,e(-N\cdot^2/4)$. Then $\ip{h\varphi_I}u=\int_G\varphi_I\eta^2\gtrsim1$; and $\abs{\wh u}\lesssim N^{-1/2}$ on $[-\frac N2,-\frac N4]$ by the stationary phase estimate, while off this interval the phase has no stationary point and $\wh u$ has $L^2$ norm $O(N^{-10})$. Plancherel's theorem gives the claim.}
\item \emph{The two sums.} The absolute model adds terms of one sign:
\[
\int_{N/8}^{N/4}\abs{a_{P_1}(f)}\,\abs{a_{P_2}(g)}\,\abs{a_{P_3}(h)}\,d\xi\;\gtrsim\;\frac1N\cdot\frac1N\cdot N^{1/2}\;=\;N^{-\frac32}\;=\;(\mm)^{\frac34} .
\]
In the signed model the same products cancel: for $y,z\in E$ and $x$ in the support of $h$, the three wave packets of the tri-tile of frequency $\xi$ above $I$ have the joint phase $e\big(\xi\,(2x-y-z)\big)$, and $2x-y-z\ge\frac15$: the integration in $\xi$ leaves $O(N^{-2})$ on this band, and zero on the whole fiber.
\end{enumerate}
\noindent This is \eqref{eq:superp} at work:
\begin{keyline}
The superposition over the frequencies of the tri-tiles records the time correlation.
\end{keyline}
\noindent Three conclusions follow.
\begin{enumerate}[label=\textup{(\arabic*)},leftmargin=2.1em,itemsep=1pt,topsep=3pt]
\item \emph{The exponent $\frac34$ is the truth about the absolute model.} On this example the absolute model \emph{attains} the classical bound \eqref{eq:classnum}, even after the set $G$ is imposed.
\item \emph{The absolute model stops at $r=\frac23$.} It satisfies the required bound only if $N^{-3/2}\lesssim N^{-1/r}$ for all $N$, that is, only if $r\ge\frac23$.
\item \emph{The frequency correlation alone cannot pass the barrier.} The absolute sum --- at this scale, and likewise at every scale between $1$ and $2$ --- is the sum \eqref{eq:weights} for the weights, of modulus one on these tri-tiles and zero elsewhere, that align the phases of the products: \emph{no estimate below $\frac23$ holds uniformly in the weights,} if the set $G$ is not to depend on them.
\end{enumerate}
\noindent The obstruction concerns the model, not the operator. Below $\frac23$ the model is only \emph{conditionally summable}: with its signs it sums to the operator, but under absolute values it obeys no bound that is uniform in the inputs (for unconditional model sums see also \cite{La00}).

\begin{keyh}[kh:corr]{Rank I loses the time correlation: below \texorpdfstring{$\frac23$}{2/3}, only conditional summability}
The products $a_{P_1}(f)\,a_{P_2}(g)\,a_{P_3}(h)$ of the tri-tiles above one cell interfere, and in the model their interference alone, with the equal weights of \eqref{eq:rankImodel}, records the time correlation. The absolute model \eqref{eq:absmodel} discards it. Hence below $\frac23$ what holds the bilinear Hilbert transform together is the \emph{single-scale} cancellation among the products of coefficients of the \emph{pair} $(f,g)$: the time correlation must be used while the two inputs are still together.
\khfoot{the identity \eqref{eq:onebump}, on which the pair is kept}{What does the barrier dictate?}
\end{keyh}

\subsection{What the barrier dictates: five requirements}\label{ss:faces}\label{ss:dictates}
The loss lies in the model: it is the loss of the time correlation; the second pillar shows how the inputs feel it. Five requirements follow, each calling for one concept of the new approach, in the order \textup{(C)}, \textup{(G)}, \textup{(L)} of the three questions of \S\ref{ss:outlook}: \textup{(R1)} concerns the correlations; \textup{(R2)--(R4)} the energy distributions --- \textup{(R2)} dispersion, \textup{(R3)} the sparse--uniform dichotomy itself, \textup{(R4)} concentration; \textup{(R5)} the resolution. Each goes with the Key Heuristic of the same number.
\begin{enumerate}[label=\textbf{(R\arabic*)},leftmargin=2.8em,itemsep=3pt,topsep=3pt]
\item \emph{Keep both correlations.} By Key Heuristic~\ref{kh:corr}, the two inputs must not be separated before the time correlation is used \ $\longrightarrow$ \ \emph{the joint Fourier coefficient} (\S\ref{ss:joint0}).
\item \emph{Measure dispersion: for a uniform input the absolute model is small, but the classical count is blind.} Let $E\subset[0,1]$ be a set of measure $m$ with no arithmetic structure --- the third input of Figure~\ref{fig:threeinputs}: above its grain all its wave packets are light, the mean excepted --- and $u:=\one_E$, of energy $\norm u_2^2=m$, \emph{read at the scales above its grain}. The mean of $u$ gives trees of the largest size, $\sigma\approx m$, of total length about one, which hold the energy $m^2$; the rest of the energy is dispersed among very many trees of very small size. At the size $\sigma\approx m$, and for its contribution to $X(u)$:
\begin{align*}
&\text{\emph{the truth:}}&N_\sigma(u)&\approx1 ,&X(u)&\approx m ;\\
&\text{\emph{the classical count \eqref{eq:classintro}:}}&N_\sigma(u)&\lesssim\frac{\norm u_2^2}{\sigma^2}\approx\frac1m ,&X(u)&\lesssim m^{\frac34} .
\end{align*}
The classical count attributes to the trees of size $m$ the whole energy $m$ of the input, of which they hold only the proportion $m$: \emph{it sees the energy, and not its distribution}. Dispersion must be measured by a quantity that sees how the energy is distributed among the tiles \ $\longrightarrow$ \ \emph{the fourth power, in frequency} (\S\ref{ss:norm}).
\item \emph{Decide the sparse--uniform dichotomy: whether an input is uniform or sparse must be decided, not merely observed} --- by a test that survives all that is later done to an input, and whose failure is usable \ $\longrightarrow$ \ \emph{the same fourth power, in space}: uniform sets and sparse pieces (\S\ref{ss:spread}).
\item \emph{Use concentration: for a sparse input the absolute model itself is too large.} This is the example of \S\ref{ss:counter}: an interval is the extreme sparse set. There the classical estimate \eqref{eq:Xgoal} is sharp, and nothing done \emph{after} the absolute values can repair the model: the truth is small because the time correlation ties the spatial locations of the three functions. But a sparse input has something that Rank~I never uses: \emph{room} --- many translations move it inside a set not much larger than itself. The cancellation must be restored before the absolute values, by a localization that keeps the pair together and serves all the scales of a tree \ $\longrightarrow$ \ \emph{the localizing pair}, on the translations of the sparse pieces (\S\ref{ss:second}).
\item \emph{Select the resolution.} Read at the cell $I$, the interval $E$ of \S\ref{ss:counter} is dispersed among $N$ wave packets; read at the cells of length about $\frac1N$, it is concentrated in a few. Which face an input shows depends on the resolution, and without curvature no phase tells which resolution is the right one \ $\longrightarrow$ \ \emph{the inputs themselves select it} (\S\ref{ss:resolution}).
\end{enumerate}
Then both correlations are exploited, and the localized model is absolutely summable again (\S\ref{ss:return}).
\section{The new approach: Rank II and the joint Fourier coefficient}\label{ss:new}

We meet the five requirements one at a time, and then return to Rank~I. One object is at work throughout, the joint Fourier coefficient $J_\tau(f,g)(x)$: its parameter $\tau$ holds the frequency correlation, its point $x$ the time correlation. Rank~I leaves the time correlation unused, together with its degree of freedom, the translations. Rank~II exploits it through three joint Fourier coefficients, all read on one geometric object, the \emph{line of pairs} $\{(y,z):\ y+z=2x\}$ of a point $x$:
\begin{itemize}[leftmargin=1.6em,itemsep=1pt,topsep=2pt]
\item \emph{of the two inputs,} $J_\tau(f,g)$: it \emph{keeps} the pairs together, and with them both correlations (\S\ref{ss:joint0});
\item \emph{of one input with itself,} $J_0(u,u)$: it tells how the pairs of points of the input gather on common midpoints. This is the fourth power. Read in frequency, it \emph{measures} the dispersion and counts the trees (\S\ref{ss:norm}); read in space, it \emph{decides} between a uniform set and a sparse piece (\S\ref{ss:spread});
\item \emph{of two functions that live on the translations of the sparse pieces,} the \emph{localizing pair}: it cuts the lines of pairs into short pieces, and so localizes the output with the inputs. This \emph{uses} concentration (\S\ref{ss:second}).
\end{itemize}
The inputs \emph{select} the resolution at which each is applied (\S\ref{ss:resolution}), and the model returns to Rank~I (\S\ref{ss:return}).

\subsection{Keeping the inputs together: the joint Fourier coefficient}\label{ss:joint0}

\noindent\emph{The classical view, and \textup{(R1)}.} In Rank~I, as soon as the wave packets are formed, each tile has a coefficient of one input, with its own absolute value. But the time correlation is a relation among the coefficients of the \emph{pair}, and the absolute values destroy it (Key Heuristic~\ref{kh:corr}).

\smallskip\noindent\emph{The new concept.} For a fixed output point $x$ the operator sees $f\otimes g$ only on the line of pairs of $x$, which is the time correlation \eqref{eq:timecorr} drawn in the plane of the spatial locations of the two inputs. The joint Fourier coefficient $J_\tau(f,g)(x)$ of \eqref{eq:J} is the Fourier coefficient of the pair along this line; at $\tau=0$ it is the \emph{midpoint function} of the pair, the total mass that the pair places on the line.

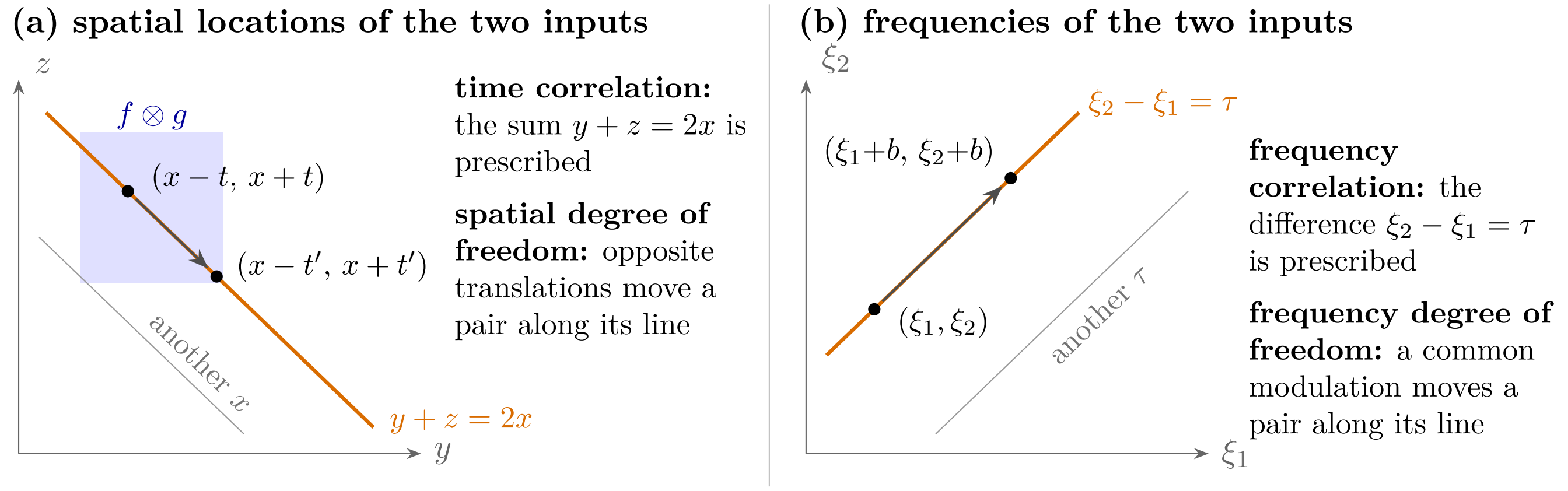
\begin{figure}[!ht]
\centering
\resizebox{\textwidth}{!}{\frontsizes%
\begin{tikzpicture}[x=0.78cm,y=0.75cm,>=Stealth,
  tx/.style={font=\footnotesize,align=flush left,text width=3.5cm,anchor=north west,execute at begin node={\hyphenpenalty=10000\exhyphenpenalty=10000}}]
\node[font=\bfseries\small,anchor=west] at (-0.3,6.55) {(a) spatial locations of the two inputs};
\draw[->,black!60] (0,0)--(5.9,0) node[right]{\small $y$}; \draw[->,black!60] (0,0)--(0,5.7) node[above right=-2pt and 1pt]{\small $z$};
\fill[blue!12] (0.9,2.6) rectangle (3.0,4.9);
\node[font=\footnotesize,blue!60!black] at (1.95,5.15) {$f\otimes g$};
\draw[black!40] (0.3,3.3)--(3.3,0.3);
\node[font=\footnotesize,black!55,rotate=-44,anchor=south] at (2.45,1.15) {another $x$};
\draw[very thick,orange!85!black] (0.4,5.2)--(5.2,0.4);
\node[font=\footnotesize,orange!85!black,anchor=west] at (5.25,0.5) {$y+z=2x$};
\fill (1.6,4.0) circle (2pt); \fill (2.9,2.7) circle (2pt);
\draw[->,black!70,thick] (1.72,3.88)--(2.78,2.82);
\node[font=\footnotesize,anchor=west] at (1.75,4.2) {$(x-t,\,x+t)$};
\node[font=\footnotesize,anchor=west] at (3.0,2.85) {$(x-t',\,x+t')$};
\node[tx] at (6.2,5.95) {\textbf{time correlation:} the sum $y+z=2x$ is prescribed\\[5pt] \textbf{spatial degree of freedom:} opposite translations move a pair along its line};
\draw[black!25] (11.0,-0.5)--(11.0,6.85);
\begin{scope}[xshift=9.0cm]
\node[font=\bfseries\small,anchor=west] at (-0.3,6.55) {(b) frequencies of the two inputs};
\draw[->,black!60] (0,0)--(5.9,0) node[right]{\small $\xi_1$}; \draw[->,black!60] (0,0)--(0,5.7) node[above right=-2pt and 1pt]{\small $\xi_2$};
\draw[black!40] (1.9,0.3)--(5.6,4.0);
\node[font=\footnotesize,black!55,rotate=44,anchor=north] at (4.05,2.4) {another $\tau$};
\draw[very thick,orange!85!black] (0.3,1.5)--(4.0,5.2);
\node[font=\footnotesize,orange!85!black,anchor=west] at (3.95,5.35) {$\xi_2-\xi_1=\tau$};
\fill (1.0,2.2) circle (2pt); \fill (3.0,4.2) circle (2pt);
\draw[->,black!70,thick] (1.12,2.32)--(2.88,4.08);
\node[font=\footnotesize,anchor=west] at (1.15,2.0) {$(\xi_1,\xi_2)$};
\node[font=\footnotesize,anchor=east] at (2.95,4.6) {$(\xi_1{+}b,\,\xi_2{+}b)$};
\node[tx] at (6.3,5.0) {\textbf{frequency correlation:} the difference $\xi_2-\xi_1=\tau$ is prescribed\\[5pt] \textbf{frequency degree of freedom:} a common modulation moves a pair along its line};
\end{scope}
\end{tikzpicture}%
}
\caption{\textbf{The joint Fourier coefficient: two correlations, two degrees of freedom.} The coefficient $J_\tau(f,g)(x)$ sees (a) $f\otimes g$ only on the line $y+z=2x$, and (b) $\wh f\otimes\wh g$ only on the line $\xi_2-\xi_1=\tau$.}\label{fig:freedoms}
\end{figure}

\smallskip\noindent\emph{What it captures.} Both correlations, each with its degree of freedom:
\begin{equation}\label{eq:Jsym}
J_\tau\big(f(\cdot+a),g(\cdot-a)\big)(x)=e(-\tau a)J_\tau(f,g)(x),\quad J_\tau(M_bf,M_bg)(x)=e(2bx)J_\tau(f,g)(x) .
\end{equation}
Opposite translations move the pair along its line of pairs, and multiply the coefficient by a unimodular constant; common modulations move the pair of frequencies along the line $\xi_2-\xi_1=\tau$ of \eqref{eq:Jhat}, and modulate the output. Neither changes $\tau$, which the kernel prescribes (Figure~\ref{fig:freedoms}).

\smallskip\noindent\emph{What it improves.} Nothing of the classical model is lost: above a cell the tri-tiles, integrated over their frequency $\xi$, are the joint coefficient read at a fixed $\tau$: this integral is its frequency degree of freedom (Section~\ref{sec:tiles}). What is gained is that the pair can be operated on \emph{before} it is separated, through the translations, the degree of freedom that Rank~I has not used.

\subsection{Measuring dispersion: from the energy to the fourth power}\label{ss:norm}

\noindent\emph{The classical view, and \textup{(R2)}.} The trees are counted by the conservation of energy \eqref{eq:classintro}: the count knows the energies of the tiles above a cell only through their sum, and for a uniform input it is blind (\S\ref{ss:dictates}). By \eqref{eq:dispintro}, concentrated and dispersed energies differ in the \emph{sum of their squares}.

\smallskip\noindent\emph{The new concept: the fourth power.} Let $v$ be supported on a cell $I$; in the Fourier basis of $L^2(2I)$ it has the energies $e_n(v):=\abs{\wh v(n/(2\abs I))}^2/(2\abs I)$, with $\sum_ne_n(v)=\norm v_2^2$. The \emph{fourth power} of $v$ is
\begin{equation}\label{eq:q}
q(v):=\underbrace{\int_{\R}\abs{\wh v}^4\;=\;2\abs I\sum_ne_n(v)^2}_{\text{\normalsize (A) in frequency}}\;=\;\underbrace{2\int_{\R}\abs{J_0(v,v)}^2\;=\;\int_{\R}\abs{\ip v{v(\cdot-t)}}^2\,dt}_{\text{\normalsize (B) in space}} .
\end{equation}
This is \eqref{eq:twopointorigin} on the line: one number, in the two manifestations of the concentration--dispersion dichotomy.
\begin{itemize}[leftmargin=2.2em,itemsep=1pt,topsep=2pt]
\item[\textup{(A)}] \emph{In frequency,} on the frequency fiber, it is the sum of the squared energies above the cell.
\item[\textup{(B)}] \emph{In space,} on the lines of pairs, it counts, with the weights that $v$ gives them, the pairs of time correlation pairs with a common midpoint, since $J_0(v,v)(x)$ collects the pairs of $v$ with midpoint $x$. And two pairs have the same midpoint exactly when one is the other moved by opposite translations, $y_1+y_2=z_1+z_2\iff y_1-z_1=z_2-y_2$: so $q(v)$ also measures how $v$ correlates with its own translates.
\end{itemize}
\noindent The two are one statement: \emph{an input is dispersed in frequency exactly when few of its pairs have a common midpoint, that is, when it does not correlate with its own translates.}

\noindent Above a cell $I$ an input $u$ has the \emph{energy} $\cE_I(u):=\int_I\abs u^2$ and the \emph{concentrated energy}
\begin{equation}\label{eq:mu}
\cC_I(u):=\Big(\frac{q(u\one_I)}{\abs I}\Big)^{1/2}=\Big(2\sum_ne_n(u\one_I)^2\Big)^{1/2}\ \le\ \cE_I(u) ,
\end{equation}
comparable to the energy when a few wave packets hold it, and to $M^{-1/2}$ times the energy when $M$ wave packets hold it equally. An input read on disjoint cells that cover its support has three numbers,
\begin{equation}\label{eq:threeintro}
\cE:=\sum_I\cE_I(u),\qquad\cC:=\sum_I\cC_I(u),\qquad\delta:=\sup_V\frac1{\abs V}\sum_{I\subset V}\cC_I(u) :
\end{equation}
its energy, its concentrated energy and the \emph{density} of the latter, where $V$ runs over all intervals.

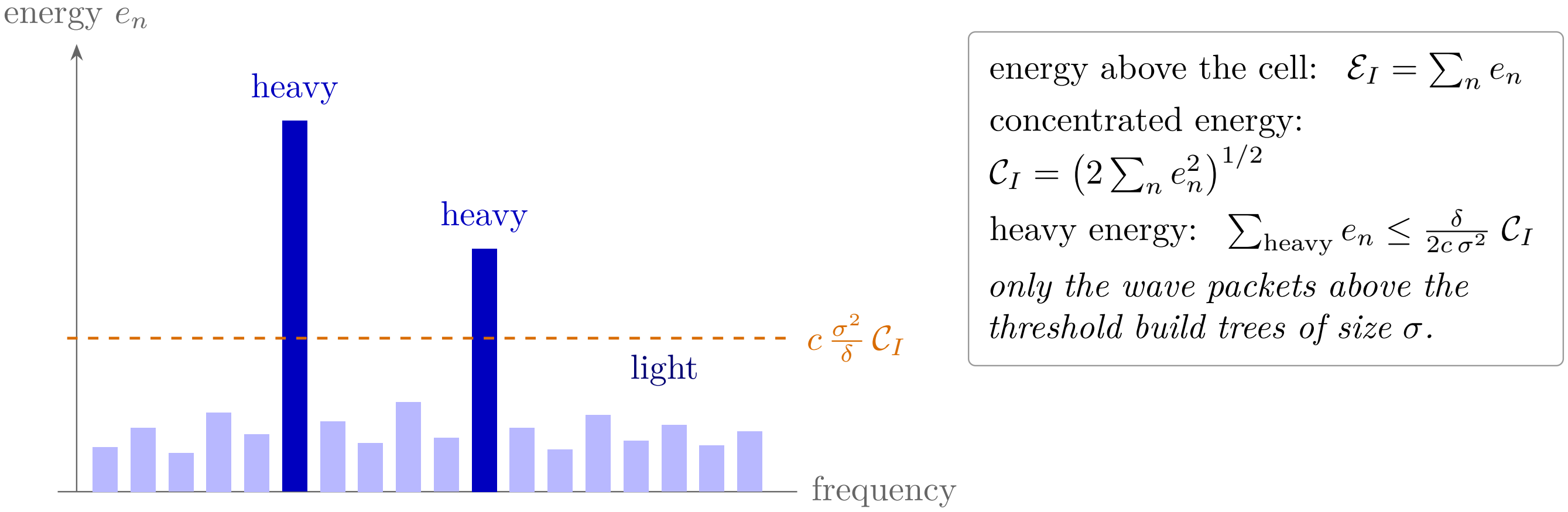
\begin{figure}[!ht]
\centering
\resizebox{\textwidth}{!}{\frontsizes%
\begin{tikzpicture}[scale=0.96,x=1cm,y=1.35cm,>=Stealth]
\draw[black!60] (-0.2,0)--(7.6,0) node[right,font=\footnotesize]{frequency};
\draw[->,black!60] (0,0)--(0,3.5) node[above,font=\footnotesize]{energy $e_n$};
\foreach \n/\hh in {0/0.35,1/0.5,2/0.3,3/0.62,4/0.45,5/2.9,6/0.55,7/0.38,8/0.7,9/0.42,10/1.9,11/0.5,12/0.33,13/0.6,14/0.4,15/0.52,16/0.36,17/0.47}{
  \pgfmathsetmacro{\xx}{0.3+0.4*\n}
  \pgfmathtruncatemacro{\isheavy}{\hh>1.2}
  \ifnum\isheavy=1 \fill[blue!75!black] (\xx-0.13,0) rectangle (\xx+0.13,\hh);
  \else \fill[blue!28] (\xx-0.13,0) rectangle (\xx+0.13,\hh); \fi}
\draw[dashed,orange!85!black,thick] (-0.1,1.2)--(7.5,1.2);
\node[font=\footnotesize,orange!85!black,anchor=west] at (7.55,1.2) {$c\,\frac{\sigma^2}{\delta}\,\cC_I$};
\node[font=\footnotesize,blue!75!black] at (2.3,3.15) {heavy};
\node[font=\footnotesize,blue!75!black] at (4.3,2.15) {heavy};
\node[font=\footnotesize,blue!45!black] at (6.2,0.95) {light};
\node[draw=black!40,rounded corners=2pt,align=left,font=\footnotesize,text width=5.6cm,anchor=north west,inner sep=6pt] at (9.4,3.6) {
energy above the cell: $\ \cE_I=\sum_ne_n$\\[3pt]
concentrated energy:\\[1pt] $\cC_I=\big(2\sum_ne_n^2\big)^{1/2}$\\[3pt]
heavy energy: $\ \sum_{\text{heavy}}e_n\le\frac{\delta}{2c\,\sigma^2}\;\cC_I$\\[4pt]
\emph{only the wave packets above the threshold build trees of size $\sigma$.}};
\end{tikzpicture}%
}
\caption{\textbf{Heavy wave packets.} The energies of the wave packets above one cell. The threshold is set by the concentrated energy of the cell --- the fourth power --- and not by its energy.}\label{fig:heavyintro}
\end{figure}

\smallskip\noindent\emph{What it captures: only heavy wave packets build trees.} Let $\cT$ be a tree of size $\sigma$, and $I$ a cell below its top. Seen from the cell, the tree is a single frequency: it reads the wave packet of the cell at its own frequency, of energy $e_{\cT,I}$. Call a wave packet of $I$ \emph{heavy} if its energy is at least $c\,\frac{\sigma^2}\delta\,\cC_I(u)$, and \emph{light} otherwise. For idealized wave packets (no tails, constant bump functions), the count of trees follows in three lines.
\begin{enumerate}[label=\textup{(\roman*)},leftmargin=2.2em,itemsep=2pt,topsep=3pt]
\item \emph{A tree collects its energy from the cells below it, one wave packet from each:}
\[
\sigma^2\,\abs{I_\cT}\;\lesssim\;\sum_{I\subset I_\cT}e_{\cT,I} .
\]
\item \emph{Light wave packets cannot sustain the size $\sigma$:} by the definition of $\delta$ they contribute at most
\[
c\,\frac{\sigma^2}\delta\sum_{I\subset I_\cT}\cC_I(u)\;\le\;c\,\sigma^2\,\abs{I_\cT} ,
\]
a small part of the left side of \textup{(i)}. \emph{The tree is built by the heavy wave packets of its cells.}
\item \emph{The heavy energy is controlled by the fourth power:} with $e_n:=e_n(u\one_I)$, in every cell
\[
\sum_{n\ \text{heavy}}e_n\;\le\;\frac{\delta}{c\,\sigma^2\,\cC_I(u)}\sum_ne_n^2\;=\;\frac{\delta}{2c\,\sigma^2}\;\cC_I(u) .
\]
\end{enumerate}
\noindent If the trees selected at the size $\sigma$ read different wave packets of a cell, adding up over the trees and the cells gives $\sigma^2N_\sigma(u)\lesssim\frac\delta{\sigma^2}\,\cC$: \emph{the new count of trees,} for tri-tiles no shorter than the nearby cells; its proof (Section~\ref{sec:count}) needs only their almost orthogonality and H\"older's inequality. And no wave packet is heavy when $c\,\sigma^2>\delta$, because $e_n\le\cC_I(u)$. Figure~\ref{fig:heavyintro} shows the two kinds of wave packets above one cell.

\smallskip\noindent\emph{What it improves:} the total count of trees $X(u)$ of \S\ref{ss:X}. The two counts, side by side:\par\nopagebreak
\smallskip
\noindent\begin{minipage}[t]{0.47\textwidth}
\emph{The classical count.} The selected trees hold disjoint parts of the energy:
\begin{equation}\label{eq:classcount}
\sigma^2N_\sigma\le C\,\cE ,\qquad\sigma\lesssim\size(u),
\end{equation}
\begin{equation}\label{eq:Xclass}
X(u)\le C\,\cE^{1/4}\,\size(u)^{1/2}.
\end{equation}
\end{minipage}\hfill\vrule width 0.5pt\hfill
\begin{minipage}[t]{0.47\textwidth}
\emph{The new count.} Only the heavy wave packets build trees:
\begin{equation}\label{eq:newcountb}
\sigma^4N_\sigma\le C\,\delta\,\cC ,\qquad\sigma\le C\delta^{1/2},
\end{equation}
\begin{equation}\label{eq:Xnew}
X(u)\le C\big(\cC\,\delta\big)^{1/4}\Big(1+\log\frac\cE\cC\Big).
\end{equation}
\end{minipage}
\smallskip

\noindent The classical count knows how the energy is distributed only through the size, that is, through the heaviest trees; the new one is small exactly when the energy is dispersed. For the uniform set of \S\ref{ss:faces}, read on cells much longer than its grain, the concentrated energy of a cell is about $m$ times its energy, so that $\cE\approx m$, $\cC\approx m^2$ and $\delta\approx m^2$: up to a logarithm, $X(\one_E)\lesssim m$ in place of $m^{3/4}$. \emph{This is the goal \eqref{eq:Xgoal}, reached on $X$ itself.} Table~\ref{tab:uniform} sets this input beside two others.
\begin{table}[!ht]\small\renewcommand{\arraystretch}{1.2}
\centering
\begin{tabular*}{\textwidth}{@{\extracolsep{\fill}}p{0.31\textwidth}cccccc@{}}\toprule
& $\cE$ & \emph{size} & $\cC$ & $\delta$ & \emph{classical $X$} & \emph{new $X$}\\\midrule
one heavy wave packet per cell & $L$ & $1$ & $L$ & $1$ & $L^{1/4}$ & $L^{1/4}$\\
$M$ light wave packets per cell & $L$ & $M^{-1/2}$ & $LM^{-1/2}$ & $M^{-1/2}$ & $M^{-1/4}L^{1/4}$ & $M^{-1/4}L^{1/4}$\\
a uniform set of measure $m$ & $m$ & $\le m$ & $m^2$ & $m^2$ & $m^{3/4}$ & $m$\\\bottomrule
\end{tabular*}
\vspace{5pt}
\caption{The two counts \eqref{eq:Xclass} and \eqref{eq:Xnew} on three idealized inputs (constants and logarithms omitted). In the first two rows the cells tile an interval of length $L$, and the energy above each cell is its length; there the size sees the whole truth, and the two counts agree. They differ on the third input, whose mean is heavier than its other wave packets.}\label{tab:uniform}
\end{table}

\begin{keyh}[kh:heavy]{Only heavy wave packets build trees}
A tree of size $\sigma$ collects its energy from the heavy wave packets of the cells below it, and the heavy energy is counted by the fourth power --- the time correlation, read on one input: $\sigma^4N_\sigma\lesssim\delta\,\cC$. An input whose energy is dispersed has few trees.
\khfoot{Proposition~\ref{prop:heavy}}{Which inputs are dispersed?}
\end{keyh}

\subsection{Deciding the dichotomy: from the frequency fibers to the time correlation pairs}\label{ss:spread}

\noindent\emph{The classical view, and \textup{(R3)}.} In Rank~I, whether an input is uniform or sparse is read in the manifestation \textup{(A)} of \eqref{eq:q}, on the frequency fiber above a cell, and it is only observed, through the sizes. Read there, the property of being uniform has two defects.
\begin{itemize}[leftmargin=1.6em,itemsep=1pt,topsep=2pt]
\item \emph{Uniformity is not stable.} The count of \S\ref{ss:norm} needs $\cC_I(u)$ to be small compared with $\cE_I(u)$ for \emph{every} function $u$ that the tri-tiles read above the cell: the input, its restrictions to subsets, its products with bounded functions. Each of these operations moves the energy from one wave packet to another, and the energies of the input say nothing about those of the new function.
\item \emph{The failure of uniformity cannot be used.} When the energy is concentrated, the fiber returns a list of heavy wave packets, that is, of \emph{frequencies}; but, by \textup{(R4)}, a concentrated input needs a localization \emph{in space}, and a frequency does not tell where the input lives.
\end{itemize}
Both defects disappear in the manifestation \textup{(B)} of \eqref{eq:q}, in space: there uniformity becomes a property of the \emph{set} on which the input lives, and its failure produces \emph{translations} to act upon.

\smallskip\noindent\emph{The new concept: the sparse--uniform dichotomy, read on the translations.} Let $v$ be the part of an input above a cell $I$, and $c(t):=\ip v{v(\cdot-t)}$ its correlation with its translate by $t$; for the indicator function of a set $Y\subset I$ this is the \emph{overlap} $c(t)=\abs{Y\cap(Y+t)}$, the part of $Y$ that the translation by $t$ keeps in $Y$. \emph{The correlations are the Fourier series of the energies},
\[
c(t)=\sum_{n\in\Z}e_n(v)\,e\Big(\frac{nt}{2\abs I}\Big)\quad(\abs t\le\abs I),\qquad\text{hence}\qquad\int_{\R}\abs c^2=2\abs I\sum_ne_n(v)^2=q(v) ,
\]
which is \eqref{eq:q} once more. Each of the two cases is thus recognized on either side of the Fourier transform:
\begin{itemize}[leftmargin=1.6em,itemsep=1pt,topsep=2pt]
\item \emph{concentration in frequency is persistence under translations:} a heavy wave packet gives $c(t)$ a term of modulus $e_n$ for \emph{every} $t$, so $\abs{c(t)}\ge e_n$ in the mean square --- many translations keep much of the input;
\item \emph{dispersion in frequency is dilution by translations:} the terms of $M$ wave packets of equal energies have $M$ different frequencies, and cancel --- in the mean square, $\abs{c(t)}$ is $M^{-1/2}$ times the energy.
\end{itemize}
\noindent\emph{In terms of the time correlation:} for $v=\one_Y$, $q(\one_Y)=\int c(t)^2\,dt$ is the measure of the triples $(y_1,y_2,t)$ such that $y_1,y_2$ and $y_1-t,\ y_2+t$ all lie in $Y$ --- a pair of points of $Y$, and the same pair moved along its line of pairs by opposite translations. \emph{The fourth power measures how many opposite translations keep the pairs of\/ $Y$ inside $Y$}: few for a uniform set, many for a sparse one.

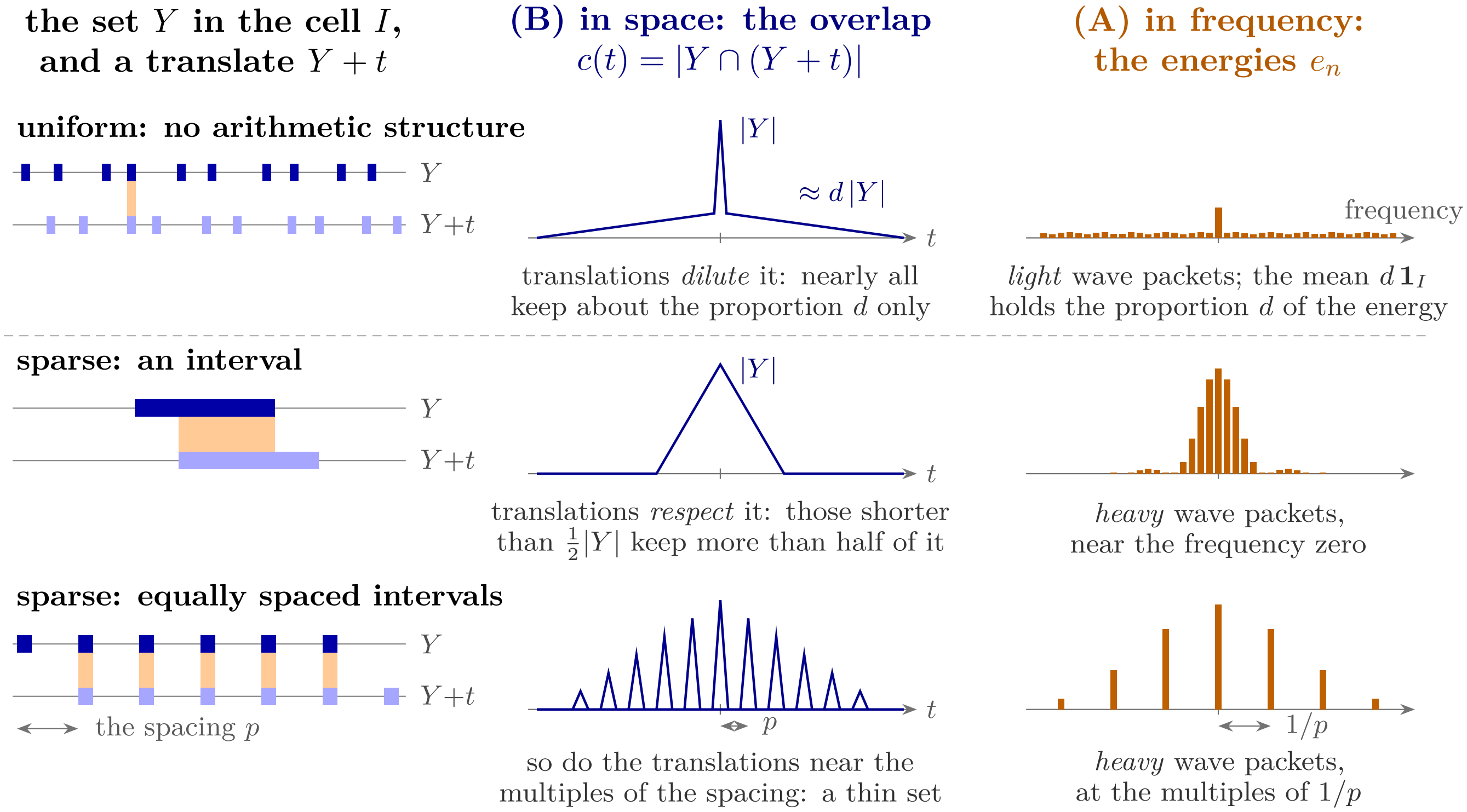
\begin{figure}[!ht]
\centering
\resizebox{\textwidth}{!}{\frontsizes%
\begin{tikzpicture}[x=1cm,y=1cm,>=Stealth,
  hd/.style={font=\small\bfseries,align=center},
  rl/.style={font=\footnotesize\bfseries,anchor=west},
  nt/.style={font=\scriptsize,align=center,black!80,text width=5.5cm}]
\node[hd] at (2.4,1.95) {the set $Y$ in the cell $I$,\\ and a translate $Y+t$};
\node[hd,blue!50!black] at (8.2,1.95) {(B) in space: the overlap\\ $c(t)=\abs{Y\cap(Y+t)}$};
\node[hd,orange!70!black] at (13.9,1.95) {(A) in frequency:\\ the energies $e_n$};
\foreach \yy in {0,-2.7,-5.4}{
  \draw[black!45] (0.1,\yy+0.45)--(4.6,\yy+0.45); \draw[black!45] (0.1,\yy-0.15)--(4.6,\yy-0.15);
  \node[font=\scriptsize,anchor=west,black!70] at (4.62,\yy+0.45) {$Y$}; \node[font=\scriptsize,anchor=west,black!70] at (4.62,\yy-0.15) {$Y{+}t$};
  \draw[->,black!55] (6.0,\yy-0.3)--(10.45,\yy-0.3) node[right=-1pt,font=\scriptsize,black!65]{$t$};
  \draw[black!55] (8.2,\yy-0.36)--(8.2,\yy-0.24);
  \draw[->,black!55] (11.7,\yy-0.3)--(16.15,\yy-0.3);
  \draw[black!55] (13.9,\yy-0.36)--(13.9,\yy-0.24);}
\node[font=\scriptsize,black!65,anchor=west] at (15.2,0.0) {frequency};
\node[rl] at (0,0.98) {uniform: no arithmetic structure};
\foreach \p in {0.10,0.47,1.02,1.31,1.88,2.23,2.86,3.17,3.71,4.06}{
  \fill[blue!65!black] (0.1+\p,0.35) rectangle (0.1+\p+0.10,0.55);
  \fill[blue!35] (0.1+\p+0.29,-0.25) rectangle (0.1+\p+0.39,-0.05);}
\fill[orange!55,opacity=0.75] (1.41,-0.05) rectangle (1.51,0.35);
\draw[blue!55!black,thick] (6.1,-0.3)--(8.13,-0.02)--(8.2,1.05)--(8.27,-0.02)--(10.3,-0.3);
\node[font=\scriptsize,blue!45!black,anchor=south west] at (8.95,-0.1) {$\approx d\,\abs Y$};
\node[font=\scriptsize,blue!45!black,anchor=west] at (8.27,0.93) {$\abs Y$};
\fill[orange!75!black] (13.86,-0.3) rectangle (13.94,0.05);
\foreach \n in {-20,...,-1,1,2,...,20}{
  \pgfmathsetmacro{\hh}{0.035+0.03*abs(sin(47*\n))}
  \fill[orange!75!black] (13.9+0.1*\n-0.035,-0.3) rectangle (13.9+0.1*\n+0.035,-0.3+\hh);}
\node[nt] at (8.2,-0.93) {translations \emph{dilute} it: nearly all\\[-1pt] keep about the proportion $d$ only};
\node[nt] at (13.9,-0.93) {\emph{light} wave packets; the mean $d\,\one_I$\\[-1pt] holds the proportion $d$ of the energy};
\node[rl] at (0,-1.72) {sparse: an interval};
\fill[blue!65!black] (1.5,-2.35) rectangle (3.1,-2.15);
\fill[blue!35] (2.0,-2.95) rectangle (3.6,-2.75);
\fill[orange!55,opacity=0.75] (2.0,-2.75) rectangle (3.1,-2.35);
\draw[blue!55!black,thick] (6.1,-3.00)--(7.47,-3.00)--(8.2,-1.75)--(8.93,-3.00)--(10.3,-3.00);
\node[font=\scriptsize,blue!45!black,anchor=west] at (8.27,-1.82) {$\abs Y$};
\fill[orange!75!black] (13.9-0.035,-3.00) rectangle (13.9+0.035,-1.80);
\foreach \n in {-12,...,-1,1,2,...,12}{
  \pgfmathsetmacro{\hh}{1.2*(sin(32.7*\n)/(0.571*\n))^2}
  \fill[orange!75!black] (13.9+0.1*\n-0.035,-3.00) rectangle (13.9+0.1*\n+0.035,-3.00+\hh);}
\node[nt] at (8.2,-3.65) {translations \emph{respect} it: those shorter\\[-1pt] than $\frac12\abs Y$ keep more than half of it};
\node[nt] at (13.9,-3.65) {\emph{heavy} wave packets,\\[-1pt] near the frequency zero};
\node[rl] at (0,-4.42) {sparse: equally spaced intervals};
\foreach \k in {0,...,5}{
  \fill[blue!65!black] (0.15+0.7*\k,-5.05) rectangle (0.15+0.7*\k+0.167,-4.85);
  \fill[blue!35] (0.85+0.7*\k,-5.65) rectangle (0.85+0.7*\k+0.167,-5.45);}
\foreach \k in {1,...,5}{\fill[orange!55,opacity=0.75] (0.15+0.7*\k,-5.45) rectangle (0.15+0.7*\k+0.167,-5.05);}
\draw[<->,black!55] (0.15,-5.92)--(0.85,-5.92); \node[font=\scriptsize,black!65,anchor=west] at (0.9,-5.92) {the spacing $p$};
\foreach \k in {-5,...,5}{
  \pgfmathsetmacro{\hh}{1.25*(1-abs(\k)/6)}
  \draw[blue!55!black,thick] (8.2+0.32*\k-0.09,-5.70)--(8.2+0.32*\k,-5.70+\hh)--(8.2+0.32*\k+0.09,-5.70);}
\draw[blue!55!black,thick] (6.1,-5.70)--(10.3,-5.70);
\draw[<->,black!55] (8.2,-5.89)--(8.52,-5.89); \node[font=\scriptsize,black!65,anchor=west] at (8.54,-5.89) {$p$};
\foreach \k/\hh in {0/1.2,1/0.92,-1/0.92,2/0.45,-2/0.45,3/0.12,-3/0.12}{
  \fill[orange!75!black] (13.9+0.6*\k-0.035,-5.70) rectangle (13.9+0.6*\k+0.035,-5.70+\hh);}
\draw[<->,black!55] (13.9,-5.89)--(14.5,-5.89); \node[font=\scriptsize,black!65,anchor=west] at (14.52,-5.89) {$1/p$};
\node[nt] at (8.2,-6.50) {so do the translations near the\\[-1pt] multiples of the spacing: a thin set};
\node[nt] at (13.9,-6.50) {\emph{heavy} wave packets,\\[-1pt] at the multiples of $1/p$};
\draw[black!30,densely dashed] (0,-1.42)--(16.3,-1.42);
\end{tikzpicture}%
}
\caption{\textbf{The sparse--uniform dichotomy on the two sides of the Fourier transform.} The overlaps of a set with its translates are the Fourier series of the energies of its wave packets: dilution by translations is dispersion in frequency, and persistence under translations is concentration in frequency. The first and the third set have the same density $d$: \emph{it is the arithmetic structure, not the density, that distinguishes them.}}\label{fig:dictionary}
\end{figure}

\smallskip\noindent\emph{The new concept: uniform sets.} The test is therefore made in space, on the \emph{set} $Y\subset I$ on which the input lives above the cell, and it asks one question: \emph{do translations dilute $Y$?}
\begin{itemize}[leftmargin=1.6em,itemsep=2pt,topsep=2pt]
\item \emph{The test.} Let $A\subset I$ be a set of points and $B\subset[-\abs I,\abs I]$ a set of translations. Each translate $Y-t$ covers a proportion of $A$, and the test is the average of this proportion over the translations $t\in B$. For $A=Y$ it is the average of $c(t)/\abs Y$, the proportion of $Y$ that a translation keeps.
\item \emph{The definition.} The set $Y$ is \emph{uniform at the density $d$} on $I$ if, for all $A$ and $B$ not too small (how small is the \emph{level} of the test, Definition~\ref{def:uniform}),
\begin{equation}\label{eq:uniformsets}
\frac1{\abs B}\int_B\frac{\abs{(Y-t)\cap A}}{\abs A}\,dt\ \le\ 8d :
\end{equation}
\emph{translations dilute $Y$ to the density $d$, wherever one looks}: this makes the test stable.
\item \emph{The density does not decide.} What makes a set $Y\subset I$ with $\abs Y=d\,\abs I$ uniform is the absence of \emph{arithmetic structure}: apart from its mean, no frequency is heavy,
\begin{equation}\label{eq:nostructure}
\sup_{\xi\in\R}\,\big|\wh{\one_Y}(\xi)-d\,\wh{\one_I}(\xi)\big|\ \le\ \eta\,d\,\abs I\qquad\text{with a small }\eta .
\end{equation}
\emph{Such a set is uniform at the density $d$:} by Plancherel's theorem and the Cauchy--Schwarz inequality, the left side of \eqref{eq:uniformsets} is at most $d+\eta\,d\,\abs I\,(\abs A\,\abs B)^{-1/2}$, hence at most $8d$ as soon as $\abs A\,\abs B\ge\eta^2\abs I^2$: for all the $A$, $B$ of the test, if $\eta$ is small enough.
\item \emph{Two sets that are not uniform.} An interval $Y$ of length comparable with that of the cell is not, for any $d<\frac18$: with $A$ its left half and $B$ the translations $0\le t\le\abs Y/2$, two sets that the test admits, every translate $Y-t$ covers $A$, and the left side of \eqref{eq:uniformsets} equals one. Nor is a union of equally spaced short intervals, for $d$ well below $1$, \emph{even if it has the density $d$ in every interval that is not too short:} it returns onto itself under every translation near a multiple of the spacing.
\end{itemize}
Figure~\ref{fig:dictionary} shows the three sets on the two sides: their overlaps, and their energies.

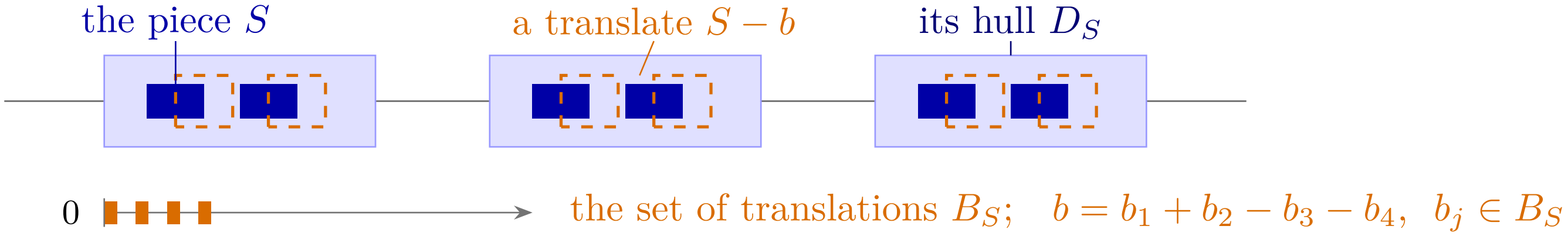
\begin{figure}[!ht]
\centering
\resizebox{\textwidth}{!}{\frontsizes%
\begin{tikzpicture}[x=1.3cm,y=1.3cm,>=Stealth]
\draw[black!60] (-0.3,1.6)--(8.4,1.6);
\foreach \a in {0.4,3.1,5.8}{
  \fill[blue!12] (\a,1.28) rectangle (\a+1.9,1.92);
  \draw[blue!40] (\a,1.28) rectangle (\a+1.9,1.92);
  \fill[blue!65!black] (\a+0.30,1.48) rectangle (\a+0.70,1.72);
  \fill[blue!65!black] (\a+0.95,1.48) rectangle (\a+1.35,1.72);
  \draw[orange!85!black,dashed,thick] (\a+0.50,1.42) rectangle (\a+0.90,1.78);
  \draw[orange!85!black,dashed,thick] (\a+1.15,1.42) rectangle (\a+1.55,1.78);}
\node[font=\footnotesize,blue!65!black] at (0.9,2.15) {the piece $S$};
\node[font=\footnotesize,orange!85!black] at (4.25,2.15) {a translate $S-b$};
\node[font=\footnotesize,blue!45!black] at (6.75,2.15) {its hull $D_S$};
\draw[blue!45!black,thin] (6.75,2.02)--(6.75,1.92);
\draw[orange!85!black,thin] (4.25,2.02)--(4.15,1.78);
\draw[blue!65!black,thin] (0.9,2.02)--(0.9,1.72);
\draw[->,black!55] (0.4,0.82)--(3.4,0.82);
\foreach \b in {0.4,0.62,0.84,1.06}{\fill[orange!85!black] (\b,0.74) rectangle (\b+0.09,0.90);}
\draw[black!55] (0.4,0.72)--(0.4,0.92);
\node[font=\scriptsize,anchor=east] at (0.34,0.82) {$0$};
\node[font=\footnotesize,orange!85!black,anchor=west] at (3.55,0.82) {the set of translations $B_S$;\quad $b=b_1+b_2-b_3-b_4$,\ \ $b_j\in B_S$};
\end{tikzpicture}%
}
\caption{\textbf{A sparse piece.} The piece $S$ (dark) has density at least $d$ in its hull $D_S$ (light), the set that its translates $S-b$ (dashed), $b=b_1+b_2-b_3-b_4$ with $b_j\in B_S$, sweep out. The localizing pair lives on them.}\label{fig:spieceintro}
\end{figure}

\smallskip\noindent\emph{The new concept: sparse pieces.} When the test fails, it fails in one way: many translations respect a part of the set. An interval $S$ stays inside its double under translations shorter than $\abs S/2$; a union of equally spaced short intervals stays inside a slightly larger one under translations near the multiples of the spacing. In general, a \emph{sparse piece at the density $d$} above a cell $I$ is a set $S$ with
\begin{itemize}[leftmargin=1.6em,itemsep=1pt,topsep=2pt]
\item a \emph{set of translations} $B_S\subset[0,\abs I]$, which is not too small;
\item a \emph{hull} $D_S\subset2I$, the set that $S$ sweeps out under these translations: the union of its translates $S-b$, $b=b_1+b_2-b_3-b_4$ with $b_j\in B_S$. In the hull the piece has density at least $d$: $\abs S\ge d\,\abs{D_S}$.
\end{itemize}
The hull plays for the piece the part that the double plays for an interval: it is the \emph{room} of \S\ref{ss:faces}, in which the translations keep the piece, and in which the piece is dense (Figure~\ref{fig:spieceintro}).

\noindent By the structure theorem (Proposition~\ref{prop:sparse}) this is the general form: \emph{every set $Y\subset I$ is the disjoint union of a part uniform at the density $d$ and of finitely many sparse pieces at this density.}

\begin{figure}[!ht]
\centering
\resizebox{\textwidth}{!}{\frontsizes%
\begin{tikzpicture}[x=1cm,y=1cm,>=Stealth,every node/.append style={font=\footnotesize},
  hull/.style={draw=orange!75!black,fill=orange!13,rounded corners=1.5pt},
  nt/.style={font=\footnotesize,align=left,anchor=north west,text width=4.85cm,inner sep=0pt}]
\node[anchor=east,align=right] at (1.8,3.45) {the set $E$:\\ $N$ clusters};
\draw[black!55] (2.0,3.4)--(11.4,3.4);
\draw[black!55] (2.0,3.28)--(2.0,3.52) (11.4,3.28)--(11.4,3.52);
\node[font=\scriptsize,black!65] at (2.0,3.02) {$0$}; \node[font=\scriptsize,black!65] at (11.4,3.02) {$1$};
\foreach \c in {3.8,5.9,8.6,10.5}{\filldraw[hull] (\c-0.9,3.1) rectangle (\c+0.9,3.7);}
\foreach \c in {3.8,8.6}{\foreach \o in {-0.40,-0.31,-0.17,-0.08,0.06,0.13,0.27,0.38}{\fill[orange!85!black] (\c+\o,3.22) rectangle (\c+\o+0.045,3.58);}}
\foreach \c in {5.9,10.5}{\foreach \o in {-0.42,-0.27,-0.2,-0.05,0.04,0.19,0.3,0.36}{\fill[orange!85!black] (\c+\o,3.22) rectangle (\c+\o+0.045,3.58);}}
\draw[decorate,decoration={brace,amplitude=3pt},black!70] (3.35,3.78)--(4.25,3.78); \node[font=\scriptsize,black!80] at (3.8,4.08) {$L$};
\node[font=\scriptsize,black!80,anchor=south] at (6.2,4.3) {a cluster: density $\mu$ in an interval of length $L$};
\draw[->,black!55,thin] (5.95,4.32)--(5.92,3.74);
\node[font=\scriptsize,orange!70!black,anchor=south] at (9.3,3.74) {the hulls: the intervals, doubled};
\draw[black!30] (5.45,3.08)--(3.2,1.92) (6.35,3.08)--(9.2,1.92);
\filldraw[draw=orange!75!black,fill=orange!7] (3.2,1.2) rectangle (9.2,1.9);
\foreach \p in {3.47,4.47,4.93,5.93,6.53,7.53,8.27,8.67}{\fill[orange!85!black] (\p,1.3) rectangle (\p+0.3,1.8);}
\node[anchor=east,align=right] at (1.8,1.55) {one cluster,\\ enlarged};
\draw[decorate,decoration={brace,amplitude=3pt,mirror},black!70] (3.2,1.1)--(9.2,1.1); \node[font=\scriptsize,black!80] at (6.2,0.78) {$L$};
\node[font=\scriptsize,black!80] at (6.2,0.42) {the density $\mu$, and no arithmetic structure};
\draw[black!25] (11.68,0.25)--(11.68,4.75);
\node[nt] at (11.88,4.7) {$m:=\abs E=N\,L\,\mu$};
\node[nt] at (11.88,3.95) {\textbf{tested at a density $d\ll\mu$:}\\[1pt] each cluster is a sparse piece;\\[1pt] the hulls have total measure\\[1pt] about $N\,L=m/\mu$};
\node[nt] at (11.88,1.9) {\textbf{tested at a density above $\mu$:}\\[1pt] each cluster is a uniform set,\\[1pt] having no arithmetic structure};
\end{tikzpicture}%
}
\caption{\textbf{The running example: a set made of clusters,} and the two answers of the test. The example returns in \S\ref{ss:second}, \S\ref{ss:resolution}, \S\ref{ss:return} and \S\ref{ss:rungs}.}\label{fig:clusters}
\end{figure}
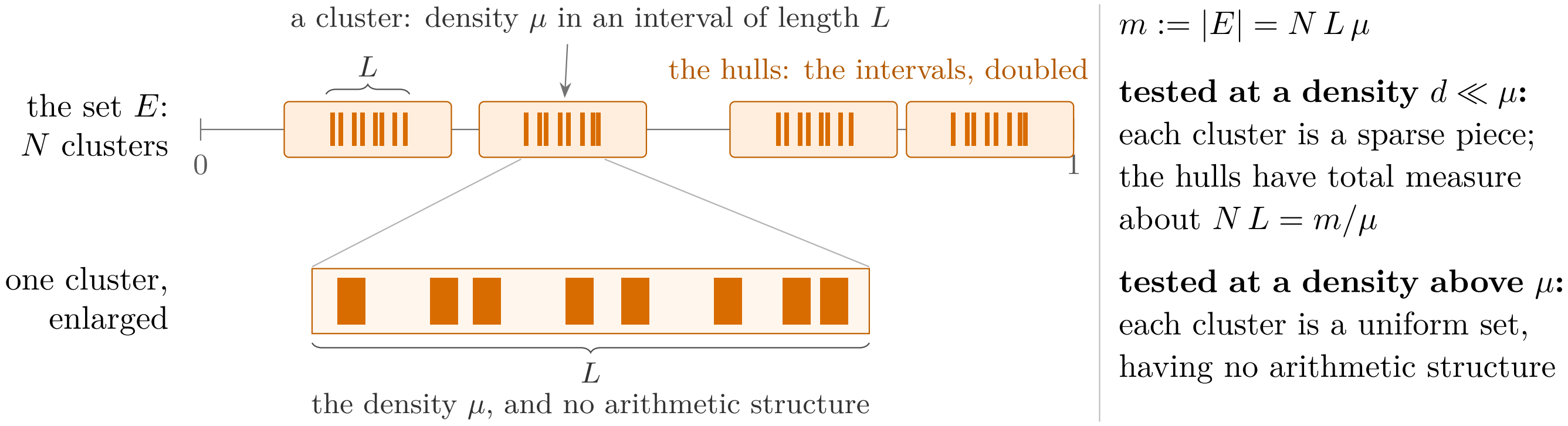

\smallskip\noindent\emph{The running example: a set made of clusters.} Let $E\subset[0,1]$ consist of $N$ \emph{clusters}: each cluster lies in an interval of length $L$, in which it has the density $\mu$ and no arithmetic structure \eqref{eq:nostructure}; and the $N$ disjoint intervals, whose number is large, are placed in $[0,1]$ so that their union has no arithmetic structure either, on any cell much longer than $L$ (how much longer depends on the level of the test, \S\ref{ss:rungs}). Thus $m:=\abs E=N\,L\,\mu$ (Figure~\ref{fig:clusters}).

\noindent \emph{At a density well below $\mu$ each cluster is a sparse piece:} the translations shorter than $L$ dilute it to the density $\mu$ only; its translations fill the interval $[0,L/4]$, its hull lies in its interval, doubled, and the hulls have total measure about $N\,L=m/\mu$. \emph{At a density above $\mu$ each cluster is a uniform set.}
The interval of \S\ref{ss:counter} is one cluster with $\mu=1$; the set of \S\ref{ss:faces} is one with $L=1$ and $\mu=m$.

\smallskip\noindent\emph{What it captures and improves.} Each of the two cases now comes in the form that its remedy needs.
\begin{itemize}[leftmargin=1.6em,itemsep=3pt,topsep=3pt]
\item \emph{Uniform: decided in space, used in frequency.} If $Y\subset I$ is uniform at the density $d$,
\begin{equation}\label{eq:fourthintro}
\cC_I(u)\lesssim d\;\cE_I(u)\qquad\text{for every $u$ supported on $Y$ (Lemma~\ref{lem:fourth}, at a high enough level).}
\end{equation}
For $u=\one_Y$ the reason is in plain view (a set $Y$ too small to be tested is negligible: $q(\one_Y)\le\abs Y^3$): by \eqref{eq:uniformsets} with $A=Y$, the translations that keep more than the proportion $8d$ of $Y$ --- the very short ones among them --- form a set too small to matter; for all the others $c(t)\le8d\,\abs Y$. Hence $q(\one_Y)=\int_{\abs t\le\abs I}c(t)^2\,dt\lesssim\abs I\,(d\,\abs Y)^2$, which is \eqref{eq:fourthintro}. And since the hypothesis concerns the set, and the test passes from the sets $A$, $B$ to arbitrary weights \eqref{eq:uniformfun}, the conclusion holds for \emph{every} function on it --- the input, its restrictions, its products with the bounded weights of the next step: this is the stability that the frequency fiber could not give, and the hypothesis of the count of \S\ref{ss:norm}.
\item \emph{Sparse: found in space, used in space.} The failed test returns a piece $S$ with two objects, both used in \S\ref{ss:second}: \emph{its translations $B_S$}, on which the pair can be acted upon through its spatial degree of freedom; and \emph{its hull $D_S$, which is not large:} $\abs{D_S}\le\abs S/d$, so the hulls of disjoint pieces of $E$ have total measure at most $\abs E/d$ --- about $m/\mu$ for the clusters.
\end{itemize}

\begin{observation}[The connection with additive combinatorics]\label{obs:gowers}
In additive combinatorics, $q(v)=\norm v_{U^2}^4$ is the fourth power of the Gowers uniformity norm of order two \cite{Go01,TV06}, and for the indicator function of a set it is the \emph{additive energy}, the measure, in $dy_1\,dy_2\,dz_1$, of the quadruples with $y_1+y_2=z_1+z_2$; its relevance for the single scale pieces of multilinear Hilbert transforms was noted in \cite[Remark~1.9]{HL23}. The sparse--uniform dichotomy is a relative of the structure--uniformity dichotomy of that subject \cite{LieLGC}.
\end{observation}

\begin{keyh}[kh:dich]{The sparse--uniform dichotomy is decided on the translations}
What is concentrated in frequency persists under translations; what is dispersed is diluted by them. A set is \emph{uniform} at a density $d$ above a cell when translations dilute it to this density, wherever one looks; to \emph{have} the density $d$ is not enough. On a uniform set every function has a concentrated energy of at most about $d$ times its energy, and the fourth power counts its trees. When this fails, translations keep a piece of the set inside a hull in which the piece has density at least $d$: a \emph{sparse piece}.
\khfoot{Lemma~\ref{lem:fourth} and Proposition~\ref{prop:sparse}}{What is to be done with a sparse piece?}
\end{keyh}

\subsection{Using concentration: from the trees to the localizing pair}\label{ss:second}

\noindent\emph{The classical view, and \textup{(R4)}.} Concentration is organized into trees, and nothing more is done with it: after the absolute values a sparse input, which lives on short pieces, is set against the \emph{whole} dual function, although by the time correlation two such pieces meet it only near their midpoints. This is the loss of \S\ref{ss:counter}, and no count repairs it. \textup{(R4)} asks for a localization of the inputs to their pieces which acts \emph{before} the absolute values; which localizes the \emph{pair}, so that the output is localized with it, at the midpoints; and which is \emph{the same at all the scales}, since a tree uses all its scales at once. A cut of each input by functions adapted to the cells of a scale fails the last two.

\smallskip\noindent\emph{The new concept: the joint space-localizing pair.} Let $W\ge0$ be bounded, with support in $[-T,T]$, and $W_a:=W(\cdot-a)$. The pair $(W_{a_1},W_{a_2})$ has its own midpoint function, $J_0(W_{a_1},W_{a_2})(x)=(W*W)(2x-a_1-a_2)$, which lives near the midpoint of $a_1$ and $a_2$. For every time correlation pair $(y_1,y_2)$ with midpoint $x$, the substitution $\alpha_i=y_i-a_i$ gives
\[
\iint W_{a_1}(y_1)\,W_{a_2}(y_2)\;J_0(W_{a_1},W_{a_2})(x)\,da_1\,da_2\;=\;\int_{\R}(W*W)^2\;=\;q(W) :
\]
\emph{a partition of unity on every line of pairs}, normalized by the fourth power of $W$.

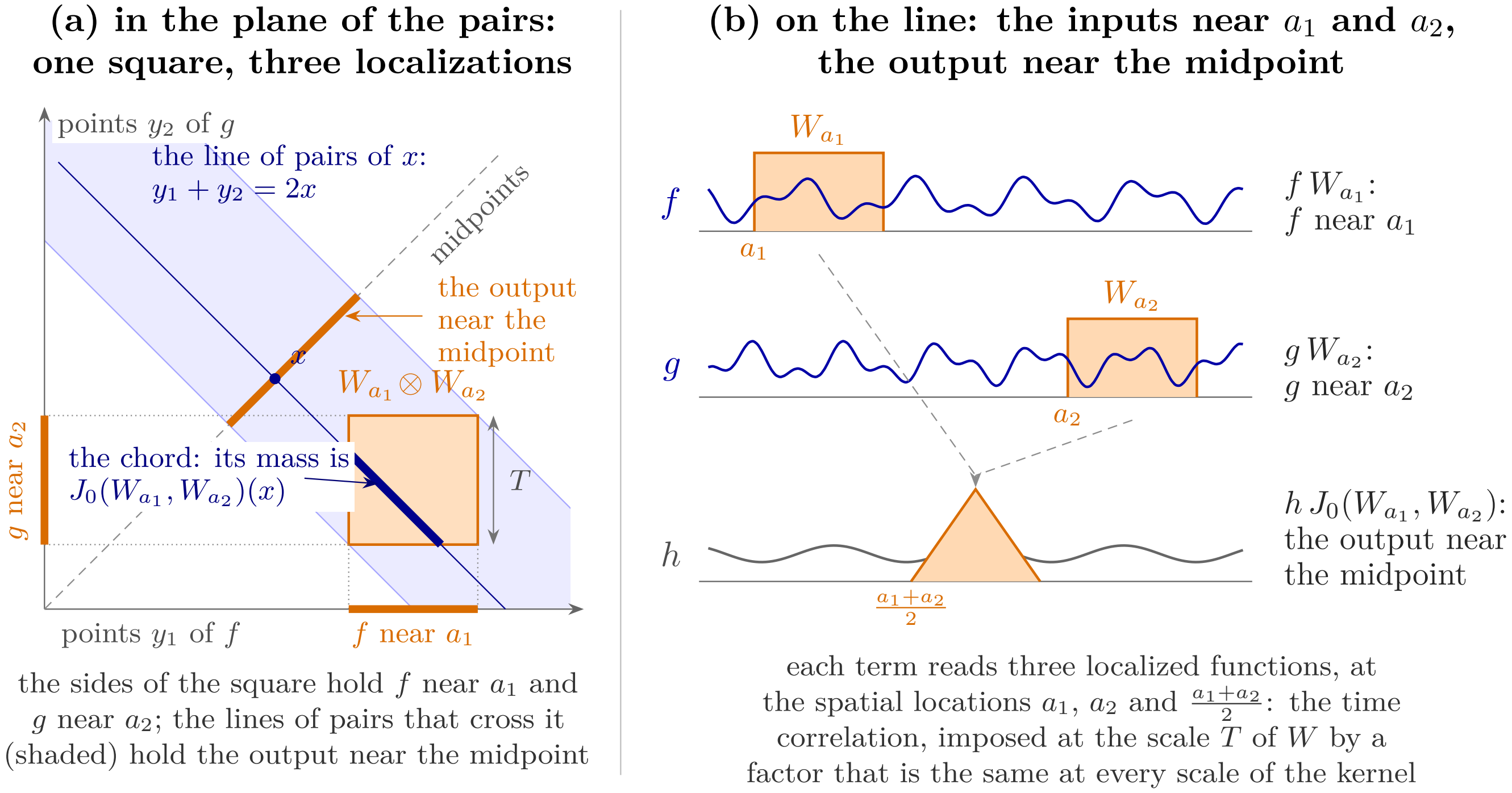
\begin{figure}[!ht]
\centering
\resizebox{\textwidth}{!}{\frontsizes%
\begin{tikzpicture}[x=1cm,y=1cm,>=Stealth,
  hd/.style={font=\small\bfseries,align=center},
  sp/.style={orange!85!black}]
\node[hd] at (3.4,6.75) {(a) in the plane of the pairs:\\ one square, three localizations};
\begin{scope}
\clip (0.6,0.6) rectangle (6.3,5.9);
\fill[blue!8] (-1,6.2)--(-1,9.0)--(9.0,-1)--(6.2,-1)--cycle;
\draw[blue!35,thin] (-1,6.2)--(6.2,-1) (-1,9.0)--(9.0,-1);
\end{scope}
\draw[->,black!60] (0.6,0.6)--(6.45,0.6); \draw[->,black!60] (0.6,0.6)--(0.6,6.05);
\node[font=\scriptsize,black!70,anchor=north west,inner sep=1.5pt] at (0.72,0.52) {points $y_1$ of $f$};
\node[font=\scriptsize,black!70,anchor=north west,fill=white,inner sep=1.5pt] at (0.68,6.05) {points $y_2$ of $g$};
\draw[black!45,densely dashed] (0.6,0.6)--(5.55,5.55);
\node[font=\scriptsize,black!65,rotate=45,anchor=north] at (5.12,5.08) {midpoints};
\fill[orange!25] (3.9,1.3) rectangle (5.3,2.7); \draw[sp,thick] (3.9,1.3) rectangle (5.3,2.7);
\node[font=\footnotesize,sp,anchor=south] at (4.6,2.72) {$W_{a_1}\!\otimes W_{a_2}$};
\draw[<->,black!55] (5.47,1.3)--(5.47,2.7); \node[font=\scriptsize,black!70,anchor=west] at (5.5,2.0) {$T$};
\draw[black!45,densely dotted] (3.9,0.6)--(3.9,1.3) (5.3,0.6)--(5.3,1.3) (0.6,1.3)--(3.9,1.3) (0.6,2.7)--(3.9,2.7);
\draw[sp,line width=2.4pt] (3.9,0.6)--(5.3,0.6); \draw[sp,line width=2.4pt] (0.6,1.3)--(0.6,2.7);
\node[font=\scriptsize,sp] at (4.6,0.32) {$f$ near $a_1$};
\node[font=\scriptsize,sp,rotate=90] at (0.32,2.0) {$g$ near $a_2$};
\draw[sp,line width=2.4pt] (2.6,2.6)--(4.0,4.0);
\node[font=\scriptsize,sp,anchor=west,align=left] at (4.72,3.72) {the output\\[-1pt] near the\\[-1pt] midpoint};
\draw[->,sp,thin] (4.7,3.78)--(3.86,3.78);
\draw[blue!55!black] (0.75,5.45)--(5.6,0.6);
\draw[blue!55!black,line width=2.6pt] (3.9,2.3)--(4.9,1.3);
\fill[blue!55!black] (3.1,3.1) circle (1.7pt); \node[font=\scriptsize,blue!50!black,anchor=south west] at (3.12,3.12) {$x$};
\node[font=\scriptsize,blue!50!black,anchor=south west,align=left] at (1.62,4.86) {the line of pairs of $x$:\\[-1pt] $y_1+y_2=2x$};
\node[font=\scriptsize,blue!50!black,anchor=north west,align=left,fill=white,inner sep=1.5pt] at (0.8,2.42) {the chord: its mass is\\[-1pt] $J_0(W_{a_1},W_{a_2})(x)$};
\draw[->,blue!45!black,thin] (3.42,2.02)--(4.22,1.96);
\node[font=\scriptsize,black!80,align=center,text width=6.35cm,execute at begin node={\hyphenpenalty=10000\exhyphenpenalty=10000}] at (3.35,-0.62) {the sides of the square hold $f$ near $a_1$ and $g$ near $a_2$; the lines of pairs that cross it (shaded) hold the output near the midpoint};
\draw[black!25] (6.85,-1.2)--(6.85,7.1);
\begin{scope}[xshift=7.2cm]
\node[hd] at (4.65,6.75) {(b) on the line: the inputs near $a_1$ and $a_2$,\\ the output near the midpoint};
\draw[black!60] (0.5,4.7)--(6.5,4.7); \node[font=\small,blue!65!black,anchor=east] at (0.45,5.0) {$f$};
\fill[orange!30] (1.1,4.7) rectangle (2.5,5.55); \draw[sp,thick] (1.1,4.7)--(1.1,5.55)--(2.5,5.55)--(2.5,4.7);
\draw[blue!65!black,thick] plot[smooth,domain=0.6:6.4,samples=120] (\x,{4.7+0.34+0.16*sin(deg(5*\x))+0.1*cos(deg(11*\x))});
\node[font=\footnotesize,sp] at (1.8,5.8) {$W_{a_1}$}; \node[font=\scriptsize,sp] at (1.1,4.48) {$a_1$};
\node[font=\footnotesize,black!85,anchor=west,align=left] at (6.7,5.0) {$f\,W_{a_1}$:\\[-1pt] $f$ near $a_1$};
\draw[black!60] (0.5,2.9)--(6.5,2.9); \node[font=\small,blue!65!black,anchor=east] at (0.45,3.2) {$g$};
\fill[orange!30] (4.5,2.9) rectangle (5.9,3.75); \draw[sp,thick] (4.5,2.9)--(4.5,3.75)--(5.9,3.75)--(5.9,2.9);
\draw[blue!65!black,thick] plot[smooth,domain=0.6:6.4,samples=120] (\x,{2.9+0.36+0.15*cos(deg(6*\x))+0.1*sin(deg(13*\x))});
\node[font=\footnotesize,sp] at (5.2,4.0) {$W_{a_2}$}; \node[font=\scriptsize,sp] at (4.5,2.68) {$a_2$};
\node[font=\footnotesize,black!85,anchor=west,align=left] at (6.7,3.2) {$g\,W_{a_2}$:\\[-1pt] $g$ near $a_2$};
\draw[black!60] (0.5,0.9)--(6.5,0.9); \node[font=\small,black!70,anchor=east] at (0.45,1.2) {$h$};
\draw[black!60,thick] plot[smooth,domain=0.6:6.4,samples=80] (\x,{0.9+0.3+0.09*sin(deg(4*\x))});
\fill[orange!30] (2.8,0.9)--(3.5,1.9)--(4.2,0.9)--cycle; \draw[sp,thick] (2.8,0.9)--(3.5,1.9)--(4.2,0.9);
\node[font=\scriptsize,sp] at (2.8,0.62) {$\frac{a_1+a_2}2$};
\node[font=\footnotesize,black!85,anchor=west,align=left] at (6.7,1.35) {$h\,J_0(W_{a_1},W_{a_2})$:\\[-1pt] the output near\\[-1pt] the midpoint};
\draw[black!45,densely dashed] (1.8,4.45)--(3.5,2.05); \draw[black!45,densely dashed] (5.2,2.65)--(3.5,2.05); \draw[->,black!45,densely dashed] (3.5,2.05)--(3.5,1.92);
\node[font=\scriptsize,black!80,align=center,text width=8.9cm,execute at begin node={\hyphenpenalty=10000\exhyphenpenalty=10000}] at (4.65,-0.62) {each term reads three localized functions, at the spatial locations $a_1$, $a_2$ and $\frac{a_1+a_2}2$: the time correlation, imposed at the scale $T$ of $W$ by a factor that is the same at every scale of the kernel};
\end{scope}
\end{tikzpicture}%
}
\caption{\textbf{The joint space-localizing pair.} (a) One term of the partition of unity, in the plane of the pairs: the line of pairs of an output point $x$ cuts a chord in the square, whose mass is the midpoint function $J_0(W_{a_1},W_{a_2})(x)$. (b) The same three localizations on the line, in the identity \eqref{eq:pair}.}\label{fig:rankII}
\end{figure}

\noindent Multiplying by $f(y_1)\,g(y_2)\,e(-\tau t)$ and integrating in $t$ we obtain, for all $x$ and $\tau$, the exact identity
\begin{equation}\label{eq:pair}
\boxed{\ q(W)\,J_\tau(f,g)(x)=\iint J_\tau\big(fW_{a_1},\,gW_{a_2}\big)(x)\;J_0(W_{a_1},W_{a_2})(x)\,da_1\,da_2\ }
\end{equation}
The pair $(W_{a_1},W_{a_2})$ is the \emph{joint space-localizing pair}: it localizes in space, and jointly, the two inputs and the output (Figure~\ref{fig:rankII}). For notational simplicity we refer to it as the \emph{localizing pair}.

\noindent \emph{In the plane of the pairs} $(y_1,y_2)$ (Figure~\ref{fig:rankII}(a)) the product $W_{a_1}(y_1)W_{a_2}(y_2)$ lives on a square, and the square localizes three things at once: $y_1$ near $a_1$, $y_2$ near $a_2$, and, through the lines of pairs that cross it, the midpoint near $\frac{a_1+a_2}2$. \emph{On the line} (Figure~\ref{fig:rankII}(b)) the identity distributes every time correlation pair, together with its midpoint, among the triples of spatial locations $a_1$, $a_2$, $\frac{a_1+a_2}2$: the inputs are localized by the factors $W_{a_1}$ and $W_{a_2}$, and the output \emph{with them}, by the one new factor $J_0(W_{a_1},W_{a_2})(x)$. This factor depends on the output point alone --- not on $\tau$, hence not on the scale: it localizes \emph{at all the scales at once.} It is absorbed by the dual function, with
\begin{equation}\label{eq:third}
\norm{h\,J_0(W_{a_1},W_{a_2})}_2^2\le\norm h_\infty^2\,\frac{q(W)}2 ,
\end{equation}
and the trees are not cut.
In the language of the tiles, the localizing pair realizes the spatial triple $(P^1,P^2,P^3)$ of Figure~\ref{fig:rankI}(b) at the scale of $W$: \emph{the time correlation, which no tri-tile captures, is imposed on the inputs themselves before the tri-tiles are formed. \emph{Two points and their midpoint:} this is the lower half of \hyperref[front:picture]{the opening picture}, where each straight band is one term of \eqref{eq:pair}.}

\smallskip\noindent\emph{What it captures and improves.} Every term of \eqref{eq:pair} is a form of three localized functions, $fW_{a_1}$, $gW_{a_2}$ and $h\,J_0(W_{a_1},W_{a_2})$, and the whole of Rank~I applies to it: tri-tiles, trees, absolute values. Let now $W$ live on the translations of the sparse pieces: it vanishes outside the translations $b_1+b_2-b_3-b_4$, $b_j\in B_S$. Three gains follow.
\begin{enumerate}[label=\textup{(\arabic*)},leftmargin=2em,itemsep=1pt,topsep=2pt,beginpenalty=10000]
\item \emph{The translations range over the hulls:} $fW_a\ne0$ on a piece $S$ forces $a\in D_S$; and the hulls are small, of total measure at most $\abs E/d$ for the pieces of a set $E$ found at the density $d$.
\item \emph{The three spatial locations are tied at the scale $T$ of\/ $W$,} whatever the scale of the tri-tile: the localized inputs live within $T$ of $a_1$ and of $a_2$, the dual function within $T$ of their midpoint. At this scale the time correlation now holds in \emph{every} term, and absolute values can no longer destroy it.
\item \emph{Each localized input is a uniform input.} Inside its hull a sparse piece is read in sets uniform at a higher density $\Delta$ (\S\ref{ss:resolution}); as \eqref{eq:fourthintro} holds for \emph{all} functions on a uniform set, $\cC_I(fW_a)\lesssim\Delta\,\cE_I(fW_a)$.
\end{enumerate}
\emph{In the two examples} let $W$ be the indicator function of the interval $[0,T]$.
\begin{itemize}[leftmargin=1.6em,itemsep=1pt,topsep=2pt]
\item \emph{The interval $E$ of \S\ref{ss:counter}} is a sparse piece, and its hull is the double of $E$. Let $T:=\frac12\abs E$. Then $fW_{a_1}$ and $gW_{a_2}$ vanish unless both translations lie in the hull, and for these the factor $J_0(W_{a_1},W_{a_2})$ lives near $E$, where $h=0$. So every term of \eqref{eq:pair}, paired with $h$, is zero, and with it the form that Rank~I evaluated as $N^{-3/2}$ (Figure~\ref{fig:pairexample}).
\item \emph{The clusters of Figure~\ref{fig:clusters}.} Let $T:=\frac12L$. Then (1) $a$ ranges over the hulls, of total measure about $m/\mu$; (2) the spatial locations are tied at the scale $L$; (3) each $fW_a$ is a uniform input, with $\Delta\approx\mu$.
\end{itemize}
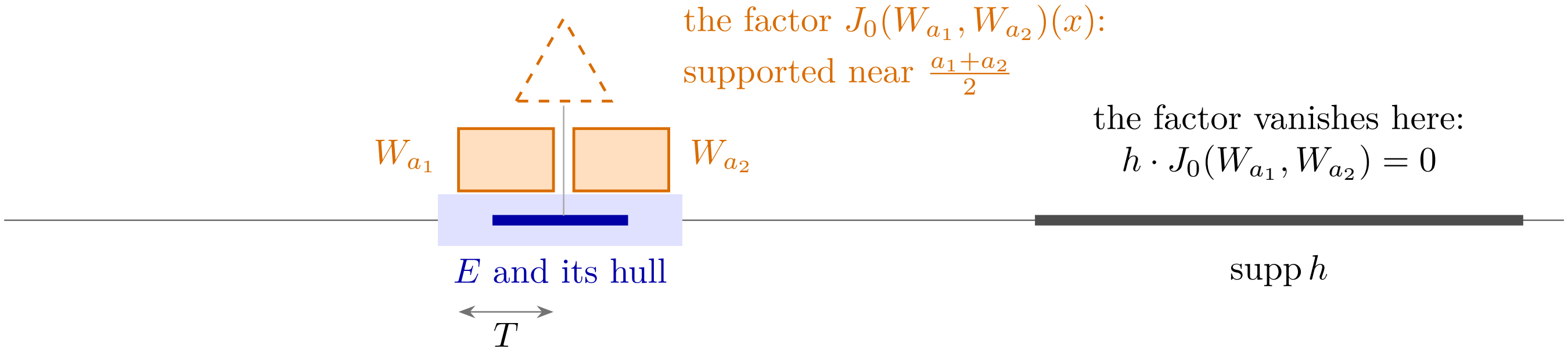
\begin{figure}[!ht]
\centering
\resizebox{\textwidth}{!}{\frontsizes%
\begin{tikzpicture}[x=1.36cm,y=0.92cm,>=Stealth]
\draw[black!60] (0,0)--(11.5,0);
\fill[blue!12] (3.2,-0.28) rectangle (5.0,0.28);
\draw[line width=3pt,blue!65!black] (3.6,0)--(4.6,0);
\node[font=\footnotesize,blue!65!black] at (4.1,-0.55) {$E$ and its hull};
\draw[orange!85!black,thick,fill=orange!25] (3.35,0.32) rectangle (4.05,1.0);
\node[font=\footnotesize,orange!85!black,anchor=east] at (3.3,0.7) {$W_{a_1}$};
\draw[orange!85!black,thick,fill=orange!25] (4.2,0.32) rectangle (4.9,1.0);
\node[font=\footnotesize,orange!85!black,anchor=west] at (4.95,0.7) {$W_{a_2}$};
\draw[orange!85!black,thick,dashed] (3.775,1.3)--(4.125,2.2)--(4.475,1.3)--cycle;
\node[font=\footnotesize,orange!85!black,anchor=west] at (4.9,2.16) {the factor $J_0(W_{a_1},W_{a_2})(x)$:};
\node[font=\footnotesize,orange!85!black,anchor=west] at (4.9,1.60) {supported near $\tfrac{a_1+a_2}2$};
\draw[black!35] (4.125,0.05)--(4.125,1.25);
\draw[line width=3pt,black!70] (7.6,0)--(11.2,0);
\node[font=\footnotesize] at (9.4,-0.55) {$\supp h$};
\node[font=\footnotesize,align=center] at (9.4,0.85) {the factor vanishes here:\\ $h\cdot J_0(W_{a_1},W_{a_2})=0$};
\draw[<->,black!55] (3.35,-1.0)--(4.05,-1.0); \node[font=\footnotesize] at (3.7,-1.25) {$T$};
\end{tikzpicture}%
}
\caption{\textbf{The example of Figure~\ref{fig:counter}:} the cancellation is restored \emph{before} the absolute values.}\label{fig:pairexample}
\end{figure}

\noindent\emph{The choice of $W$.} Each of the three gains asks \emph{one property of\/ $W$,} which Section~\ref{sec:pair} makes exact.

\begin{leitbox}{The choice of $W$: one property for each gain}
\renewcommand{\arraystretch}{1.12}\setlength{\tabcolsep}{0pt}%
\begin{tabular}{@{}p{0.045\linewidth}>{\raggedright\arraybackslash}p{0.265\linewidth}>{\centering\arraybackslash}p{0.07\linewidth}p{0.075\linewidth}>{\raggedright\arraybackslash}p{0.545\linewidth}@{}}
\multicolumn{2}{@{}l}{\emph{The gain}} & & \multicolumn{2}{l@{}}{\emph{asks for the property of $W$ (named as in \S\ref{sec:pair})}}\\\midrule
\textbf{(1)} & the translations range over the hulls & $\longrightarrow$ & \textbf{(W1)} & \emph{$W$ lives on the translations of the sparse pieces:} $W=0$ outside the translations $b_1+b_2-b_3-b_4$, $b_j\in B_S$\\\addlinespace[3pt]
\textbf{(2)} & the three spatial locations are tied at the scale~$T$ & $\longrightarrow$ & \textbf{(W2)} & \emph{$W$ has the length and the fourth power of an interval of length $T$:} $W=0$ outside $[-T,T]$, and $q(W)=T^3$, which is, up to a constant, the fourth power of $\one_{[0,T]}$\\\addlinespace[3pt]
\textbf{(3)} & each localized input is a uniform input & $\longrightarrow$ & \textbf{(W3)} & \emph{$W$ preserves uniformity:} if $\abs f\le1$ lives on a set that is uniform at the density $\Delta$ on a cell $I$, of a scale that $W$ serves, then $\cC_I(fW_a)\lesssim\Delta^2\,\abs I$, as for $f$ itself
\end{tabular}
\end{leitbox}

\noindent The three have to hold together. \emph{If the translations of the piece fill an interval,} as they do for a cluster of the running example, $W$ is a multiple of the indicator function of an interval, and \textup{(3)} follows from \eqref{eq:fourthintro}. \emph{If they form a thin set,} as they do for equally spaced short intervals (Figure~\ref{fig:dictionary}, third row), then by \textup{(1)} $W$ must live on this thin set, by \textup{(2)} it is large there, and \textup{(3)} is no longer automatic. Section~\ref{sec:pair} shows that \emph{a thin set serves as well as an interval}: among the functions that live on the translations, $W$ is chosen with nearly the largest fourth power for its energy, and one $W$ serves a whole \emph{block} of consecutive scales, as one frequency serves all the scales of a tree.

\begin{keyh}[kh:pair]{The localizing pair imposes the time correlation on the inputs}
A localizing pair living on the translations of the sparse pieces is a partition of unity on the lines of pairs: it acts on the inputs and, with them, on the output at the midpoints, by an exact identity, the same at all the scales. After it a sparse input is a family of uniform inputs, indexed by its hulls, and a piece of one input meets a piece of the other, and the dual function, only at their midpoint: \emph{this is how the time correlation is exploited.}
\khfoot{Proposition~\ref{prop:pair}}{At which density is a piece uniform, and at which scales?}
\end{keyh}

\subsection{Selecting the resolution: from the operator to the inputs}\label{ss:resolution}

\noindent\emph{The classical view, and \textup{(R5)}.} In the classical settings the operator dictates the resolution --- by its kernel, and with curvature also by its phase (\S\ref{ss:pillar2}) --- and the inputs have no part in it. Here they do, through the \emph{sparse--uniform dichotomy} of \S\ref{ss:spread}: above a cell and at a density $d$ two cases occur, each with its remedy.
\begin{itemize}[leftmargin=1.6em,itemsep=0pt,topsep=2pt]
\item \emph{the uniform case:} the set is uniform at the density $d$ --- the fourth power counts the trees (\S\ref{ss:norm});
\item \emph{the sparse case:} the set is not uniform at the density $d$, and then it contains a sparse piece --- the localizing pair lives on the translations of the piece (\S\ref{ss:second}).
\end{itemize}
\emph{Which of the two cases occurs depends on the cell and on the density.} The running example shows it (Figure~\ref{fig:clusters}): the set $E$ of the $N$ clusters of density $\mu$ is
\begin{itemize}[leftmargin=1.6em,itemsep=0pt,topsep=2pt]
\item \emph{uniform}, at the density $m=\abs E$, on the long cells, from which a cluster is too small to be seen;
\item \emph{not uniform}, at any density well below $\mu$, on the shorter cells, from which the clusters are seen: there each cluster is a \emph{sparse piece};
\item \emph{uniform again}, at the higher density $\mu$, inside the hull of each cluster.
\end{itemize}
Two things are therefore missing, and the inputs themselves supply both: \emph{the stopping scales} tell, for every point and every scale, which of the two cases occurs, and hence which remedy applies; \emph{the generations} tell, for every sparse piece, the density at which it is uniform inside its hull.

\begin{figure}[!ht]
\centering
\resizebox{\textwidth}{!}{\frontsizes%
\begin{tikzpicture}[x=1cm,y=1cm,>=Stealth,every node/.append style={font=\footnotesize},
  hd/.style={font=\small\bfseries,align=center},
  cellb/.style={draw=black!35,fill=blue!6},
  stopb/.style={draw=orange!80!black,fill=orange!28,thick},
  nt/.style={align=left,anchor=west,text width=5.75cm,inner sep=0pt}]
\node[hd] at (5.6,5.45) {one test, at a density $\Delta$: the cells are read from the long ones down};
\filldraw[cellb] (1.6,4.2) rectangle (9.6,4.8);
\foreach \k in {0,1}{\filldraw[cellb] (1.6+4*\k,3.3) rectangle (5.6+4*\k,3.9);}
\foreach \k in {0,...,3}{\filldraw[cellb] (1.6+2*\k,2.4) rectangle (3.6+2*\k,3.0);}
\foreach \k in {0,...,7}{\filldraw[cellb] (1.6+\k,1.5) rectangle (2.6+\k,2.1);}
\filldraw[stopb] (1.6,2.4) rectangle (3.6,3.0);
\filldraw[stopb] (7.6,1.5) rectangle (8.6,2.1);
\draw[black!55] (1.6,0.75)--(9.6,0.75);
\foreach \p in {1.77,3.92,4.38,5.06,5.67,6.34,6.79,7.24,8.92,9.34}{\fill[blue!45] (\p,0.64) rectangle (\p+0.06,0.86);}
\foreach \p in {2.2,2.32,2.43,2.59,2.7,2.82,2.97,3.09}{\fill[orange!85!black] (\p,0.64) rectangle (\p+0.06,0.86);}
\foreach \p in {7.83,7.93,8.04,8.14,8.26}{\fill[orange!85!black] (\p,0.64) rectangle (\p+0.06,0.86);}
\node[anchor=east,black!70,font=\scriptsize] at (1.5,0.75) {the set};
\node[font=\scriptsize,orange!80!black] at (2.65,0.33) {a sparse piece};
\node[font=\scriptsize,orange!80!black] at (8.07,0.33) {a sparse piece};
\node[font=\scriptsize,blue!55!black] at (5.45,1.18) {the uniform remainder};
\draw[->,black!60] (1.1,4.9)--(1.1,1.4);
\node[black!70,font=\scriptsize,anchor=east,align=right] at (0.97,4.5) {long\\[-1pt] cells}; \node[black!70,font=\scriptsize,anchor=east,align=right] at (0.97,1.8) {short\\[-1pt] cells};
\draw[orange!80!black,thick] (1.0,2.7)--(1.2,2.7); \node[orange!80!black,font=\scriptsize,anchor=east] at (0.97,2.7) {$r(y)$};
\draw[densely dashed,black!75] (2.62,0.88)--(2.62,4.95); \fill (2.62,0.75) circle (1.5pt);
\node[font=\scriptsize] at (2.62,5.1) {$y$};
\draw[decorate,decoration={brace,amplitude=4pt},blue!50!black] (9.78,4.8)--(9.78,3.3);
\node[nt,blue!50!black] at (10.08,4.05) {$s>r(y)$: on the cell of length $s$ the point $y$ lies in a set that is uniform at the density $\Delta$\\[2pt] $\longrightarrow$ \textbf{the fourth power}};
\draw[decorate,decoration={brace,amplitude=4pt},orange!80!black] (9.78,3.0)--(9.78,1.5);
\node[nt,orange!80!black] at (10.08,2.25) {$s\le r(y)$: the point $y$ lies in a sparse piece at the density $\Delta$, found on the cell of length $r(y)$\\[2pt] $\longrightarrow$ \textbf{the localizing pair}};
\end{tikzpicture}%
}
\caption{\textbf{The stopping scale of a point.} A sparse piece is removed on the cell on which the test finds it, whose length is the stopping scale $r(y)$ of its points; what the test leaves is the uniform remainder.}\label{fig:stopintro}
\end{figure}
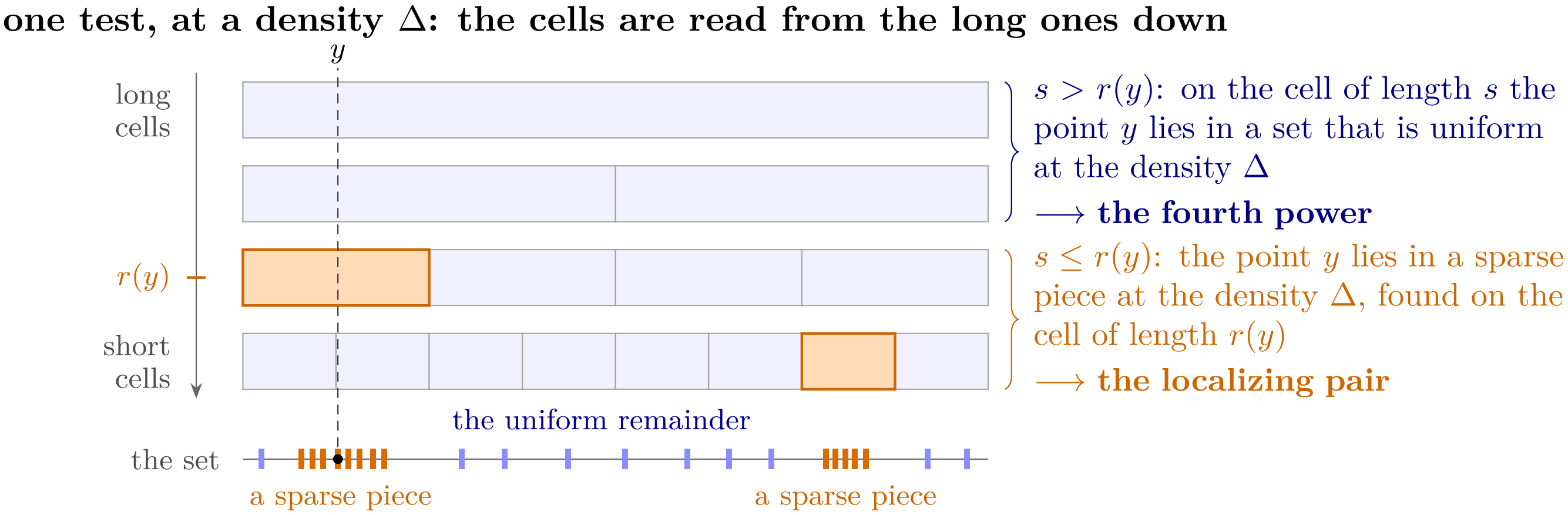

\smallskip\noindent\emph{The new concept: stopping scales.} The inputs decide, point by point, by a stopping time argument in which the test of \S\ref{ss:spread} takes the place of an average. A set is tested at a density $\Delta$ on the dyadic cells, from the long ones down to the short ones. On each cell:
\begin{itemize}[leftmargin=1.6em,itemsep=0pt,topsep=2pt]
\item \emph{test} what is left of the set: it splits into a uniform part and sparse pieces at the density $\Delta$;
\item \emph{remove} the sparse pieces;
\item \emph{record} the \emph{stopping scale} $r(y)$ of each removed point $y$: the length of the cell on which it was removed ($r(y):=0$ if it is never removed).
\end{itemize}
What is left has passed the test on every cell so far. Hence the stopping scale divides the scales $s$ above a point $y$ into two ranges, one for each case (Figure~\ref{fig:stopintro}): for $s>r(y)$ the point lies in a uniform set, the \emph{uniform remainder}, and the fourth power applies; for $s\le r(y)$ it lies in a sparse piece, and the localizing pair applies.

\begin{leitbox}{The meaning of the stopping scale}
\emph{The stopping scale of a point is the length of the longest cell on which the test finds a sparse piece that contains the point.} On the longer cells translations dilute the set around $y$: whatever structure the set has there is too small to be seen, and $y$ is one point of a uniform set. On the cell of length $r(y)$, for the first time, translations keep a piece of the set around $y$ in place; from this scale down the piece is a set of its own, with its own room --- its hull --- and its own translations.

\noindent\emph{In the running example} the piece is the cluster of $y$: seen from a long cell, the cluster is one grain of a uniform set; $r(y)$ is the length of the first cell from which the cluster is seen; and from there down the cluster is read inside its hull.
\end{leitbox}

\noindent\emph{The new concept: generations.} One test does not finish the work. A sparse piece that it removes is a new set, denser, with an inner structure that is not yet known: the test has shown that its density in the hull is at least $\Delta$, not that it is \emph{uniform} there. So \emph{the piece is tested again}, at a higher density, on the cell on which it was found and on those inside it: its uniform remainder is kept, and its own sparse pieces are removed, with a second stopping scale, not longer than the first; and so on, piece inside piece. \emph{A point may have several stopping scales, one for each nested piece that contains it.}

\noindent\emph{The densities of the tests.} Let the input $i$ be bounded by the indicator function of a set $E_i$ of measure $m_i\le1$, and fix an integer $K\ge2$. The $K$ tests are made at the densities
\[
m_i^{1-\frac1K}\;\le\;m_i^{1-\frac2K}\;\le\;\dots\;\le\;m_i^{\frac1K}\;\le\;1 ,
\]
each larger than the previous one by the factor $m_i^{-1/K}$.
\begin{itemize}[leftmargin=1.6em,itemsep=1pt,topsep=2pt]
\item \emph{The generation $0$} is the set $E_i$; it is tested at the first density.
\item \emph{The generation $j$} consists of the sparse pieces removed by the $j$-th test. Each of them has, in its hull, a density at least $d:=m_i^{1-j/K}$, the density of that test. It is tested at the next density, $\Delta:=d\,m_i^{-1/K}$; the sparse pieces that this test removes form the generation $j+1$.
\end{itemize}
\noindent Three properties make the construction work.
\begin{itemize}[leftmargin=1.6em,itemsep=1pt,topsep=2pt]
\item \emph{It ends:} the last density is $1$, and every set is uniform at the density one.
\item \emph{Every point is read at every scale, and once.} The stopping scales of a point do not increase from one generation to the next, and divide the scales above it into ranges. In each range the point lies in the uniform remainder of one piece.
\item \emph{The densities measure each piece.} A cluster of density $\mu$ is removed as a sparse piece as long as the density of the test is well below $\mu$, and it is a uniform remainder at the first density above $\mu$. The generations thus find the density at which each piece is uniform inside its hull, up to the factor $m_i^{-1/K}$ between two consecutive tests. \emph{Apart from logarithms, this factor is the only loss of the proof.}
\end{itemize}

\begin{figure}[!ht]
\centering
\resizebox{\textwidth}{!}{\frontsizes%
\begin{tikzpicture}[x=1cm,y=1cm,>=Stealth,every node/.append style={font=\footnotesize},
  hd/.style={font=\footnotesize\bfseries,anchor=west,inner sep=0pt},
  rd/.style={font=\scriptsize,align=left,anchor=west,text width=2.55cm,inner sep=0pt},
  nt/.style={font=\footnotesize,align=left,anchor=north west,text width=5.5cm,inner sep=0pt}]
\draw[->,black!60] (0.3,6.75)--(0.3,0.55);
\node[black!70,font=\scriptsize,anchor=south] at (0.3,6.78) {long}; \node[black!70,font=\scriptsize,anchor=north] at (0.3,0.52) {short};
\node[black!70,font=\scriptsize,rotate=90] at (0.02,3.6) {the scales above the point $y$};
\draw[orange!80!black,very thick] (0.18,4.82)--(0.75,4.82); \draw[red!60!black,very thick] (0.18,2.46)--(0.75,2.46);
\node[rd,orange!80!black] at (0.85,4.82) {first stopping scale of $y$};
\node[rd,red!60!black] at (0.85,2.46) {second stopping scale of $y$};
\node[rd,blue!55!black] at (0.55,5.85) {$y$ is read in the uniform remainder of $E_i$};
\node[rd,orange!70!black] at (0.55,3.62) {$y$ is read in the uniform remainder of $S$};
\node[rd,red!60!black] at (0.55,1.28) {$y$ is read in $S'$, which is uniform};
\draw[black!55] (3.35,5.85)--(10.75,5.85);
\foreach \p in {3.6,4.12,5.3,5.72,7.72,8.2,8.62,10.3,10.6}{\fill[blue!50] (\p,5.72) rectangle (\p+0.06,5.98);}
\foreach \c in {4.72,9.5}{\filldraw[draw=orange!75!black,fill=orange!13,rounded corners=1.2pt] (\c-0.45,5.57) rectangle (\c+0.45,6.13);
  \foreach \o in {-0.2,-0.13,-0.04,0.03,0.11,0.17}{\fill[orange!85!black] (\c+\o,5.7) rectangle (\c+\o+0.045,6.0);}}
\filldraw[draw=orange!80!black,fill=orange!16,thick,rounded corners=1.2pt] (6.2,5.55) rectangle (7.3,6.15);
\foreach \o in {-0.26,-0.19,-0.1,-0.03,0.06,0.13,0.21}{\fill[orange!85!black] (6.75+\o,5.7) rectangle (6.75+\o+0.045,6.0);}
\node[font=\footnotesize,orange!75!black,anchor=west] at (7.33,6.3) {$S$};
\fill (6.84,5.85) circle (1.5pt); \node[font=\scriptsize,anchor=north] at (6.84,5.52) {$y$};
\draw[black!30] (6.2,5.53)--(3.35,4.0) (7.3,5.53)--(10.75,4.0);
\node[hd,fill=white,inner sep=1.5pt] at (3.3,6.62) {generation $0$: the set $E_i$};
\filldraw[draw=orange!80!black,fill=orange!10,thick] (3.35,3.25) rectangle (10.75,3.98);
\foreach \p in {3.62,4.3,4.75,5.6,8.3,8.85,9.3,10.42}{\fill[orange!85!black] (\p,3.45) rectangle (\p+0.09,3.78);}
\filldraw[draw=red!60!black,fill=red!10,rounded corners=1.2pt] (9.5,3.36) rectangle (10.3,3.87);
\foreach \o in {-0.2,-0.11,-0.02,0.07,0.15}{\fill[red!65!black] (9.9+\o,3.45) rectangle (9.9+\o+0.05,3.78);}
\filldraw[draw=red!60!black,fill=red!12,thick,rounded corners=1.2pt] (6.25,3.33) rectangle (7.65,3.9);
\foreach \o in {-0.45,-0.33,-0.2,-0.08,0.05,0.18,0.3,0.4}{\fill[red!65!black] (6.95+\o,3.45) rectangle (6.95+\o+0.05,3.78);}
\node[font=\footnotesize,red!60!black,anchor=west] at (7.66,3.62) {$S'$};
\fill (7.03,3.62) circle (1.5pt); \node[font=\scriptsize,anchor=north] at (7.03,3.22) {$y$};
\draw[black!30] (6.25,3.31)--(3.35,1.66) (7.65,3.31)--(10.75,1.66);
\node[hd,fill=white,inner sep=1.5pt] at (3.3,4.3) {generation $1$: the sparse piece $S$, in its hull};
\filldraw[draw=red!60!black,fill=red!7,thick] (3.35,0.92) rectangle (10.75,1.64);
\foreach \p in {3.6,4.5,4.95,6.0,6.42,7.6,8.02,9.05,9.5,10.35}{\fill[red!65!black] (\p,1.1) rectangle (\p+0.17,1.46);}
\fill[white] (7.685,1.28) circle (1.6pt); \fill (7.685,1.28) circle (1.1pt); \node[font=\scriptsize,anchor=north] at (7.685,0.9) {$y$};
\node[hd,fill=white,inner sep=1.5pt] at (3.3,1.96) {generation $2$: the sparse piece $S'$, in its hull};
\node[font=\scriptsize,black!80,anchor=east] at (7.35,0.4) {at most $K$ generations: the last density is $1$};
\draw[black!25] (11.22,0.2)--(11.22,6.85);
\node[nt] at (11.44,6.72) {\emph{tested at the density $m_i^{1-\frac1K}$:}\\[2pt] its sparse pieces are removed, each on the first cell from which it is seen};
\node[nt] at (11.44,4.42) {\emph{density at least $m_i^{1-\frac1K}$ in its hull;\\ tested at the next density, $m_i^{1-\frac2K}$:}\\[2pt] its own sparse pieces are removed};
\node[nt] at (11.44,2.08) {\emph{density at least $m_i^{1-\frac2K}$ in its hull;\\ tested at the next density, $m_i^{1-\frac3K}$:}\\[2pt] here it is uniform, and nothing is removed};
\end{tikzpicture}%
}
\caption{\textbf{The generations: a zoom into the hulls.} A point $y$ that is removed twice has two stopping scales, which divide the scales above it into three ranges; in each range the point is read in a uniform set, at the density of the test that this set has passed.}\label{fig:generations}
\end{figure}
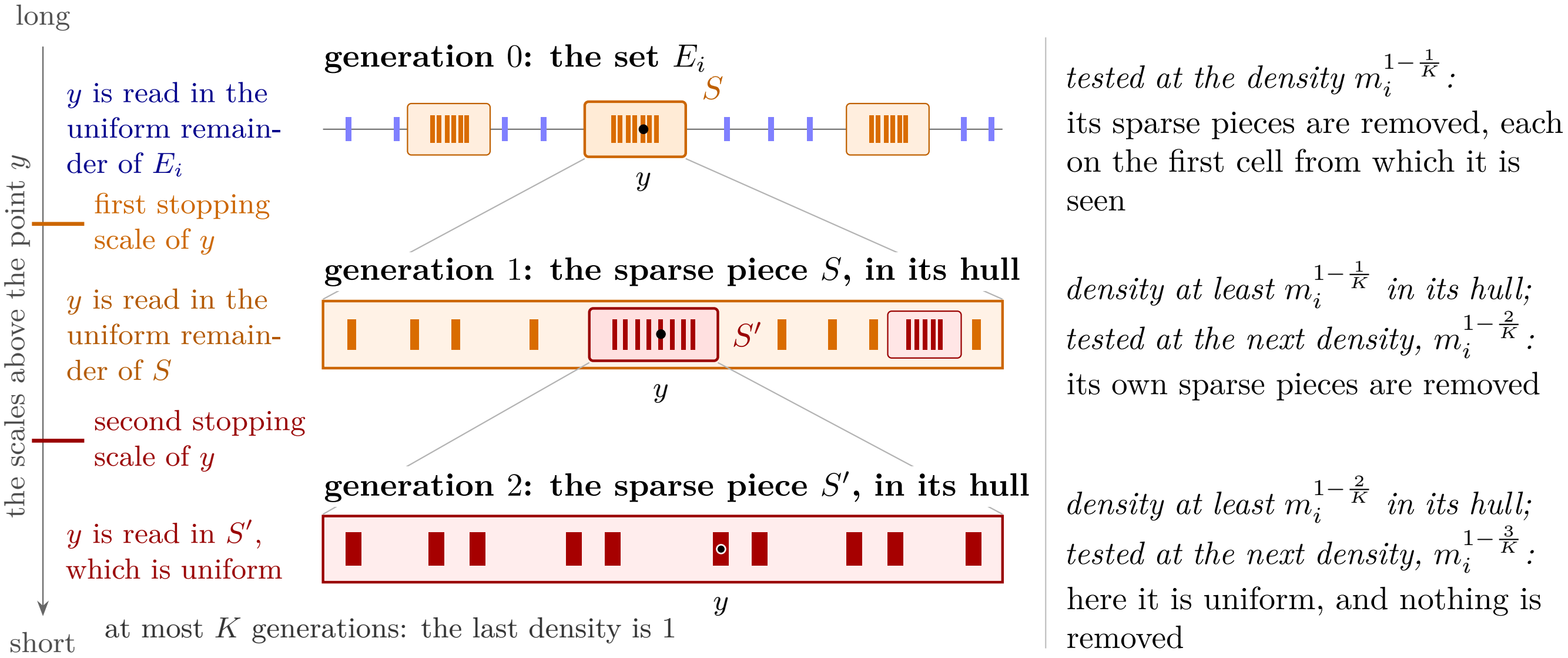

\smallskip\noindent\emph{What it captures and improves.} The inputs select, for each point and each scale, the generation that reads the point, and with it the translations of the localizing pair. The form splits accordingly into $K^2$ terms, one for each pair of generations (Section~\ref{sec:stopping}); how the tri-tiles read the stopping scales is told in Section~\ref{sec:counts} (Figure~\ref{fig:generations}: three generations, their densities, the two stopping scales of a point).

\begin{keyh}[kh:res]{The inputs select the resolution}
With no phase to dictate it, each input selects its own resolution, point by point. The stopping scales say at which scales a point is read in a uniform set, for the fourth power, and at which in a sparse piece, for the localizing pair; the generations find, piece inside piece, the density at which each piece is uniform inside its hull.
\khfoot{Propositions~\ref{prop:retained} and~\ref{prop:reads}}{What is the bound?}
\end{keyh}

\subsection{From Rank II back to Rank I}\label{ss:return}

\noindent\emph{The classical view.} In the absolute model of Rank~I a tri-tile ties the three functions at its own scale only, and by \eqref{eq:Xintro} each input is one number, taken over the whole line, against the norm of the whole dual function. The bound is $(\mm)^{3/4}$.

\begin{figure}[!ht]
\centering
\resizebox{\textwidth}{!}{\frontsizes%
\begin{tikzpicture}[x=1cm,y=1cm,>=Stealth,
  hd/.style={font=\small\bfseries,align=center},
  nt/.style={font=\scriptsize,align=center,text width=7.0cm}]
\node[hd] at (4.15,4.55) {(a) Rank~I: one tri-tile};
\fill[black!10] (1.05,1.1) rectangle (7.35,3.85);
\draw[<->,black!65] (1.05,4.0)--(7.35,4.0); \node[font=\scriptsize,black!75,fill=white,inner sep=1.5pt] at (4.2,4.0) {its cell, of length $s$};
\foreach \yy/\lab in {3.3/{$f_1$},2.4/{$f_2$},1.5/{$h$}}{\draw[black!50] (0.75,\yy)--(7.6,\yy); \node[font=\footnotesize,anchor=east] at (0.7,\yy) {\lab};}
\foreach \p in {1.45,1.68,1.9,2.12,3.85,4.08,4.3,4.52,6.1,6.32,6.55}{\fill[blue!65!black] (\p,3.19) rectangle (\p+0.09,3.41);}
\foreach \p in {2.65,2.9,3.14,4.22,4.45,4.7,4.92,5.7,5.92}{\fill[violet!75!black] (\p,2.29) rectangle (\p+0.09,2.51);}
\foreach \a/\b in {0.85/2.5,3.4/5.4,6.4/7.5}{\draw[black!75,line width=2.6pt] (\a,1.5)--(\b,1.5);}
\node[nt,anchor=north] at (4.15,0.95) {every piece of $f_1$ in the cell meets every piece of $f_2$ in the cell, and the dual function on the whole of it; then each input is one number:};
\node[font=\footnotesize,draw=black!55,rounded corners=2pt,fill=black!3,inner sep=5pt] at (4.15,-1.27) {$X(f_1)\,X(f_2)\,\norm h_2\ \lesssim\ (m_1m_2)^{\frac34}$};
\draw[black!25] (8.2,-1.95)--(8.2,4.85);
\begin{scope}[xshift=8.3cm]
\node[hd] at (4.15,4.55) {(b) Rank~II: one term of \eqref{eq:pair}};
\fill[orange!25] (4.0,1.1) rectangle (4.95,3.85);
\draw[<->,orange!80!black] (4.0,4.0)--(4.95,4.0); \node[font=\scriptsize,orange!80!black,anchor=west] at (5.0,4.0) {$T$};
\foreach \yy/\lab in {3.3/{$f_1$},2.4/{$f_2$},1.5/{$h$}}{\draw[black!50] (0.75,\yy)--(7.6,\yy); \node[font=\footnotesize,anchor=east] at (0.7,\yy) {\lab};}
\node[font=\scriptsize,black!75,anchor=west] at (6.45,1.8) {on $G$};
\foreach \a/\b in {1.3/2.4,3.7/4.75,5.95/6.8}{\filldraw[draw=blue!55!black,fill=blue!12,rounded corners=1.5pt] (\a,3.08) rectangle (\b,3.52);}
\foreach \p in {1.45,1.68,1.9,2.12,3.85,4.08,4.3,4.52,6.1,6.32,6.55}{\fill[blue!65!black] (\p,3.19) rectangle (\p+0.09,3.41);}
\foreach \a/\b in {2.5/3.4,4.07/5.15,5.55/6.17}{\filldraw[draw=violet!70!black,fill=violet!12,rounded corners=1.5pt] (\a,2.18) rectangle (\b,2.62);}
\foreach \p in {2.65,2.9,3.14,4.22,4.45,4.7,4.92,5.7,5.92}{\fill[violet!75!black] (\p,2.29) rectangle (\p+0.09,2.51);}
\foreach \a/\b in {0.85/2.5,3.4/5.4,6.4/7.5}{\draw[black!75,line width=2.6pt] (\a,1.5)--(\b,1.5);}
\fill[orange!85!black] (4.2,3.3) circle (1.7pt); \node[font=\scriptsize,orange!80!black] at (4.2,2.92) {$a_1$};
\fill[orange!85!black] (4.6,2.4) circle (1.7pt); \node[font=\scriptsize,orange!80!black] at (4.6,2.02) {$a_2$};
\fill[orange!85!black] (4.4,1.5) circle (1.7pt); \node[font=\scriptsize,orange!80!black] at (4.4,1.25) {$x$};
\node[nt,anchor=north] at (4.15,0.95) {$a_1$ in a hull of $f_1$, $a_2$ in a hull of $f_2$ and $x$ in $G$, within $T$: a piece of $f_1$ meets a piece of $f_2$ and the part of the dual function at their midpoint};
\node[font=\footnotesize,draw=blue!55!black,rounded corners=2pt,fill=blue!5,inner sep=4pt] at (4.15,-1.27) {$\underbrace{\frac{\Delta_1\Delta_2}{T}}_{\text{one pair}}\cdot\ \underbrace{\frac{m_1}{d_1}\cdot T\,\frac{m_2}{d_2}}_{\text{the pairs}}\ =\ (m_1m_2)^{1-\frac1K}$};
\end{scope}
\end{tikzpicture}%
}
\caption{\textbf{Rank~I and Rank~II, seen from above.} (a) Each input is one number. (b) A piece of each input, inside its hulls, meets the dual function at their midpoint; the bound in the box is computed below.}\label{fig:numintro}
\end{figure}
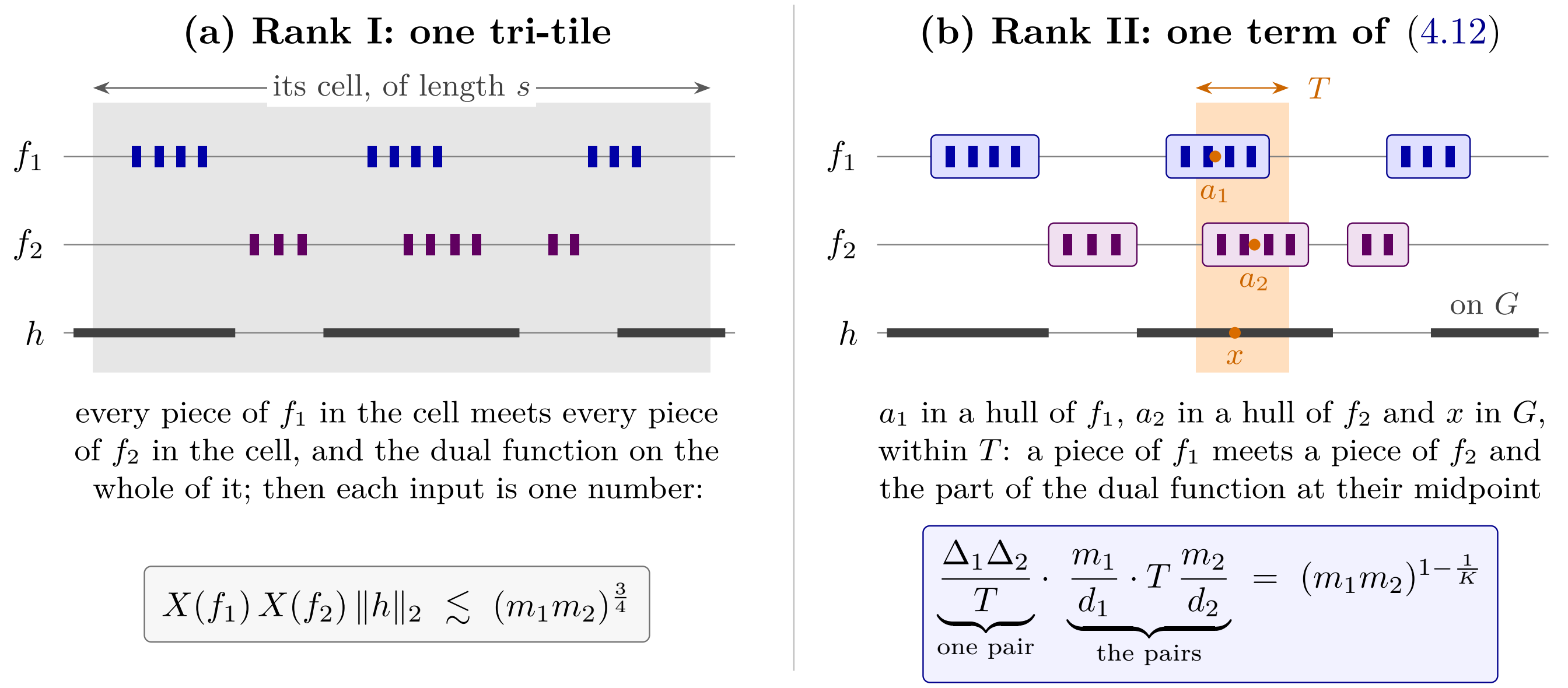

\smallskip\noindent\emph{The new concept: the model of Rank~II.} The time correlation has been used to measure, to decide and to localize, at the resolution that the inputs select. Each input has become a family of localized inputs $f_iW_a$, one for each point $a$ of its hulls, and each of them is a uniform input. For each pair of translations $(a_1,a_2)$ the model is that of Rank~I --- tri-tiles, trees and absolute values --- with the fourth power in the count. So one product of three numbers is replaced by a superposition of such products, each taken locally:
\[
\underbrace{\norm h_2\;X(f_1)\;X(f_2)}_{\text{\normalsize Rank~I}}\quad\longrightarrow\quad\underbrace{\frac1{q(W)}\iint\norm{h\,J_0(W_{a_1},W_{a_2})}_2\;X(f_1W_{a_1})\;X(f_2W_{a_2})\;da_1\,da_2}_{\text{\normalsize Rank~II}} .
\]
The frequency correlation is exploited by the tri-tiles, the time correlation by the localizing pair: \emph{Rank~II has returned to Rank~I} (Figure~\ref{fig:numintro}: \hyperref[front:picture]{the opening picture}, with its numbers).

\smallskip\noindent\emph{What it captures and improves: the bound $m_1m_2$.} Two observations say what the bound should be.
\begin{itemize}[leftmargin=1.6em,itemsep=2pt,topsep=3pt]
\item \emph{A uniform input gives its density.} If the sets $E_i$ are uniform at their densities $m_i$ on the shortest cells, then $X(f_i)\lesssim m_i$ up to a logarithm, and \eqref{eq:Xintro} gives $m_1m_2$: the product of the densities (Corollary~\ref{cor:uniform}).
\item \emph{A sparse input gives the density inside its hulls, times the measure of the hulls.} In each term the input $i$ is read inside hulls, found by a test at a density $d_i$, and there in sets that have passed the next test, at the density $\Delta_i=d_i\,m_i^{-1/K}$. The pieces are disjoint subsets of $E_i$ with density at least $d_i$ in their hulls, so the hulls have total measure at most $m_i/d_i$. The product $\Delta_i\cdot\frac{m_i}{d_i}=m_i^{1-1/K}$ is again $m_i$, up to the factor $m_i^{-1/K}$.
\end{itemize}
If the model saw each input inside its hulls only, and let the two inputs meet only where the time correlation does, the bound would therefore be
\begin{equation}\label{eq:heurbound}
\Delta_1\Delta_2\cdot\frac{m_1}{d_1}\cdot\frac{m_2}{d_2}\;=\;(\mm)^{1-\frac1K} .
\end{equation}
Rank~I, which knows each input by one number, cannot do this. \emph{The localizing pair can.}

\smallskip\noindent Fix a pair of translations $(a_1,a_2)$, and let $W$ be a multiple of $\one_{[0,T]}$, normalized by $q(W)=T^3$.
\begin{itemize}[leftmargin=1.6em,itemsep=2pt,topsep=3pt]
\item \emph{One localized input.} The function $f_iW_{a_i}$ lives, in an interval of length $T$, on a set that is uniform at the density $\Delta_i$. Its three numbers \eqref{eq:threeintro} are therefore
\begin{align*}
&\text{energy:}&\cE&\lesssim\Delta_i\,T&&\text{(a set uniform at $\Delta_i$ has density $\lesssim\Delta_i$);}\\
&\text{concentrated energy:}&\cC&\lesssim\Delta_i\,\cE\lesssim\Delta_i^2\,T&&\text{(by \eqref{eq:fourthintro}, on every cell);}\\
&\text{its density:}&\delta&\lesssim\Delta_i\cdot\Delta_i=\Delta_i^2&&\text{(by \eqref{eq:fourthintro}, and the same density).}
\end{align*}
Up to a logarithm, the new count \eqref{eq:Xnew} turns them into one number:
\begin{equation}\label{eq:Xlocal}
X\big(f_iW_{a_i}\big)\;\lesssim\;\big(\Delta_i^2\,T\cdot\Delta_i^2\big)^{1/4}\;=\;\Delta_i\,T^{1/4} .
\end{equation}
\item \emph{One pair of translations.} By \eqref{eq:Xintro} for the three localized functions, with \eqref{eq:third} for the dual function, and after the division by $q(W)$ in \eqref{eq:pair}, the pair $(a_1,a_2)$ contributes the product of the densities, divided by $T$:
\begin{equation}\label{eq:numerology}
\underbrace{\frac1{T^3}}_{\text{\footnotesize normalization}}\cdot\underbrace{T^{3/2}}_{\text{\footnotesize dual function}}\cdot\;\underbrace{\Delta_1T^{1/4}\cdot\Delta_2T^{1/4}}_{\text{\footnotesize the two inputs}}\;=\;\frac{\Delta_1\Delta_2}T .
\end{equation}
\item \emph{The pairs of translations.} The time correlation allows few of them. By the three gains of \S\ref{ss:second} a term vanishes unless
  \begin{itemize}[leftmargin=1.4em,itemsep=0pt,topsep=1pt,label=--]
  \item $a_1$ lies in the hulls of the first input, a set of measure at most $m_1/d_1$;
  \item $a_2$ lies in the hulls of the second input, with the midpoint of $a_1,a_2$ near the set $G$; and the term decays once $\abs{a_1-a_2}$ exceeds $T$ (Proposition~\ref{prop:block}). The set $G$ is chosen so that, up to logarithms, these hulls occupy at most the proportion $m_2/d_2$ of the relevant intervals centered at its points: in effect, for each $a_1$ the translation $a_2$ ranges over a set of measure about $T\,m_2/d_2$ at most.
  \end{itemize}
The sum over the pairs is therefore
\[
\frac{\Delta_1\Delta_2}T\cdot\frac{m_1}{d_1}\cdot T\,\frac{m_2}{d_2}\;=\;(\mm)^{1-\frac1K} ,
\]
which is \eqref{eq:heurbound}: the factor $\frac1T$ of one pair is absorbed by the length $T$ of the range of $a_2$, and \emph{the normalization of the localizing pair is returned exactly.}
\end{itemize}
There are $K^2$ terms, with the loss $m_i^{-1/K}$ of one generation only, and $K>1/\varepsilon$ gives \eqref{eq:targetintro}. For two sets of clusters the bound reads $\mu_1\mu_2\cdot\frac{m_1}{\mu_1}\cdot\frac{m_2}{\mu_2}=\mm$, where Rank~I sees $(\mm)^{3/4}$.
\begin{keyline}
A sparse input is a uniform input on a smaller set. The localizing pair lets the model\\ see it so, and the time correlation decides where the two inputs meet the dual function.
\end{keyline}

\subsection{Summary: the two ranks}\label{ss:summary}
\emph{Rank~I stands on the frequency correlation alone; Rank~II, through the joint Fourier coefficient, exploits both correlations, and then returns to Rank~I.} Seen from above, Rank~I works on one side of the Fourier transform, and Rank~II adds the other:

\smallskip
\noindent{\small\renewcommand{\arraystretch}{1.12}\begin{tabular}{@{\hskip0.4em}>{\itshape}p{0.19\textwidth}@{\hskip0.6em}p{0.395\textwidth}@{\hskip0.6em}p{0.38\textwidth}@{}}
 & \textup{\textbf{Rank~I: in frequency}} & \textup{\textbf{Rank~II adds: in space}}\\\hline
the symmetry & the frequency correlation & the time correlation\\
its degree of freedom & common modulations & opposite translations\\
sparse or uniform & the energies of the wave packets of a cell & the translations of a set\\
concentration & one frequency for all the scales of a tree & one localizing pair for a block of scales
\end{tabular}}

\medskip
\noindent In the curved setting (\S\ref{ss:outlook}) the concept has another form \cite{LieLGC}: two inputs are grouped inside a \emph{maximal} joint Fourier coefficient, the maximizing frequency becomes a new linearizing function, and the return to Rank~I comes from propagating its constancy. Here the situation is antithetical in each respect: \emph{no maximal coefficient} --- the kernel prescribes $\tau$ exactly; \emph{the sparse--uniform dichotomy stays on the inputs}, decided on the translations; and \emph{the return to Rank~I comes from the localizing pair and the stopping scales}.
\addtocontents{toc}{\protect\setcounter{tocdepth}{1}}
\FloatBarrier
\partheading{Part II}{The proof}{The proof}

\section{From the heuristics to the theorems}\label{sec:strategy}
Part~II turns the heuristics of Part~I into theorems, in the same order. The classical material is confined to Sections~\ref{sec:tiles} and~\ref{sec:main}. Of the preceding pages the proofs use only the conventions of the footnotes~\ref{fn:e}, \ref{fn:hat} and~\ref{fn:conv}, the joint Fourier coefficient \eqref{eq:J}--\eqref{eq:Jhat}, the definitions of $X$ \eqref{eq:Xdef}, of $q$ \eqref{eq:q} and of $\cE_I$, $\cC_I$ \eqref{eq:mu}, and the identity \eqref{eq:pair} with the bound \eqref{eq:third}; so a reader may start here. Let $\Lambda:=\sum_{s_0\le s\le s_1}\Lambda_s$ be the trilinear form of finitely many consecutive dyadic scales of the kernel (\S\ref{ss:kernel}).\footnote{From here on, unless stated otherwise, the scales $s,T,\dots$ are dyadic, and the intervals named $I,J$ are dyadic and half-open.}

\begin{theorem}[The restricted estimate]\label{thm:restricted}
Let $E_1,E_2$ be bounded measurable sets with $0<m_i:=\abs{E_i}\le1$ and let $\varepsilon>0$. For all $s_0\le s_1$ there is a closed set $G$ with $\abs{\R\setminus G}<\frac18$, depending only on $E_1,E_2,s_0,s_1,\varepsilon$, such that
\[
\abs{\Lambda(f_1,f_2,h)}\le C_\varepsilon\,(\mm)^{1-\varepsilon}\qquad\text{for all }\abs{f_i}\le\one_{E_i},\ \abs h\le\one_G,\ \norm h_2\le1 .
\]
The constant does not depend on $s_0,s_1$.
\end{theorem}

\noindent Three features guide the proof: the bound is \emph{uniform in the truncation}, so that no estimate may depend on the number of scales; the set $G$ is \emph{chosen before the functions}, from the sets $E_i$ and the truncation alone, to control the hulls of the sparse pieces; and the dual function is \emph{normalized in $L^2$}, a norm that the localizing pair changes and that must be returned.

\smallskip\noindent\textbf{What the heuristics leave out.} Part~I looks at one input and at one scale at a time. But a tree uses all its scales at once, and for both inputs. Three questions arise, each with an idea of its own.
\begin{enumerate}[label=(\alph*),leftmargin=2em,itemsep=1pt,topsep=2pt]
\item \emph{One localizing pair must serve many scales} (\S\ref{ss:blocks}): the scales are grouped into blocks on which the \emph{relative fourth power} of the translations does not double.
\item \emph{One decomposition of each input is not enough} (\S\ref{ss:incexc}, \S\ref{ss:iteration}): the tests of each input would have to \emph{precede} those of the other. By bilinearity, the second input may be decomposed \emph{afresh for each generation of the first}; the form becomes a sum of $K^2$ \emph{products} of uniform remainders.
\item \emph{A tri-tile must read one fixed component of each input} (Section~\ref{sec:counts}). A tri-tile of scale $s$ reads a point $y$ only if the stopping scale of $y$ is below $s$: a condition on the two \emph{together}, whereas a tree needs tri-tiles that read fixed functions. The answer is geometric: drawn in the half plane of the spatial locations and of the scales, the stopping scales form nearly horizontal \emph{lines}, and, near the tri-tile, the condition becomes \emph{``the tri-tile lies above the line of the point''}, where the number of this line is known from the point alone.
\end{enumerate}

\smallskip\noindent\textbf{How the steps combine.} Table~\ref{tab:challenges}, the hinge of the paper, sets each heuristic of Part~I against the theorem that it becomes. Each step leaves a question, in italics at the end of its row, which the next one answers; the same questions close the sections of the proof. \emph{The sections follow the order of the ideas; the bound is assembled in the opposite order} (Section~\ref{sec:assembly}). As in the original method the resolution comes first (Sections~\ref{sec:stopping},~\ref{sec:counts}); then the localizing pair is inserted (Section~\ref{sec:pair}); the localized inputs are uniform (Section~\ref{sec:uniform}), and their trees are counted last (Section~\ref{sec:count}).
\begin{table}[!ht]\footnotesize\renewcommand{\arraystretch}{1.06}
\begin{tabular}{@{}>{\raggedright\arraybackslash}p{0.078\textwidth}>{\raggedright\arraybackslash}p{0.195\textwidth}>{\raggedright\arraybackslash}p{0.27\textwidth}>{\raggedright\arraybackslash}p{0.385\textwidth}@{}}\toprule
 & \emph{the classical view}\newline\emph{(Rank~I) and its limit} & \emph{the heuristic (Rank~II):}\newline\emph{Part~I} & \emph{the theorem:}\newline\emph{Part~II}\\\midrule
\textbf{(C)}\,\textup{(R1)}\newline\emph{keep} & each input alone: only the frequency correlation is captured & the pair is kept in its joint Fourier coefficient, with both correlations (Key Heuristic~\ref{kh:corr}; \S\ref{ss:joint0}) & the form, cell by cell, as a superposition of joint coefficients \eqref{eq:onebump}; trees and their selection (Section~\ref{sec:tiles}, Lemma~\ref{lem:selection})\newline$\longrightarrow$ \emph{How small is the total count of trees $X$?}\\\addlinespace[2.6pt]
\textbf{(G)}\,\textup{(R2)}\newline\emph{measure} & the trees are counted by the energy, blind to its distribution & the fourth power, in frequency: only heavy wave packets build trees (Key Heuristic~\ref{kh:heavy}; \S\ref{ss:norm}) & $\sigma^4N_\sigma\lesssim\delta\,\cC$, hence $X\lesssim(\cC\,\delta)^{1/4}$ up to a logarithm (Section~\ref{sec:count}, Prop.~\ref{prop:heavy}, Cor.~\ref{cor:count})\newline$\longrightarrow$ \emph{For which inputs is it small?}\\\addlinespace[2.6pt]
\textbf{(G)}\,\textup{(R3)}\newline\emph{decide} & read on the wave packets above a cell; only observed & the fourth power, in space: translations dilute a uniform set, keep a sparse piece (Key Heuristic~\ref{kh:dich}; \S\ref{ss:spread}) & uniform: $\cC_I(u)\lesssim d\,\cE_I(u)$ for every $u$ on the set, and the barrier is passed; if not, there is a sparse piece (Section~\ref{sec:uniform}, Lemma~\ref{lem:fourth}, Cor.~\ref{cor:uniform}, Prop.~\ref{prop:sparse})\newline$\longrightarrow$ \emph{What is to be done with a sparse piece?}\\\addlinespace[2.6pt]
\textbf{(G)}\,\textup{(R4)}\newline\emph{use} & organized into trees; for sparse inputs the model is truly $(\mm)^{3/4}$ & the localizing pair, on the translations of the sparse pieces (Key Heuristic~\ref{kh:pair}; \S\ref{ss:second}) & one localizing pair for a block of scales, on thin sets of translations as on intervals (Section~\ref{sec:pair}, Lemma~\ref{lem:extremal}, Prop.~\ref{prop:pair})\newline$\longrightarrow$ \emph{At which density is a piece uniform, and at which scales?}\\\addlinespace[2.6pt]
\textbf{(L)}\,\textup{(R5)}\newline\emph{select} & dictated by the operator: its kernel, and with curvature its phase & stopping scales and generations: the inputs select it, point by point (Key Heuristic~\ref{kh:res}; \S\ref{ss:resolution}) & a sum of $K^2$ \emph{products} of uniform remainders; the tri-tiles read them along nearly horizontal lines, through fixed components (Sections~\ref{sec:stopping}, \ref{sec:counts}, Prop.~\ref{prop:retained}, \ref{prop:reads})\newline$\longrightarrow$ \emph{What is the bound of a product?}\\\addlinespace[2.6pt]
\emph{the return} & $(\mm)^{3/4}$: the line $r=\frac23$ & a sparse input is a uniform input on a smaller set (\S\ref{ss:return}) & $(\mm)^{1-1/K}$ up to logarithms: all $r>\frac12$ (Sections~\ref{sec:assembly}, \ref{sec:main}, Prop.~\ref{prop:block}, Theorem~\ref{thm:restricted})\\\bottomrule
\end{tabular}
\vspace{3pt}
\caption{\textbf{From the heuristics to the theorems:} the steps, the requirements, the two parts, and the questions that link them.}\label{tab:challenges}
\end{table}

\section{Keeping the inputs together: the joint Fourier coefficient at one scale}\label{sec:tiles}

\begin{goal}
\textbf{The heuristic} (Key Heuristic~\ref{kh:corr}, \S\ref{ss:joint0}): \emph{the two inputs must be kept together until the time correlation is used.} The form is a superposition of joint Fourier coefficients; the tri-tiles above a cell, integrated over their frequency, are the joint coefficient read at a fixed $\tau$; a single one holds the frequency correlation only.

\textbf{Proved here.}
\begin{itemize}[leftmargin=1.5em,itemsep=0pt,topsep=2pt]
\item \emph{With the two inputs together} (\S\ref{ss:kernel}, \S\ref{ss:tiles}): the superposition \eqref{eq:super}, localized to the cells by one bump function --- the identity \eqref{eq:onebump}, on which every later operation on the pair is performed.
\item \emph{With the two inputs separated, as in Rank~I} (\S\ref{ss:tiles}, \S\ref{ss:trees}): the tri-tiles \eqref{eq:model}, the trees with their sizes, and the tree estimate \eqref{eq:tree}.
\item \emph{The selection of trees} of Lacey and Thiele (\S\ref{ss:selection}), stated with its \emph{test functions} (Lemma~\ref{lem:selection}), from which Section~\ref{sec:count} counts the trees.
\end{itemize}
\end{goal}

\subsection{The kernel at one scale}\label{ss:kernel}
Let $\varphi$ be a real even Schwartz function whose Fourier transform is smooth, nonnegative, supported in $[-\frac1{32},\frac1{32}]$ and positive near zero; then $\varphi>0$ on $[-8,8]$. Put
\[
\Phi(t):=\int\varphi(x-t)\,\varphi(x+t)\,\varphi(x)\,dx,\qquad\wh\Phi(v)=\int\wh\varphi(\alpha)\,\wh\varphi(\alpha+v)\,\wh\varphi(-2\alpha-v)\,d\alpha .
\]
Then $\wh\Phi$ is even, nonnegative, supported in $[-\frac1{16},\frac1{16}]$ and positive near zero; multiply $\varphi$ by a constant so that $\int_0^\infty\wh\Phi(v-2)\,\frac{dv}v=1$. For a dyadic scale $s$ let
\begin{equation}\label{eq:psi}
\wh{\psi_s}(\tau):=-i\pi\sum_{\epsilon=\pm1}\epsilon\int_1^2\wh\Phi\big(\lambda s\tau-2\epsilon\big)\,\frac{d\lambda}\lambda ,\qquad\Lambda_s(f,g,h):=\iint f(x-t)\,g(x+t)\,h(x)\,\psi_s(t)\,dt\,dx .
\end{equation}
Then $\abs\tau\simeq1/s$ on the support of $\wh{\psi_s}$; and with $\psi_s(t)=\int\wh{\psi_s}(\tau)\,e(\tau t)\,d\tau$ in \eqref{eq:psi}, the form at the scale $s$ is a superposition of joint coefficients of the pair:
\begin{equation}\label{eq:super}
\Lambda_s(f,g,h)=\iint\wh{\psi_s}(\tau)\,J_{-\tau}(f,g)(x)\,h(x)\,d\tau\,dx .
\end{equation}
Since the intervals $[s,2s)$ partition the half line, $\sum_s\wh{\psi_s}(\tau)=-i\pi\sgn\tau$, the multiplier of $\pv\frac1t$. The form $\Lambda=\sum_{s_0\le s\le s_1}\Lambda_s$ has the multiplier $-i\pi\sgn(\tau)\big[\chi(s_0\tau)-\chi(2s_1\tau)\big]$, where $\tau=\xi_1-\xi_2$ and $\chi(u):=1-\int_0^{\abs u}\wh\Phi(v-2)\frac{dv}v$ is smooth, of compact support, and equal to one near zero. To multiply the symbol of $\BHT$ by $\chi(a(\xi_1-\xi_2))$ is to average $\BHT(f(\cdot-u),g(\cdot+u))$ against a kernel in $u$ whose $L^1$ norm does not depend on $a$; so by \cite{LT97,LT99} and Minkowski's inequality
\begin{equation}\label{eq:banach}
\abs{\Lambda(f,g,h)}\le C_p\,\norm f_p\norm g_{p'}\norm h_\infty ,\qquad1<p<\infty ,
\end{equation}
uniformly in $s_0,s_1$. This estimate is used only in \S\ref{ss:labels} and in Section~\ref{sec:main}.

\subsection{One cell, one bump function: the tri-tiles}\label{ss:tiles}
\begin{figure}[!ht]
\centering
\resizebox{\textwidth}{!}{\frontsizes%
\begin{tikzpicture}[x=1cm,y=1cm,>=Stealth,
  nt/.style={font=\footnotesize},hd/.style={font=\footnotesize\bfseries}]
\node[hd,anchor=west] at (0,1.62) {one bump function};
\draw[->,black!60] (0,0)--(7.9,0) node[above left=1pt and -4pt,font=\scriptsize]{space};
\draw[blue!60!black,thick] plot[smooth,domain=0:7.5,samples=70] (\x,{1.35*exp(-((\x-3.7)/1.55)^2)});
\draw[line width=2.6pt,black!28] (2.6,0)--(4.8,0); \node[nt,black!65] at (2.82,0.24) {$I$};
\fill[blue!60!black] (1.9,0) circle (2pt); \fill[blue!60!black] (5.5,0) circle (2pt); \fill[orange!80!black] (3.7,0) circle (2pt);
\node[nt,below=2pt] at (1.9,0) {$x-t$}; \node[nt,below=2pt] at (5.5,0) {$x+t$}; \node[nt,below=2pt,orange!80!black] at (3.7,0) {$x$};
\node[nt,blue!60!black,anchor=west] at (5.05,1.02) {$\varphi_I$, for $f$, $g$ and $h$};
\draw[black!25] (8.45,-0.75)--(8.45,1.75);
\node[hd,anchor=west] at (8.8,1.62) {three frequencies};
\draw[->,black!60] (8.8,0)--(17.5,0) node[above left=1pt and -4pt,font=\scriptsize]{frequency};
\draw[black!60] (13.1,-0.08)--(13.1,0.08) node[above=1pt,nt]{$0$};
\draw[orange!80!black,fill=orange!30] (9.85,-0.13) rectangle (10.35,0.13);
\draw[blue!60!black,fill=blue!25] (13.9,-0.13) rectangle (14.4,0.13);
\draw[blue!60!black,fill=blue!25] (14.9,-0.13) rectangle (15.4,0.13);
\draw[black!50,dashed] (14.65,-0.24)--(14.65,0.72) node[above=-1pt,nt]{$\xi$};
\node[nt,anchor=north,orange!80!black] at (10.1,-0.17) {$\xi_{P_3}=-2\xi$};
\node[nt,anchor=north east,blue!60!black] at (14.55,-0.17) {$\xi_{P_2}=\xi-\frac\epsilon{\lambda s}$};
\node[nt,anchor=north west,blue!60!black] at (14.75,-0.17) {$\xi_{P_1}=\xi+\frac\epsilon{\lambda s}$};
\draw[->,thick,orange!80!black] (10.1,0.34)--(9.0,0.34) node[midway,above=-1pt,nt]{$-2b$};
\draw[->,thick,blue!60!black] (15.0,0.34)--(15.55,0.34) node[midway,above=-1pt,nt]{$+b$};
\draw[->,thick,blue!60!black] (13.8,0.34)--(14.35,0.34) node[midway,above=-1pt,nt]{$+b$};
\end{tikzpicture}%
}
\caption{\textbf{One cell $I$, one tri-tile.} Left: the three entries have the same bump function; $x$ is the midpoint of the two input points. Right: the frequency correlation places the three tiles; a common modulation by $b$ moves $P_1,P_2$ by $b$ and $P_3$ by $-2b$.}\label{fig:onebump}
\end{figure}
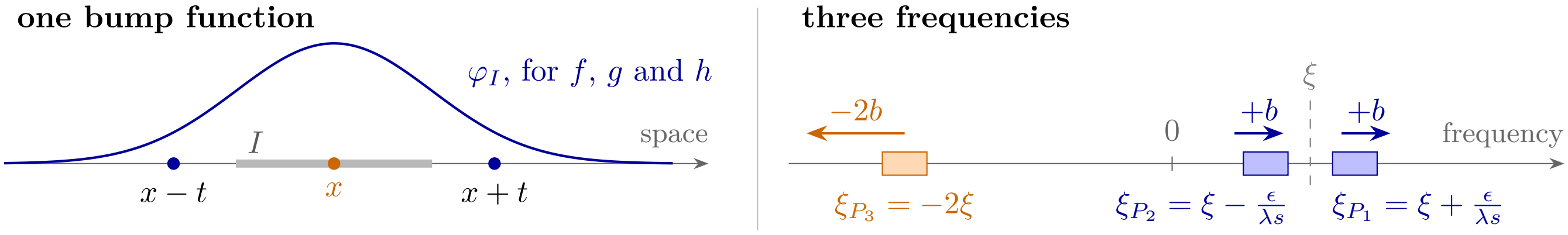

Let $1\le\lambda\le2$, and for a dyadic interval $I$ of length $s$ write $\varphi_I(y):=\lambda^{-2/3}\varphi\big((y-c(I))/(\lambda s)\big)$. In the variable $x/s$ the product $\varphi_I(x-t)\varphi_I(x+t)\varphi_I(x)$ has Fourier support of radius less than one; its sum over the intervals of length $s$ is therefore constant in $x$ and equals its average, $\lambda^{-1}\Phi\big(t/(\lambda s)\big)$. We insert this in the superposition \eqref{eq:super}, where by \eqref{eq:psi} the integration in $\tau$ against $\wh\Phi(\lambda s\tau-2\epsilon)$ returns the kernel $(\lambda s)^{-1}\Phi\big(t/(\lambda s)\big)\,e\big(2\epsilon t/(\lambda s)\big)$, and obtain the exact identity
\begin{equation}\label{eq:onebump}
\Lambda_s(f,g,h)=-i\pi\sum_{\epsilon=\pm1}\epsilon\int_1^2\sum_{\abs I=s}\frac1{s}\int J_{-2\epsilon/(\lambda s)}\big(f\varphi_I,\,g\varphi_I\big)(x)\,(h\varphi_I)(x)\,dx\,\frac{d\lambda}\lambda :
\end{equation}
the joint coefficient of the two inputs multiplied by $\varphi_I$, paired with the dual function multiplied by $\varphi_I$. \emph{The three entries have the same bump function, and all restrictions of the inputs at the cell $I$ are made on \eqref{eq:onebump}.} By \eqref{eq:Jhat} and Plancherel, the inner integral, with its factor $\frac1s$, is
\begin{equation}\label{eq:model}
s^{1/2}\int_{\R}a_{P_1}(f)\,a_{P_2}(g)\,a_{P_3}(h)\,d\xi ,\qquad a_{P_i}(u):=\ip u{\varphi_{P_i}},
\end{equation}
where $\vP=(P_1,P_2,P_3)$ is the \emph{tri-tile} of \emph{frequency} $\xi$ above $I_{\vP}:=I$: three tiles with the common spatial location $I$ and the central frequencies
\begin{equation}\label{eq:tritile}
(\xi_{P_1},\xi_{P_2},\xi_{P_3}):=\Big(\xi+\frac\epsilon{\lambda s},\ \xi-\frac\epsilon{\lambda s},\ -2\xi\Big),\qquad\varphi_{P_i}(y):=s^{-1/2}\varphi_I(y)\,e(\xi_{P_i}\,y) .
\end{equation}
The frequency correlation dictates the three frequencies (Figure~\ref{fig:onebump}): the two input frequencies differ by what the kernel prescribes at this scale, and the dual one is minus their sum.

\noindent With $(c_1,c_2,c_3):=(1,1,-2)$, the three numbers $\xi_{P_i}/c_i$ --- the frequencies read on the axis of the inputs --- are at least $1/(2s)$ apart and span at most $2/s$.

\smallskip\noindent\emph{Classes.} We split $\int_{\R}F(\xi)\,d\xi=\frac1s\int_0^8\sum_{k\in\Z}F\big(\frac{\theta+8k}s\big)\,d\theta$ and separate the scales according to $\log_2s$ modulo $6$. A \emph{class} of tri-tiles is given by $\epsilon$, $\lambda$, $\theta$ and a residue; at the scale $s$ its tri-tiles have the frequencies $(\theta+8\Z)/s$, and by \eqref{eq:model} it contributes $\sum_{\vP}\abs{I_{\vP}}^{-1/2}a_{P_1}(f)\,a_{P_2}(g)\,a_{P_3}(h)$. From now on a class is fixed; all constants are uniform in it. For entries in $L^2\cap L^\infty$ its sums converge absolutely: above each $I$, Parseval's identity on the lattice, for the periodization of $u\varphi_I$, gives $\sum\abs{a_{P_i}(u)}^2\le C\int\abs u^2\abs{\varphi_I}$, which adds up over $I$, while $\abs{a_{P_3}(h)}\le Cs^{1/2}\norm h_\infty$. So it suffices to estimate finite collections.

\subsection{Trees and sizes}\label{ss:trees}
A \emph{tree} $\cT$ with top $(I_\cT,\xi_\cT)$ is a collection of tri-tiles of one class with
\[
I_{\vP}\subset I_\cT,\qquad\Big|\frac{\xi_{P_i}}{c_i}-\xi_\cT\Big|\le\frac3{\abs{I_{\vP}}}\quad(i=1,2,3);
\]
it has at most one tri-tile above each interval. In an entry $i$ a tri-tile of a tree is \emph{overlapping} if $\abs{\xi_{P_i}/c_i-\xi_\cT}<1/(4\abs{I_{\vP}})$ --- its tile $P_i$ sits at the top frequency --- and \emph{lacunary} otherwise; since the three numbers $\xi_{P_i}/c_i$ are at least $1/(2s)$ apart, \emph{a tri-tile is overlapping in at most one entry.} The two kinds are measured differently:
\begin{itemize}[leftmargin=1.6em,itemsep=1pt,topsep=2pt]
\item \emph{lacunary in $i$ --- a square sum:} the entry is measured by the \emph{size}
\[
\size_i:=\sup_{\cT}\Big(\frac1{\abs{I_\cT}}\sum_{\vP\in\cT}\abs{a_{P_i}}^2\Big)^{1/2},
\]
the supremum over the trees of the collection that are lacunary in $i$;
\item \emph{overlapping in $i$ --- a supremum:} here $\size_i\ge\sup_{\vP}\abs{I_{\vP}}^{-1/2}\abs{a_{P_i}}$, the supremum over the tri-tiles of the collection, because a single tri-tile is a tree lacunary in $i$ (move its top by $1/(4s)$).
\end{itemize}
Every tree is the union of three trees with the same top, each lacunary in two entries. On each of them, the supremum in the remaining entry and the Cauchy--Schwarz inequality in the two lacunary ones give the \emph{tree estimate} \cite{LT99,MTT02}:
\begin{equation}\label{eq:tree}
\sum_{\vP\in\cT}\abs{I_{\vP}}^{-1/2}\prod_{i=1}^3\abs{a_{P_i}}\le3\,\abs{I_\cT}\prod_{i=1}^3\size_i .
\end{equation}

\subsection{The selection of trees, and its test functions}\label{ss:selection}
\noindent\emph{The setting: one entry, and what its tri-tiles read.} The rest of this section and the next one deal with \emph{one entry at a time}: we fix $i$ and write $a_{\vP}:=a_{P_i}$. All the tri-tiles belong to one class (\S\ref{ss:tiles}): two scales differ by a factor of at least $64$, and two frequencies of one scale by a multiple of $8/\abs{I_{\vP}}$. As the inputs select their own resolution, the tri-tiles will not all read the same function. Section~\ref{sec:counts} brings this dependence to the simplest form, which we take as our setting:
\begin{equation}\label{eq:reads}
a_{\vP}=\ip{w_{b(\vP)}}{\varphi_{P_i}} ,
\end{equation}
where the \emph{label} $b(\vP)$ depends only on the spatial location $I_{\vP}$, and for each label $w_b\in L^2$ is a \emph{component} of the input of the entry. \emph{The classical situation is that of a single label,} with $w_b$ the input itself; the reader may keep it in mind throughout, since several labels only add sums over $b$.

\smallskip\noindent\emph{The classical form of the selection, and the present one.} The sizes do not say \emph{how many trees} of a given size a collection contains. The selection of trees of Lacey and Thiele \cite{LT97,LT99} counts them through the conservation of energy: in the classical situation, $\sigma^2N_\sigma\le C\norm w_2^2$ for the total length $N_\sigma$ of the tops of the trees of size $\sigma$. Lemma~\ref{lem:selection} is this selection, \emph{stated one step before its conclusion}: it names the functions $\Psi_b$ against which the selected trees test the input, and it records their almost orthogonality. The count then depends on how the input is paired with them: the Cauchy--Schwarz inequality gives the classical count; Section~\ref{sec:count} pairs the input with the \emph{same} functions one cell at a time, and in frequency, where the fourth power enters.

\begin{lemma}[The selection of trees]\label{lem:selection}
Let $\sigma>0$, and let a finite collection of tri-tiles of one class, with the coefficients \eqref{eq:reads}, have $\size_i\le\sigma$. Then the collection contains trees $\cT_1,\dots,\cT_n$, lacunary in $i$, with tops $(I_k,\xi_k)$ --- the \emph{selected trees} --- and trees $\cT_k^*\supset\cT_k$ with the same tops, such that:
\begin{enumerate}[label=(\alph*),leftmargin=2em,itemsep=1pt,topsep=3pt]
\item \emph{every selected tree is large:} $\ \sum_{\vP\in\cT_k}\abs{a_{\vP}}^2>(\sigma/4)^2\,\abs{I_k}$;
\item \emph{nothing large is left:} after the removal of $\cT_1^*\cup\dots\cup\cT_n^*$ the collection has $\size_i\le\sigma/2$;
\item \emph{the selected trees are almost orthogonal:} with $N_\sigma:=\sum_k\abs{I_k}$, the total length of their tops, and $\alpha_{\vP}:=a_{\vP}/\sigma$, the functions
\begin{equation}\label{eq:Psi}
\Psi_b:=\sum_k\ \sum_{\vP\in\cT_k,\ b(\vP)=b}\alpha_{\vP}\,\varphi_{P_i}\qquad\text{satisfy}\qquad\sum_b\norm{\Psi_b}_2^2\le C\,N_\sigma .
\end{equation}
\end{enumerate}
\end{lemma}

\noindent\emph{How to read the lemma.}
\begin{itemize}[leftmargin=1.6em,itemsep=1pt,topsep=2pt]
\item \emph{Selected, and removed.} The selected trees $\cT_k$ are lacunary in $i$. By (a) they nearly attain the size; and they alone enter $N_\sigma$ and the functions $\Psi_b$. $\cT_k^*$ consists of \emph{all} the tri-tiles under the top $(I_k,\xi_k)$; the source of (c) is its removal as a whole, which keeps the later trees apart from $\cT_k$.
\item \emph{The normalization.} Since $\size_i\le\sigma$, for a single tri-tile and for a lacunary tree $\cT_k$,
\begin{equation}\label{eq:alpha}
\abs{\alpha_{\vP}}\le\abs{I_{\vP}}^{1/2},\qquad\sum_{\vP\in\cT_k}\abs{\alpha_{\vP}}^2\le\abs{I_k} .
\end{equation}
\item \emph{The pairing.} By \eqref{eq:reads}, the definition of $\Psi_b$ and (a),
\begin{equation}\label{eq:selection}
\sum_b\ip{w_b}{\Psi_b}=\frac1\sigma\sum_k\sum_{\vP\in\cT_k}\abs{a_{\vP}}^2\ \ge\ \frac{\sigma N_\sigma}{16} :
\end{equation}
\emph{tested against the functions $\Psi_b$, the components of the input show the correlation $\sigma N_\sigma$}; hence the name \emph{test functions}. Everything that is known about $N_\sigma$ comes from this one pairing.
\item \emph{Its classical evaluation: the conservation of energy.} By the Cauchy--Schwarz inequality and (c),
\begin{equation}\label{eq:conservation}
\frac{\sigma N_\sigma}{16}\ \le\ \Big(\sum_b\norm{w_b}_2^2\Big)^{1/2}\big(C\,N_\sigma\big)^{1/2} ,\qquad\text{that is,}\qquad\sigma^2N_\sigma\le C\sum_b\norm{w_b}_2^2 .
\end{equation}
Section~\ref{sec:count} evaluates the same pairing in another way, and obtains $\sigma^4N_\sigma\le C\,\delta\,\cC$ (Proposition~\ref{prop:heavy}).
\end{itemize}

\begin{figure}[!ht]
\centering
\resizebox{\textwidth}{!}{\frontsizes%
\begin{tikzpicture}[x=1.3cm,y=1.22cm,>=Stealth]
\draw[->,black!60] (-0.4,0.55)--(11.2,0.55) node[right]{\small space};
\draw[->,black!60] (-0.4,0.55)--(-0.4,4.75) node[above]{\small frequency};
\draw[dashed,blue!60!black,thick] (0,3.0)--(6.6,3.0) node[right,font=\small]{$\xi_k$};
\draw[blue!55!black,fill=blue!30,fill opacity=0.35] (0,2.62) rectangle (6,2.86);
\foreach \a in {0,3}{\draw[blue!55!black,fill=blue!30,fill opacity=0.3] (\a,2.1) rectangle (\a+3,2.58);}
\foreach \a in {0,1.5,3,4.5}{\draw[blue!55!black,fill=blue!30,fill opacity=0.22] (\a,1.1) rectangle (\a+1.5,2.06);}
\draw[blue!60!black,very thick] (3,2.1) rectangle (6,2.58); \node[font=\small,blue!60!black] at (4.5,2.34) {$\vP$};
\draw[decorate,decoration={brace,mirror,amplitude=4pt}] (0,0.43)--(6,0.43) node[midway,below=5pt]{\small $I_k$};
\node[font=\small,blue!60!black] at (0.8,0.84) {$\cT_k$};
\draw[dashed,orange!80!black,thick] (7.2,4.2)--(10.6,4.2) node[right,font=\small]{$\xi_{k'}$};
\draw[orange!80!black,very thick,fill=orange!30,fill opacity=0.5] (8.0,1.75) rectangle (8.75,3.67); \node[font=\small,orange!80!black] at (8.375,2.7) {$\vec Q$};
\draw[decorate,decoration={brace,mirror,amplitude=4pt}] (7.25,0.43)--(10.25,0.43) node[midway,below=5pt]{\small $I_{k'}$};
\draw[black!55,dotted,thick] (1.5,1.75) rectangle (2.25,3.67);
\draw[black!55] (1.55,1.8)--(2.2,3.62); \draw[black!55] (2.2,1.8)--(1.55,3.62);
\node[font=\footnotesize,black!65,align=center] at (1.9,4.25) {not possible: removed\\ together with $\cT_k^*$};
\draw[<->,black!50] (6.05,2.34)--(7.95,2.34); \node[font=\footnotesize,black!65,align=center] at (6.98,1.72) {only the tails\\ interact};
\end{tikzpicture}%
}
\caption{\textbf{The separation behind the selection of trees.} A selected tri-tile $\vec Q$ that is shorter than a tri-tile $\vP\in\cT_k$ selected in the same stage and meets it in frequency belongs to a tree selected later, and $I_{\vec Q}\cap I_k=\emptyset$: inside $I_k$ it would have been removed together with $\cT_k^*$.}\label{fig:selection}
\end{figure}
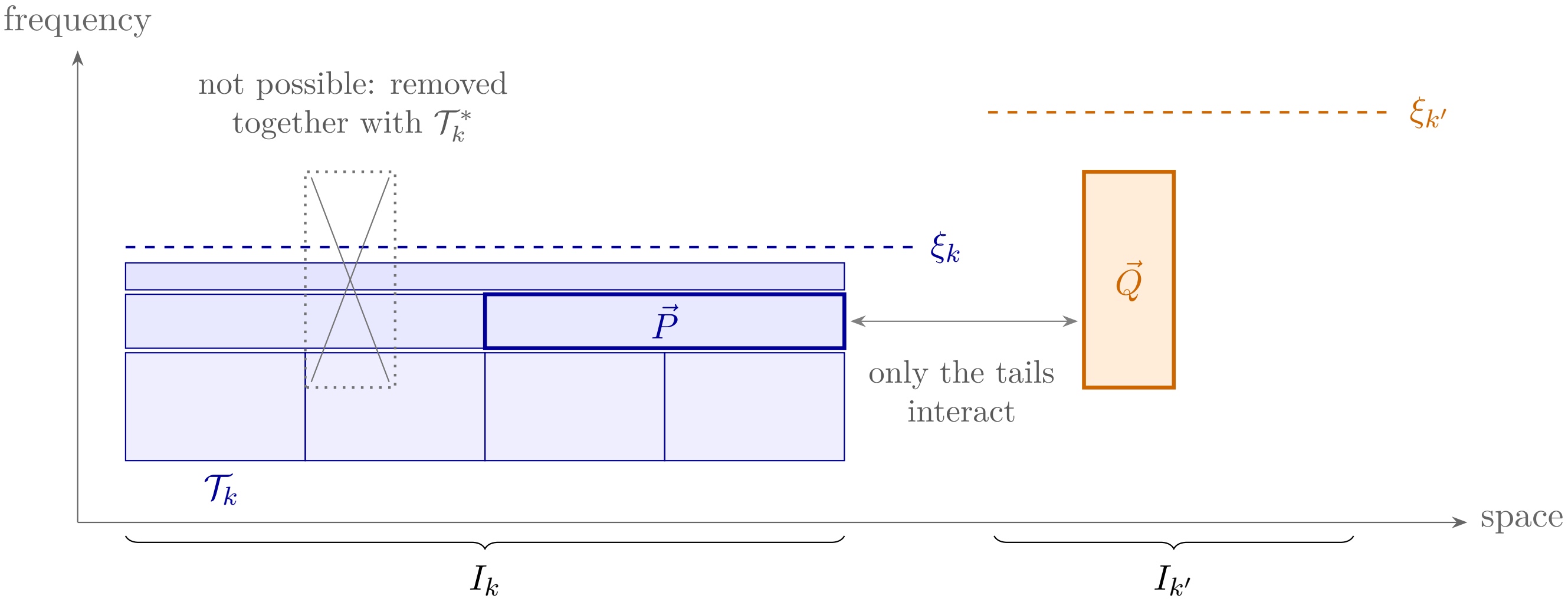

\smallskip\noindent\emph{The plan, and the picture behind \textup{(c)}.} The selection has two stages, each ordered by the top frequencies (Step~1). A selected tri-tile shorter than another of its stage, and meeting it in frequency, lies outside the top interval of the other (Step~2): the two interact only through their tails (Step~3, Figure~\ref{fig:selection}).

\begin{proof}[Proof of Lemma~\ref{lem:selection}]
Write $\eta_{\vP}:=\xi_{P_i}/c_i$. If the wave packets of $\vP$ and $\vec Q$ in the entry $i$ \emph{meet in frequency} --- their Fourier supports intersect --- then $\abs{\eta_{\vP}-\eta_{\vec Q}}\le\frac1{16}\big(\abs{I_{\vP}}^{-1}+\abs{I_{\vec Q}}^{-1}\big)$.

\step{1}{the selection is greedy, and ordered in frequency.} In a first stage a top $(I,\xi)$ is \emph{admissible} if the tri-tiles $\vP$ not yet removed that lie under it \emph{and below its frequency}, $\xi-\eta_{\vP}\ge1/(4\abs{I_{\vP}})$, have $\sum\abs{a_{\vP}}^2>(\sigma/4)^2\abs I$. Choose an admissible top $(I_k,\xi_k)$ with the least $\xi_k$ (it exists: as the collection is finite, only finitely many intervals $I$ have an admissible top, and for each of them the admissible frequencies form a finite union of closed bounded intervals); let $\cT_k$ be this set of tri-tiles and $\cT_k^*$ the set of \emph{all} the tri-tiles not yet removed under the top; remove $\cT_k^*$, and repeat. A top that is admissible after a removal was admissible before it, so the selected frequencies $\xi_k$ do not decrease. The second stage is the same above the tops, $\eta_{\vP}-\xi\ge1/(4\abs{I_{\vP}})$, with the greatest $\xi$. Then (a) holds by the choice of the tops; and (b) holds because a lacunary tree that is left splits into the part below its top and the part above it, and each fails the test of its stage: the tree has at most $2(\sigma/4)^2\le(\sigma/2)^2$ per unit length of its top.

\step{2}{the order gives a separation.} Consider the first stage; the second is symmetric. Let $\vP\in\cT_k$ and $\vec Q\in\cT_{k'}$ be selected in it, with $\abs{I_{\vec Q}}\le\abs{I_{\vP}}/64$ and $\abs{\eta_{\vP}-\eta_{\vec Q}}\le1/(15\abs{I_{\vec Q}})$. Then
\begin{equation}\label{eq:sep}
I_{\vec Q}\cap I_k=\emptyset\qquad\text{(Figure~\ref{fig:selection})} .
\end{equation}
Indeed, $\xi_k$ lies within $3/\abs{I_{\vP}}$ of $\eta_{\vP}$, hence within $(\frac3{64}+\frac1{15})/\abs{I_{\vec Q}}<1/(8\abs{I_{\vec Q}})$ of $\eta_{\vec Q}$, whereas $\xi_{k'}\ge\eta_{\vec Q}+1/(4\abs{I_{\vec Q}})$: so $\xi_{k'}>\xi_k$, and the tree of $\vec Q$ was selected after $\cT_k^*$ was removed. Moreover $\vec Q$ lies under the frequency $\xi_k$, as its three frequencies span at most $2/\abs{I_{\vec Q}}$; if $I_{\vec Q}$ met $I_k$, it would lie in $I_k$, and $\vec Q$ would have been removed with $\cT_k^*$.

\step{3}{separated wave packets are almost orthogonal.} Each $\Psi_b$ is the sum of two functions, one for each stage, and it suffices to bound each of them: \emph{from now on all the selected tri-tiles belong to the first stage.} Wave packets that do not meet in frequency are orthogonal, so $\sum_b\norm{\Psi_b}_2^2$ is at most the sum of $\abs{\alpha_{\vP}}\,\abs{\alpha_{\vec Q}}\,\abs{\ip{\varphi_{P_i}}{\varphi_{Q_i}}}$ over the pairs of selected tri-tiles that meet in frequency. \emph{Pairs of equal lengths} have the same frequency, hence different spatial locations unless they coincide; by the decay of the wave packets and \eqref{eq:alpha} they contribute at most $C\sum_{\vP}\abs{\alpha_{\vP}}^2\le C\,N_\sigma$. \emph{Pairs of different lengths:} fix $\vP\in\cT_k$, and let $\vec Q$ run over the \emph{shorter} selected tri-tiles that meet $\vP$ in frequency. By \eqref{eq:sep} each $I_{\vec Q}$ is disjoint from $I_k$; and the $I_{\vec Q}$ are pairwise disjoint, since two of them of the same length have the same frequency, and to two of different lengths \eqref{eq:sep} applies as well: both meet $\vP$ in frequency, which keeps their frequencies $\eta$ within $\frac1{15}$ of the inverse of the shorter length. As $\abs{\alpha_{\vec Q}}\le\abs{I_{\vec Q}}^{1/2}$, the decay of the two wave packets bounds each term by $C\abs{I_{\vP}}^{-1/2}\int_{I_{\vec Q}}\big(1+\dist(y,I_{\vP})/\abs{I_{\vP}}\big)^{-5}dy$; hence
\[
\sum_{\vec Q}\abs{\alpha_{\vec Q}}\,\abs{\ip{\varphi_{P_i}}{\varphi_{Q_i}}}\ \le\ \frac C{\abs{I_{\vP}}^{1/2}}\int_{\R\setminus I_k}\Big(1+\frac{\dist(y,I_{\vP})}{\abs{I_{\vP}}}\Big)^{-5}dy .
\]
Multiply by $\abs{\alpha_{\vP}}\le\abs{I_{\vP}}^{1/2}$ and sum over $\vP\in\cT_k$: the tri-tiles of $\cT_k$ of one length $\ell$ have disjoint spatial locations in $I_k$, and the integral decays in the distance from $I_{\vP}$ to the ends of $I_k$; so the sum is at most $C\sum_{\ell\le\abs{I_k}}\ell\le C\,\abs{I_k}$, and the sum over $k$ is $C\,N_\sigma$.
\end{proof}

\noindent\textbf{Where we stand.} The two inputs are kept together in the identity \eqref{eq:onebump}. After the absolute values each enters through its total count of trees $X$ (\S\ref{ss:X}).\leads{How small is $X$? (Section~\ref{sec:count})}
\section{Measuring dispersion: only heavy wave packets build trees}\label{sec:count}

\begin{goal}
\textbf{The heuristic} (Key Heuristic~\ref{kh:heavy}, \S\ref{ss:norm}): \emph{only heavy wave packets build trees.} The classical count, $\sigma^2N_\sigma\lesssim\cE$, knows an input only through its energy; the fourth power sees how the energy is distributed. Seen from a cell below it, a tree is a single frequency; to sustain its size it must meet a heavy wave packet of the cell; and the fourth power bounds the energy that the heavy wave packets hold.

\textbf{Proved here.} The classical theory evaluates the pairing \eqref{eq:selection} in $L^2$, by the Cauchy--Schwarz inequality. Here it is evaluated cell by cell, on the side of the Fourier transform, in $L^4$, by H\"older's inequality: between the energy of a cell and its heaviest wave packet.
\begin{itemize}[leftmargin=1.5em,itemsep=0pt,topsep=2pt]
\item \emph{The new count} (\S\ref{ss:heavy}): $\sigma^4N_\sigma\lesssim\delta\,\cC$ (Proposition~\ref{prop:heavy}).
\item \emph{The one new ingredient} (\S\ref{ss:treecells}): \emph{on a cell, a tree is one frequency} (Lemma~\ref{lem:treecells}).
\item \emph{The absolute model} (\S\ref{ss:sum}): it is bounded by the three numbers $\cE,\cC,\delta$ of each input (Corollary~\ref{cor:count}), which is all that the later sections use.
\end{itemize}
\end{goal}

\subsection{The setting: a component read on its cells}\label{ss:cellcount}
\begin{figure}[!ht]
\centering
\resizebox{\textwidth}{!}{\frontsizes%
\begin{tikzpicture}[x=1.0cm,y=0.80cm,>=Stealth]
\draw[black!60] (-0.2,0)--(6.0,0);
\foreach \a in {0,1.45,2.2,3.65,4.4,5.85}{\draw[black!70] (\a,-0.12)--(\a,0.12);}
\draw[blue!60!black,thick] plot[smooth] coordinates {(0,0.5) (0.45,0.9) (0.9,0.4) (1.45,0.7) (1.8,1.1) (2.2,0.5) (2.75,0.8) (3.2,0.45) (3.65,0.9) (4.0,0.6) (4.4,1.0) (5.0,0.5) (5.85,0.8)};
\node[font=\small,blue!60!black] at (0.4,1.3) {$w_b$};
\fill[orange!25,opacity=0.6] (2.2,-0.12) rectangle (3.65,1.45);
\draw[line width=2.2pt,orange!80!black] (2.2,0)--(3.65,0);
\node[font=\footnotesize] at (2.92,-0.42) {a cell $I$ of the label $b$};
\draw[->,black!60] (2.92,1.55)--(2.92,4.6);
\node[font=\footnotesize,anchor=east,align=right] at (2.8,4.05) {frequency fiber\\ above $I$};
\foreach \y/\w in {1.75/0.25,2.02/0.9,2.29/0.3,2.56/0.2,2.83/1.5,3.1/0.35,3.37/0.25,3.64/0.6,3.91/0.2}{\fill[blue!60!black] (2.97,\y) rectangle (2.97+\w,\y+0.17);}
\node[font=\footnotesize,anchor=west,align=left] at (4.55,3.2) {the energies\\ $e_n$ of its\\ wave packets};
\draw[black!30] (7.15,-1.0)--(7.15,4.9);
\begin{scope}[xshift=8.05cm,x=0.78cm]
\draw[->,black!60] (-0.3,0)--(11.3,0) node[below left,font=\footnotesize,xshift=8pt,yshift=-1pt]{space};
\draw[->,black!60] (-0.3,0)--(-0.3,4.9) node[anchor=south west,font=\footnotesize,xshift=-4pt]{frequency};
\fill[black!5] (1,0) rectangle (9,4.5);
\draw[dashed,black!45] (1,-0.15)--(1,4.5); \draw[dashed,black!45] (9,-0.15)--(9,4.5);
\draw[<->,black!60] (1,-0.8)--(9,-0.8) node[midway,fill=white,inner sep=1.5pt,font=\footnotesize]{$4I$};
\foreach \k in {0,...,7}{\draw[orange!70!black,fill=orange!18] (4,0.5*\k+0.3) rectangle (6,0.5*\k+0.8);}
\draw[line width=2.4pt,orange!80!black] (4,0)--(6,0); \node[font=\footnotesize,orange!80!black] at (5,-0.35) {$I$};
\node[font=\footnotesize,orange!80!black] at (5.5,4.75) {the frequency fiber above $I$};
\draw[blue!60!black,thick,fill=blue!45,fill opacity=0.6] (4,3.42) rectangle (8,3.67);
\node[font=\footnotesize,blue!60!black] at (8.55,3.55) {(a)};
\draw[red!70!black,thick,dashed,fill=red!25,fill opacity=0.5] (4.5,0.4) rectangle (5,2.4);
\draw[red!70!black,thick] (4.34,0.3)--(5.16,2.5); \draw[red!70!black,thick] (5.16,0.3)--(4.34,2.5);
\node[font=\footnotesize,red!70!black] at (3.4,1.4) {(b)};
\draw[blue!60!black,thick,fill=blue!45,fill opacity=0.6] (9.8,0.9) rectangle (10.3,2.9);
\node[font=\footnotesize,blue!60!black] at (10.05,3.25) {(c)};
\end{scope}
\end{tikzpicture}%
}
\caption{Left: the component $w_b$ is read cell by cell, through the energies $e_n$ of its wave packets. Right: the hypothesis \eqref{eq:cells}. (a)~A tri-tile at least as long as the cell meets the fiber in one wave packet; (b)~a much shorter one inside $4I$ would meet a whole band, and is excluded; (c)~outside $4I$ short tri-tiles may occur.}\label{fig:cellsetting}
\end{figure}
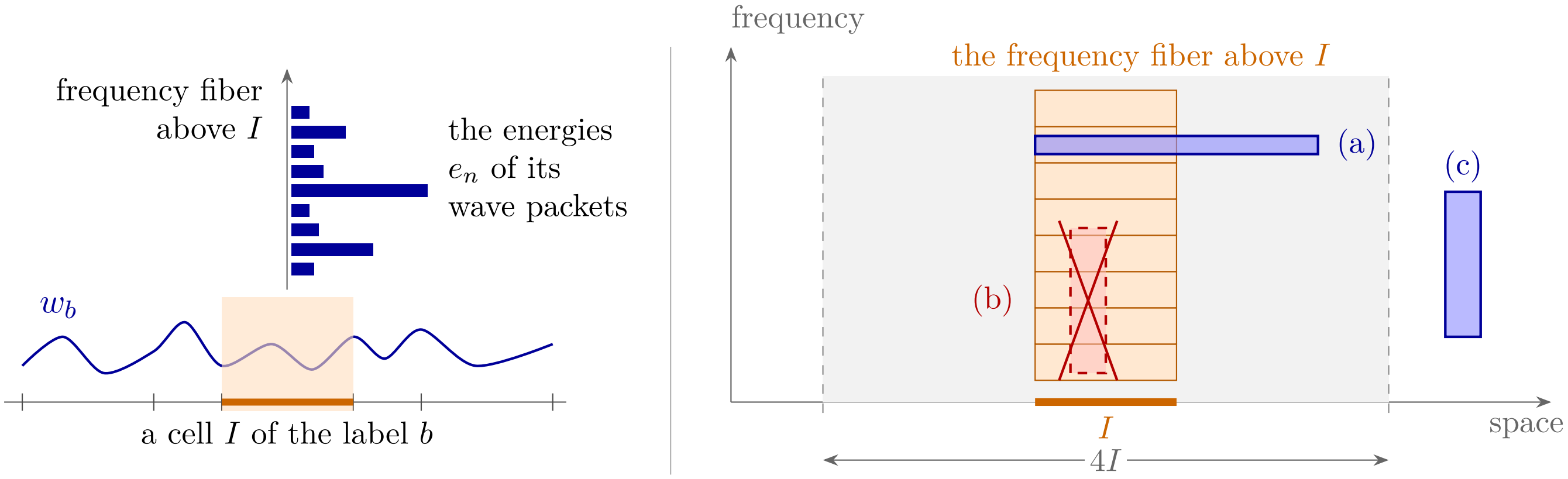

An entry $i\in\{1,2\}$ is fixed, with labels and components as in \S\ref{ss:selection}: $a_{\vP}=\ip{w_{b(\vP)}}{\varphi_{P_i}}$.
\begin{itemize}[leftmargin=2.2em,itemsep=2pt,topsep=3pt]
\item[\textbf{(1)}] \textbf{Cells.} For each label $b$ the component $w_b$ is supported on disjoint dyadic intervals, the \emph{cells} of $b$, whose doubles overlap at most $C$ times; cells of different labels may overlap arbitrarily. We write $w_{b,I}:=w_b\one_I$, and the sums $\sum_{b,I}$ run over all labels and all their cells.
\item[\textbf{(2)}] \textbf{The energy and the concentrated energy of a cell} (\S\ref{ss:norm}):
\begin{equation}\label{eq:cellnumbers}
\cE_{b,I}:=\int_I\abs{w_b}^2,\qquad\cC_{b,I}:=\cC_I(w_b)=\Big(\frac1{\abs I}\int_{\R}\abs{\wh{w_{b,I}}}^4\Big)^{1/2} .
\end{equation}
The Fourier transform of $w_{b,I}$ is thus measured in three norms (Figure~\ref{fig:cellsetting}, left):
\begin{equation}\label{eq:normsH}
\norm{\wh{w_{b,I}}}_2^2=\cE_{b,I},\qquad\norm{\wh{w_{b,I}}}_4^4=\abs I\,\cC_{b,I}^2,\qquad\norm{\wh{w_{b,I}}}_\infty^2\le\sqrt2\,\abs I\,\cC_{b,I} :
\end{equation}
the energy of the cell, its concentrated energy, its heaviest wave packet. The third holds since $\wh{w_{b,I}}^{\,2}$ is the Fourier transform of $w_{b,I}*w_{b,I}$, supported on an interval of length $2\abs I$.
\item[\textbf{(3)}] \textbf{The three numbers of the input:}
\begin{equation}\label{eq:three}
\cE:=\sum_{b,I}\cE_{b,I}=\sum_b\norm{w_b}_2^2 ,\qquad\cC:=\sum_{b,I}\cC_{b,I} ,\qquad\delta:=\sup_V\,\frac1{\abs V}\sum_{b,I:\,I\subset V}\cC_{b,I} ,
\end{equation}
the supremum over all intervals $V$: its \emph{energy}, its \emph{concentrated energy}, and the \emph{density} of the latter, \emph{over all the labels together}. Only upper bounds for them will be needed.
\item[\textbf{(4)}] \textbf{The hypothesis: near a cell, no tri-tile is much shorter than the cell.} For every tri-tile $\vP$ and every cell $I$ of its label,
\begin{equation}\label{eq:cells}
I_{\vP}\cap4I\ne\emptyset\quad\Longrightarrow\quad\abs{I_{\vP}}>\tfrac14\abs I .
\end{equation}
A tri-tile not much shorter than the cell reads the component on it through \emph{a single frequency}; a much shorter one responds to a whole band of the fiber (Figure~\ref{fig:cellsetting}, right).
\end{itemize}

\noindent In Section~\ref{sec:counts} the tri-tiles of a label lie above a nearly horizontal line, and its cells are as long as this line is high (Definition~\ref{def:cells}): not longer, for \eqref{eq:cells}; and not shorter, so that the points of the component lie in uniform sets.

\subsection{The count of trees}\label{ss:heavy}
\begin{proposition}[The count of trees]\label{prop:heavy}
In the setting of \S\ref{ss:cellcount}, with the hypothesis \eqref{eq:cells}, let the trees be selected by Lemma~\ref{lem:selection} at the size $\sigma$, and let $N_\sigma$ be the total length of their tops. Then
\begin{equation}\label{eq:law}
\sigma^2N_\sigma\le C\,\cE ;\qquad\boxed{\,\sigma^4N_\sigma\le C\,\delta\,\cC\,}\,;\qquad N_\sigma=0\ \ \textup{unless}\ \ \sigma\le C\delta^{1/2} .
\end{equation}
\end{proposition}

\begin{figure}[!ht]
\centering
\resizebox{\textwidth}{!}{\frontsizes%
\begin{tikzpicture}[x=0.97cm,y=0.95cm,>=Stealth,
 declare function={hw(\x)=0.3+2.1*exp(-((\x-1.3)/0.28)^2)+0.7*exp(-((\x-2.5)/0.3)^2)+0.45*exp(-((\x-3.3)/0.25)^2)+2.6*exp(-((\x-4.2)/0.3)^2)+0.9*exp(-((\x-5.4)/0.3)^2)+1.5*exp(-((\x-6.6)/0.26)^2)+0.6*exp(-((\x-7.8)/0.3)^2)+1.75*exp(-((\x-9.0)/0.25)^2);}]
\foreach \c/\d in {1.3/0.209,4.2/0.264,6.6/0.123,9.0/0.154}{
  \fill[blue!22] ({\c-\d},0) -- plot[domain={\c-\d}:{\c+\d},samples=24] (\x,{hw(\x)}) -- ({\c+\d},0) -- cycle;}
\draw[->,black!60] (0,0)--(10.5,0) node[right,black]{\footnotesize $\xi$};
\draw[->,black!60] (0,0)--(0,3.45) node[right=2pt,black]{\footnotesize $\abs{\wh{w_{b,I}}(\xi)}^2$};
\draw[blue!60!black,thick] plot[domain=0:10.2,samples=260] (\x,{hw(\x)});
\draw[dashed,black!70] (0,1.5)--(10.35,1.5);
\foreach \c/\d in {1.3/0.209,4.2/0.264,6.6/0.123,9.0/0.154}{\draw[line width=2.4pt,blue!60!black] ({\c-\d},0)--({\c+\d},0);}
\draw[->,orange!80!black,thick] (2.5,-0.55)--(2.5,-0.1);
\node[font=\footnotesize,orange!80!black,anchor=north,align=center] at (2.5,-0.52) {a tree at a\\ light frequency};
\draw[->,blue!60!black,thick] (6.6,-0.55)--(6.6,-0.14);
\node[font=\footnotesize,blue!60!black,anchor=north,align=center] at (6.6,-0.52) {a tree at a\\ heavy frequency};
\begin{scope}[xshift=10.75cm]
\draw[dashed,black!70] (0,3.15)--(0.8,3.15);
\node[font=\footnotesize,anchor=west,align=left] at (1.0,3.15) {the threshold: $\ c_0\,\dfrac{\sigma^2}\delta\,\abs I\,\cC_{b,I}$};
\draw[blue!60!black,thick] (0,2.2)--(0.8,2.2);
\node[font=\footnotesize,anchor=west,align=left] at (1.0,2.2) {below it: the light frequencies};
\draw[line width=2.4pt,blue!60!black] (0,1.45)--(0.8,1.45);
\node[font=\footnotesize,anchor=west,align=left] at (1.0,1.45) {above it: the heavy frequencies};
\fill[blue!22] (0,0.2) rectangle (0.8,0.7);
\node[font=\footnotesize,anchor=west,align=left] at (1.0,0.45) {the heavy energy of the cell:\\[1pt] at most $\dfrac{\delta}{c_0\,\sigma^2}\,\cC_{b,I}$};
\end{scope}
\end{tikzpicture}%
}
\caption{\textbf{The light and the heavy frequencies of a cell.} The frequency fiber above a cell $I$ of the label $b$: the light frequencies (below the threshold) cannot sustain a tree of the size $\sigma$; the heavy ones (above it) can, and the energy that the cell holds there (shaded) is counted by the fourth power.}\label{fig:onetree}
\end{figure}
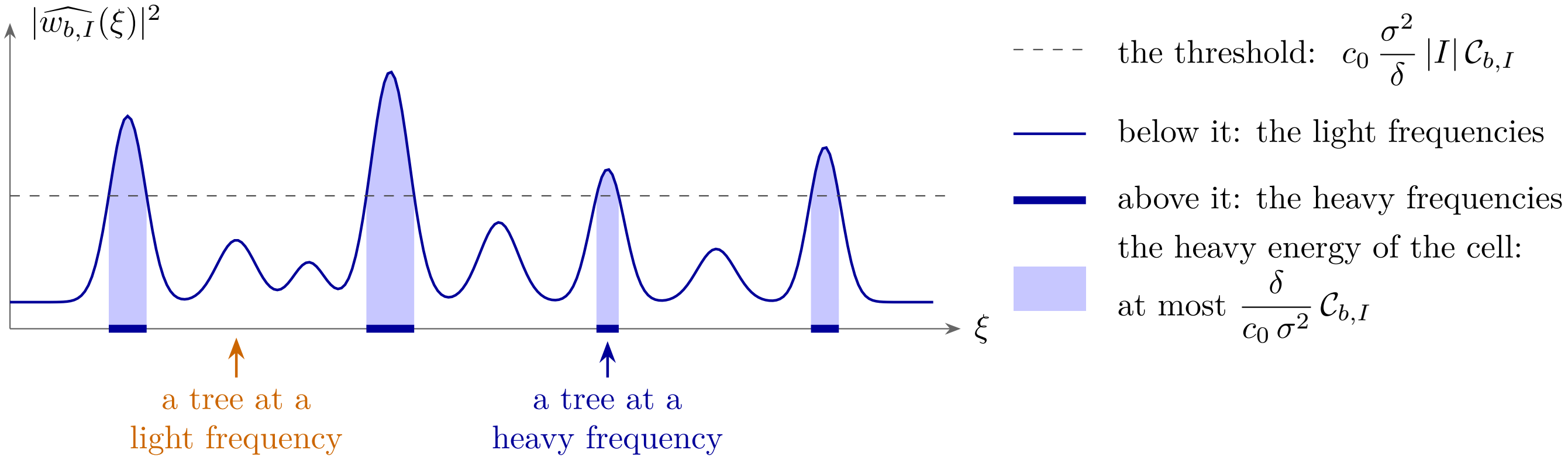

\noindent\emph{The picture} is that of \S\ref{ss:norm} (Figure~\ref{fig:onetree}). With a small constant $c_0>0$, call a frequency $\xi$ \emph{heavy} for the cell $I$ of the label $b$ if $\abs{\wh{w_{b,I}}(\xi)}^2>c_0\,\frac{\sigma^2}\delta\,\abs I\,\cC_{b,I}$, and \emph{light} otherwise. The light frequencies, all together, give to the pairing \eqref{eq:selection} too little to sustain the size $\sigma$: at most $C\sqrt{c_0}\,\sigma N_\sigma$, by the second bound of the lemma below. So the trees are built at the heavy frequencies, and by the fourth power a cell holds there at most the energy $\frac{\delta}{c_0\,\sigma^2}\,\cC_{b,I}$.

\noindent\emph{The proof} need not separate the two kinds of frequencies: H\"older's inequality does it by itself. The three bounds rest on the three norms \eqref{eq:normsH}, in the same order: the pairing \eqref{eq:selection} is read on the cells, and each norm of the input is paired with the dual norm of the test functions. Of the trees we need to know one thing, how their test functions $\Psi_b$ \eqref{eq:Psi} are \emph{seen from the cells}. Let $\chi_I$ be equal to one on $I$, supported on $2I$, with $\abs{\chi_I}+\abs I\abs{\chi_I'}\le C$, and $\Psi_{b,I}:=\chi_I\Psi_b$.

\begin{lemma}[On a cell, a tree is one frequency]\label{lem:treecells}
Under the hypothesis \eqref{eq:cells},
\begin{equation}\label{eq:treecells}
\sum_{b,I}\norm{\Psi_{b,I}}_2^2\le C\,N_\sigma,\qquad\qquad\sum_{b,I}\big(\abs I\,\cC_{b,I}\big)^{1/2}\,\norm{\wh{\Psi_{b,I}}}_1\ \le\ C\,\delta^{1/2}\,N_\sigma .
\end{equation}
\end{lemma}

\begin{proof}[Proof of Proposition~\ref{prop:heavy}, given Lemma~\ref{lem:treecells} (proved in \S\ref{ss:treecells})]
As $w_b=\sum_Iw_{b,I}$ and $\chi_I=1$ on $I$, by \eqref{eq:selection} and Plancherel's theorem
\begin{equation}\label{eq:pairingcells}
\frac{\sigma N_\sigma}{16}\ \le\ \sum_{b,I}\ip{w_{b,I}}{\Psi_{b,I}}\ =\ \sum_{b,I}\int\wh{w_{b,I}}\ \overline{\wh{\Psi_{b,I}}} .
\end{equation}
We bound the right side in three ways.
\begin{itemize}[leftmargin=1.6em,itemsep=2pt,topsep=2pt]
\item \emph{$L^2$ against $L^2$: the energy.} By the Cauchy--Schwarz inequality and the first bound of \eqref{eq:treecells} it is at most $\sum_{b,I}\cE_{b,I}^{1/2}\,\norm{\Psi_{b,I}}_2\le(\cE\cdot C\,N_\sigma)^{1/2}$: this is the classical count \eqref{eq:conservation}.
\item \emph{$L^\infty$ against $L^1$: the heaviest wave packet.} By the third norm of \eqref{eq:normsH} and the second bound of \eqref{eq:treecells} it is at most
\[
2^{1/4}\sum_{b,I}\big(\abs I\,\cC_{b,I}\big)^{1/2}\,\norm{\wh{\Psi_{b,I}}}_1\ \le\ C\,\delta^{1/2}N_\sigma :\qquad\text{hence }\ \sigma\le C\,\delta^{1/2},\ \text{ unless }N_\sigma=0 .
\]
\item \emph{$L^4$ against $L^{4/3}$: the fourth power, between the two.} The norm in $L^{4/3}$ is at most the geometric mean of those in $L^1$ and in $L^2$. So
\begin{align*}
\norm{\wh{w_{b,I}}}_4\,\norm{\wh{\Psi_{b,I}}}_{4/3}\ &\le\ \big(\abs I\,\cC_{b,I}^2\big)^{1/4}\,\norm{\wh{\Psi_{b,I}}}_1^{1/2}\,\norm{\Psi_{b,I}}_2^{1/2}\\
&=\ \Big(\big(\abs I\,\cC_{b,I}\big)^{1/2}\norm{\wh{\Psi_{b,I}}}_1\Big)^{1/2}\cdot\Big(\norm{\Psi_{b,I}}_2^2\Big)^{1/4}\cdot\Big(\cC_{b,I}\Big)^{1/4} .
\end{align*}
We add over the labels and the cells, by H\"older's inequality (exponents $2,4,4$). By both bounds of \eqref{eq:treecells} the right side of \eqref{eq:pairingcells} is at most $\big(C\,\delta^{1/2}N_\sigma\big)^{1/2}\big(C\,N_\sigma\big)^{1/4}\,\cC^{1/4}$: hence $\sigma\,N_\sigma^{1/4}\le C\,(\delta\,\cC)^{1/4}$.\qedhere
\end{itemize}
\end{proof}

\subsection{On a cell, a tree is one frequency: proof of Lemma~\ref{lem:treecells}}\label{ss:treecells}
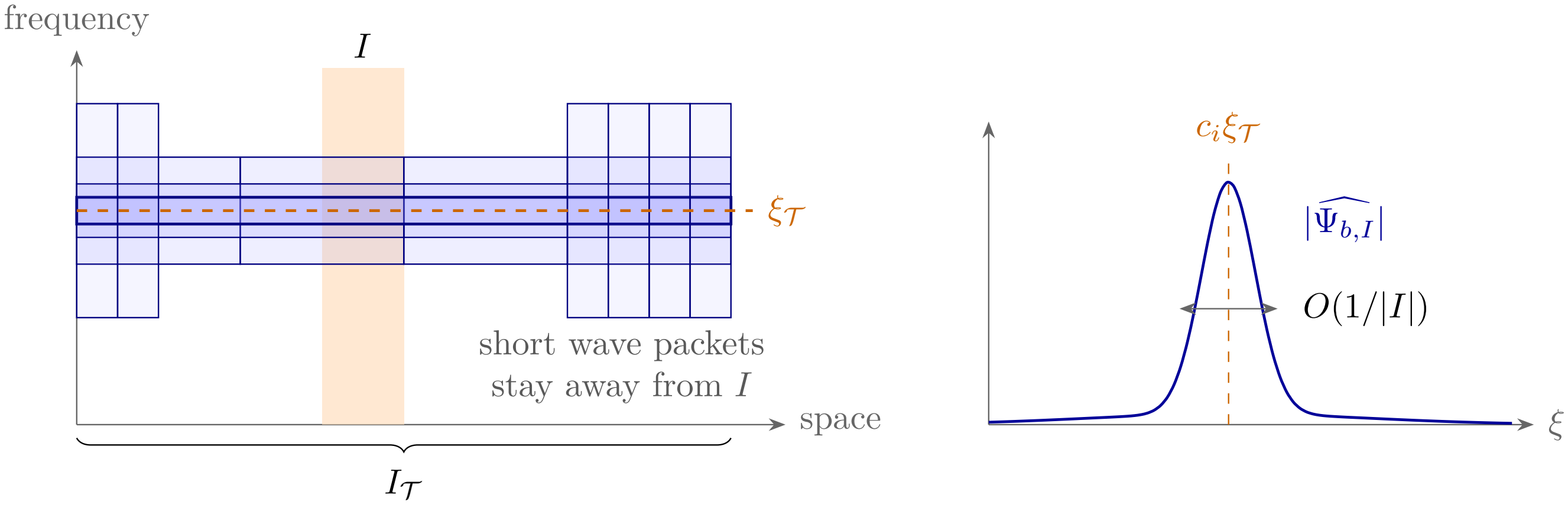
\begin{figure}[!ht]
\centering
\resizebox{\textwidth}{!}{\frontsizes%
\begin{tikzpicture}[x=1.1cm,y=0.9cm,>=Stealth]
\draw[->,black!60] (0,0)--(6.5,0) node[right]{\footnotesize space};
\draw[->,black!60] (0,0)--(0,4.2) node[above]{\footnotesize frequency};
\fill[orange!25,opacity=0.7] (2.25,0) rectangle (3.0,4.0);
\foreach \a in {0,1.5,3,4.5}{\draw[blue!50!black,fill=blue!40,fill opacity=0.15] (\a,1.8) rectangle (\a+1.5,3.0);}
\foreach \a in {0,3}{\draw[blue!50!black,fill=blue!40,fill opacity=0.2] (\a,2.1) rectangle (\a+3,2.7);}
\draw[blue!50!black,thick,fill=blue!40,fill opacity=0.3] (0,2.25) rectangle (6,2.55);
\foreach \a in {0,0.375,4.5,4.875,5.25,5.625}{\draw[blue!50!black,fill=blue!40,fill opacity=0.1] (\a,1.2) rectangle (\a+0.375,3.6);}
\draw[decorate,decoration={brace,mirror,amplitude=4pt}] (0,-0.15)--(6,-0.15) node[midway,below=5pt]{\footnotesize $I_\cT$};
\draw[dashed,orange!80!black,thick] (0,2.4)--(6.2,2.4) node[right]{\footnotesize $\xi_\cT$};
\node[font=\footnotesize] at (2.62,4.25) {$I$};
\node[font=\footnotesize,black!65,align=center] at (5.0,0.65) {short wave packets\\ stay away from $I$};
\begin{scope}[xshift=9.2cm]
\draw[->,black!60] (0,0)--(5.0,0) node[right]{\footnotesize $\xi$};
\draw[->,black!60] (0,0)--(0,3.4);
\draw[blue!60!black,thick] plot[smooth,domain=0:4.8,samples=80] (\x,{2.6*exp(-((\x-2.2)/0.35)^2)+0.12*exp(-((\x-2.2)/1.8)^2)});
\draw[dashed,orange!80!black] (2.2,0)--(2.2,3.0) node[above,font=\footnotesize]{$c_i\xi_\cT$};
\draw[<->,black!60] (1.75,1.3)--(2.65,1.3); \node[font=\footnotesize,anchor=west] at (2.75,1.3) {$O(1/\abs I)$};
\node[font=\footnotesize,blue!60!black,anchor=west] at (2.75,2.3) {$\abs{\wh{\Psi_{b,I}}}$};
\end{scope}
\end{tikzpicture}%
}
\caption{\textbf{On a cell, a tree is one frequency.} Left: near a cell $I$ below it, the wave packets of a tree are not much shorter than the cell. Right: seen from the cell, the tree has its Fourier transform concentrated within $O(1/\abs I)$ of the top frequency, as a single frequency does.}\label{fig:treecell}
\end{figure}

\noindent\emph{The heuristic, on one tree} (Figure~\ref{fig:treecell}).

\noindent Let there be one label, one selected tree $\cT$ and cells $I\subset I_\cT$. The wave packets of the tree have their frequencies within $3\abs{c_i}/\abs{I_{\vP}}$ of $c_i\xi_\cT$, the top frequency as the entry $i$ reads it. So the test function is \emph{the top frequency of the tree, with an amplitude} that lives on the top interval and varies at the scales of the tri-tiles, not faster. In a first approximation the amplitude is constant, $\Psi=e(c_i\xi_\cT\,\cdot)\,\one_{I_\cT}$. \emph{Suppose that the pairing \eqref{eq:selection} survives this replacement;} then
\begin{equation}\label{eq:heurchain}
\frac{\sigma\,\abs{I_\cT}}{16}\ \overset{(1)}{\le}\ \abs{\ip w\Psi}\ \overset{(2)}{=}\ \Big|\sum_{I\subset I_\cT}\wh{w_I}(c_i\xi_\cT)\Big|\ \overset{(3)}{\le}\ 2^{1/4}\sum_{I\subset I_\cT}\big(\abs I\,\cC_I\big)^{1/2}\ \overset{(4)}{\le}\ 2^{1/4}\,\delta^{1/2}\,\abs{I_\cT} ,
\end{equation}
so that $\sigma\lesssim\delta^{1/2}$. The four steps:
\begin{itemize}[leftmargin=2.2em,itemsep=0pt,topsep=2pt]
\item[(1)] the pairing \eqref{eq:selection}, for this one tree: the supposition just made, which the proof removes;
\item[(2)] \emph{the tree reads one Fourier coefficient of the input on each cell below it:} for $I\subset I_\cT$, $\ip{w_I}\Psi=\int_Iw(y)\,e(-c_i\xi_\cT y)\,dy=\wh{w_I}(c_i\xi_\cT)$;
\item[(3)] a Fourier coefficient is at most the heaviest wave packet of its cell, the third norm of \eqref{eq:normsH};
\item[(4)] the Cauchy--Schwarz inequality, $\sum_I(\abs I\,\cC_I)^{1/2}\le(\sum_I\abs I)^{1/2}(\sum_I\cC_I)^{1/2}$, and \eqref{eq:three} for $\delta$.
\end{itemize}
\noindent As the Fourier transform of $\chi_I\,e(c_i\xi_\cT\,\cdot)$, with the exponential continued beyond the top, has an $L^1$ norm of at most $C$, (3) and (4) are the second bound of \eqref{eq:treecells} for this tree; in general, it says that \emph{each selected tree reads $O(1)$ frequencies on each cell}.

\noindent\emph{From the heuristic to the lemma} three idealizations have to be removed:
\begin{itemize}[leftmargin=1.6em,itemsep=0pt,topsep=2pt]
\item \emph{there are many trees and many labels:} the triangle inequality reduces the bound to one tree;
\item \emph{the tree has tails outside its top:} the cells outside $I_\cT$ read it too, with a decay that $\delta$ absorbs;
\item \emph{the amplitude is not constant.} With the top frequency removed, a wave packet that is long compared with the cell varies slowly on it; a short one could oscillate, but by the hypothesis \eqref{eq:cells} it stays away from the cell, where its tail is small.
\end{itemize}

\begin{proof}[Proof of Lemma~\ref{lem:treecells}]
The first bound is (c) of Lemma~\ref{lem:selection}, because the doubles of the cells of each label overlap at most $C$ times. The second removes the three idealizations: Step~1 passes to one tree, with its top frequency removed; Steps~2--4 treat its amplitude, cell by cell; Step~5 adds up.

\step{1}{one tree, with its top frequency removed.} The function $\Psi_b$ is the sum of the contributions of the selected trees, whose tops have the total length $N_\sigma$. By the triangle inequality it suffices to fix one of them, $\cT$, with top $(I_\cT,\xi_\cT)$ and $L_\cT:=\abs{I_\cT}$, and to prove
\begin{equation}\label{eq:onetreeB}
\sum_{b,I}\big(\abs I\,\cC_{b,I}\big)^{1/2}\,\norm{\wh{\chi_IV_b}}_1\ \le\ C\,\delta^{1/2}\,L_\cT ,\qquad\text{where}\quad V_b:=e(-c_i\xi_\cT\,\cdot)\sum_{\vP\in\cT,\ b(\vP)=b}\alpha_{\vP}\,\varphi_{P_i} ;
\end{equation}
the modulation does not change the $L^1$ norm of the Fourier transform.

\step{2}{a function that varies at the scale of a cell is one frequency on it.} By the Cauchy--Schwarz inequality with the weight $1+\abs I^2\xi^2$,
\begin{equation}\label{eq:sobolev}
\abs I\,\norm{\wh{\chi_IV_b}}_1^2\ \le\ C\int_{2I}\big(\abs{V_b}^2+\abs I^2\abs{V_b'}^2\big) .
\end{equation}

\step{3}{the density of the cells, seen from the tree.} From the tree a cell $I$ is seen at the length $\ell_I:=\abs I+\dist(I,I_\cT)$. The cells with $\ell_I\le2^jL_\cT$ lie in an interval of length $3\cdot2^jL_\cT$; so, by \eqref{eq:three},
\begin{equation}\label{eq:deltasum}
\sum_{b,I}\cC_{b,I}\,\Big(1+\frac{\ell_I}{L_\cT}\Big)^{-2}\ \le\ C\sum_{j\ge0}2^{-2j}\cdot\delta\,2^jL_\cT\ \le\ C\,\delta\,L_\cT .
\end{equation}
We apply the Cauchy--Schwarz inequality to the sum over the cells in \eqref{eq:onetreeB}, with the factors $\cC_{b,I}^{1/2}(1+\ell_I/L_\cT)^{-1}$ and $(1+\ell_I/L_\cT)\,\abs I^{1/2}\norm{\wh{\chi_IV_b}}_1$. By \eqref{eq:deltasum} and \eqref{eq:sobolev}, \eqref{eq:onetreeB} follows from
\begin{equation}\label{eq:treeweight}
\sum_{b,I}\Big(1+\frac{\ell_I}{L_\cT}\Big)^2\int_{2I}\big(\abs{V_b}^2+\abs I^2\abs{V_b'}^2\big)\ \le\ C\,L_\cT .
\end{equation}

\step{4}{the wave packets of the tree, seen from a cell.} Let $V_{b,\ell}$ be the part of $V_b$ from the tri-tiles of length $\ell$, and
\[
U_{b,\ell}:=\sum_{\vP\in\cT,\ \abs{I_{\vP}}=\ell,\ b(\vP)=b}\frac{\abs{\alpha_{\vP}}}{\ell^{1/2}}\Big(1+\frac{\dist(\cdot,I_{\vP})}\ell\Big)^{-3},\qquad\sum_{b,\ell}\norm{U_{b,\ell}}_2^2\le C\sum_{\vP\in\cT}\abs{\alpha_{\vP}}^2\le C\,L_\cT ,
\]
since a tree has at most one tri-tile above each interval, and by \eqref{eq:alpha}. \emph{Long wave packets vary slowly on the cell, and short ones are far from it:} for every tri-tile $\vP$ of the sum
\[
\ell_I\ \le\ C\big(\ell+\dist(y,I_{\vP})\big)\qquad(y\in2I) .
\]
Indeed $\ell_I\le2\abs I+\dist(y,I_{\vP})$, as $I_{\vP}\subset I_\cT$; and $\abs I<4\ell$, or else the hypothesis \eqref{eq:cells} places $I_{\vP}$ outside $4I$, and $\abs I\le\dist(y,I_{\vP})$. With the top frequency removed, a wave packet of length $\ell$ varies at the scale $\ell$, and it decays faster than any power of the distance; hence
\begin{equation}\label{eq:pointwise}
\abs{V_{b,\ell}}+\ell\,\abs{V_{b,\ell}'}\ \le\ C\,\Big(1+\frac{\ell_I}\ell\Big)^{-4}\,U_{b,\ell}\qquad\text{on }2I .
\end{equation}

\step{5}{the sum.} In \eqref{eq:treeweight} we use $(1+\ell_I/L_\cT)^2\le2+2(\ell_I/L_\cT)^2$.
\begin{itemize}[leftmargin=1.6em,itemsep=1pt,topsep=2pt]
\item \emph{The term $2\int_{2I}\abs{V_b}^2$.} The wave packets of $\cT$ of different lengths have disjoint Fourier supports, so $\sum_b\norm{V_b}_2^2=\sum_{b,\ell}\norm{V_{b,\ell}}_2^2\le C\sum_{b,\ell}\norm{U_{b,\ell}}_2^2\le C\,L_\cT$; and the doubles of the cells of each label overlap at most $C$ times.
\item \emph{The other terms.} As $\abs I\le\ell_I$ and $\ell\le L_\cT$, \eqref{eq:pointwise} gives on $2I$
\[
\frac{\ell_I}{L_\cT}\,\abs{V_{b,\ell}}+\Big(1+\frac{\ell_I}{L_\cT}\Big)\abs I\,\abs{V_{b,\ell}'}\ \le\ C\,\min\Big(\frac{\ell_I}\ell,\frac\ell{\ell_I}\Big)\,U_{b,\ell} .
\]
The minimum is summable over the lengths $\ell$, uniformly in $I$. So, by the Cauchy--Schwarz inequality over $\ell$, these terms are at most $C\sum_\ell U_{b,\ell}^2$ on $2I$, and their integrals over the doubles of the cells add up to at most $C\,L_\cT$.\qedhere
\end{itemize}
\end{proof}

\subsection{The absolute model}\label{ss:sum}
\begin{corollary}[The count of trees, summed]\label{cor:count}
For a finite collection of tri-tiles of one class let the entries $i=1,2$ have labels, components and cells as in \S\ref{ss:cellcount}, with the hypothesis \eqref{eq:cells} and the three numbers $\cE_i,\cC_i,\delta_i$ of \eqref{eq:three}, and let the third entry read one function $h$. Then (with the right side read as zero if $\cC_i=0$)
\begin{equation}\label{eq:count}
\sum_{\vP}\abs{I_{\vP}}^{-1/2}\prod_{i=1}^3\abs{a_{P_i}}\le C\,\norm h_2\prod_{i=1,2}\big(\cC_i\,\delta_i\big)^{1/4}\Big(1+\log_+\frac{\cE_i}{\cC_i}\Big).
\end{equation}
\end{corollary}

\begin{proof}
\step{1}{from the tri-tiles to the total counts of trees $X$, as in \S\ref{ss:X}.} For each entry apply Lemma~\ref{lem:selection} at the dyadic sizes $\sigma$, going down, and let $N_{i,\sigma}$ be the total length of the tops selected in the entry $i$ at the size $\sigma$. The tri-tiles removed at the sizes $\sigma_1,\sigma_2,\sigma_3$ in the three entries are covered by the removed trees of any one entry, and on them the three sizes are at most $\sigma_1,\sigma_2,\sigma_3$; so the tree estimate \eqref{eq:tree} bounds their part of the sum by $3\,\sigma_1\sigma_2\sigma_3\,\min\big(N_{1,\sigma_1},N_{2,\sigma_2},N_{3,\sigma_3}\big)$. The third entry has a single label, with the component $h$, so that $N_{3,\sigma_3}\le C\norm h_2^2/\sigma_3^2$ by \eqref{eq:conservation}. Let $N:=\min(N_{1,\sigma_1},N_{2,\sigma_2})$. Splitting the sum over $\sigma_3$ at $\sigma_3^2N=\norm h_2^2$, we get
\[
\sum_{\sigma_3}\sigma_3\,\min\Big(N,\,\frac{C\norm h_2^2}{\sigma_3^2}\Big)\ \le\ C\,\norm h_2\,N^{1/2}\ \le\ C\,\norm h_2\,N_{1,\sigma_1}^{1/4}\,N_{2,\sigma_2}^{1/4} .
\]
With the factor $\sigma_1\sigma_2$, the sums over $\sigma_1$ and $\sigma_2$ separate: the left side of \eqref{eq:count} is at most $C\norm h_2X_1X_2$, with the total counts of trees $X_i:=\sum_\sigma\sigma\,N_{i,\sigma}^{1/4}$ of \eqref{eq:Xdef}. This is \eqref{eq:Xintro}.

\step{2}{the total count of one entry.} The bounds \eqref{eq:law} of Proposition~\ref{prop:heavy} (Figure~\ref{fig:heavy}) give
\[
\sigma\,N_{i,\sigma}^{1/4}\le C\,\min\big(\sigma^{1/2}\cE_i^{1/4},\ (\cC_i\,\delta_i)^{1/4}\big),\qquad\text{and}\quad N_{i,\sigma}=0\ \text{ unless }\ \sigma\le C\delta_i^{1/2} .
\]
\begin{figure}[!ht]
\centering
\resizebox{\textwidth}{!}{\frontsizes%
\begin{tikzpicture}[x=1.33cm,y=0.92cm,>=Stealth]
\draw[->,black!60] (0,0)--(5.0,0) node[right]{\footnotesize $\log\sigma$};
\draw[->,black!60] (0,0)--(0,3.9) node[right=2pt]{\footnotesize $\log N_\sigma$};
\fill[blue!10] (0,3.6)--(1.8,1.8)--(2.5,0.4)--(2.5,0)--(0,0)--cycle;
\draw[thick,blue!60!black] (0,3.6)--(3.6,0);
\draw[thick,orange!80!black] (1.2,3.0)--(2.5,0.4);
\draw[thick,black!70] (2.5,0)--(2.5,0.4);
\node[font=\footnotesize] at (2.85,-0.3) {$C\sqrt\delta$};
\draw[dotted] (1.8,1.8)--(1.8,0); \node[font=\footnotesize] at (1.75,-0.3) {$\sigma_*$};
\node[font=\footnotesize,blue!60!black,anchor=west,align=left] at (5.9,3.2) {$(L^2)$\ \ the energy:\ \ $N_\sigma\lesssim\cE/\sigma^2$};
\node[font=\footnotesize,orange!80!black,anchor=west,align=left] at (5.9,2.4) {$(L^4)$\ \ the concentrated energy:\ \ $N_\sigma\lesssim\delta\,\cC/\sigma^4$};
\node[font=\footnotesize,black!75,anchor=west,align=left] at (5.9,1.6) {$(L^\infty)$\ \ the heaviest wave packet:\ \ $N_\sigma=0$ above $C\sqrt\delta$};
\draw[black!30] (5.9,1.1)--(12.3,1.1);
\node[font=\footnotesize,black!75,anchor=west,align=left] at (5.9,0.6) {the fourth power takes over at $\sigma_*=(\delta\,\cC/\cE)^{1/2}$};
\end{tikzpicture}%
}
\caption{The three bounds \eqref{eq:law} for $N_\sigma$, one for each norm of \eqref{eq:normsH}; the shaded region is what they allow together, and only the sizes between the two thresholds produce the logarithm of \eqref{eq:count}.}\label{fig:heavy}
\end{figure}
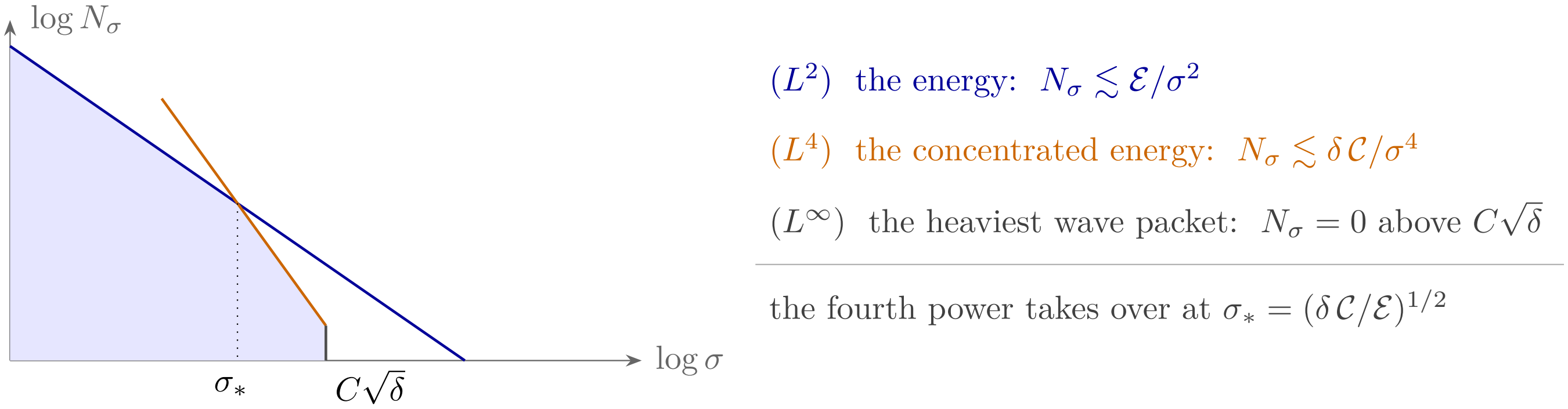

\noindent Let $\sigma_*:=(\delta_i\,\cC_i/\cE_i)^{1/2}$. The first bound is used for $\sigma\le\sigma_*$, where it sums to $C(\cC_i\delta_i)^{1/4}$, and the second for the $O\big(1+\log_+(\cE_i/\cC_i)\big)$ dyadic sizes between $\sigma_*$ and $C\delta_i^{1/2}$. Hence $X_i\le C\,(\cC_i\,\delta_i)^{1/4}\big(1+\log_+\frac{\cE_i}{\cC_i}\big)$, which proves \eqref{eq:count}; as only \eqref{eq:law} was used, upper bounds may take the place of the three numbers.
\end{proof}
\noindent\textbf{Where we stand.} Key Heuristic~\ref{kh:heavy} is a theorem: $X\lesssim(\cC\,\delta)^{1/4}$, up to a logarithm, and the count gains when the concentrated energy is small.\leads{For which inputs is it small? (Section~\ref{sec:uniform})}
\section{Deciding the dichotomy: uniform sets and sparse pieces}\label{sec:uniform}

\begin{goal}
\textbf{The heuristic} (Key Heuristic~\ref{kh:dich}, \S\ref{ss:spread}): \emph{the sparse--uniform dichotomy is decided on the translations:} they dilute a uniform set, whose functions have a small fourth power, and keep a sparse piece in its hull.

\textbf{Proved here.} One test (Definition~\ref{def:uniform}) decides, for a set $Y$ in a cell $I$ and a density $0<d\le1$.
\begin{itemize}[leftmargin=1.5em,itemsep=0pt,topsep=2pt]
\item \emph{If\/ $Y$ passes, it is uniform} (\S\ref{ss:fourthsmall}): $\cC_I(u)\lesssim d\,\cE_I(u)$ for every function $u$ supported on $Y$, at a high enough level (Lemma~\ref{lem:fourth}). This feeds the count of Section~\ref{sec:count}, and gives a first theorem: \emph{for uniform inputs the barrier is passed} (Corollary~\ref{cor:uniform}).
\item \emph{If\/ $Y$ fails, it contains a sparse piece $S$} (\S\ref{ss:sparse}), with a set of translations $B_S$ that keep it in place: its \emph{hull}, the set swept out by the translates $S-b_1-b_2+b_3+b_4$, $b_j\in B_S$, has measure at most $\abs S/d$ (Proposition~\ref{prop:sparse}, proved in Appendix~\ref{app:sparse}). On these translations Section~\ref{sec:pair} builds the localizing pair.
\end{itemize}
\end{goal}

\subsection{How the fourth power dictates the test}\label{ss:whytrans}
Throughout, $I$ is a cell and $Y\subset I$ a measurable set; a function $u$ is \emph{supported on $Y$} if $u=u\one_Y$. An input is known through its support, and the proof will restrict it to subsets and multiply it by bounded functions; so the question that Section~\ref{sec:count} leaves concerns the \emph{set}: for which sets $Y$, and with which gain $d$, does $\cC_I(u)\lesssim d\,\cE_I(u)$ hold for \emph{every} function $u$ supported on $Y$? Let $u\ge0$ be such a function, and let $c(t):=\ip u{u(\cdot-t)}$ be its correlation with its translate by $t$. By \eqref{eq:q}, $q(u)=\int c(t)^2dt$. We open one factor; as $u=u\one_Y$, the Cauchy--Schwarz inequality gives
\begin{equation}\label{eq:openq}
q(u)=\iint u(y+t)\,u(y)\,c(t)\,dy\,dt\;\le\;\norm u_2\,\norm u_1^{1/2}\,\bigg(\int_{\R}\Big(\int_{Y-t}u\Big)\,c(t)^2\,dt\bigg)^{1/2} .
\end{equation}
The set enters through an expression $\int(\int_{Y-t}f)\,g(t)\,dt=\int_Yf*g$, here with $f=u$ and $g=c^2$: $f\ge0$ is a weight on the points of the cell, $g\ge0$ a weight on the translations, and the expression is the mass that $f$ gives to the translate $Y-t$, averaged over $t$ with the weight $g$. If $Y$ has the density $d$ and no arithmetic structure \eqref{eq:nostructure}, the translates receive on average about the proportion $d$ of the mass of $f$. \emph{Suppose for a moment that this holds for our two weights.} Then, for $\norm u_2=1$, \eqref{eq:openq} gives $q(u)^2\lesssim d\,\norm u_1^2\,q(u)$, where $\norm u_1^2\le\abs Y=d\,\abs I$: so $q(u)\lesssim d^2\abs I$, which is $\cC_I(u)\lesssim d\,\cE_I(u)$. In truth the weights $u$ and $c^2$ may concentrate on sets too small to be averaged; this part is the error term of \eqref{eq:uniformfun}, and Lemma~\ref{lem:fourth} absorbs it at a high enough level. The definition asks for this proportion in the simplest case, that of the indicator functions of a set $A$ of points and of a set $B$ of translations; all the other weights follow \eqref{eq:uniformfun}. Since $(\one_A*\one_B)(2x)=J_0(\one_A,\one_B)(x)$, it asks that \emph{no pair of sets places more than a fixed proportion of its midpoint function on $\frac12Y$} --- a statement about the joint Fourier coefficient at the frequency zero.

\subsection{Uniform sets}\label{ss:uniformdef}
\begin{definition}\label{def:uniform}
Let $I$ be an interval, $0<d\le1$ and $\kappa\ge1+\log(1/d)$. A measurable set $Y\subset I$ is \emph{uniform at the density $d$ and the level $\kappa$ on $I$} --- for short, uniform at $(d,\kappa)$ --- if
\begin{equation}\label{eq:unitest}
\frac1{\abs B}\int_B\frac{\abs{(Y-t)\cap A}}{\abs A}\,dt\;=\;\frac{\abs{\{(y,t)\in A\times B:\ y+t\in Y\}}}{\abs A\,\abs B}\;\le\;8d
\end{equation}
for \emph{all} measurable sets $A\subset I$ of points and $B\subset[-\abs I,\abs I]$ of translations such that
\begin{equation}\label{eq:admissible}
\abs A\ge e^{-\kappa}\abs I\qquad\text{and}\qquad\abs B\ge e^{-\kappa}\abs I .
\end{equation}
\end{definition}

\begin{figure}[!ht]
\centering
\resizebox{\textwidth}{!}{\frontsizes%
\begin{tikzpicture}[x=5.2cm,y=2.0cm,>=Stealth]
\begin{scope}
\clip (0,-1) rectangle (1,1);
\foreach \a/\b in {0.04/0.08,0.16/0.18,0.26/0.31,0.40/0.42,0.51/0.54,0.63/0.68,0.76/0.78,0.88/0.93}{\fill[blue!28] (\a+1,-1)--(\b+1,-1)--(\b-1,1)--(\a-1,1)--cycle;}
\end{scope}
\draw[black!30] (0,0)--(1,0);
\draw[orange!80!black,thick,fill=orange!35,fill opacity=0.35] (0.30,-0.36) rectangle (0.78,0.16);
\node[font=\footnotesize] at (0.54,-0.10) {$A\times B$};
\draw[dashed,black!70] (0,0.60)--(1,0.60);
\foreach \a/\b in {0.03/0.08,0.16/0.18,0.28/0.33}{\draw[blue!60!black,line width=1.6pt] (\a,0.60)--(\b,0.60);}
\node[font=\footnotesize,anchor=west] at (1.015,0.60) {$t$};
\draw[black!60] (0,-1) rectangle (1,1);
\foreach \a/\b in {0.04/0.08,0.16/0.18,0.26/0.31,0.40/0.42,0.51/0.54,0.63/0.68,0.76/0.78,0.88/0.93}{\draw[blue!60!black,line width=1.6pt] (\a,-1.10)--(\b,-1.10);}
\node[font=\footnotesize,blue!55!black,anchor=west] at (1.015,-1.10) {$Y$};
\draw[orange!80!black,line width=1.6pt] (0.30,-1.24)--(0.78,-1.24); \node[font=\footnotesize,orange!70!black,anchor=west] at (0.80,-1.25) {$A$};
\draw[orange!80!black,line width=1.6pt] (-0.03,-0.36)--(-0.03,0.16); \node[font=\footnotesize,orange!70!black,anchor=east] at (-0.045,-0.10) {$B$};
\node[font=\footnotesize,anchor=east] at (-0.03,0.96) {$\abs I$}; \node[font=\footnotesize,anchor=east] at (-0.03,-0.96) {$-\abs I$};
\node[font=\footnotesize] at (0.5,-1.50) {the points $y\in I$};
\node[font=\footnotesize,rotate=90] at (-0.21,0) {the translations $t$};
\begin{scope}[shift={(1.17,0)}]
\fill[blue!28] (0,0.80) rectangle (0.07,0.94);
\node[anchor=west,font=\footnotesize] at (0.10,0.87) {the set $\{(y,t):\ y+t\in Y\}$};
\draw[dashed,black!70] (0,0.50)--(0.07,0.50); \draw[blue!60!black,line width=1.6pt] (0.015,0.50)--(0.055,0.50);
\node[anchor=west,font=\footnotesize,align=left] at (0.10,0.43) {its section at the height $t$: the translate $Y-t$\\ (at $t=0$, the set $Y$ itself)};
\draw[orange!80!black,thick,fill=orange!35,fill opacity=0.35] (0,-0.12) rectangle (0.07,0.02);
\node[anchor=west,font=\footnotesize,align=left] at (0.10,-0.12) {a set $A\subset I$ of points, a set $B$ of translations,\\ each of measure at least $e^{-\kappa}\abs I$};
\node[anchor=west,font=\footnotesize] at (0,-0.72) {the test: $\ \displaystyle\frac{\text{area of the shaded part of }A\times B}{\abs A\,\abs B}\;\le\;8d$};
\end{scope}
\end{tikzpicture}%
}
\caption{The test of uniformity \eqref{eq:unitest}, in the plane of the points $y$ and of the translations $t$.}\label{fig:twopoint}
\end{figure}
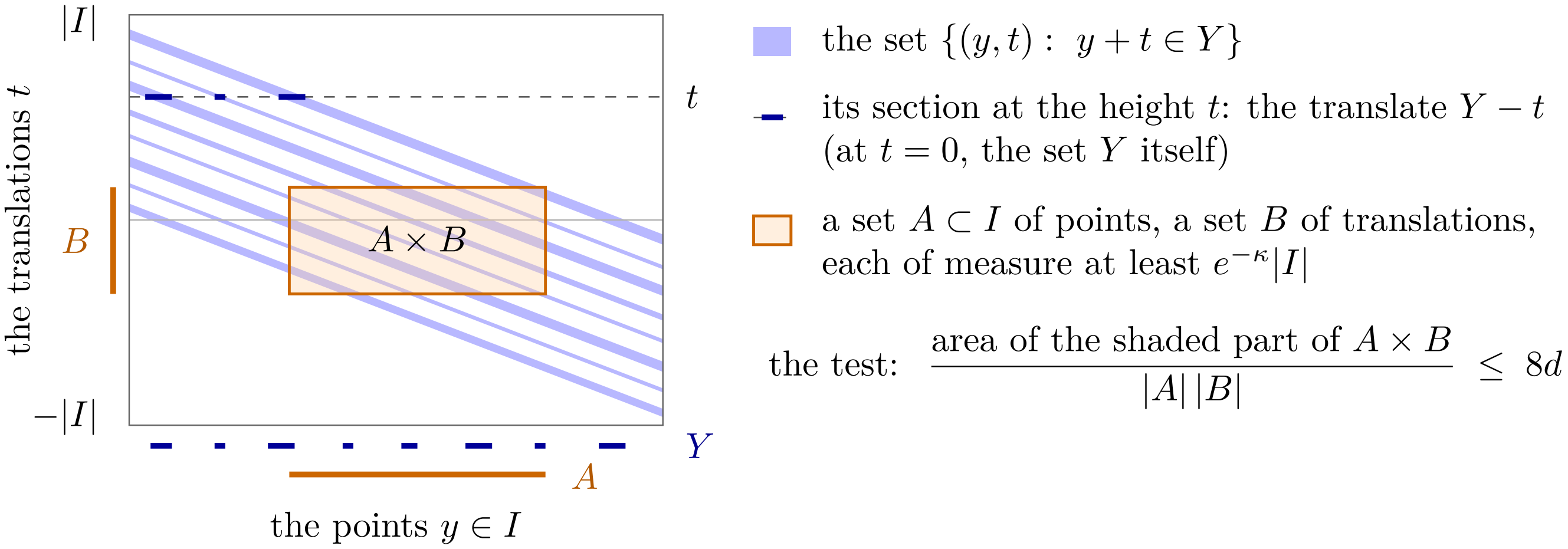

\noindent\emph{This is the test of \S\ref{ss:spread}:} the left side of \eqref{eq:unitest} is the proportion of $A$ that a translate $Y-t$ covers, averaged over $t\in B$. The level $\kappa$ says how small the two sets may be; the factor $8$ is room for Proposition~\ref{prop:sparse}. In the plane of the points $y$ and of the translations $t$, shade the set $\{(y,t):\,y+t\in Y\}$, whose section at the height $t$ is the translate $Y-t$: \emph{$Y$ is uniform at $(d,\kappa)$ when the shaded set covers at most the proportion $8d$ of every product $A\times B$ whose two sides are not too small} (Figure~\ref{fig:twopoint}).

\smallskip\noindent\emph{Three properties.} Let $Y$ be uniform at $(d,\kappa)$ on $I$.
\begin{enumerate}[label=(\roman*),leftmargin=2.2em,itemsep=1pt,topsep=2pt]
\item \emph{Subsets, and lower levels.} Subsets of $Y$ are uniform at $(d,\kappa)$ on $I$: the left side of \eqref{eq:unitest} does not increase. So is $Y$ at every lower level $\kappa'\ge1+\log(1/d)$, which admits fewer sets in \eqref{eq:admissible}.
\item \emph{The density is at most $16d$:} the test with $A=I$ and $B=[-\abs I,\abs I]$ gives $\abs Y\le16\,d\,\abs I$. Conversely, a set with $\abs Y=d\,\abs I$ and no arithmetic structure, \eqref{eq:nostructure} with $\eta\le e^{-\kappa}$, is uniform at $(d,\kappa)$ (\S\ref{ss:spread}); the density alone does not decide, as the archetype (b) below shows.
\item \emph{The form in which uniformity is used: from sets to weights.} For all nonnegative functions $f$ supported on $I$ and $g$ supported on $[-\abs I,\abs I]$,
\begin{equation}\label{eq:uniformfun}
\int_Yf*g\ \le\ 8d\int f*g+3\,e^{-\kappa/2}\,\abs I\,\norm f_2\norm g_2 :
\end{equation}
\emph{a function $f*g$ places on $Y$ at most the proportion $8d$ of its mass,} up to the last term. This is the layer cake formula: with $A_\lambda:=\{f>\lambda\}$ and $B_\mu:=\{g>\mu\}$, the left side is the integral over $\lambda,\mu>0$ of the measure of $\{(y,t)\in A_\lambda\times B_\mu:\ y+t\in Y\}$, which is at most $8d\,\abs{A_\lambda}\abs{B_\mu}$ when both sets satisfy \eqref{eq:admissible}. The sets $A_\lambda$ that do not are nested: they lie in one set $A_*$ with $\abs{A_*}\le e^{-\kappa}\abs I$, and contribute at most $\int_{A_*}\!f\cdot\int g\le(e^{-\kappa}\abs I)^{1/2}\norm f_2\,(2\abs I)^{1/2}\norm g_2$; likewise for the sets $B_\mu$.
\end{enumerate}

\begin{figure}[!ht]
\centering
\resizebox{\textwidth}{!}{\frontsizes%
\begin{tikzpicture}[x=5.0cm,y=3.1cm,>=Stealth]
\begin{scope}
\begin{scope}
\clip (0,-0.5) rectangle (1,0.5);
\fill[blue!28] (0.30+0.5,-0.5)--(0.70+0.5,-0.5)--(0.70-0.5,0.5)--(0.30-0.5,0.5)--cycle;
\end{scope}
\draw[black!30] (0,0)--(1,0);
\draw[orange!80!black,thick,fill=orange!45,fill opacity=0.55] (0.30,0) rectangle (0.50,0.20);
\node[font=\footnotesize] at (0.40,0.075) {$A\times B$};
\draw[dashed,black!70] (0,0.165)--(1,0.165);
\draw[blue!60!black,line width=1.6pt] (0.135,0.165)--(0.535,0.165);
\node[font=\footnotesize,blue!55!black,anchor=west] at (1.015,0.165) {$Y-t$};
\draw[black!60] (0,-0.5) rectangle (1,0.5);
\draw[blue!60!black,line width=1.6pt] (0.30,-0.555)--(0.70,-0.555); \node[font=\footnotesize,blue!55!black,anchor=west] at (0.71,-0.555) {$Y$};
\draw[orange!80!black,line width=1.6pt] (0.30,-0.625)--(0.50,-0.625); \node[font=\footnotesize,orange!70!black,anchor=west] at (0.51,-0.632) {$A$};
\draw[orange!80!black,line width=1.6pt] (-0.03,0)--(-0.03,0.20); \node[font=\footnotesize,orange!70!black,anchor=east] at (-0.045,0.10) {$B$};
\node[font=\footnotesize,anchor=east] at (-0.03,0.47) {$\abs I/2$}; \node[font=\footnotesize,anchor=east] at (-0.03,-0.47) {$-\abs I/2$};
\node[font=\footnotesize,rotate=90] at (-0.27,0) {the translations $t$};
\node[font=\footnotesize] at (0.5,-0.745) {the points $y\in I$};
\node[font=\small] at (0.5,0.59) {(a) an interval};
\end{scope}
\begin{scope}[xshift=7.6cm]
\begin{scope}
\clip (0,-0.5) rectangle (1,0.5);
\foreach \j in {0,1,2,3,4}{\fill[blue!28] (0.2*\j+0.03+0.5,-0.5)--(0.2*\j+0.13+0.5,-0.5)--(0.2*\j+0.13-0.5,0.5)--(0.2*\j+0.03-0.5,0.5)--cycle;}
\foreach \j in {2,3}{\foreach \m in {-1,0,1}{\fill[orange!85!black,fill opacity=0.85] (0.2*\j+0.03,0.2*\m) rectangle (0.2*\j+0.08,0.2*\m+0.05);}}
\end{scope}
\draw[black!30] (0,0)--(1,0);
\draw[dashed,black!70] (0,0.225)--(1,0.225);
\foreach \j in {1,2,3,4}{\draw[blue!60!black,line width=1.6pt] (0.2*\j-0.195,0.225)--(0.2*\j-0.095,0.225);}
\node[font=\footnotesize,blue!55!black,anchor=west] at (1.015,0.225) {$Y-t$};
\draw[black!60] (0,-0.5) rectangle (1,0.5);
\foreach \j in {0,1,2,3,4}{\draw[blue!60!black,line width=1.6pt] (0.2*\j+0.03,-0.555)--(0.2*\j+0.13,-0.555);}
\node[font=\footnotesize,blue!55!black,anchor=west] at (0.94,-0.555) {$Y$};
\foreach \j in {2,3}{\draw[orange!80!black,line width=1.6pt] (0.2*\j+0.03,-0.625)--(0.2*\j+0.08,-0.625);}
\node[font=\footnotesize,orange!70!black,anchor=west] at (0.69,-0.632) {$A$};
\foreach \m in {-1,0,1}{\draw[orange!80!black,line width=1.6pt] (-0.03,0.2*\m)--(-0.03,0.2*\m+0.05);}
\node[font=\footnotesize,orange!70!black,anchor=east] at (-0.045,0.025) {$B$};
\draw[<->,black!55] (0.23,-0.69)--(0.43,-0.69); \node[font=\footnotesize,black!70] at (0.33,-0.745) {$p$};
\node[font=\footnotesize] at (0.76,-0.745) {the points $y\in I$};
\node[font=\small] at (0.5,0.59) {(b) equally spaced short intervals};
\end{scope}
\end{tikzpicture}%
}
\caption{The two archetypes of a set that is not uniform, in the plane of Figure~\ref{fig:twopoint} (for $\abs t\le\abs I/2$): every translate $Y-t$, $t\in B$, covers $A$, so that $A\times B$ is shaded entirely. (Schematic: not to scale.)}\label{fig:archetypes}
\end{figure}
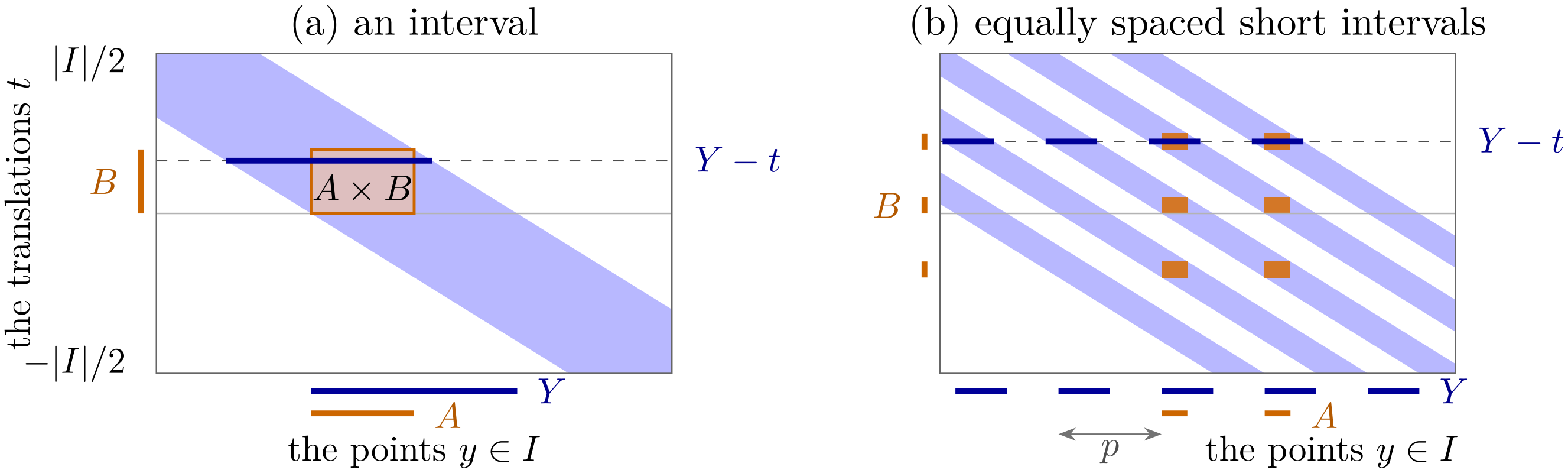

\smallskip\noindent\emph{The two archetypes of a set that is not uniform} --- the two sparse sets of Figure~\ref{fig:dictionary}. In each a product $A\times B$ is shaded entirely, so that the left side of \eqref{eq:unitest} equals one: the test fails for every $d<\frac18$.
\begin{enumerate}[label=(\alph*),leftmargin=2.2em,itemsep=1pt,topsep=2pt]
\item \emph{An interval $Y$ of length $2d\abs I$:} with $A$ its left half and $B=[0,d\abs I]$, every translate $Y-t$, $t\in B$, covers $A$. The frequency fiber above $I$ does not see this --- there the energy of the interval is dispersed among about $1/d$ wave packets --- yet its concentrated energy is about $d^{3/2}\abs I$, far above the $d^2\abs I$ of a uniform set of the same measure.
\item \emph{A union $Y$ of equally spaced short intervals,} of length $2dp$ and spacing $p$, across the cell: the translations near the multiples of the spacing bring it back onto itself. In frequency, this is a heavy wave packet at a nonzero frequency. Figure~\ref{fig:archetypes} shows the two products $A\times B$.
\end{enumerate}

\noindent In both, the set has a regularity that many translations respect; in (a) these translations form an interval, in (b) a thin set. By Proposition~\ref{prop:sparse} this is the only way in which the test can fail.

\subsection{Uniform sets are small in the fourth power}\label{ss:fourthsmall}
\noindent The count of Section~\ref{sec:count} asks for a small concentrated energy; \eqref{eq:openq}, which dictated the test, gives it.

\begin{lemma}[Uniform sets are small in the fourth power]\label{lem:fourth}
Let $Y\subset I$ be uniform at $(d,\kappa)$ on $I$, with $\kappa\ge6\log(2/d)$. Then
\begin{equation}\label{eq:fourth}
\cC_I(u)\ \le\ 12\,d\;\cE_I(u)\qquad\text{for every function $u$ supported on }Y .
\end{equation}
\end{lemma}

\begin{proof}
The fourth power is monotone, $q(u)=\norm{u*u}_2^2\le q(\abs u)$; by this and by homogeneity let $u\ge0$ and $\norm u_2=1$. We use \eqref{eq:openq}, and then the test, in the form \eqref{eq:uniformfun}, for the pair $f:=u$, $g:=c^2$. Here $\int c^2=q(u)$, and $\norm{c^2}_2\le q(u)^{1/2}$ because $c\le1$; so
\[
q(u)^2\ \le\ \norm u_1\int_Yu*c^2\ \le\ 8\,d\,\norm u_1^2\,q(u)+3\,e^{-\kappa/2}\,\abs I\,\norm u_1\,q(u)^{1/2} .
\]
And $\norm u_1^2\le\abs Y\le16\,d\,\abs I$, by the Cauchy--Schwarz inequality and (ii) of \S\ref{ss:uniformdef}. \emph{The test has been used twice, for the density of\/ $Y$ and for the pair $(u,c^2)$, each time with the gain $d$.} As $q(u)=\abs I\,\cC_I(u)^2$ and $e^{-\kappa/2}\le d^3/8$, we obtain
\[
\cC_I(u)^3\ \le\ 128\,d^2\,\cC_I(u)+4\,d^3 ,\qquad\text{which forces}\qquad\cC_I(u)\le12\,d .\qedhere
\]
\end{proof}

\smallskip\noindent\emph{A first theorem.} The count and Lemma~\ref{lem:fourth} already pass the barrier, for uniform inputs.

\begin{corollary}[Uniform inputs]\label{cor:uniform}
Let $\abs{f_i}\le\one_{E_i}$ and $h\in L^2\cap L^\infty$, and suppose that $E_i\cap I$ is uniform at $(\Delta_i,\kappa)$ on every cell $I$ of the shortest length $s_0$, where $\kappa\ge6\log(2/\Delta_i)$, $i=1,2$. Then
\begin{equation}\label{eq:uniforminputs}
\abs{\Lambda(f_1,f_2,h)}\ \le\ C\,\norm h_2\prod_{i=1,2}\big(\Delta_i^3\,m_i\big)^{1/4}\Big(1+\log\frac1{\Delta_i}\Big) ;
\end{equation}
for $\Delta_i\approx m_i$ this is, up to logarithms, the full product $\mm$.
\end{corollary}

\begin{proof}
There is one label, and its cells are the intervals of length $s_0$: no tri-tile is shorter, so that \eqref{eq:cells} holds. By \eqref{eq:fourth} and (ii) of \S\ref{ss:uniformdef}, on each cell $\cC_I(f_i)\le C\Delta_i\,\abs{E_i\cap I}\le C\Delta_i^2\abs I$. So $f_i$ has the three numbers $\cE_i\le m_i$, $\cC_i\le C\Delta_i\,m_i$ and $\delta_i\le C\Delta_i^2$; insert them in \eqref{eq:count}, for each class of tri-tiles \eqref{eq:model}.
\end{proof}

\noindent\emph{For uniform inputs Rank~I suffices, once its trees are counted by the fourth power; and one length of cells, the shortest, serves all the scales.} An example is the set of \S\ref{ss:dictates} that the classical count misjudges, at scales much longer than its grain. But an arbitrary input need not be uniform on the shortest cells, at a density near its own. What is it then?

\subsection{Sparse pieces}\label{ss:sparse}
\noindent\emph{The aim.} For the localizing pair it is not enough to know that a set fails the test: we need its \emph{structure}. The archetypes show what to look for: a piece of the set that many translations keep inside a set of comparable measure. \emph{Which translations?} Those of the localizing pair: it lives on the differences $B-B$ of a set $B$ and is centered at one of them (\S\ref{ss:secondpair}), so it moves the piece by differences of two differences. We therefore write $2B-2B:=(B-B)-(B-B)=\{b_1+b_2-b_3-b_4:\ b_j\in B\}$.

\begin{definition}[Sparse pieces]\label{def:sparse}
Let $I$ be an interval and $0<d\le1$. A \emph{sparse piece of the density $d$ in $I$} is a set $S\subset I$ of positive measure together with a compact set $B_S\subset[0,\abs I]$ of positive measure, its \emph{translations}, such that its \emph{hull}, the set that it sweeps out under them,\footnote{A measurable set is a Borel set up to a null set, which changes no test and is left in the uniform part. So we may assume that all the sets are Borel sets; the hulls, continuous images of Borel sets, are then analytic sets, hence measurable.}
\begin{equation}\label{eq:hull}
D_S\;:=\;S-(2B_S-2B_S)\;=\bigcup_{b\,\in\,2B_S-2B_S}(S-b) ,
\end{equation}
lies in $2I$ and has measure at most $\abs S/d$. Its \emph{thinness} is the number $\log\big(\abs I/\min(\abs S,\abs{B_S})\big)$.
\end{definition}

\begin{figure}[!ht]
\centering
\resizebox{\textwidth}{!}{\frontsizes%
\begin{tikzpicture}[x=1cm,y=1.3cm,>=Stealth]
\begin{scope}
\draw[black!55] (-0.2,0)--(5.6,0);
\fill[black!12] (0.7,-0.28) rectangle (4.7,0.28); \draw[black!45] (0.7,-0.28) rectangle (4.7,0.28);
\fill[blue!60!black] (1.7,-0.14) rectangle (3.7,0.14);
\draw[orange!85!black,thick,dashed] (2.1,-0.21) rectangle (4.1,0.21);
\node[font=\footnotesize,blue!55!black] at (2.0,0.52) {$S$};
\node[font=\footnotesize,black!70] at (0.95,0.52) {$D_S$};
\node[font=\footnotesize,orange!70!black] at (4.05,0.52) {$S-b$};
\draw[->,black!55] (0.7,-1.02)--(3.4,-1.02); \node[font=\footnotesize,black!70,anchor=west] at (3.45,-1.02) {translations};
\draw[orange!85!black,line width=2.2pt] (0.7,-1.02)--(1.2,-1.02);
\draw[black!55] (0.7,-0.94)--(0.7,-1.10); \node[font=\footnotesize,black!70] at (0.7,-1.30) {$0$};
\node[font=\footnotesize,orange!70!black,anchor=west] at (1.05,-0.74) {$B_S=[0,\abs S/4]$};
\node[font=\small] at (0.1,0.52) {(a)};
\end{scope}
\begin{scope}[xshift=7.1cm]
\draw[black!55] (-0.2,0)--(8.1,0);
\foreach \k in {0,...,9}{\fill[black!12] (0.79*\k+0.05,-0.28) rectangle (0.79*\k+0.53,0.28); \draw[black!45] (0.79*\k+0.05,-0.28) rectangle (0.79*\k+0.53,0.28);}
\foreach \k in {2,...,7}{\fill[blue!60!black] (0.79*\k+0.17,-0.14) rectangle (0.79*\k+0.41,0.14);}
\foreach \k in {3,...,8}{\draw[orange!85!black,thick,dashed] (0.79*\k+0.24,-0.21) rectangle (0.79*\k+0.48,0.21);}
\node[font=\footnotesize,blue!55!black] at (1.87,0.52) {$S$};
\node[font=\footnotesize,black!70] at (0.4,0.52) {$D_S$};
\node[font=\footnotesize,orange!70!black] at (6.75,0.52) {$S-b$};
\draw[->,black!55] (0.17,-1.02)--(4.3,-1.02); \node[font=\footnotesize,black!70,anchor=west] at (4.35,-1.02) {translations};
\foreach \m in {0,1}{\draw[orange!85!black,line width=2.6pt] (0.79*\m+0.17,-1.02)--(0.79*\m+0.26,-1.02);}
\draw[black!55] (0.17,-0.94)--(0.17,-1.10); \node[font=\footnotesize,black!70] at (0.17,-1.30) {$0$};
\node[font=\footnotesize,orange!70!black,anchor=west] at (0.45,-0.74) {$B_S$: near the multiples of the spacing; thin};
\node[font=\small] at (-0.45,0.52) {(b)};
\end{scope}
\end{tikzpicture}%
}
\caption{A sparse piece $S$ (dark), its translations $B_S$, a translate $S-b$ with $b\in2B_S-2B_S$ (dashed), and the hull $D_S$ that these translates sweep out (light), in the two archetypes.}\label{fig:sparse}
\end{figure}
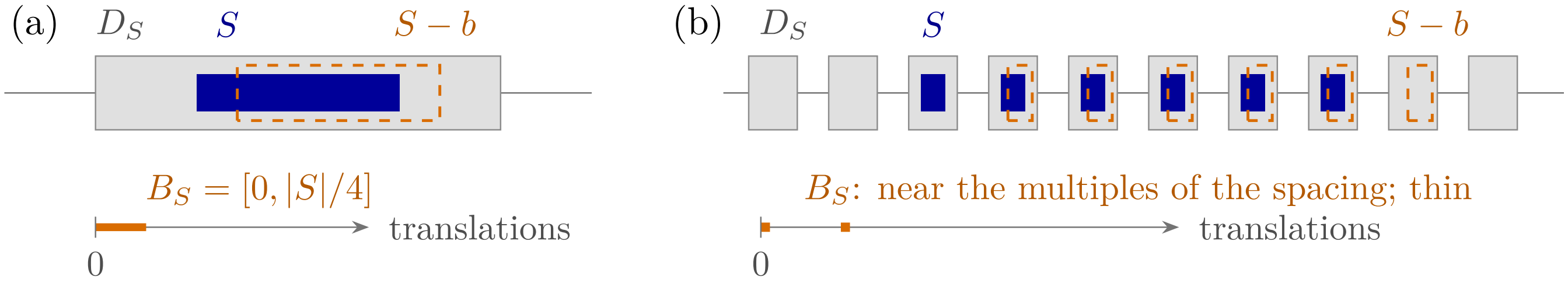

\noindent\emph{How to read the definition} (Figure~\ref{fig:sparse}).

\begin{itemize}[leftmargin=1.6em,itemsep=1pt,topsep=2pt]
\item \emph{What the hull is.} The translations move the piece, in general out of $S$ and out of the set in which it was found. The hull collects all its translates, and in it the piece still has density at least $d$. \emph{It is to the piece what the double is to an interval.}
\item \emph{Why it is needed.} The localizing pair of Section~\ref{sec:pair} lives on $2B_S-2B_S$ and is translated by $a$; it meets the piece only if $a\in D_S$. So \emph{the hull is the set over which the translation of the localizing pair ranges}; and the hulls of disjoint pieces of $Y$ are small, of total measure at most $\abs Y/d$.
\item \emph{What the thinness measures:} how small the piece and its set of translations are. They may be very small, but only this logarithm will enter the proof.
\end{itemize}

\begin{proposition}[The structure theorem; proved in Appendix~\ref{app:sparse}]\label{prop:sparse}
Let $I$ be an interval, $0<d\le1$ and $\kappa\ge1+\log(1/d)$. Every measurable set $Y\subset I$ is the disjoint union of a set that is uniform at $(d,\kappa)$ on $I$ and of finitely many sparse pieces of the density $d$ in $I$, whose thinness is at most $C\kappa^8$.
\end{proposition}

\noindent\emph{In the running example} (Figure~\ref{fig:clusters}), for $d$ well below $\mu$, the clusters themselves are such pieces: their translations fill the interval $[0,L/4]$, and their hulls lie in their intervals, doubled.

\smallskip\noindent\emph{The idea of the proof.} A failure of the test is an excess \emph{on average}: for one product $A\times B$ the translates of\/ $Y$ cover more than the proportion $8d$ of $A$. Read on several translations at once, this small proportion becomes a proportion close to one; and an average that is close to one on a set of points is little changed by many translations. \emph{These take the place of the short translations of an interval:} the piece is the part of\/ $Y$ on which such an average is high, and its hull lies where the average is only slightly lower.

\smallskip\noindent\textbf{Where we stand.} Key Heuristic~\ref{kh:dich} is a theorem, given the Appendix: on a uniform set the concentrated energy is at most about $d$ times the energy.\leads{What is to be done with a sparse piece? (Section~\ref{sec:pair})}
\section{Using concentration: one localizing pair for a block of scales}\label{sec:pair}

\begin{goal}
\textbf{The heuristic} (Key Heuristic~\ref{kh:pair}, \S\ref{ss:second}): \emph{the localizing pair imposes the time correlation on the inputs.} For \emph{every} bounded $W\ge0$ of bounded support, with $W_a:=W(\cdot-a)$, the identity \eqref{eq:pair} inserts the pair $(W_{a_1},W_{a_2})$ and localizes the inputs without separating them. \emph{Which $W$?}

\textbf{Proved here.}
\begin{itemize}[leftmargin=1.5em,itemsep=0pt,topsep=2pt]
\item \emph{What is asked of $W$, and why} (\S\ref{ss:asked}): three properties \textup{(W1)--(W3)}, one for each gain of \S\ref{ss:second}; the indicator function of an interval of translations has them --- the model.
\item \emph{The difficulty} (\S\ref{ss:thin}): the translations of a sparse piece may form a thin set, with no interval of the length that the model needs.
\item \emph{The new concept} (\S\ref{ss:theta}): the \emph{relative fourth power} $\theta_s$ of the translations, which measures how thin they are, seen from a cell of length $s$.
\item \emph{The result} (\S\ref{ss:blocks}, \S\ref{ss:secondpair}): one $W$ for each \emph{block} of scales, on which $\theta_s$ does not double. It is built from an extremal function, which \emph{reproduces itself} (Lemma~\ref{lem:extremal}); so \emph{a thin set of translations serves as well as an interval} (Proposition~\ref{prop:pair}).
\end{itemize}
\end{goal}

\subsection{What is asked of the localizing pair, and why}\label{ss:asked}
\noindent\emph{The setting} (constructed in Section~\ref{sec:stopping}). Two inputs $f_1,f_2$ and a dual function $h$, all bounded by one.
\begin{itemize}[leftmargin=1.6em,itemsep=1pt,topsep=2pt]
\item \emph{The pieces:} the input $f_i$ is read on a sparse piece $S_i$, found on a cell of length $\rho_i$, with its translations $B_i\subset[0,\rho_i]$, its hull $D_i$ and a thinness of at most $A$, where $A\ge1$.
\item \emph{The uniform sets inside them,} at a higher density $\Delta_i$: on each cell $I$ of length at most $\rho_i$ the tri-tiles read $f_i$ on a set $Y\subset S_i\cap I$ that is uniform at $(\Delta_i,\kappa)$ on $I$.
\end{itemize}

\smallskip\noindent\emph{How $W$ is used.} We recall the identity: for all $x$ and $\tau$,
\begin{equation*}
q(W)\,J_\tau(f_1,f_2)(x)=\iint J_\tau\big(f_1W_{a_1},\,f_2W_{a_2}\big)(x)\;J_0(W_{a_1},W_{a_2})(x)\,da_1\,da_2 .\tag{\ref{eq:pair}}
\end{equation*}
Each pair of translations $(a_1,a_2)$ gives a form of Rank~I for $f_1W_{a_1}$, $f_2W_{a_2}$ and $h\,J_0(W_{a_1},W_{a_2})$: at most the norm of the third function times the total counts of trees $X$ of the first two (Corollary~\ref{cor:count}). So, schematically (cf.\ Proposition~\ref{prop:block}), the forms of the scales that $W$ serves are at most
\begin{equation}\label{eq:useW}
\frac C{q(W)}\iint\norm{h\,J_0(W_{a_1},W_{a_2})}_2\,X\big(f_1W_{a_1}\big)\,X\big(f_2W_{a_2}\big)\,da_1\,da_2 ,\quad\ \ X(u)\lesssim\big(\cC\,\delta\big)^{1/4}\Big(1+\log_+\frac\cE\cC\Big) ;
\end{equation}
the count of trees knows an input $u$, read on disjoint cells, through its three numbers \eqref{eq:three}. \emph{Each part of \eqref{eq:useW} asks one property of $W$:} the integral over the translations; the normalization, together with the norm of the dual function; the total counts of trees of the two inputs. These are the properties that the gains \textup{(1)}, \textup{(2)}, \textup{(3)} of \S\ref{ss:second} ask, in this order, now made exact:

\begin{leitbox}{What is asked: a function $W\ge0$, a length $T$ and a positive measure $\nu$ on $\R$ such that}
\begin{enumerate}[label=\textup{(W\arabic*)},leftmargin=3.1em,itemsep=3pt,topsep=1pt]
\item \emph{$W$ lives on the translations of both pieces:} $W=0$ off $2B_i-2B_i$, for $i=1,2$.\\
\emph{Why --- gain \textup{(1)}, the integral:} $f_iW_a\ne0$ forces $a\in S_i-(2B_i-2B_i)=D_i$, so \emph{the translations range over the hulls}, which are small.
\item \emph{$W$ has the length and the fourth power of an interval of length $T$:} $W=0$ off $[-T,T]$, and $q(W)=T^3$.\\
\emph{Why --- gain \textup{(2)}, the normalization and the dual function:} $f_iW_{a_i}$ lives within $T$ of $a_i$, and $J_0(W_{a_1},W_{a_2})$ within $T$ of $\frac{a_1+a_2}2$, so \emph{the three spatial locations are tied at the scale $T$}; and $\norm{h\,J_0(W_{a_1},W_{a_2})}_2\le q(W)^{1/2}\norm h_\infty$ for every $W$, by \eqref{eq:third}, which together with the factor $1/q(W)$ is $T^{-3/2}\norm h_\infty$.
\item \emph{$W$ keeps the localized inputs uniform:} with $\nu_a(Y):=\nu(Y-a)$,
\begin{equation}\label{eq:pairest}
\cC_I\big(W_a\one_Y\big)\le d\,\nu_a(Y)\qquad\text{and}\qquad\nu_a(Y)\lesssim d\,\abs I
\end{equation}
for every $a\in\R$ and every set $Y$ that is uniform at $(d,\kappa)$, at a high enough level $\kappa$, on an interval $I$ whose length is a scale that $W$ serves.\\
\emph{Why --- gain \textup{(3)}, the two inputs:} for $W=1$ and $\nu$ a multiple of the Lebesgue measure these are the two facts of Section~\ref{sec:uniform} about a uniform set, $\cC_I(\one_Y)\lesssim d\,\abs Y$ and $\abs Y\le16\,d\,\abs I$, on which the count rests; \eqref{eq:pairest} asks that they survive the multiplication by $W_a$.
\end{enumerate}
\end{leitbox}

\noindent\emph{The model: an interval of translations.} If $[0,T]\subset2B_i-2B_i$ for $i=1,2$, then $W:=(\tfrac32)^{1/4}\,\one_{[0,T]}$ and $\nu(Y):=C\,\abs{Y\cap[0,T]}$ have the three properties at every scale $s\le T$: $q(\one_{[0,T]})=\frac23T^3$, and \eqref{eq:pairest} is Lemma~\ref{lem:fourth} for $W_a\one_Y$, with $\abs Y\le16\,d\,\abs I$. \emph{Here $\nu$ is, up to a constant, the energy of $W$.}

\smallskip\noindent\emph{What the three properties give: the numerology of \S\ref{ss:return}, exactly} (Proposition~\ref{prop:block}). The localized input $f_iW_a$ has the numbers $\cC\lesssim\Delta_i^2\,T$ and $\delta\lesssim\Delta_i^2$ of a uniform set of the density $\Delta_i$ in an interval of length $T$, so that $X(f_iW_a)\lesssim\Delta_i\,T^{1/4}$ up to a logarithm. One pair of translations contributes $\Delta_1\Delta_2/T$ to \eqref{eq:useW}, as in \eqref{eq:numerology}, and the integral in $a_2$, within about $T$ of $a_1$, absorbs the factor $\frac1T$: \emph{the normalization is returned, and the product of the densities is left, on the hulls of the two pieces.}

\subsection{The difficulty: a thin set of translations}\label{ss:thin}
\noindent\emph{The model needs an interval of translations as long as the scale $T$, and a sparse piece need not have one.} In the archetype (b) of \S\ref{ss:uniformdef} --- intervals of length $\ell$ at the spacing $p$ --- its translations lie within about $\ell$ of the multiples of $p$ (Figure~\ref{fig:sparse}(b)): a \emph{thin set}. On such a set the three properties pull against one another:
\begin{itemize}[leftmargin=1.6em,itemsep=1pt,topsep=2pt]
\item by \textup{(W1)}, $W$ lives, within $T$ of zero, on a set of measure $\tau\,T$ with $\tau$ much smaller than one;
\item by \textup{(W2)}, it still has the fourth power of an interval of length $T$, which forces a large energy: $q(W)\le\tau\,T\,\norm W_2^4$ by the inequalities of Young and H\"older, hence $\norm W_2^2\ge\tau^{-1/2}\,T$;
\item by \textup{(W3)}, the count must not see this energy --- and the measure $\nu=C\,W^2dy$ of the model, whose mass is now far above $T$, fails the second estimate of \eqref{eq:pairest}.
\end{itemize}
\emph{The way out lies in the thinness itself:} on a cell from which the translations look thin, what lives on them has a small fourth power for its energy, and this gain cancels the large energy. We first find the functions that live on the translations, then measure their gain (\S\ref{ss:theta}), and the scales at which it cancels the energy (\S\ref{ss:blocks}).

\smallskip\noindent\emph{The functions that live on the translations: the overlap.} One function $W$ multiplies both inputs, so it is sought on the differences common to $B_1$ and $B_2$; recentered, it will satisfy \textup{(W1)}. To vanish outside them is not enough: the gain of a uniform set comes from the test \eqref{eq:uniformfun}, and the test must survive the multiplication by $W$. The \emph{overlap} of a compact set $B$ of positive measure is
\begin{equation}\label{eq:overlap}
\beta_B(x):=\frac{\abs{B\cap(B-x)}}{\abs B}=\frac1{\abs B}\int\one_B(b)\,\one_B(b+x)\,db ,
\end{equation}
the proportion of the translations $b\in B$ with $b+x\in B$. It is continuous and even, $0\le\beta_B\le1=\beta_B(0)$, and $\beta_B(x)>0$ only if $x\in B-B$: \emph{the overlap lives on the differences of the translations.} For an interval $B=[0,b]$ it is $(1-\abs x/b)_+$; for the thin set of the archetype (b) it is again thin (Figure~\ref{fig:overlap} in \S\ref{ss:theta}). \emph{The overlap of the pair of pieces} is the product
\begin{equation}\label{eq:B}
\beta:=\beta_{B_1}\,\beta_{B_2},\qquad\text{and}\qquad\beta^a:=\beta(\cdot-a)\quad(a\in\R) ;
\end{equation}
if only one of the two inputs is read on a sparse piece, $\beta$ is the overlap of the translations of that piece. With $\rho:=\min(\rho_1,\rho_2)$, or the length of the cell of the only piece, $\beta$ lives on the common differences, a subset of $[-\rho,\rho]$. It has two properties.
\begin{itemize}[leftmargin=1.6em,itemsep=2pt,topsep=2pt]
\item \emph{The common differences are many:} as $\abs{B_i}\ge e^{-A}\rho_i$,
\begin{equation}\label{eq:massbeta}
\int\beta\;=\;\frac{\norm{\one_{B_1}*\one_{B_2}}_2^2}{\abs{B_1}\,\abs{B_2}}\;\ge\;\frac{\abs{B_1}\,\abs{B_2}}{\rho_1+\rho_2}\;\ge\;\tfrac12\,e^{-2A}\rho .
\end{equation}
The equality is Plancherel's theorem, as $\abs{B_i}\,\beta_{B_i}$ has the Fourier transform $\abs{\wh{\one_{B_i}}}^2$; then use the Cauchy--Schwarz inequality for $\one_{B_1}*\one_{B_2}$, which has the integral $\abs{B_1}\abs{B_2}$ and lives on an interval of length $\rho_1+\rho_2$. (For one sparse piece, $\int\beta=\abs B$.)
\item \emph{The test survives.} The overlap is an average of products, with one factor for each variable of a convolution: by the substitution $b=a+z-t$ in \eqref{eq:overlap}, for all $f,g\ge0$,
\[
\beta_B(\cdot-a)\cdot(f*g)=\frac1{\abs B}\int f_z*g_z\,dz,\qquad f_z:=f\,\one_B(\cdot+z),\quad g_z:=g\,\one_B(a+z-\cdot) .
\]
So \emph{under the weight $\beta_B(\cdot-a)$ a function $f*g$ is again a superposition of functions $f*g$,} and hence also under $\beta^a$, the product of two such weights: expand one overlap, and then the other in each term. Apply \eqref{eq:uniformfun} to each of the resulting functions, with $\frac1{\abs B}\int\norm{f_z}_2\norm{g_z}_2\,dz\le\norm f_2\norm g_2$ by the Cauchy--Schwarz inequality: if $Y$ is uniform at $(d,\kappa)$ on $I$, then for all nonnegative $f$ on $I$ and $g$ on $[-\abs I,\abs I]$, and all $a\in\R$,
\begin{equation}\label{eq:weighted}
\int_Y\beta^a\,(f*g)\;\le\;8d\int\beta^a\,(f*g)+3\,e^{-\kappa/2}\,\abs I\,\norm f_2\norm g_2 .
\end{equation}
\end{itemize}
We therefore look for $W$ among the functions $\sqrt{\beta^a}\,u$, with $u$ an arbitrary function; the square root, because a Cauchy--Schwarz inequality will square the weight (Step~1 of Lemma~\ref{lem:relative}).

\subsection{The new concept: the relative fourth power of the translations}\label{ss:theta}
\noindent From here on we use two properties of the fourth power $q(v)=\int\abs{\wh v}^4=\norm{v*v}_2^2$:
\begin{enumerate}[label=\textup{(q\arabic*)},leftmargin=2.6em,itemsep=0pt,topsep=2pt]
\item \emph{it is monotone:} $q(v)\le q(V)$ if $\abs v\le V$;
\item \emph{four functions:} $\abs{\ip{v_1*v_2}{v_3*v_4}}\le\prod_{j=1}^4q(v_j)^{1/4}$ (Plancherel's theorem, H\"older's inequality).
\end{enumerate}
\noindent For the functions $\eta$ supported on an interval $J$ the bound $\cC_J(\eta)\le\cE_J(\eta)$ of \eqref{eq:mu} is nearly attained by $\one_J$: the model has, up to a constant, \emph{the largest fourth power for its energy}. A function that lives on the translations falls short of it, by a factor that measures how thin the translations are.

\begin{definition}[The relative fourth power]\label{def:theta}
Let $\beta$ be the overlap \eqref{eq:B} of the pair of pieces. The \emph{relative fourth power of the translations at the scale $s>0$} is
\begin{equation}\label{eq:theta}
\theta_s:=\sup\bigg\{\frac{\cC_J\big(\sqrt\beta\,u\big)}{\cE_J(u)}\ :\ J\subset\R\ \text{an interval of length }s,\ \ u\in L^2\ \text{supported on }J,\ \ u\ne0\bigg\} .
\end{equation}
Equivalently, as $\cC_J(v)=(q(v)/s)^{1/2}$ and $\cE_J(u)=\norm u_2^2$: $\theta_s$ is the least constant such that, for every interval $J$ of length $s$ and every function $u$ supported on $J$,
\begin{equation}\label{eq:thetaq}
q\big(\sqrt\beta\,u\big)\ \le\ \theta_s^2\;s\,\norm u_2^4 .
\end{equation}
\end{definition}
\noindent Since $J$ runs over \emph{all} the intervals of length $s$, dyadic or not, the weights $\beta^a$ give the same $\theta_s$ for every $a$. The constant $\theta_s$ has two readings:
\begin{itemize}[leftmargin=1.6em,itemsep=2pt,topsep=2pt]
\item \emph{In space, it measures how thin the translations are at the scale $s$:}
\begin{equation}\label{eq:thetabounds}
\frac1{\sqrt2}\,\sup_{\abs J=s}\ \frac1s\int_J\beta\ \ \le\ \ \theta_s\ \ \le\ \ \sup_{\abs J=s}\ \Big(\frac{\abs{J\cap\{\beta>0\}}}s\Big)^{1/2} ;
\end{equation}
$\theta_s^2$ is at most \emph{the largest proportion of an interval of length $s$ that the common differences of the translations occupy}. (Left: $u:=\sqrt\beta\,\one_J$ and $v:=\sqrt\beta\,u$ have $\norm v_1=\norm u_2^2=\int_J\beta$ and $\norm v_1^4\le2s\,q(v)$, as $v*v$ lives on an interval of length $2s$. Right: $q(v)\le\norm v_{4/3}^4\le\abs{J\cap\{\beta>0\}}\,\norm v_2^4$: Young, H\"older.)
\item \emph{In frequency, it is a forced dispersion.} As $\cC_J\approx M^{-1/2}\cE_J$ for an energy divided among $M$ wave packets \eqref{eq:mu}, the function $\sqrt\beta\,u$ is, above a cell of length $s$, no more concentrated than the energy of $u$ divided among $1/\theta_s^2$: \emph{what lives on a thin set cannot be concentrated in frequency.}
\end{itemize}
\noindent\emph{How $\theta_s$ enters the proof: through one inequality.} If $F$ is supported on an interval of length $s$, then for every $w\in L^2$ and every $a\in\R$
\begin{equation}\label{eq:thetause}
\norm{\big(\sqrt{\beta^a}\,w\big)*F}_2^2\ \le\ 2\,\theta_s\,s^{1/2}\,q(F)^{1/2}\,\norm w_2^2 :
\end{equation}
\emph{what lives on the translations meets what lives on a cell with the gain $\theta_s$.} Indeed, let $w_j$ be the parts of $w$ on consecutive intervals of length $s$. The functions $(\sqrt{\beta^a}\,w_j)*F$ live on intervals of length $2s$, at most two of which overlap; and each has a squared norm of at most $q(\sqrt{\beta^a}\,w_j)^{1/2}\,q(F)^{1/2}\le\theta_s\,s^{1/2}\norm{w_j}_2^2\;q(F)^{1/2}$, by \textup{(q2)} and \eqref{eq:thetaq}.

\begin{figure}[!ht]
\centering
\resizebox{\textwidth}{!}{\frontsizes%
\begin{tikzpicture}[>=Stealth,x=1cm,y=1cm]
\tikzset{setB/.style={line width=2.8pt,orange!85!black},
         ov/.style={fill=orange!24,draw=orange!85!black,line width=0.5pt},
         cellJ/.style={line width=1.5pt,black!80},
         base/.style={black!55,line width=0.4pt},
         res/.style={font=\small,inner sep=2.5pt,rounded corners=1.5pt,draw=black!45,fill=black!4}}
\newcommand{\cellbracket}[3]{
  \draw[cellJ] (#1,#3)--(#2,#3); \draw[cellJ] (#1,#3-0.09)--(#1,#3+0.09); \draw[cellJ] (#2,#3-0.09)--(#2,#3+0.09);
  \node[font=\scriptsize,anchor=west,inner sep=3pt] at (#2,#3-0.02) {$J$};}
\node[font=\small,anchor=west] at (-0.05,4.42) {\textbf{(a)} an interval of translations};
\node[font=\small,anchor=west] at (5.95,4.42) {\textbf{(b)} a thin set of translations: intervals of length $\ell$ at the spacing $p$};
\draw[black!30] (5.45,4.66)--(5.45,1.6);
\draw[base] (0.2,3.72)--(4.8,3.72);
\draw[setB] (2.5,3.72)--(4.8,3.72);
\node[font=\footnotesize,anchor=south east,inner sep=2pt] at (2.42,3.72) {the set $B=[0,\rho]$};
\draw[ov] (0.2,2.05)--(2.5,3.15)--(4.8,2.05)--cycle;
\draw[base] (0,2.05)--(5,2.05);
\foreach \x/\l in {0.2/{-\rho},2.5/0,4.8/\rho}{\draw[base] (\x,1.98)--(\x,2.12); \node[font=\scriptsize,anchor=north] at (\x,1.97) {$\l$};}
\node[font=\footnotesize] at (2.5,2.4) {its overlap $\beta$};
\draw[base] (6.2,3.72)--(17.2,3.72);
\foreach \j in {0,...,7}{\pgfmathsetmacro{\xx}{11.7+0.6875*\j}\draw[setB] (\xx,3.72)--(\xx+0.13,3.72);}
\node[font=\footnotesize,anchor=south east,inner sep=2pt] at (11.6,3.72) {the set $B\subset[0,\rho]$};
\draw[<->,black!75,line width=0.4pt] (13.075,3.5)--(13.7625,3.5); \node[font=\scriptsize,anchor=north,inner sep=1.5pt] at (13.42,3.5) {$p$};
\draw[black!75,line width=0.4pt] (15.2,3.63)--(15.42,3.4); \node[font=\scriptsize,anchor=west,inner sep=1pt] at (15.42,3.34) {$\ell$};
\draw[black!40,densely dashed,line width=0.4pt] (6.2,2.05)--(11.7,3.15)--(17.2,2.05);
\foreach \j in {-7,...,7}{
  \pgfmathsetmacro{\xx}{11.7+0.6875*\j}
  \pgfmathsetmacro{\hh}{1.1*(1-abs(\j)/8)}
  \draw[ov] (\xx-0.13,2.05)--(\xx,2.05+\hh)--(\xx+0.13,2.05)--cycle;}
\draw[base] (6,2.05)--(17.4,2.05);
\foreach \x/\l in {6.2/{-\rho},11.7/0,17.2/\rho}{\draw[base] (\x,1.98)--(\x,2.12); \node[font=\scriptsize,anchor=north] at (\x,1.97) {$\l$};}
\node[font=\scriptsize,anchor=north] at (12.3875,1.97) {$p$};
\node[font=\scriptsize,anchor=north] at (13.075,1.97) {$2p$};
\node[font=\footnotesize,anchor=west,align=left,inner sep=1pt] at (6.2,3.12) {its overlap $\beta$: within $\ell$\\ of the multiples of $p$};
\begin{scope}[yshift=0.05cm]
\node[font=\small,anchor=west] at (-0.05,1.18) {\textbf{(c)} what a cell $J$ of length $s$ sees of the overlap, and the relative fourth power $\theta_s$};
\draw[black!30] (5.45,0.8)--(5.45,-1.98);
\draw[ov] (0.5,-0.5)--(2.5,0.32)--(4.5,-0.5)--cycle;
\draw[base] (0.3,-0.5)--(4.7,-0.5);
\cellbracket{1.95}{3.05}{-0.76}
\node[font=\footnotesize,anchor=north] at (2.5,0.78) {every $s\le\rho$};
\node[font=\footnotesize,anchor=north] at (2.5,-0.9) {an interval};
\node[res,anchor=north] at (2.5,-1.34) {$\frac12\le\theta_s\le1$};
\foreach \k in {0,...,5}{\pgfmathsetmacro{\xx}{6.45+0.56*\k}\draw[ov] (\xx-0.07,-0.5)--(\xx,0.24)--(\xx+0.07,-0.5)--cycle;}
\draw[base] (6.05,-0.5)--(9.65,-0.5);
\cellbracket{6.25}{9.45}{-0.76}
\node[font=\footnotesize,anchor=north] at (7.85,0.78) {$p\le s\le\rho$};
\node[font=\footnotesize,anchor=north] at (7.85,-0.9) {several short intervals};
\node[res,anchor=north] at (7.85,-1.34) {$\theta_s^2\approx\ell/p$};
\foreach \xx in {10.25,11.75,13.25}{\draw[ov] (\xx-0.15,-0.5)--(\xx,0.24)--(\xx+0.15,-0.5)--cycle;}
\draw[base] (9.95,-0.5)--(13.55,-0.5);
\cellbracket{11.2}{12.3}{-0.76}
\node[font=\footnotesize,anchor=north] at (11.75,0.78) {$\ell\le s\le p$};
\node[font=\footnotesize,anchor=north] at (11.75,-0.9) {one short interval};
\node[res,anchor=north] at (11.75,-1.34) {$\theta_s^2\approx\ell/s$};
\draw[ov] (14.05,-0.5)--(15.65,0.32)--(17.25,-0.5)--cycle;
\draw[base] (13.85,-0.5)--(17.45,-0.5);
\cellbracket{15.2}{16.1}{-0.76}
\node[font=\footnotesize,anchor=north] at (15.65,0.78) {$s\le\ell$};
\node[font=\footnotesize,anchor=north] at (15.65,-0.9) {the inside of one};
\node[res,anchor=north] at (15.65,-1.34) {$\theta_s\approx1$};
\draw[->,black!70,line width=0.6pt] (9.55,0.54)--(10.05,0.54);
\draw[->,black!70,line width=0.6pt] (13.45,0.54)--(13.95,0.54);
\end{scope}
\end{tikzpicture}%
}
\caption{\textbf{The overlap of the translations, and what a cell sees of it.} (a), (b) Translations $B$ with a range of length $\rho$ (for a sparse piece, a fraction of its cell) and their overlap $\beta=\beta_B$ \eqref{eq:overlap}; not to scale. (c) The cell $J$ of \eqref{eq:theta}, for each range of $s$, and the size of $\theta_s$.}\label{fig:overlap}
\end{figure}
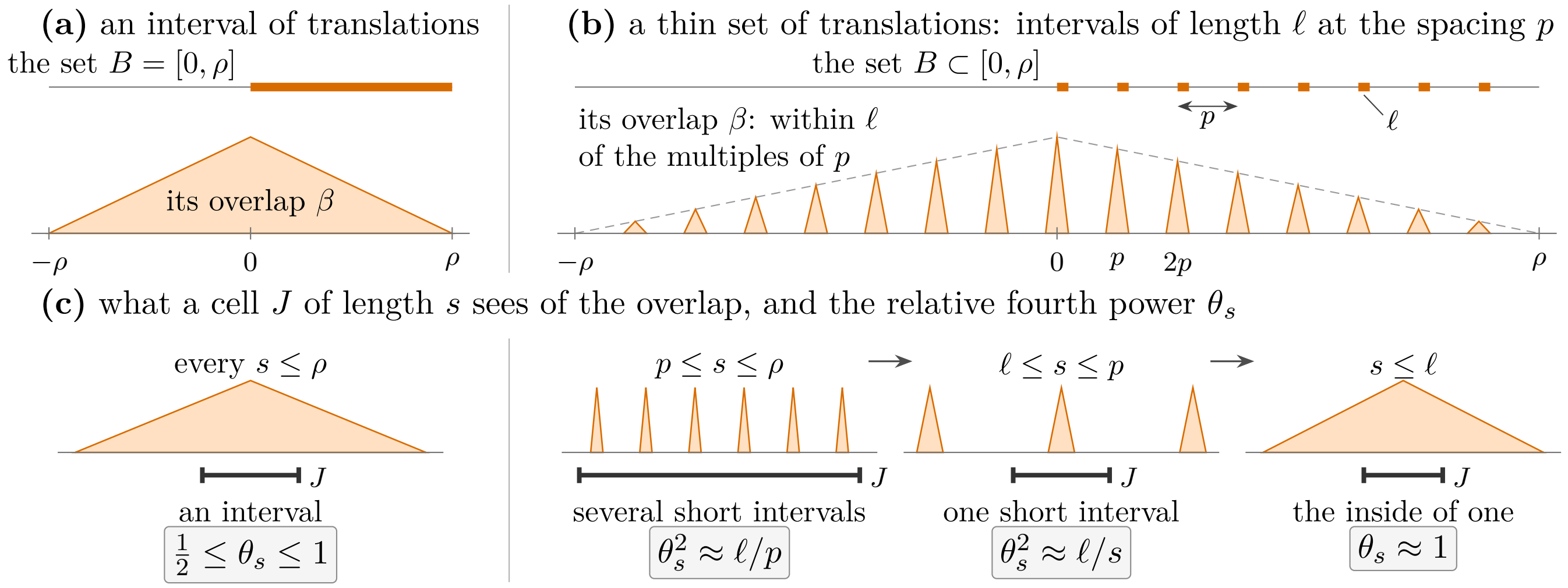

\smallskip\noindent\emph{The two archetypes.} For an interval of translations of length comparable with $\rho$, $\theta_s\approx1$ at all the scales $s\le\rho$, by \eqref{eq:thetabounds}; \emph{relative} means: compared with this case. For a thin set of intervals of length $\ell$ at the spacing $p$, a cell of length $s$ sees several of them, one, or the inside of one, and $\theta_s^2$ is about $\ell/p$, $\ell/s$ and $1$ (Figure~\ref{fig:overlap}). \emph{Seen from a shorter cell, a thin set is less thin.}

\noindent\emph{On a uniform set the gain $d$ comes on top of $\theta_s$:}

\begin{lemma}[Uniform sets, relative to the translations]\label{lem:relative}
Let $Y\subset I$ be uniform at $(d,\kappa)$ on $I$. Then for every function $u$ supported on $Y$ and every $a\in\R$
\begin{equation}\label{eq:relative}
\cC_I\big(\sqrt{\beta^a}\,u\big)\ \le\ \big(16\,d\,\theta_{\abs I}+2\,e^{-\kappa/4}\big)\,\cE_I(u) .
\end{equation}
\end{lemma}

\begin{proof}
By \textup{(q1)} and by homogeneity let $u\ge0$ and $\norm u_2=1$. Let $v:=\sqrt{\beta^a}\,u$, let $c:=v*\tilde v$, where $\tilde v(y):=v(-y)$, be the correlation of $v$ with its translates, and $k:=v*c$. Then $\norm v_2\le1$ and $q(v)=\norm c_2^2=\ip vk$. Three steps bound it: by the mass of $\beta^ak^2$ on $Y$, by the test, by \eqref{eq:thetause}.

\step{1}{the mass that $\beta^a\,k^2$ places on $Y$ controls $q(v)$.} By the Cauchy--Schwarz inequality, $q(v)=\int_Yu\,\sqrt{\beta^a}\,k\le\big(\int_Y\beta^a\,k^2\big)^{1/2}$.

\step{2}{$k^2$ is a superposition of functions $f*g$, and the test applies.} We expand the square of $k$:
\[
k^2=\int f_t*g_t\,dt,\qquad f_t:=v\,v(\cdot-t),\quad g_t:=c\,c(\cdot+t),\qquad\int\norm{f_t}_2\norm{g_t}_2\,dt\le\norm v_2^2\,\norm c_2^2\le q(v) ,
\]
with $f_t\ge0$ supported on $I$ and $g_t\ge0$ on $[-\abs I,\abs I]$. By \eqref{eq:weighted} for each pair $(f_t,g_t)$, integrated in $t$,
\[
\int_Y\beta^a\,k^2\ \le\ 8d\int\beta^a\,k^2+3\,e^{-\kappa/2}\,\abs I\,q(v) .
\]

\step{3}{the whole mass, by the relative fourth power.} The function $\tilde v$ is supported on an interval of length $\abs I$, and \mbox{$\ip{\sqrt{\beta^a}\,k}\eta=\ip c{(\sqrt{\beta^a}\,\eta)*\tilde v}$} for every $\eta\in L^2$. By the Cauchy--Schwarz inequality and \eqref{eq:thetause} with $F:=\tilde v$,
\[
\int\beta^a\,k^2\ \le\ \norm c_2^2\cdot2\,\theta_{\abs I}\,\abs I^{1/2}\,q(v)^{1/2}\ =\ 2\,\theta_{\abs I}\,\abs I^{1/2}\,q(v)^{3/2} .
\]
As $q(v)=\abs I\,\cC_I(v)^2$, the three steps give $\cC_I(v)^2\le16\,d\,\theta_{\abs I}\,\cC_I(v)+3\,e^{-\kappa/2}$, hence \eqref{eq:relative}. \emph{The relative fourth power enters in Step~3 alone;} for $\beta=1$ the lemma is Lemma~\ref{lem:fourth} again, up to the constants.
\end{proof}

\noindent\emph{The lemma uses the test, and not only its consequence \eqref{eq:fourth}.} An interval $Y$ of length $d^2\abs I$ satisfies \eqref{eq:fourth}, by Young's inequality. But let the translations fill an interval of the same length, and let $a$ be the center of $Y$: the overlap $\beta^a$ is at least $\frac12$ on $Y$, and vanishes outside the double of $Y$. Then $\theta_{\abs I}\approx d$, by the right side of \eqref{eq:thetabounds} and by $u=\one_Y$ in \eqref{eq:theta}; and $\cC_I(\sqrt{\beta^a}\,\one_Y)\approx d\;\cE_I(\one_Y)$, without the gain $d\,\theta_{\abs I}\approx d^2$. \emph{For $d<\frac18$ such an interval fails the test} at the levels $\kappa\ge\log(2/d^2)$ (archetype~(a), \S\ref{ss:uniformdef}), \emph{and it is the test that the localizing pair inherits.}

\subsection{One localizing pair for a block of scales}\label{ss:blocks}
Let $W=\gamma\sqrt\beta\,u$ be normalized by $q(W)=T^3$, where $u$ has unit norm, lives on an interval of length $T$ and nearly attains $\theta_T$; the model is $W=\gamma\,u$ with $u=T^{-1/2}\one_{[0,T]}$. The two are set side by side, for a set $Y$ that is uniform in a cell $I$ of length $s\le T$, at a level so high that the error term of \eqref{eq:relative} is negligible, and with $u_a:=u(\cdot-a)$.
\begin{leitbox}{The mechanism: a large energy and a small fourth power cancel}
\noindent\renewcommand{\arraystretch}{1.3}\begin{tabular}{@{}l@{\qquad}l@{\qquad}l@{}}
 & \emph{the model} (Lemma~\ref{lem:fourth}) & \emph{a thin set of translations} (Lemma~\ref{lem:relative})\\\hline
\emph{the energy} $\le$ & $\gamma^2\approx T$ & $\gamma^2\approx T/\theta_T$,\quad by \eqref{eq:thetaq}\\
\emph{the fourth power on $Y$} & $\cC_I(W_a\one_Y)\lesssim d\;\gamma^2\!\int_Yu_a^2$ & $\cC_I(W_a\one_Y)\lesssim d\;\theta_s\,\gamma^2\!\int_Yu_a^2$\\
\emph{the measure $\nu$; its mass} & $C\gamma^2u^2\,dy$;\quad about $T$ & $C\theta_s\gamma^2u^2\,dy$;\quad about $(\theta_s/\theta_T)\,T$
\end{tabular}

\smallskip\noindent\emph{The energy may grow by $1/\theta_T$, the fourth power falls by $\theta_s$; the two cancel, up to the loss $\theta_s/\theta_T$ of a pair normalized at the scale $T$ and read at the scale $s$.} For an interval of translations there is no loss; for a thin set the loss may grow as $s$ decreases, up to $1/\theta_\rho$. \emph{The remedy: a new $W$ each time $\theta$ has doubled.}
\end{leitbox}

\begin{definition}[The blocks]\label{def:blocks}
Let $T_1:=\rho$ and, while it exists, let $T_{j+1}$ be the largest scale $s_0\le s<T_j$ with $\theta_s>2\theta_{T_j}$. The $j$-th \emph{block} $[L,T]$ is the set of the scales $T_{j+1}<s\le T_j$, with \emph{top} $T=T_j$.
\end{definition}

\noindent\emph{On a block the loss is at most two, and the blocks are few:}
\begin{equation}\label{eq:block}
\theta_s\le2\,\theta_T\quad(L\le s\le T),\qquad\theta_T\ge\theta_\rho\ge c\,e^{-2A},\qquad\#\{\text{blocks}\}\le1+\log_2\frac1{\theta_\rho}\lesssim1+A .
\end{equation}
The first is the definition (in the last block $L:=s_0$). For the second, the left side of \eqref{eq:thetabounds} for $J=[0,\rho]$, where $\int_0^\rho\beta=\frac12\int\beta\ge\frac14e^{-2A}\rho$ by \eqref{eq:massbeta}, gives $\theta_\rho\ge e^{-2A}/(4\sqrt2)$. And each new top at least doubles $\theta$, while $\theta\le1$. \emph{A block of scales is to a localizing pair what a tree is to a frequency.}

\smallskip\noindent\emph{Uniform sets, on a block.} Let $s$ be a scale of a block $[L,T]$, let $\abs I=s$, and let $Y\subset I$ be uniform at $(d,\kappa)$ on $I$, with $\kappa\ge C_1(1+A+\log(1/d))$. Then for every $a\in\R$
\begin{equation}\label{eq:blockfourth}
\cC_I\big(\sqrt{\beta^a}\,u\big)\ \le\ \begin{cases}2\,\theta_T\;\cE_I(u)&\text{for every $u$ supported on $I$},\\[2pt]C\,d\,\theta_T\;\cE_I(u)&\text{for every $u$ supported on $Y$}.\end{cases}
\end{equation}
The first line is \eqref{eq:thetaq} with $\theta_s\le2\theta_T$. The second is Lemma~\ref{lem:relative}: the hypothesis on $\kappa$ makes the error $2e^{-\kappa/4}$ of the test at most $d\,\theta_\rho\le d\,\theta_T$.

\subsection{The localizing pair of a block}\label{ss:secondpair}
\noindent\emph{The mechanism dictates the pair:} $W:=\gamma\sqrt\beta\,v$ and $d\nu:=C_0\,\theta_T\gamma^2v^2\,dy$, where $v$, of unit norm on an interval of length $T$, nearly attains $\theta_T$, and $\gamma$ normalizes. By \eqref{eq:blockfourth} everything is then in place, except the second estimate of \eqref{eq:pairest}: as $\theta_T\gamma^2\approx T$, it says that
\begin{equation}\label{eq:spread}
\int_Yv(y-a)^2\,dy\ \lesssim\ d\,\frac{\abs I}T\qquad\text{for every uniform set $Y\subset I$ and every $a\in\R$:}
\end{equation}
\emph{a uniform set receives from $v^2$ no more than from the constant density $\frac1T$ of the model.} For the model this is $\abs Y\le16\,d\,\abs I$. For a function of unit norm it is false in general: its energy may lie in one cell. \emph{It is true for an extremal function, because such a function reproduces itself.}

\smallskip\noindent\emph{Heuristically,} suppose that the maximum of $q(\sqrt\beta\,v)$ among the functions of unit norm on an interval $J$ of length $T$ is attained by $v\ge0$, and let $g:=\sqrt\beta\,v$. Then
\[
q(g)\,v\;=\;\one_J\,\sqrt\beta\;(g*g*\tilde g)\qquad\text{(the equation of an extremal function).}
\]
So $\int_Yv^2$ is, up to the factor $q(g)$, \emph{a pairing of four functions that live on the translations, one of them supported on $Y$:} a fourth power, which is small by \eqref{eq:blockfourth}. The proof takes one step of the equation, instead of a solution.

\begin{lemma}[An extremal function reproduces itself]\label{lem:extremal}
For every block $[L,T]$ there are an interval $J$ of length $T$ and a bounded function $v\ge0$, supported on $J$ and of unit norm in $L^2$, which nearly attains $\theta_T$,
\[
\tfrac12\,T\,\theta_T^2\ \le\ q\big(\sqrt\beta\,v\big)\ \le\ T\,\theta_T^2 ,
\]
and which satisfies \eqref{eq:spread} for every interval $I$ whose length is a scale of the block and every set $Y\subset I$ that is uniform at $(d,\kappa)$ on $I$, with $\kappa\ge C_1(1+A+\log(1/d))$.
\end{lemma}

\begin{proof}
\step{1}{one step of the equation: $v$ is again nearly extremal.} By \eqref{eq:theta} there are an interval $J$ of length $T$ and a function $u\ge0$ on $J$ with $\norm u_2=1$ such that $g:=\sqrt\beta\,u$ has $q(g)\ge\frac12T\theta_T^2$. Let
\[
k:=\one_J\,\sqrt\beta\;(g*g*\tilde g),\qquad v:=k/\norm k_2,\qquad w:=\sqrt\beta\,v .
\]
The function $k$ is bounded, by $q(g)^{1/2}\norm g_2$. Moreover $\ip uk=\ip g{g*g*\tilde g}=q(g)$ and $\norm k_2=\ip vk=\ip w{g*g*\tilde g}=\ip{w*g}{g*g}$; so, by the Cauchy--Schwarz inequality, \textup{(q2)} and \eqref{eq:thetaq},
\begin{equation}\label{eq:onestep}
q(g)\ \le\ \norm k_2\ \le\ q(w)^{1/4}\,q(g)^{3/4},\qquad\text{hence}\qquad\tfrac12\,T\theta_T^2\ \le\ q(g)\ \le\ \norm k_2\ \le\ q(w)\ \le\ T\theta_T^2 .
\end{equation}

\step{2}{a uniform set receives little of $v^2$.} By a translation let $a=0$ in \eqref{eq:spread}; let $s:=\abs I$, and $\one_Yv\ne0$ (the other case is trivial). Let $\zeta:=\sqrt\beta\,\one_Yv/\norm{\one_Yv}_2$. Testing $k=\norm k_2\,v$ against $\one_Yv$,
\[
\norm{\one_Yv}_2\,\norm k_2\;=\;\ip{g*g*\tilde g}\zeta\;=\;\ip{g*g}{g*\zeta}\;\le\;q(g)^{1/2}\,\norm{g*\zeta}_2 :
\]
the pairing of four functions of the heuristic. The function $\zeta$ lives on $I$, of length $s$, and $g=\sqrt\beta\,u$ with $\norm u_2=1$. By \eqref{eq:thetause} with $F:=\zeta$, and then by $\theta_s\le2\theta_T$ and the second line of \eqref{eq:blockfourth} for $\zeta$,
\[
\norm{g*\zeta}_2^2\ \le\ 2\,\theta_s\,s^{1/2}\,q(\zeta)^{1/2}\ \le\ 4\,\theta_T\,s^{1/2}\cdot C\,d\,\theta_T\,s^{1/2}\ =\ C\,d\,s\,\theta_T^2 .
\]
With $\norm k_2\ge q(g)\ge\frac12T\theta_T^2$ this gives $\norm{\one_Yv}_2^2\le C\,d\,s\,\theta_T^2/q(g)\lesssim d\,s/T$.
\end{proof}

\noindent\emph{The bound \eqref{eq:spread} is thus a quotient of two fourth powers,} one read on the cell and one on the whole interval $J$: $s\,\theta_T^2$, with the gain $d$ of the uniform set, against $T\,\theta_T^2$. \emph{The relative fourth power cancels, however small it is:} the thinness of the set of translations does no harm.

\begin{proposition}[The localizing pair of a block]\label{prop:pair}
Let $[L,T]$ be a block of the pair of pieces. There are a bounded function $W\ge0$ and a positive measure $\nu$ on $\R$, which depend only on the overlap $\beta$ of the pair and on the block, with the three properties asked in \S\ref{ss:asked}:
\begin{enumerate}[label=\textup{(W\arabic*)},leftmargin=3.2em,itemsep=1pt,topsep=3pt]
\item $W$ vanishes outside $2B_i-2B_i$, for each sparse piece $S_i$ of the pair;
\item $W$ vanishes outside $[-T,T]$, and $q(W)=T^3$; moreover $\norm W_2^2\le2T/\theta_T$;
\item the two estimates \eqref{eq:pairest} hold for every $a\in\R$, every interval $I$ whose length is a scale of the block, and every set $Y\subset I$ that is uniform at $(d,\kappa)$ on $I$ with $\kappa\ge C_1(1+A+\log(1/d))$.
\end{enumerate}
\end{proposition}

\begin{proof}
Let $J$ and $v$ be those of Lemma~\ref{lem:extremal}, $w:=\sqrt\beta\,v$, and $\gamma>0$ with $\gamma^4q(w)=T^3$; then $\gamma^2\le\sqrt2\,T/\theta_T$. Take $y_0\in J$ with $\beta(y_0)>0$, and let
\[
W(y):=\gamma\,w(y+y_0),\qquad d\nu(y):=C_0\,\theta_T\,\gamma^2\,v(y+y_0)^2\,dy .
\]
\begin{itemize}[leftmargin=1.6em,itemsep=1pt,topsep=2pt]
\item \textup{(W1)} $w$ vanishes where $\beta$ does, hence outside $B_i-B_i$, which contains $y_0$; so $W$ vanishes outside $(B_i-B_i)-(B_i-B_i)=2B_i-2B_i$.
\item \textup{(W2)} $w$ vanishes outside $J$, which has the length $T$ and contains $y_0$; so $W$ vanishes outside $[-T,T]$. And $q(W)=\gamma^4q(w)=T^3$, $\ \norm W_2^2\le\gamma^2\norm v_2^2\le2T/\theta_T$.
\item \textup{(W3)} As $W_a\one_Y=\sqrt{\beta^{a-y_0}}\cdot\gamma\,v(\cdot+y_0-a)\,\one_Y$, by the second line of \eqref{eq:blockfourth}
\[
\cC_I\big(W_a\one_Y\big)\ \le\ C\,d\,\theta_T\,\gamma^2\int_Yv(y+y_0-a)^2\,dy\ =\ \frac C{C_0}\;d\,\nu_a(Y)\ \le\ d\,\nu_a(Y)\qquad\text{if }C_0\ge C ;
\]
and $\nu_a(Y)\lesssim\theta_T\gamma^2\cdot d\,\abs I/T\lesssim d\,\abs I$, by \eqref{eq:spread}.\qedhere
\end{itemize}
\end{proof}

\noindent\emph{How to read the proposition.} On the scales of a block, $W$ and $\nu$ have the three properties of the model; two things differ. \emph{The energy} $\norm W_2^2$ may be $1/\theta_T$ times larger: it enters \eqref{eq:useW} through a logarithm only, and $\log(1/\theta_T)\lesssim1+A$ by \eqref{eq:block}. \emph{The level} $\kappa$ must be higher: the thinner the translations, the finer the tests (Section~\ref{sec:stopping}).

\begin{figure}[!ht]
\centering
\resizebox{\textwidth}{!}{\frontsizes%
\begin{tikzpicture}[>=Stealth,x=0.93cm,y=0.935cm]
\tikzset{wpair/.style={fill=orange!28,draw=orange!85!black,line width=0.6pt},
         base/.style={black!55,line width=0.4pt},
         slab/.style={fill=orange!15},
         pt/.style={fill=black!78},
         top/.style={fill=orange!90!black,draw=black!80,line width=0.4pt}}
\node[font=\small,anchor=west] at (-0.05,5.05) {\textbf{(a)} $\theta_s$ at the scales $s=\rho,\frac\rho2,\frac\rho4,\dots$; the blocks};
\fill[slab] (1.030,1.305) rectangle (3.590,2.165);
\draw[orange!80!black,densely dashed,line width=0.5pt] (1.030,2.165)--(3.590,2.165);
\node[font=\scriptsize,orange!50!black,anchor=south west,inner sep=1.5pt] at (1.060,2.165) {$2\theta_{T_1}$};
\node[below,font=\footnotesize,inner sep=3pt] at (2.310,0.53) {block 1};
\fill[slab] (3.590,2.254) rectangle (5.510,3.114);
\draw[orange!80!black,densely dashed,line width=0.5pt] (3.590,3.114)--(5.510,3.114);
\node[font=\scriptsize,orange!50!black,anchor=south west,inner sep=1.5pt] at (3.620,3.114) {$2\theta_{T_2}$};
\node[below,font=\footnotesize,inner sep=3pt] at (4.550,0.53) {block 2};
\fill[slab] (5.510,3.544) rectangle (8.710,4.390);
\node[below,font=\footnotesize,inner sep=3pt] at (7.290,0.53) {block 3};
\draw[black!30,line width=0.4pt] (1.030,4.390)--(8.710,4.390);
\draw[->,black!70] (1.030,0.95)--(9.060,0.95) node[right,font=\small,inner sep=2pt]{$s$};
\draw[black!70] (1.030,0.95)--(1.030,4.51);
\node[font=\small,anchor=east,inner sep=2pt] at (0.610,3.09) {$\theta_s$};
\draw[black!70] (0.950,0.950)--(1.030,0.950); \node[left,font=\scriptsize,inner sep=2pt] at (0.950,0.950) {$\frac1{16}$};
\draw[black!70] (0.950,1.810)--(1.030,1.810); \node[left,font=\scriptsize,inner sep=2pt] at (0.950,1.810) {$\frac18$};
\draw[black!70] (0.950,2.670)--(1.030,2.670); \node[left,font=\scriptsize,inner sep=2pt] at (0.950,2.670) {$\frac14$};
\draw[black!70] (0.950,3.530)--(1.030,3.530); \node[left,font=\scriptsize,inner sep=2pt] at (0.950,3.530) {$\frac12$};
\draw[black!70] (0.950,4.390)--(1.030,4.390); \node[left,font=\scriptsize,inner sep=2pt] at (0.950,4.390) {$1$};
\draw[black!70] (1.350,0.95)--(1.350,0.87);
\draw[black!70] (1.990,0.95)--(1.990,0.87);
\draw[black!70] (2.630,0.95)--(2.630,0.87);
\draw[black!70] (3.270,0.95)--(3.270,0.87);
\draw[black!70] (3.910,0.95)--(3.910,0.87);
\draw[black!70] (4.550,0.95)--(4.550,0.87);
\draw[black!70] (5.190,0.95)--(5.190,0.87);
\draw[black!70] (5.830,0.95)--(5.830,0.87);
\draw[black!70] (6.470,0.95)--(6.470,0.87);
\draw[black!70] (7.110,0.95)--(7.110,0.87);
\draw[black!70] (7.750,0.95)--(7.750,0.87);
\draw[black!70] (8.390,0.95)--(8.390,0.87);
\node[below,font=\small,inner sep=2.5pt] at (1.350,0.87) {$\rho$};
\node[below,font=\small,inner sep=2.5pt] at (3.270,0.87) {$p$};
\node[below,font=\small,inner sep=2.5pt] at (6.470,0.87) {$\ell$};
\draw[black!50,line width=1pt] (1.350,3.868)--(1.990,4.019)--(2.630,4.089)--(3.270,4.124)--(3.910,4.140)--(4.550,4.149)--(5.190,4.153)--(5.830,4.155)--(6.470,4.156)--(7.110,4.157)--(7.750,4.158)--(8.390,4.160);
\node[font=\scriptsize,black!70,anchor=north west,align=left,inner sep=1.5pt] at (1.126,3.748) {an interval\\[-1pt] of translations};
\fill[pt] (1.990,1.463) circle (2.1pt);
\fill[pt] (2.630,1.568) circle (2.1pt);
\fill[pt] (3.270,1.824) circle (2.1pt);
\fill[pt] (4.550,2.684) circle (2.1pt);
\fill[pt] (5.190,3.114) circle (2.1pt);
\fill[pt] (6.470,3.868) circle (2.1pt);
\fill[pt] (7.110,4.019) circle (2.1pt);
\fill[pt] (7.750,4.090) circle (2.1pt);
\fill[pt] (8.390,4.127) circle (2.1pt);
\draw[top] (1.350,1.305) circle (3pt);
\node[font=\scriptsize,anchor=west,inner sep=4pt] at (1.370,1.275) {$T_1$};
\draw[top] (3.910,2.254) circle (3pt);
\node[font=\scriptsize,anchor=west,inner sep=4pt] at (3.930,2.224) {$T_2$};
\draw[top] (5.830,3.544) circle (3pt);
\node[font=\scriptsize,anchor=west,inner sep=4pt] at (5.850,3.514) {$T_3$};
\node[font=\scriptsize,black!78,anchor=south,inner sep=1.5pt] at (4.550,1.050) {the thin set};
\draw[black!40,line width=0.4pt] (3.590,0.20)--(3.590,4.390);
\draw[black!40,line width=0.4pt] (5.510,0.20)--(5.510,4.390);
\node[font=\small,anchor=west] at (10.00,5.05) {\textbf{(b)} the localizing pair $W$ of each block, $q(W)=T^3$};
\draw[base] (10.20,3.75)--(13.00,3.75);
\draw[base] (10.350,3.69)--(10.350,3.81); \node[font=\scriptsize,anchor=north,inner sep=1.5pt] at (10.350,3.69) {$-T_1$};
\draw[base] (11.600,3.69)--(11.600,3.81); \node[font=\scriptsize,anchor=north,inner sep=1.5pt] at (11.600,3.69) {$0$};
\draw[base] (12.850,3.69)--(12.850,3.81); \node[font=\scriptsize,anchor=north,inner sep=1.5pt] at (12.850,3.69) {$T_1$};
\draw[orange!85!black,line width=2.2pt] (10.975,3.75)--(10.975,3.926);
\draw[orange!85!black,line width=2.2pt] (11.131,3.75)--(11.131,4.036);
\draw[orange!85!black,line width=2.2pt] (11.288,3.75)--(11.288,4.161);
\draw[orange!85!black,line width=2.2pt] (11.444,3.75)--(11.444,4.281);
\draw[orange!85!black,line width=2.2pt] (11.600,3.75)--(11.600,4.370);
\draw[orange!85!black,line width=2.2pt] (11.756,3.75)--(11.756,4.261);
\draw[orange!85!black,line width=2.2pt] (11.913,3.75)--(11.913,4.131);
\draw[orange!85!black,line width=2.2pt] (12.069,3.75)--(12.069,4.004);
\node[font=\footnotesize,anchor=west,align=left,inner sep=1pt] at (13.35,3.97) {\emph{block 1,} $T_1=\rho$: on eight\\ short intervals;\ \ $\norm W_2^2\approx7.5\,T_1$};
\draw[base] (10.20,2.60)--(13.00,2.60);
\draw[base] (10.350,2.54)--(10.350,2.66); \node[font=\scriptsize,anchor=north,inner sep=1.5pt] at (10.350,2.54) {$-T_2$};
\draw[base] (11.600,2.54)--(11.600,2.66); \node[font=\scriptsize,anchor=north,inner sep=1.5pt] at (11.600,2.54) {$0$};
\draw[base] (12.850,2.54)--(12.850,2.66); \node[font=\scriptsize,anchor=north,inner sep=1.5pt] at (12.850,2.54) {$T_2$};
\draw[wpair] (11.524,2.60)--(11.524,2.606)--(11.532,2.629)--(11.537,2.650)--(11.544,2.690)--(11.549,2.723)--(11.556,2.781)--(11.563,2.849)--(11.568,2.898)--(11.576,2.977)--(11.580,3.029)--(11.588,3.107)--(11.593,3.156)--(11.600,3.220)--(11.607,3.156)--(11.612,3.107)--(11.620,3.029)--(11.624,2.977)--(11.632,2.898)--(11.637,2.849)--(11.644,2.781)--(11.651,2.723)--(11.656,2.690)--(11.663,2.650)--(11.668,2.629)--(11.676,2.606)--(11.676,2.60)--cycle;
\node[font=\footnotesize,anchor=west,align=left,inner sep=1pt] at (13.35,2.82) {\emph{block 2,} $T_2=\rho/16$: on one\\ short interval;\ \ $\norm W_2^2\approx4.2\,T_2$};
\draw[base] (10.20,1.45)--(13.00,1.45);
\draw[base] (10.350,1.39)--(10.350,1.51); \node[font=\scriptsize,anchor=north,inner sep=1.5pt] at (10.350,1.39) {$-T_3$};
\draw[base] (11.600,1.39)--(11.600,1.51); \node[font=\scriptsize,anchor=north,inner sep=1.5pt] at (11.600,1.39) {$0$};
\draw[base] (12.850,1.39)--(12.850,1.51); \node[font=\scriptsize,anchor=north,inner sep=1.5pt] at (12.850,1.39) {$T_3$};
\draw[wpair] (10.985,1.45)--(10.985,1.453)--(11.034,1.470)--(11.082,1.494)--(11.141,1.533)--(11.190,1.573)--(11.239,1.621)--(11.297,1.687)--(11.346,1.748)--(11.395,1.813)--(11.444,1.879)--(11.493,1.945)--(11.551,2.017)--(11.600,2.070)--(11.649,2.017)--(11.707,1.945)--(11.756,1.879)--(11.805,1.813)--(11.854,1.748)--(11.903,1.687)--(11.961,1.621)--(12.010,1.573)--(12.059,1.533)--(12.118,1.494)--(12.166,1.470)--(12.215,1.453)--(12.215,1.45)--cycle;
\node[font=\footnotesize,anchor=west,align=left,inner sep=1pt] at (13.35,1.67) {\emph{block 3,} $T_3=\rho/128$: on one,\\ which fills the cell;\ \ $\norm W_2^2\approx1.5\,T_3$};
\draw[base] (10.20,0.30)--(13.00,0.30);
\draw[base] (10.350,0.24)--(10.350,0.36); \node[font=\scriptsize,anchor=north,inner sep=1.5pt] at (10.350,0.24) {$-T$};
\draw[base] (11.600,0.24)--(11.600,0.36); \node[font=\scriptsize,anchor=north,inner sep=1.5pt] at (11.600,0.24) {$0$};
\draw[base] (12.850,0.24)--(12.850,0.36); \node[font=\scriptsize,anchor=north,inner sep=1.5pt] at (12.850,0.24) {$T$};
\draw[wpair] (11.60,0.30) rectangle (12.85,0.92);
\node[font=\footnotesize,anchor=west,align=left,inner sep=1pt] at (13.35,0.52) {\emph{an interval of translations:}\\ the model;\ \ $\norm W_2^2\approx1.2\,T$};
\draw[black!30] (9.55,5.3)--(9.55,-0.1);
\draw[black!30,densely dotted] (10.05,0.98)--(17.55,0.98);
\end{tikzpicture}%
}
\caption{\textbf{The blocks of the two archetypes, and the localizing pair of each block.} (a) Computed numerically, hence approximate, for the thin set of Figure~\ref{fig:overlap} with $\ell=\rho/256$, $p=\rho/8$; orange: the tops of the blocks; shaded: $\theta_s\le2\theta_T$. (b) Each pair is drawn at its own height.}\label{fig:blockpairs}
\end{figure}
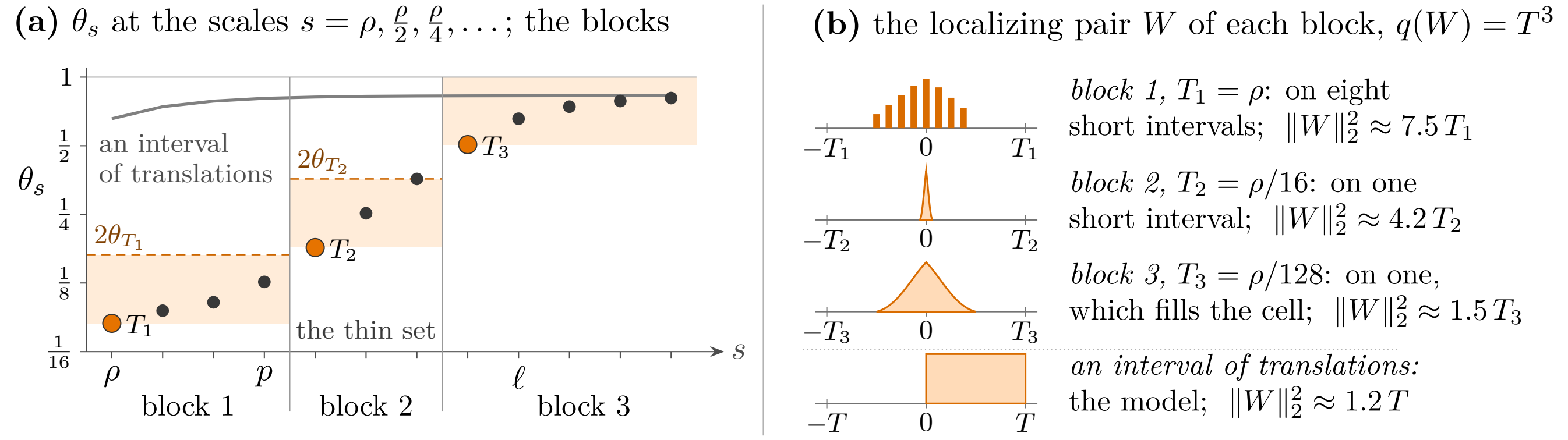

\smallskip\noindent Figure~\ref{fig:blockpairs} shows the result in the two archetypes: one block, with the model, for an interval of translations; three blocks for the thin set, where $\theta_s$ doubles twice. Each pair lives on what a cell of length $T$ sees of the translations: \emph{the shorter the block, the closer its pair to the model.}

\noindent\textbf{Where we stand.} Key Heuristic~\ref{kh:pair} is a theorem: each block of scales has its localizing pair.\leads{At which density is a piece uniform, and at which scales? (Section~\ref{sec:stopping})}
\section{Selecting the resolution: generations and stopping scales}\label{sec:stopping}

\begin{goal}
\textbf{The heuristic} (Key Heuristic~\ref{kh:res}, \S\ref{ss:resolution}): \emph{the inputs select the resolution.} A set may pass the test of Section~\ref{sec:uniform} on the long cells and fail it on a shorter one: there a sparse piece appears, denser than the set, and the piece is tested again.

\textbf{Proved here.} The form is a sum of $K^2$ \emph{products} $\sum_s\Lambda_s(U_{1,s},U_{2,s},h)$ in which, at every scale $s$, \emph{both} inputs are read in uniform sets, tested finely enough for the localizing pair of Section~\ref{sec:pair} (Proposition~\ref{prop:retained}). A test is made \emph{on a cell, at a density and at a level} (Definition~\ref{def:uniform}); three steps choose the three:
\begin{itemize}[leftmargin=1.5em,itemsep=0pt,topsep=2pt]
\item \emph{the cells} (\S\ref{ss:rungs}): one test on all the cells, from long to short, gives each point its \emph{stopping scale};
\item \emph{the densities} (\S\ref{ss:generations}): what a test removes is tested again, at a higher density --- the \emph{generations};
\item \emph{the levels} (\S\ref{ss:incexc}, \S\ref{ss:iteration}): the tests are made one after the other, each finer than all the earlier ones, on a \emph{board} on which the second input is decomposed \emph{afresh for each generation of the first}.
\end{itemize}
\end{goal}

\subsection{The cells: one test at all the scales, and the stopping scale of a point}\label{ss:rungs}
\noindent\emph{Conventions.} As in Theorem~\ref{thm:restricted}, $\abs{f_i}\le\one_{E_i}$ and $m_i=\abs{E_i}\le1$; $K\ge2$ is a fixed integer; cells and scales are dyadic, and the scales lie between $s_0$ and $s_1$. \emph{Until \S\ref{ss:incexc} we deal with one input and omit its index,} writing $f$, $E$, $m$ for $f_i$, $E_i$, $m_i$.

\smallskip\noindent\emph{One test, on one cell.} At a density $0<\Delta\le1$ and a level $\kappa\ge1+\log(1/\Delta)$ the test splits a set $Y$ in a cell $I$ into a set that is uniform at $(\Delta,\kappa)$ on $I$ and finitely many sparse pieces of the density $\Delta$, whose thinness is at most $C\kappa^8$ (Proposition~\ref{prop:sparse}; if $Y$ is itself uniform, we take none). From now on a sparse piece $S$ keeps, with its translations $B_S$ and its hull $D_S$ (Definition~\ref{def:sparse}), the cell on which it was found: a dyadic interval $I_S\supset S$, of length $\rho_S:=\abs{I_S}$. \emph{The cell says from which scale on the piece is a set of its own.} The hull is the room in which it lives, over which the localizing pair will be translated (Section~\ref{sec:assembly}); the thinness says how fine the later tests must be (\S\ref{ss:incexc}).

\smallskip\noindent\emph{The pieces.} We call \emph{pieces} the set $E$ and the sparse pieces that the tests find. The set $E$ is tested on the cells of all the lengths, and we put $\rho_E:=s_1$; a sparse piece $S$ is tested on its own cell and on the cells inside it, since above the scale $\rho_S$ its points still belong to the piece from which it was removed. We say that a piece $S$ \emph{exists at the scales $s\le\rho_S$}. A sparse piece is always meant together with the test that found it: it is distinct from $E$ and from the pieces of the other tests, even when it coincides with one of them as a set.

\smallskip\noindent\emph{One test, on all the cells.} A structure too small to be seen from a long cell is seen from a shorter one (\S\ref{ss:resolution}). So the test is made on all the cells, in the order of decreasing length, and what a cell finds is removed before the shorter cells are tested: \emph{a stopping time argument, with the test in the role that an average has classically.}

\begin{leitbox}{The stopping of a piece $S$ at the density $\Delta$ and the level $\kappa$}
The cells $I$ with $s_0\le\abs I\le\rho_S$ are visited from the long ones to the short ones. On each of them:
\begin{enumerate}[label=\textup{(\arabic*)},leftmargin=2em,itemsep=0pt,topsep=2pt]
\item \emph{Test.} Proposition~\ref{prop:sparse} at $(\Delta,\kappa)$ splits the set of the points of $S\cap I$ that are left into a uniform set and sparse pieces $S'$ (none, if this set is itself uniform).
\item \emph{Remove} the sparse pieces $S'$. Each of them keeps the cell on which it was found: $I_{S'}:=I$.
\item \emph{Record} the \emph{stopping scale} of the removed points: $r(y):=\abs I$ for $y\in S'$.
\end{enumerate}
At the end, $r(y):=0$ for the points $y\in S$ that were never removed.
\end{leitbox}

\noindent The removed sparse pieces are the \emph{successors} of $S$: pairwise disjoint subsets of $S$, with $r=\rho_{S'}$ on $S'$. The cells on which at least one piece was removed are the \emph{stopping intervals}, always named $J$: \emph{a point $y$ with $r(y)>0$ lies in a stopping interval $J$ of length $\abs J=r(y)$.}

\smallskip\noindent\emph{The meaning of the stopping scale} (\S\ref{ss:resolution}): going down through the cells that contain $y$, the one of length $r(y)$ is the first on which the test finds $y$ in a sparse piece. \emph{Heuristically,} let $E$ be the set of the running example of Part~I (Figure~\ref{fig:clusters}): clusters of one length and of one density $\mu$, with no arithmetic structure; and let $m\ll\Delta\ll\mu$. By \eqref{eq:admissible} the level admits the products $A\times B$ whose two sides have measure at least $e^{-\kappa}\abs I$. A cluster, of length $L$, fills at most the proportion $\mu L/(e^{-\kappa}\abs I)$ of such a product: it is seen, at the density $\Delta$, only from the cells with $\abs I\lesssim e^\kappa(\mu/\Delta)L$. The longer cells are taken to pass the test; the first cells that see the clusters remove pieces of them, and their length is the stopping scale. \emph{The level decides from how far above its own length a structure is seen.}

\begin{figure}[!ht]
\centering
\resizebox{\textwidth}{!}{\frontsizes%
\begin{tikzpicture}[x=1cm,y=1cm,>=Stealth,
  cell/.style={draw=black!28,line width=0.35pt},
  stopint/.style={draw=orange!75!black,line width=1.7pt},
  up/.style={fill=blue!50,draw=none},
  dn/.style={fill=orange!85!red,draw=none}]
\def\h{0.78}\def\W{9.6}
\newcommand{\grain}[3]{\fill[up] (#1,{(5-#3)*\h}) rectangle (#2,5*\h);\fill[dn] (#1,0) rectangle (#2,{(5-#3)*\h});}
\newcommand{\freegrain}[2]{\fill[up] (#1,0) rectangle (#2,5*\h);}
\fill[black!7] (0,5*\h) rectangle (\W,5*\h+0.62);
\node[font=\footnotesize,black!75] at (4.8,5*\h+0.31) {$s>\rho_S$:\ \ the piece $S$ does not exist};
\foreach \k/\n in {0/1,1/2,2/4,3/8,4/16}{
  \draw[cell] (0,{(4-\k)*\h}) rectangle (\W,{(5-\k)*\h});
  \foreach \i in {1,...,\n}{\draw[cell] ({\i*\W/\n},{(4-\k)*\h})--({\i*\W/\n},{(5-\k)*\h});}}
\foreach \a in {0.25,1.20,2.15,3.10,4.05}{\grain{\a}{\a+0.2}{1}}
\grain{7.62}{7.80}{2}\grain{7.92}{8.14}{2}\grain{8.26}{8.42}{2}
\grain{2.60}{2.70}{3}\grain{2.78}{2.88}{3}\grain{3.38}{3.48}{3}
\foreach \a in {0.78,1.74,4.48,5.40,6.00,6.52,7.33,8.92,9.30}{\freegrain{\a}{\a+0.1}}
\draw[stopint] (0.02,3*\h+0.02) rectangle (4.78,4*\h-0.02);
\draw[stopint] (7.22,2*\h+0.02) rectangle (\W-0.02,3*\h-0.02);
\draw[stopint] (2.42,1*\h+0.02) rectangle (3.58,2*\h-0.02);
\node[font=\small,inner sep=1pt,text=orange!60!black,anchor=west] at (4.88,3.5*\h) {$J_1$};
\node[font=\small,inner sep=1pt,text=orange!60!black,anchor=east] at (7.14,2.5*\h) {$J_2$};
\node[font=\small,inner sep=1pt,text=orange!60!black,anchor=west] at (3.65,1.5*\h) {$J_3$};
\draw[->,black!70] (-0.28,0)--(-0.28,5*\h+0.85) node[left,font=\footnotesize,black!80,align=right,inner sep=3pt]{scale $s$};
\node[font=\small,anchor=east] at (-0.38,4.5*\h) {$\rho_S$};
\node[font=\small,anchor=east] at (-0.38,3.5*\h) {$\rho_S/2$};
\node[font=\small,anchor=east] at (-0.38,2.5*\h) {$\rho_S/4$};
\node[font=\small,anchor=east] at (-0.38,1.5*\h) {$\rho_S/8$};
\node[font=\small,anchor=east] at (-0.38,0.5*\h) {$\rho_S/16$};
\draw[->,black!70] (0,0)--(\W+0.42,0);
\node[font=\footnotesize,black!80,anchor=north west,inner sep=2pt] at (0,-0.06) {spatial location};
\draw[black,line width=0.6pt,densely dashed] (8.03,-0.02)--(8.03,5*\h);
\fill (8.03,0) circle (2pt); \node[font=\small,anchor=north] at (8.03,-0.05) {$y$};
\draw[decorate,decoration={brace,mirror,amplitude=4pt},blue!55!black,line width=0.7pt] (9.86,3*\h+0.04)--(9.86,5*\h-0.03);
\draw[decorate,decoration={brace,mirror,amplitude=4pt},orange!70!black,line width=0.7pt] (9.86,0.06)--(9.86,3*\h-0.04);
\node[font=\small,anchor=west,align=left,text=blue!45!black] at (10.12,4*\h) {$r(y)<s\le\rho_S$:\\ $y$ has passed the test:\\ it lies in a uniform set};
\node[font=\small,anchor=west,align=left,text=orange!55!black] at (10.12,1.5*\h) {$s\le r(y)=\rho_S/4$:\\ $y$ lies in a successor $S'$,\\ the piece removed on $J_2$};
\node[font=\small,anchor=west] at (9.78,5*\h+0.34) {\emph{above the point $y$:}};
\node[font=\small,anchor=west] at (-1.75,-0.95) {\emph{at the scale $s$:}};
\fill[up] (0.95,-1.08) rectangle (1.29,-0.82);
\node[font=\footnotesize,anchor=west] at (1.33,-0.95) {$r<s$: uniform on each cell of length $s$};
\fill[dn] (7.62,-1.08) rectangle (7.96,-0.82);
\node[font=\footnotesize,anchor=west] at (8.0,-0.95) {$r\ge s$: the successors};
\draw[stopint] (11.5,-1.08) rectangle (11.88,-0.82);
\node[font=\footnotesize,anchor=west] at (11.94,-0.95) {a stopping interval $J$};
\end{tikzpicture}%
}
\caption{\textbf{The stopping of a piece $S$,} in the half plane of the spatial locations and of the scales. Above each point of $S$ stand the scales at which the piece exists; the stopping scale $r(y)$ is where the bar above $y$ changes from blue to orange. A stopping interval is framed at its own scale.}\label{fig:stopping}
\end{figure}
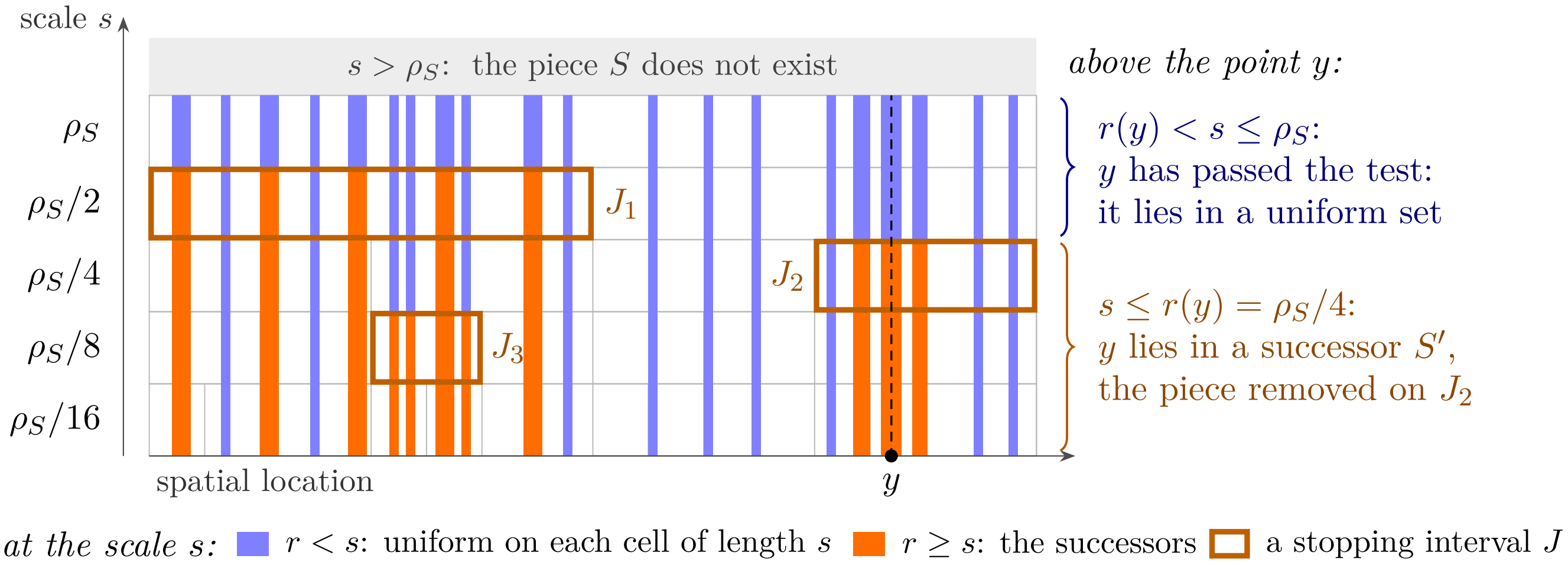

\smallskip\noindent Figure~\ref{fig:stopping} shows the stopping in the half plane of the spatial locations, drawn across, and of the scales, drawn upwards; the same half plane will serve in Section~\ref{sec:counts}.

\noindent At a scale $s\le\rho_S$ the points of $S$ thus split into two parts,
\begin{equation}\label{eq:twoparts}
S\;=\;\big\{y\in S:\ r(y)<s\big\}\ \sqcup\bigsqcup_{S':\ \rho_{S'}\ge s}S' :
\end{equation}
the first (blue) is uniform on every cell of length $s$; the second (orange) consists of the successors that exist at this scale.

\begin{lemma}[The stopping of a piece]\label{lem:stopping}
Let $S$ be a piece, stopped at $(\Delta,\kappa)$, and $r$ its stopping scale.
\begin{enumerate}[label=\textup{(\roman*)},leftmargin=2.2em,itemsep=1pt,topsep=2pt]
\item \textup{Above the stopping scales the piece is uniform:} for every cell $I$ with $s_0\le\abs I\le\rho_S$,
\begin{equation}\label{eq:UI}
S\cap I\cap\{r<\abs I\}\quad\text{is uniform at $(\Delta,\kappa)$ on $I$.}
\end{equation}
\item \textup{Below them it consists of new pieces:} the successors of $S$ are sparse pieces of the density $\Delta$, with a thinness of at most $C\kappa^8$. If $\Delta=1$, there are none.
\item \textup{The stopping intervals are few:} $\sum_J\abs J\le e^{C\kappa^8}\abs S$.
\end{enumerate}
\end{lemma}

\begin{proof}
\textup{(i)} When the cell $I$ is visited, the points of $S\cap I$ removed so far are those with $r>\abs I$: what is left is $S\cap I\cap\{r\le\abs I\}$. The pieces removed on $I$ consist of the points of this set with $r=\abs I$. So the set \eqref{eq:UI} is what remains after the removal: the uniform set of Proposition~\ref{prop:sparse}.

\textup{(ii)} is Proposition~\ref{prop:sparse} at $(\Delta,\kappa)$. If $\Delta=1$, every set passes the test \eqref{eq:unitest}, whose left side is at most one. So nothing is removed.

\textup{(iii)} By \textup{(ii)} each stopping interval $J$ is the cell of a successor $S'$, and $\abs{S'}\ge e^{-C\kappa^8}\abs J$. Choose one such successor for each $J$: they are disjoint subsets of $S$. As $\abs J\ge s_0$, the stopping intervals are finitely many, and so are the successors.
\end{proof}

\subsection{The densities: piece inside piece, the generations}\label{ss:generations}
\noindent\emph{Why one test is not enough.} A successor has density at least $\Delta$ in its hull, and this is all that the test says about it: at which density it is \emph{uniform}, on the cells inside its own, is not known. So every successor is stopped in its turn, at a higher density; and so on, piece inside piece. The densities are those of \S\ref{ss:resolution}: each is $m^{-1/K}$ times the previous one, and the $K$-th is one.

\begin{definition}[Families and generations]\label{def:family}
A \emph{family} $\cF$ of the \emph{generation} $j$, $0\le j<K$, is a finite collection of pairwise disjoint pieces:
\[
\cF=\{E\}\ \ \text{if }j=0;\qquad\text{sparse pieces of the density }m^{1-j/K}\ \ \text{if }j\ge1 .
\]
For every $j$ we call $d:=m^{1-j/K}$ the \emph{density of the family}, and $\Delta:=d\,m^{-1/K}$ the \emph{next density}. To \emph{stop} the family at a level $\kappa$ is to stop each of its pieces at $(\Delta,\kappa)$. The stopping scales form one function $r$ on the union of the pieces; all the successors form the \emph{successor family} $\cF'$; and the \emph{uniform remainder} of $\cF$ at the scale $s$ is the input at the points that then lie in a uniform set:
\begin{equation}\label{eq:Us}
U_s\;:=\;f\sum_{S\in\cF}\one_S\,\one_{\{r<s\le\rho_S\}} .
\end{equation}
\end{definition}

\noindent By Lemma~\ref{lem:stopping}(ii), $\cF'$ is a family of the generation $j+1$, whose pieces have a thinness of at most $C\kappa^8$ --- unless $j=K-1$: then $\Delta=1$, and $\cF'$ is empty. \emph{There are at most $K$ generations.}

\begin{figure}[!ht]
\centering
\resizebox{\textwidth}{!}{\frontsizes%
\begin{tikzpicture}[x=1cm,y=1cm,>=Stealth,
  cell/.style={draw=black!26,line width=0.35pt},
  gzero/.style={fill=blue!24,draw=none},
  gone/.style={fill=blue!58,draw=none},
  gtwo/.style={fill=blue!40!black,draw=none},
  frone/.style={draw=orange!80!black,line width=1.6pt},
  frtwo/.style={draw=red!60!black,line width=1.6pt}]
\def\h{0.6}\def\W{9.6}
\newcommand{\gr}[4]{\fill[gzero] (#1,{(6-#3)*\h}) rectangle (#2,6*\h);\fill[gone] (#1,{(6-#4)*\h}) rectangle (#2,{(6-#3)*\h});\fill[gtwo] (#1,0) rectangle (#2,{(6-#4)*\h});}
\foreach \k/\n in {0/1,1/2,2/4,3/8,4/16,5/32}{
  \draw[cell] (0,{(5-\k)*\h}) rectangle (\W,{(6-\k)*\h});
  \foreach \i in {1,...,\n}{\draw[cell] ({\i*\W/\n},{(5-\k)*\h})--({\i*\W/\n},{(6-\k)*\h});}}
\foreach \a in {0.55,2.56,3.92,5.2,5.78,6.3,6.86,8.16}{\gr{\a}{\a+0.12}{6}{6}}
\foreach \a in {0.24,0.92,2.92,3.5,4.3}{\gr{\a}{\a+0.14}{1}{6}}
\foreach \a in {1.34,1.74,2.14}{\gr{\a}{\a+0.14}{1}{3}}
\foreach \a in {7.42,7.9,9.22}{\gr{\a}{\a+0.14}{2}{6}}
\foreach \a in {8.5,8.74}{\gr{\a}{\a+0.14}{2}{4}}
\draw[frone] (0.03,4*\h+0.03) rectangle (4.77,5*\h-0.03);
\draw[frone] (7.23,3*\h+0.03) rectangle (\W-0.03,4*\h-0.03);
\draw[frtwo] (1.23,2*\h+0.03) rectangle (2.37,3*\h-0.03);
\draw[frtwo] (8.43,1*\h+0.03) rectangle (8.97,2*\h-0.03);
\node[font=\small,inner sep=1pt,text=orange!60!black,anchor=west] at (4.86,4.5*\h) {$I_S$};
\node[font=\small,inner sep=1pt,text=red!55!black,anchor=west] at (2.46,2.5*\h) {$I_{S'}$};
\draw[->,black!70] (-0.28,0)--(-0.28,6*\h+0.5) node[left,font=\footnotesize,black!80,align=right,inner sep=3pt]{scale $s$};
\node[font=\small,anchor=east] at (-0.38,5.5*\h) {$s_1$};
\node[font=\small,anchor=east] at (-0.38,4.5*\h) {$\rho_S$};
\node[font=\small,anchor=east] at (-0.38,2.5*\h) {$\rho_{S'}$};
\draw[->,black!70] (0,0)--(\W+0.42,0);
\node[font=\footnotesize,black!80,anchor=north east,inner sep=2pt] at (\W+0.3,-0.06) {spatial location};
\draw[black,line width=0.6pt,densely dashed] (1.81,-0.02)--(1.81,6*\h);
\fill (1.81,0) circle (2pt); \node[font=\small,anchor=north] at (1.81,-0.05) {$y$};
\node[font=\small,anchor=west] at (9.78,6*\h+0.28) {\emph{above the point $y\in S'\subset S\subset E$:}};
\draw[decorate,decoration={brace,mirror,amplitude=3pt},black!70,line width=0.6pt] (9.86,5*\h+0.04)--(9.86,6*\h-0.03);
\draw[decorate,decoration={brace,mirror,amplitude=3pt},black!70,line width=0.6pt] (9.86,3*\h+0.04)--(9.86,5*\h-0.04);
\draw[decorate,decoration={brace,mirror,amplitude=3pt},black!70,line width=0.6pt] (9.86,0.05)--(9.86,3*\h-0.04);
\fill[gzero] (10.14,5.5*\h-0.12) rectangle (10.44,5.5*\h+0.12);
\fill[gone] (10.14,4*\h-0.12) rectangle (10.44,4*\h+0.12);
\fill[gtwo] (10.14,1.5*\h-0.12) rectangle (10.44,1.5*\h+0.12);
\node[font=\small,anchor=west] at (10.5,5.5*\h) {$\rho_S<s$:\ \ the generation $0$ reads $y$, in $E$};
\node[font=\small,anchor=west] at (10.5,4*\h) {$\rho_{S'}<s\le\rho_S$:\ \ the generation $1$, in $S$};
\node[font=\small,anchor=west] at (10.5,1.5*\h) {$s\le\rho_{S'}$:\ \ the generation $2$, in $S'$};
\end{tikzpicture}%
}
\caption{\textbf{One input, all the generations} \eqref{eq:oneinput}, for $K=3$, in the half plane of Figure~\ref{fig:stopping}: the orange part of that figure is divided again, piece inside piece. The shade tells which generation reads a point at a scale; framed, the cells of the sparse pieces. Every point is read once at every scale.}\label{fig:halfgen}
\end{figure}
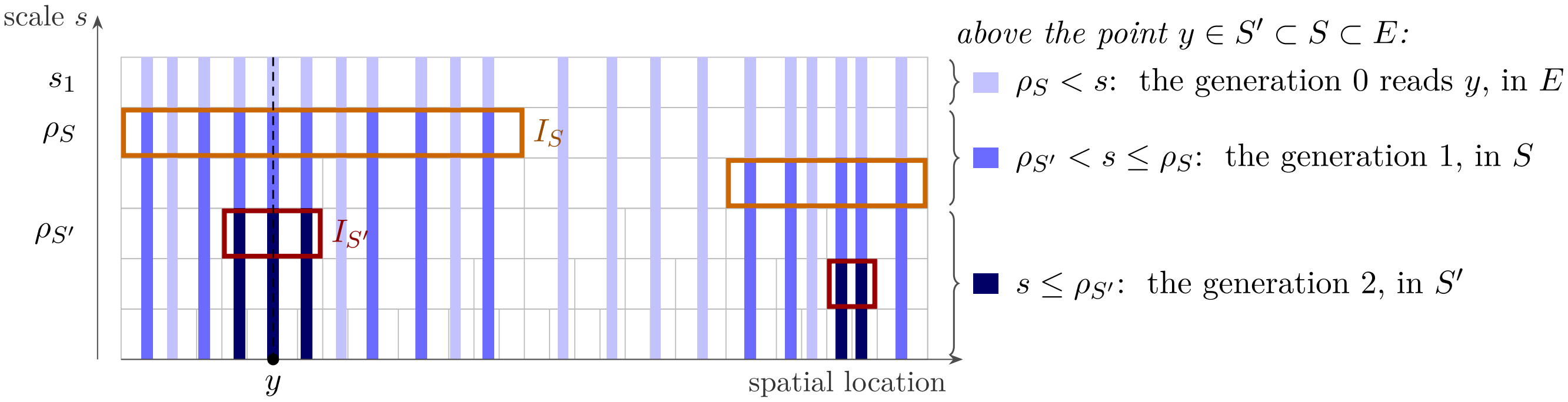

\smallskip\noindent\emph{One input alone: at every scale every point is read by exactly one generation.} We start from $\{E\}$ and stop one generation after the other, at any levels. The pieces that contain a point $y$ are nested, each of them a successor of the previous one; and each exists from the stopping scale of $y$ in the previous one down. So the ranges $r(y)<s\le\rho_S$ of these pieces divide the scales above $y$ (Figure~\ref{fig:halfgen}), and with the generation as a superscript
\begin{equation}\label{eq:oneinput}
f\;=\;U^{(0)}_s+U^{(1)}_s+\dots+U^{(K-1)}_s\qquad\text{at every scale }s .
\end{equation}

\noindent\emph{The hulls of a family of sparse pieces are small.} The pieces are disjoint subsets of $E$, each of density at least $d$ in its hull; hence
\begin{equation}\label{eq:hulls}
\sum_{S\in\cF}\abs{D_S}\ \le\ \frac1d\sum_{S\in\cF}\abs S\ \le\ \frac md\qquad(j\ge1) .
\end{equation}

\subsection{The levels: the order of the tests}\label{ss:incexc}
\noindent From here on both inputs are present, and the index $i=1,2$ returns: the family $\cF_i$ and its density $d_i$, the next density $\Delta_i:=d_i\,m_i^{-1/K}$, the stopping scale $r_i$, the uniform remainder $U_{i,s}$.

\smallskip\noindent\emph{The first idea} is to decompose each input by itself, as in \eqref{eq:oneinput}, at every scale of $\Lambda=\sum_s\Lambda_s$:
\begin{equation}\label{eq:naive}
\Lambda(f_1,f_2,h)=\sum_{j_1=0}^{K-1}\ \sum_{j_2=0}^{K-1}\ \sum_{s_0\le s\le s_1}\Lambda_s\big(U^{(j_1)}_{1,s},\,U^{(j_2)}_{2,s},\,h\big) .
\end{equation}
Both entries of these $K^2$ terms are uniform remainders. \emph{Yet the localizing pair does not apply to them:} the densities are right, the levels are not.

\smallskip\noindent\emph{What the localizing pair asks of the levels.} In a term of \eqref{eq:naive} a piece $S_1$ of the first input meets a piece $S_2$ of the second. The localizing pair lives on the translations of the sparse pieces among them, and it multiplies \emph{both} inputs. By \textup{(W3)} it keeps their uniform sets uniform if these were tested above the thinness of the translations (Proposition~\ref{prop:pair}): if $A\ge1$ bounds the thinness of the sparse pieces among $S_1$ and $S_2$, it is enough that both remainders be uniform at a level
\begin{equation}\label{eq:levelneeded}
\kappa\ \ge\ C_1\big(1+A+\log(1/\Delta_i)\big)\qquad(i=1,2) .
\end{equation}
Now a test at a level $\kappa$ may find pieces with a thinness of up to $C\kappa^8$, larger than $\kappa$. So, to guarantee \eqref{eq:levelneeded}, a uniform remainder is tested more finely than the pieces that it meets were found. \emph{The levels are an order of succession,} and the rule is:
\begin{center}
\emph{the sparse pieces that a uniform remainder meets --- its own, and those of the other input ---\\ must be found \textbf{before} the remainder is tested, at a much lower level.}
\end{center}

\smallskip\noindent\emph{The vicious circle.} The expansion \eqref{eq:naive} breaks the rule, in whatever order the tests are made. What the test of $E_1$ leaves, $U_1^{(0)}$, meets in $U_2^{(1)}$ the pieces that the test of $E_2$ finds; and conversely. \emph{Each input would have to be tested before the other} (Figure~\ref{fig:incexc}).
\begin{figure}[!ht]
\centering
\resizebox{\textwidth}{!}{\frontsizes%
\begin{tikzpicture}[x=1cm,y=1cm,>=Stealth,
  cellok/.style={draw=black!45,fill=blue!6,text width=5.1cm,minimum height=1.62cm,align=center,font=\footnotesize,inner sep=2pt},
  cellbad/.style={draw=red!65!black,line width=0.9pt,fill=red!8,text width=5.1cm,minimum height=1.62cm,align=center,font=\footnotesize,inner sep=2pt},
  hd/.style={align=center,font=\footnotesize}]
\node[font=\small\bfseries] at (10.05,2.98) {the second input, after the test of $E_2$};
\node[hd] at (7.3,2.24) {$U_2^{(0)}$: what the test\\ of $E_2$ \emph{leaves}};
\node[hd] at (12.8,2.24) {$U_2^{(1)}$: on the pieces that the\\ test of $E_2$ \emph{finds}};
\node[font=\small\bfseries,anchor=east,align=right] at (4.4,2.24) {the first input,\\ after the test of $E_1$};
\node[hd,anchor=east,align=right] at (4.4,0.83) {$U_1^{(0)}$: what the test\\ of $E_1$ \emph{leaves}};
\node[hd,anchor=east,align=right] at (4.4,-0.83) {$U_1^{(1)}$: on the pieces that\\ the test of $E_1$ \emph{finds}};
\node[cellok] at (7.3,0.83) {$U_1^{(0)}\times U_2^{(0)}$\\[2pt] no sparse piece: no condition};
\node[cellbad] at (12.8,0.83) {$U_1^{(0)}\times U_2^{(1)}$\\[2pt] \textcolor{red!60!black}{the rule asks that $E_2$ be tested}\\ \textcolor{red!60!black}{\textbf{before} $E_1$}};
\node[cellbad] at (7.3,-0.83) {$U_1^{(1)}\times U_2^{(0)}$\\[2pt] \textcolor{red!60!black}{the rule asks that $E_1$ be tested}\\ \textcolor{red!60!black}{\textbf{before} $E_2$}};
\node[cellok,fill=black!5] at (12.8,-0.83) {$U_1^{(1)}\times U_2^{(1)}$\\[2pt] \textcolor{black!60}{tested later: no obstruction yet}};
\end{tikzpicture}%
}
\caption{\textbf{The vicious circle.} If each input has one decomposition, the two red products of \eqref{eq:naive} ask of the tests of $E_1$ and $E_2$ what cannot hold together.}\label{fig:incexc}
\end{figure}

\subsection{The board of tests: the second input is decomposed afresh}\label{ss:iteration}
\noindent\emph{The way out.} The circle closes because, in \eqref{eq:naive}, \emph{one and the same} decomposition of the second input meets all the generations of the first. Nothing requires this. Decompose the first input alone:
\begin{equation}\label{eq:incexc}
\Lambda(f_1,f_2,h)\;=\;\sum_{j=0}^{K-1}\ \sum_{s_0\le s\le s_1}\Lambda_s\big(U^{(j)}_{1,s},\,f_2,\,h\big) .
\end{equation}
In each of these $K$ terms the second input is still whole: \emph{it may be decomposed in a way that depends on $j$.} The remainder $U^{(j)}_1$ stands between two tests of the first input: one finds its pieces, the other leaves it. \emph{Between the two we place a whole decomposition of the second input:}
\begin{itemize}[leftmargin=1.6em,itemsep=1pt,topsep=2pt]
\item \emph{after the first,} so that the second input is tested after the pieces that it meets have been found;
\item \emph{before the second,} so that the remainder of the first input is tested after all the pieces of the second are found.
\end{itemize}
\noindent\emph{The order of the tests} is therefore that of a board (Figure~\ref{fig:board}(a)). Its row $j=0,\dots,K-1$ belongs to the generation $j$ of the first input: $K$ tests of the second input, one for each of its generations $k<K$, and then \emph{one} test of the first. The $K(K+1)$ tests are numbered in this order, row after row, and the $n$-th is made at the level $\kappa_n$, where
\[
\kappa_1:=C_0\log\frac2{\mm},\qquad\kappa_{n+1}:=C_0\,\kappa_n^8,\qquad R:=\kappa_{K(K+1)+1} ,
\]
with a large absolute constant $C_0$. \emph{So each level is far above the thinness of everything that the earlier tests have found} (Lemma~\ref{lem:stopping}(ii)). The levels rise fast, but as $K$ is fixed they enter the bound through powers of $R$ only, that is, through logarithms.

\smallskip\noindent\emph{For $K=2$} the tests $1,2$ and $4,5$ are two decompositions of the second input, and the tests $3$ and $6$ are those of the first. The set $E_1$ is tested once, by the test $3$, and the set $E_2$ twice: by the test $1$, for the red product $U_1^{(0)}\times U_2^{(1)}$ of Figure~\ref{fig:incexc}, and again by the test $4$, for $U_1^{(1)}\times U_2^{(0)}$. \emph{The circle is open.}

\begin{leitbox}{The construction: one decomposition of the first input, and $K$ of the second}
\begin{enumerate}[label=\textup{(\arabic*)},leftmargin=2em,itemsep=1pt,topsep=1pt]
\item \emph{The first input, once.} Starting from $\{E_1\}$, the family $\cF_1^{(j)}$ of the generation $j$ is stopped by the last test of the row $j$. Its uniform remainder is $U^{(j)}_{1,s}$; its successors form the family $\cF_1^{(j+1)}$.
\item \emph{The second input, afresh in each row $j$.} Starting from $\{E_2\}$, the family $\cF_2^{(j,k)}$ of the generation $k$ is stopped by the test number $k+1$ of the row $j$. Its uniform remainder is $U^{(j,k)}_{2,s}$; its successors form the family $\cF_2^{(j,k+1)}$.
\item \emph{The products.} By \eqref{eq:incexc}, and by \eqref{eq:oneinput} for the second input in the row $j$,
\begin{equation}\label{eq:stage}
\Lambda(f_1,f_2,h)\;=\;\sum_{j=0}^{K-1}\ \sum_{k=0}^{K-1}\ \sum_{s_0\le s\le s_1}\Lambda_s\big(U^{(j)}_{1,s},\,U^{(j,k)}_{2,s},\,h\big) .
\end{equation}
\end{enumerate}
\end{leitbox}
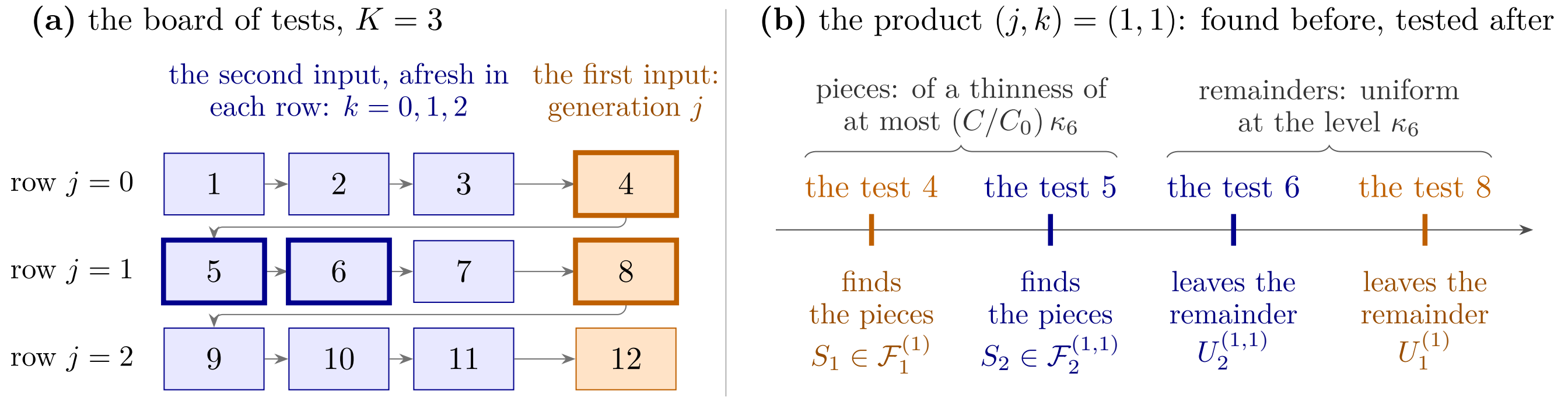
\begin{figure}[!ht]
\centering
\resizebox{\textwidth}{!}{\frontsizes%
\begin{tikzpicture}[x=1cm,y=1cm,>=Stealth,
  two/.style={draw=blue!55!black,fill=blue!9,minimum width=1.2cm,minimum height=0.74cm,font=\small,inner sep=1pt},
  one/.style={draw=orange!75!black,fill=orange!22,minimum width=1.2cm,minimum height=0.74cm,font=\small,inner sep=1pt},
  mk/.style={line width=1.7pt}]
\node[font=\small,anchor=west] at (-1.65,4.05) {\textbf{(a)} the board of tests, $K=3$};
\node[font=\footnotesize,blue!50!black,align=center] at (2.2,3.2) {the second input, afresh in\\[-1pt] each row: $k=0,1,2$};
\node[font=\footnotesize,orange!60!black,align=center] at (5.65,3.2) {the first input:\\[-1pt] generation $j$};
\foreach \j/\y/\a/\b/\c/\d in {0/2.1/1/2/3/4,1/1.05/5/6/7/8,2/0/9/10/11/12}{
  \node[font=\footnotesize,anchor=east] at (-0.12,\y) {row $j=\j$};
  \node[two] (k\j0) at (0.7,\y) {$\a$}; \node[two] (k\j1) at (2.2,\y) {$\b$}; \node[two] (k\j2) at (3.7,\y) {$\c$};
  \node[one] (l\j) at (5.65,\y) {$\d$};
  \draw[->,black!55] (k\j0)--(k\j1); \draw[->,black!55] (k\j1)--(k\j2); \draw[->,black!55] (k\j2)--(l\j);}
\foreach \a/\b in {0/1,1/2}{\draw[->,black!55,rounded corners=3pt] (l\a.south)--++(0,-0.14)-|(k\b0.north);}
\draw[orange!75!black,mk] (l0.north west) rectangle (l0.south east); \draw[blue!55!black,mk] (k10.north west) rectangle (k10.south east);
\draw[blue!55!black,mk] (k11.north west) rectangle (k11.south east); \draw[orange!75!black,mk] (l1.north west) rectangle (l1.south east);
\draw[black!30] (6.85,-0.45)--(6.85,4.2);
\node[font=\small,anchor=west] at (7.1,4.05) {\textbf{(b)} the product $(j,k)=(1,1)$: found before, tested after};
\draw[->,black!70] (7.45,1.55)--(16.55,1.55);
\foreach \x/\c/\n in {8.6/orange!75!black/4,10.75/blue!55!black/5,12.95/blue!55!black/6,15.25/orange!75!black/8}{
  \draw[\c,mk] (\x,1.36)--(\x,1.74); \node[font=\small,\c,anchor=south] at (\x,1.8) {the test $\n$};}
\node[font=\footnotesize,orange!60!black,align=center,anchor=north] at (8.6,1.2) {finds\\[-1pt] the pieces\\[1pt] $S_1\in\cF_1^{(1)}$};
\node[font=\footnotesize,blue!50!black,align=center,anchor=north] at (10.75,1.2) {finds\\[-1pt] the pieces\\[1pt] $S_2\in\cF_2^{(1,1)}$};
\node[font=\footnotesize,blue!50!black,align=center,anchor=north] at (12.95,1.2) {leaves the\\[-1pt] remainder\\[1pt] $U_2^{(1,1)}$};
\node[font=\footnotesize,orange!60!black,align=center,anchor=north] at (15.25,1.2) {leaves the\\[-1pt] remainder\\[1pt] $U_1^{(1)}$};
\draw[decorate,decoration={brace,amplitude=4pt},black!65] (7.8,2.42)--(11.55,2.42);
\node[font=\footnotesize,black!80,align=center] at (9.68,3.02) {pieces: of a thinness of\\[-1pt] at most $(C/C_0)\,\kappa_6$};
\draw[decorate,decoration={brace,amplitude=4pt},black!65] (12.15,2.42)--(16.05,2.42);
\node[font=\footnotesize,black!80,align=center] at (14.1,3.02) {remainders: uniform\\[-1pt] at the level $\kappa_6$};
\end{tikzpicture}%
}
\caption{\textbf{The board of tests.} The number in a square is the place of the test in the succession: the later a test, the higher its level. (a) Between two tests of the first input the second input is decomposed afresh. (b) So, in every product, the pieces of \emph{both} inputs are found before \emph{both} remainders are tested: here by the tests $4$ and $5$, and by the tests $6$ and $8$ (thick squares).}\label{fig:board}
\end{figure}

\enlargethispage{\baselineskip}
\begin{proposition}[The $K^2$ products]\label{prop:retained}
The form is the sum \eqref{eq:stage} of $K^2$ products. In the product $(j,k)$ write $\cF_1:=\cF_1^{(j)}$, $\cF_2:=\cF_2^{(j,k)}$ and $U_{1,s}:=U^{(j)}_{1,s}$, $U_{2,s}:=U^{(j,k)}_{2,s}$. Then, for $i=1,2$:
\begin{enumerate}[label=\textup{(\alph*)},leftmargin=2em,itemsep=1pt,topsep=3pt]
\item \textup{The entries are uniform remainders:} $U_{i,s}=f_i\sum_{S\in\cF_i}\one_S\,\one_{\{r_i<s\le\rho_S\}}$, where $\cF_i$ is a family of the input $i$, of density $d_i$, and $r_i$ is its stopping scale at the next density $\Delta_i=d_i\,m_i^{-1/K}$. For every piece $S\in\cF_i$ and every cell $I$ with $s_0\le\abs I\le\rho_S$, the set $S\cap I\cap\{r_i<\abs I\}$ is uniform at $(\Delta_i,\kappa)$ on $I$, at one level $\kappa$, the same for both inputs.
\item \textup{The level is above the thinness:} \eqref{eq:levelneeded} holds, with one bound $A$, for all the pieces $S_1\in\cF_1$ and $S_2\in\cF_2$.
\item \textup{Everything is bounded by $R$:} the levels, the thinness of all the sparse pieces and the numbers of blocks \eqref{eq:block} are at most $R$; all the stopping intervals of the construction have a total length of at most $e^R$; and $R\le C_K\big(1+\log\frac1{\mm}\big)^{C_K}$.
\end{enumerate}
\end{proposition}

\begin{proof}
Let $n$ be the number of the test that stops the family $\cF_2=\cF_2^{(j,k)}$ of the second input, and let $\kappa:=\kappa_n$ (Figure~\ref{fig:board}(b), where $n=6$).

\textup{(a)} \emph{Both remainders are tested by the test $n$ or after it.} The family $\cF_2$ is stopped by the test $n$, and $\cF_1$ by the last test of the row. By Lemma~\ref{lem:stopping}(i) the sets $S\cap I\cap\{r_i<\abs I\}$ are uniform at the level of their own test, hence at every lower level (\S\ref{ss:uniformdef}\,(i)). The formula for $U_{i,s}$ is \eqref{eq:Us}.

\textup{(b)} \emph{The pieces of both inputs are found before the test $n$.} The sparse pieces of $\cF_1$ were found by the last test of the previous row, and those of $\cF_2$ by the test $n-1$. So the thinness of all these pieces is at most $A:=\max(1,C\kappa_{n-1}^8)\le(C/C_0)\,\kappa$ (for $n=1$ there are none, and $A:=1$). Also $\log(1/\Delta_i)\le\log(1/m_i)\le\kappa_1/C_0\le\kappa/C_0$. For large $C_0$ this is \eqref{eq:levelneeded}.

\textup{(c)} The thinness of every sparse piece is at most $C$ times the eighth power of the last level, that is, $(C/C_0)\,R$, and the numbers of blocks are at most $C\big(1+(C/C_0)R\big)\le R$, by \eqref{eq:block}, if $C_0$ is large. Each of the $K(K+1)$ tests has stopping intervals of a total length of at most $e^{(C/C_0)R}$ (Lemma~\ref{lem:stopping}(iii), summed over the pieces of the family); their sum is at most $e^R$ if $C_0$ is large. Finally, $\kappa_n\le(C_0\kappa_1)^{8^{n-1}}$.
\end{proof}

\noindent\textbf{Where we stand.} The inputs have selected the resolution: \eqref{eq:stage} loses nothing, and in every product each input is read at the density next to that of its family, so that the loss $m_i^{-1/K}$ of one generation will enter once. \emph{Still missing:} what a point contributes changes with the scale, and a tree needs one function for all its scales.\leads{How does a tri-tile read the stopping scales? (Section~\ref{sec:counts})}
\section{Reading the resolution: how a tri-tile reads the stopping scales}\label{sec:counts}

\begin{goal}
\textbf{The question} \textup{(c)} \textbf{of Section~\ref{sec:strategy}.} In a product of Proposition~\ref{prop:retained} a tri-tile of scale $s$ reads the input at a point $y$ only if $r_i(y)<s$: a condition on the tri-tile and on the point \emph{together}. The count of trees asks for fixed functions \eqref{eq:reads}: every tri-tile has a \emph{label}, known from its spatial location alone, and all the tri-tiles with one label read \emph{one} function, the \emph{component} of the label.

\textbf{The idea.} In the half plane of the spatial locations and of the scales, the stopping scales lie on nearly horizontal lines, the \emph{resolution lines}, numbered from the top. \emph{A tri-tile reads a point near it exactly when it lies above the line of the point} (Lemma~\ref{lem:decision}). The number of its line is known from the point alone; whether a tri-tile lies above a given line, from the tri-tile alone.

\textbf{Proved here.} The lines are made of nearly flat \emph{tents}, set up over the stopping intervals (\S\ref{ss:tents}). They are read in dyadic groups, which give the \emph{labels} (\S\ref{ss:labels}); the \emph{cells} of a label are as long as its line is high (\S\ref{ss:cells}). \emph{For each label we are back to one line,} and the count of trees applies (Proposition~\ref{prop:reads}).
\end{goal}

\subsection{What is asked, and the model of one line}\label{ss:oneline}
\noindent\emph{The setting.} We fix a product of Proposition~\ref{prop:retained} and one of its two inputs, whose index we omit until \S\ref{ss:errors}: its family $\cF$, with the stopping scale $r$, the next density $\Delta$ and the level $\kappa$ of the product; and a piece $S\in\cF$. We also fix two scales $L\le T\le\rho_S$ and consider the tri-tiles of the scales $s\in[L,T]$ only: later, the scales of a \emph{block}, which one localizing pair serves (Definition~\ref{def:blocks}). By \eqref{eq:Us} such a tri-tile reads $f\one_S$ at the points $y$ with $r(y)<s$, and at no other point of $S$.

\smallskip\noindent\emph{What the count of trees asks} (\S\ref{ss:cellcount}). Labels, components, and for each label $b$ a partition of $\R$ into dyadic intervals, the \emph{cells} of $b$, such that
\begin{enumerate}[label=\textup{(\arabic*)},leftmargin=2.2em,itemsep=1pt,topsep=2pt]
\item \emph{the functions are fixed:} a tri-tile $\vP$ reads the component of its label, which depends on $I_{\vP}$ only;
\item \emph{the cells are not too long:} near a cell of $b$ no tri-tile with the label $b$ is much shorter \eqref{eq:cells};
\item \emph{the cells are not too short:} a cell of $b$ is longer than the stopping scales of the points of the component in it. These points then lie in a uniform set, and the three numbers \eqref{eq:three} are small.
\end{enumerate}

\begin{figure}[!ht]
\centering
\resizebox{\textwidth}{!}{\frontsizes%
\begin{tikzpicture}[x=1cm,y=1cm,>=Stealth,
  tt/.style={rectangle,fill=green!45!black,inner sep=2.6pt},
  ti/.style={green!45!black,line width=1.1pt},
  cellb/.style={fill=blue!10,draw=blue!50!black,line width=0.5pt},
  stp/.style={line width=4.2pt,orange!55},
  lone/.style={draw=black!88,line width=1.3pt},
  ltwo/.style={draw=blue!60!black,line width=1.3pt,dash pattern=on 5pt off 2pt},
  jump/.style={draw=black!55,line width=0.5pt,densely dotted}]
\node[font=\small,anchor=west] at (-0.75,3.72) {\textbf{(a)} one stopping scale $t$: one line};
\draw[->,black!70] (0,0)--(8.35,0);
\draw[->,black!70] (0,0)--(0,3.4) node[left,font=\footnotesize,black!80,inner sep=2pt]{scale};
\foreach \a in {0.35,0.62,1.5,1.75,2.55,3.3,3.55,4.75,5.5,5.72,6.9,7.45}{
  \fill[blue!50] (\a,1.0) rectangle (\a+0.1,3.2);
  \fill[orange!85!red] (\a,0) rectangle (\a+0.1,1.0);}
\draw[lone] (0,1.0)--(8.1,1.0);
\node[font=\small,anchor=east] at (-0.08,1.0) {$t$};
\foreach \k in {0,...,3}{\draw[cellb] (2*\k+0.04,-0.46) rectangle (2*\k+1.96,-0.17);}
\node[font=\footnotesize,blue!45!black] at (3.0,-0.32) {$I$};
\draw[ti] (2,1.5)--(4,1.5); \node[tt] at (3,1.5) {};
\draw[ti] (4,3.0)--(8,3.0); \node[tt] at (6,3.0) {};
\draw[ti] (6,0.72)--(7,0.72); \node[tt] at (6.5,0.72) {};
\node[font=\footnotesize,fill=white,inner sep=1.5pt,text=green!30!black,anchor=west] at (3.75,1.98) {$s>t$: it reads all the points};
\node[font=\footnotesize,fill=white,inner sep=1.5pt,text=green!30!black,anchor=east] at (5.9,0.66) {$s\le t$: it reads nothing};
\draw[black!25] (8.75,-0.5)--(8.75,3.9);
\begin{scope}[xshift=9.75cm]
\def\u{0.9}\def\q{0.68}
\node[font=\small,anchor=west] at (-0.55,3.72) {\textbf{(b)} several stopping intervals: lines that jump};
\draw[->,black!70] (0,0)--(7.55,0) node[below,font=\small,black!85,inner sep=2pt]{$v$};
\draw[->,black!70] (0,0)--(0,3.4);
\foreach \a/\b/\t in {0/4/4,2/4/2,6/8/2,6/7/1}{\draw[stp] (\a*\u,\t*\q)--(\b*\u,\t*\q);}
\foreach \x/\t in {1.1/4,3.25/2,6.4/1}{\fill[orange!85!red] (\x*\u-0.05,0) rectangle (\x*\u+0.05,\t*\q); \fill[blue!50] (\x*\u-0.05,\t*\q) rectangle (\x*\u+0.05,3.2);}
\draw[lone] (0,4*\q)--(4*\u,4*\q) (4*\u,0.015)--(6*\u,0.015) (6*\u,2*\q)--(8*\u,2*\q);
\draw[ltwo] (2*\u,2*\q)--(4*\u,2*\q) (6*\u,1*\q)--(7*\u,1*\q);
\draw[jump] (4*\u,4*\q)--(4*\u,0) (6*\u,0)--(6*\u,2*\q) (2*\u,0)--(2*\u,2*\q) (7*\u,1*\q)--(7*\u,0);
\foreach \x/\t in {1.1/4,3.25/2,6.4/1}{\fill (\x*\u,\t*\q) circle (2.3pt);}
\node[font=\small,anchor=north west,inner sep=2pt] at (3.31*\u,2*\q-0.03) {$y$};
\node[font=\footnotesize,anchor=west,inner sep=2pt] at (4.04*\u,4*\q) {the first line};
\node[font=\footnotesize,blue!50!black,anchor=south west,inner sep=1pt] at (0.98*\u,2*\q+0.12) {the second};
\draw[ti] (4*\u+0.03,1.5*\q)--(6*\u-0.03,1.5*\q); \node[tt] at (5*\u,1.5*\q) {};
\node[font=\small,green!30!black,anchor=north,inner sep=3pt] at (5*\u,1.5*\q-0.06) {$I$};
\draw[->,densely dotted,green!35!black,line width=0.9pt] (5*\u-0.12,1.5*\q+0.1) to[out=150,in=20] (3.25*\u+0.12,2*\q+0.06);
\end{scope}
\end{tikzpicture}%
}
\caption{\textbf{One line, and several.} (a) A horizontal line separates the tri-tiles that read the points from those that do not, and the cells $I$ (blue) are, up to the factor two, as long as the line is high. The bars are those of Figure~\ref{fig:stopping}. (b) Stopping intervals (orange), each at the height of its length: every stopped point lies on a line. But the lines jump: the tri-tile above $I$ lies above both of them, and must not read $y$, although its tail reaches $y$.}\label{fig:models}
\end{figure}
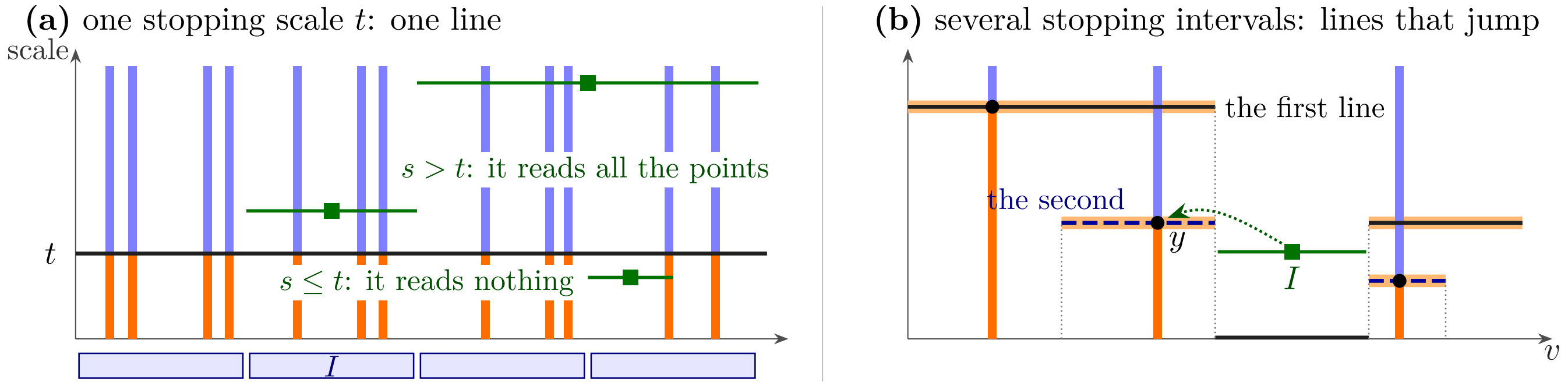

\smallskip\noindent\emph{The model: one stopping scale, one line.} Suppose that $r(y)=t$ for all $y\in S$, with $L\le t<T$. A tri-tile of scale $s>t$ reads all of $f\one_S$; one of scale $s\le t$ reads nothing. One label is enough: its tri-tiles are those with $s\ge2t$, its component is $f\one_S$, its cells are the dyadic intervals of length $2t$. \emph{In the half plane a horizontal line separates the points from the tri-tiles that read them, and the cells are, up to the factor two, as long as the line is high} (Figure~\ref{fig:models}(a)).

\noindent\emph{In general there are several lines.} A test removes from a cell only some of the points of $S$, so that several stopping scales occur above one and the same location (Figure~\ref{fig:stopping}). But they are the lengths of stopping intervals, and \emph{the stopping intervals that contain a location $v$ are nested:} from the longest to the shortest, their lengths are the heights above $v$ of a first line, of a second line, and so on; and every point $y$ with $r(y)>0$ lies on one of these lines, that of its own stopping interval (Figure~\ref{fig:models}(b)).

\smallskip\noindent\emph{What is still missing.} The lines jump at the endpoints of the stopping intervals; and a wave packet has tails, so that the tri-tiles above $I$ also read points outside $I$, beyond the jumps. So \emph{a stopping interval must be seen from outside} nearly as well as from inside.

\subsection{Tents: the stopping scales lie on nearly horizontal lines}\label{ss:tents}
\noindent\emph{What is used of Section~\ref{sec:stopping}.} Three facts, and nothing else:
\begin{enumerate}[label=\textup{(S\arabic*)},leftmargin=2.8em,itemsep=1pt,topsep=2pt]
\item $r(y)$ is $0$ or a dyadic scale; a point $y$ with $r(y)>0$ lies in a stopping interval of length $r(y)$;
\item all the stopping intervals have a total length of at most $e^R$ (Proposition~\ref{prop:retained}(c));
\item for every cell $I$ with $s_0\le\abs I\le\rho_S$, the set $S\cap I\cap\{r<\abs I\}$ is uniform at $(\Delta,\kappa)$ on $I$ (Proposition~\ref{prop:retained}(a)).
\end{enumerate}

\smallskip\noindent\emph{Tents.} Let $\cI$ be the set of all the stopping intervals of the construction of Section~\ref{sec:stopping}, of both inputs and of all the stoppings; it is finite, and $\sum_{J\in\cI}\abs J\le e^R$ by \textup{(S2)}. In the half plane we draw each $J\in\cI$ at the height $\abs J$ and continue it on both sides, going down with a small slope: over $J$ stands a \emph{tent}, whose height above the location $v$ is
\begin{equation}\label{eq:tent}
h_J(v):=\Big(\abs J-\frac{\dist(v,J)}\Gamma\Big)_+,\qquad\Gamma:=e^{2R} .
\end{equation}
(The number $\Gamma$ is so large that the points farther than $\Gamma s/4$ from a tri-tile of scale $s$ will not matter, while $\log\Gamma=2R$.)

\smallskip\noindent\emph{The resolution lines.} Let $\cL_1(v)\ge\cL_2(v)\ge\dots$ be the heights of the tents above $v$, in decreasing order, followed by zeros. The graph of $\cL_n$ is the $n$-th \emph{resolution line}.
\begin{itemize}[leftmargin=1.6em,itemsep=2pt,topsep=2pt]
\item \emph{The lines are nearly horizontal:}
\begin{equation}\label{eq:flatlines}
\abs{\cL_n(v)-\cL_n(w)}\ \le\ \frac{\abs{v-w}}\Gamma\qquad(v,w\in\R) ;
\end{equation}
if $\cL_n(v)>0$, at least $n$ tents have a height of $\cL_n(v)$ or more above $v$, and each loses at most $\abs{v-w}/\Gamma$ on the way to $w$.
\item \emph{Every point lies on a line:} for $y\in S$ let
\begin{equation}\label{eq:zy}
z(y):=1+\#\big\{J\in\cI:\ h_J(y)>r(y)\big\} ;\qquad\text{then}\qquad\cL_{z(y)}(y)=r(y) .
\end{equation}
If $r(y)>0$, the tent over the stopping interval of $y$ has exactly the height $r(y)$ above $y$, and the $z(y)-1$ higher tents come before it; if $r(y)=0$, all the tents of positive height come before. The $z(y)$-th line is \emph{the line of $y$.}
\end{itemize}
\noindent\emph{One family of lines holds all the stopping scales of the construction,} those of both inputs, of all the generations and of all the rows of the board.

\begin{figure}[!ht]
\centering
\resizebox{\textwidth}{!}{\frontsizes%
\begin{tikzpicture}[x=1cm,y=1cm,>=Stealth,
  tt/.style={rectangle,fill=green!45!black,inner sep=2.8pt},
  pt/.style={circle,draw=black,line width=0.9pt,fill=white,font=\footnotesize\bfseries,inner sep=0.6pt,minimum size=12pt},
  ti/.style={green!45!black,line width=1.1pt},
  lone/.style={draw=black!88,line width=1.6pt},
  ltwo/.style={draw=blue!60!black,line width=1.5pt,dash pattern=on 6pt off 2.5pt},
  lthree/.style={draw=violet!80!black,line width=1.5pt,dash pattern=on 1.6pt off 1.8pt},
  stopint/.style={line width=3pt,orange!80!black}]
\begin{scope}
\clip (0,0) rectangle (13.9,3.72);
\fill[orange!9] (-9.8286,0)--(1.6,3.2)--(4.8,3.2)--(16.2286,0)--cycle;
\fill[orange!17] (-2.5143,0)--(3.2,1.6)--(4.8,1.6)--(10.5143,0)--cycle;
\fill[orange!17] (5.4857,0)--(11.2,1.6)--(12.8,1.6)--(18.5143,0)--cycle;
\foreach \x/\t in {3.8/3.2,4.5/1.6,12.1/1.6}{\fill[orange!85!red] (\x-0.05,0) rectangle (\x+0.05,\t); \fill[blue!50] (\x-0.05,\t) rectangle (\x+0.05,3.72);}
\fill[blue!50] (8.55,0) rectangle (8.65,3.72);
\draw[lone] (0,2.752)--(1.6,3.2)--(4.8,3.2)--(10.857,1.504)--(11.2,1.6)--(12.8,1.6)--(13.9,1.292);
\draw[ltwo] (0,0.704)--(3.2,1.6)--(4.8,1.6)--(8.0,0.704)--(10.857,1.504)--(13.9,0.652);
\draw[lthree] (5.4857,0)--(8.0,0.704)--(10.5143,0);
\end{scope}
\draw[->,black!70] (0,0)--(14.35,0) node[below,font=\small,black!85]{$v$};
\draw[->,black!70] (0,0)--(0,3.95) node[left,font=\footnotesize,black!80,inner sep=3pt]{scale};
\draw[stopint] (1.6,-0.09)--(4.8,-0.09); \draw[stopint] (3.2,-0.25)--(4.8,-0.25); \draw[stopint] (11.2,-0.09)--(12.8,-0.09);
\node[font=\small,orange!55!black,anchor=east,inner sep=2pt] at (1.58,-0.13) {$J_1$};
\node[font=\small,orange!55!black,anchor=west,inner sep=2pt] at (4.85,-0.3) {$J_2$};
\node[font=\small,orange!55!black,anchor=west,inner sep=2pt] at (12.85,-0.19) {$J_3$};
\draw[dashed,black!40,line width=0.4pt] (0,3.2)--(1.6,3.2) (0,1.6)--(3.2,1.6);
\node[font=\small,anchor=east] at (-0.06,3.2) {$\abs{J_1}$};
\node[font=\small,anchor=east] at (-0.06,1.6) {$\abs{J_2}$};
\node[font=\small,anchor=south west,inner sep=1pt] at (5.15,3.14) {the first line $\cL_1$};
\node[font=\small,blue!50!black,anchor=west,inner sep=1pt] at (0.22,0.42) {the second, $\cL_2$};
\node[font=\small,violet!70!black,anchor=west,inner sep=1pt] at (9.55,0.72) {the third, $\cL_3$};
\draw[densely dotted,green!35!black,line width=0.8pt] (3.543,2.4)--(9.257,2.4);
\draw[green!35!black,line width=0.6pt] (3.543,2.3)--(3.543,2.5) (9.257,2.3)--(9.257,2.5);
\draw[ti] (4.8,2.4)--(8.0,2.4); \node[tt] at (6.4,2.4) {}; \node[font=\small,green!30!black,anchor=north,inner sep=3pt] at (6.4,2.3) {$\vP$};
\node[font=\footnotesize,green!30!black,anchor=south,inner sep=1.5pt] at (9.257,2.52) {$\Gamma s/4$};
\draw[ti] (11.2,2.4)--(13.9,2.4); \draw[ti,densely dotted] (13.9,2.4)--(14.4,2.4); \node[tt] at (12.8,2.4) {}; \node[font=\small,green!30!black,anchor=south,inner sep=3pt] at (12.8,2.5) {$\vec Q$};
\node[pt] at (3.8,3.2) {1}; \node[pt] at (4.5,1.6) {2}; \node[pt] at (12.1,1.6) {1}; \node[pt] at (8.6,0) {4};
\node[font=\small,anchor=south east,inner sep=1.5pt] at (3.66,3.3) {$y_1$};
\node[font=\small,anchor=south west,inner sep=1.5pt] at (4.64,1.7) {$y_2$};
\node[font=\small,anchor=south west,inner sep=1.5pt] at (12.24,1.7) {$y_3$};
\node[font=\small,anchor=north] at (8.6,-0.2) {$y_0$};
\end{tikzpicture}%
}
\caption{\textbf{Tents, and the resolution lines.} Over the stopping intervals $J_1,J_2,J_3$ stand three tents (shaded); at each location the first line is as high as the highest tent, the second as high as the second, and so on. In a point stands the number of its line: $r(y_0)=0$, and $y_0$ lies on the fourth line, at the height zero. \emph{A tri-tile reads the points whose line passes below it:} $\vP$, which lies above all the lines except the first, reads, within the distance $\Gamma s/4$ (dotted), $y_2$ and $y_0$, and not $y_1$; $\vec Q$ lies above all the lines, and reads $y_3$. (The slopes are exaggerated.)}\label{fig:tents}
\end{figure}
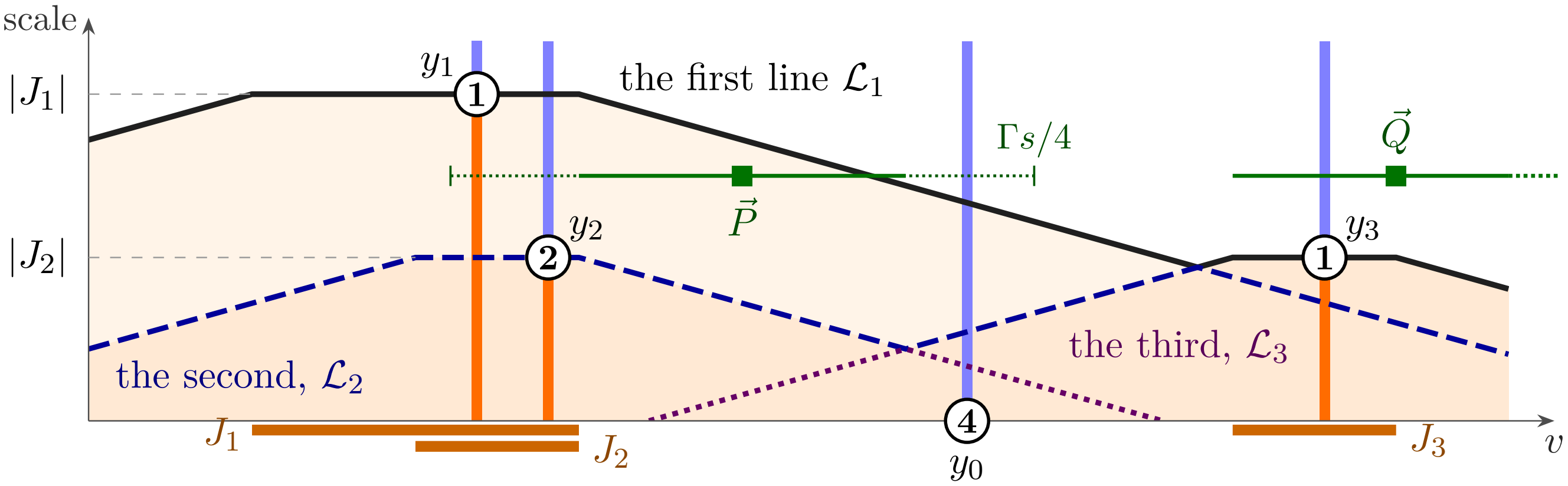

\smallskip\noindent\emph{Above a line.} A dyadic interval $I$ of length $s$, and with it the tri-tiles above $I$, is placed at the point $\big(c(I),\frac34s\big)$ of the half plane: as the scales are dyadic, a stopping scale is at least $s$ or at most $\frac12s$, and $\frac34s$ lies between the two. We say that $I$ \emph{lies above the $n$-th line} if $\cL_n(c(I))<\frac34s$ (Figure~\ref{fig:tents}).

\begin{lemma}[A tri-tile reads the points whose line passes below it]\label{lem:decision}
Let $I$ be a dyadic interval of length $s$, and $y\in S$ a point with $\abs{c(I)-y}<\Gamma s/4$. Then
\[
r(y)<s\qquad\Longleftrightarrow\qquad I\ \text{lies above the line of }y .
\]
\end{lemma}

\begin{figure}[!ht]
\centering
\resizebox{\textwidth}{!}{\frontsizes%
\begin{tikzpicture}[x=1cm,y=1cm,>=Stealth,
  tt/.style={rectangle,fill=green!45!black,inner sep=2.8pt},
  line/.style={draw=black!88,line width=1.5pt},
  ht/.style={dashed,black!40,line width=0.4pt}]
\begin{scope}
\node[font=\small,anchor=west] at (-0.75,3.2) {\textbf{(a)} $r(y)<s$: the line of $y$ passes below $I$};
\draw[->,black!70] (0,0)--(7.45,0) node[below,font=\small,black!85,inner sep=2pt]{$v$};
\draw[->,black!70] (0,0)--(0,2.85);
\foreach \t/\l in {1.8/{\frac34s},1.2/{\frac12s}}{\draw[ht] (0,\t)--(7.25,\t); \node[font=\small,anchor=east,inner sep=2pt] at (-0.04,\t) {$\l$};}
\draw[densely dotted,black!55] (6.4,0)--(6.4,1.8); \node[font=\small,anchor=north,inner sep=2pt] at (6.4,-0.03) {$c(I)$};
\node[font=\small,anchor=north,inner sep=2pt] at (0.9,-0.06) {$y$};
\fill[orange!18] (0.9,1.0)--(6.4,1.6)--(6.4,0.4)--cycle;
\fill[orange!85!red] (0.84,0) rectangle (0.96,1.0); \fill[blue!50] (0.84,1.0) rectangle (0.96,2.7);
\draw[line] (0.15,0.95)--(0.9,1.0)--(2.3,1.12)--(3.3,1.03)--(4.7,1.17)--(5.6,1.17)--(7.2,1.31);
\fill (0.9,1.0) circle (2.4pt);
\node[font=\small,anchor=north west,inner sep=2.5pt] at (0.98,0.98) {$r(y)$};
\draw[green!45!black,line width=1.1pt] (5.75,1.8)--(7.05,1.8); \node[tt] at (6.4,1.8) {};
\node[font=\small,green!30!black,anchor=south,inner sep=3pt] at (6.4,1.88) {$I$};
\node[font=\footnotesize,anchor=south west,inner sep=1pt] at (2.35,1.3) {the line of $y$};
\end{scope}
\draw[black!25] (8.05,-0.45)--(8.05,3.4);
\begin{scope}[xshift=9.4cm]
\node[font=\small,anchor=west] at (-0.75,3.2) {\textbf{(b)} $r(y)\ge s$: it does not};
\draw[->,black!70] (0,0)--(7.45,0) node[below,font=\small,black!85,inner sep=2pt]{$v$};
\draw[->,black!70] (0,0)--(0,2.85);
\foreach \t/\l in {1.2/{\frac34s},1.6/{s}}{\draw[ht] (0,\t)--(7.25,\t); \node[font=\small,anchor=east,inner sep=2pt] at (-0.04,\t) {$\l$};}
\draw[densely dotted,black!55] (6.4,0)--(6.4,1.2); \node[font=\small,anchor=north,inner sep=2pt] at (6.4,-0.03) {$c(I)$};
\node[font=\small,anchor=north,inner sep=2pt] at (0.9,-0.06) {$y$};
\fill[orange!18] (0.9,1.6)--(6.4,2.0)--(6.4,1.2)--cycle;
\fill[orange!85!red] (0.84,0) rectangle (0.96,1.6); \fill[blue!50] (0.84,1.6) rectangle (0.96,2.7);
\draw[line] (0.15,1.6)--(1.5,1.6)--(2.9,1.52)--(4.0,1.59)--(5.4,1.49)--(7.2,1.44);
\fill (0.9,1.6) circle (2.4pt);
\node[font=\small,anchor=south west,inner sep=2.5pt] at (0.98,1.62) {$r(y)$};
\draw[green!45!black,line width=1.1pt] (5.97,1.2)--(6.83,1.2); \node[tt] at (6.4,1.2) {};
\node[font=\small,green!30!black,anchor=north west,inner sep=3pt] at (6.45,1.12) {$I$};
\node[font=\footnotesize,anchor=south west,inner sep=1pt] at (3.0,1.72) {the line of $y$};
\end{scope}
\end{tikzpicture}%
}
\caption{\textbf{The proof of Lemma~\ref{lem:decision}.} Between $y$ and $c(I)$ the line of $y$ stays in the shaded region: it changes its height by less than a quarter of $s$. The scales being dyadic, this is not enough to pass from one side of the tri-tile to the other.}\label{fig:follow}
\end{figure}
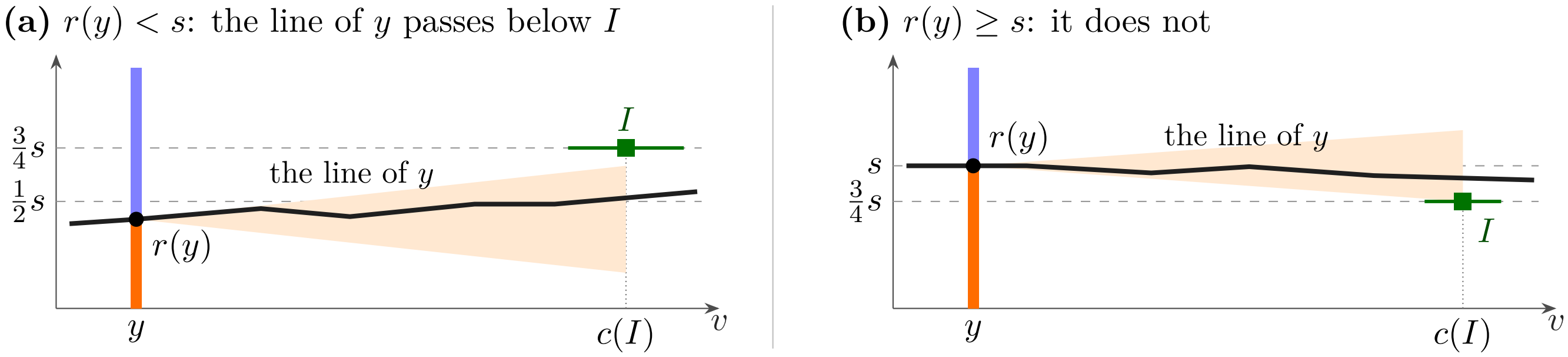

\begin{proof}
Follow the line of $y$ from $y$ to $c(I)$ (Figure~\ref{fig:follow}). Its height is $r(y)$ at $y$, by \eqref{eq:zy}, and changes by less than $\frac14s$ on the way, by \eqref{eq:flatlines}. If $r(y)<s$, then $r(y)\le\frac12s$, and at $c(I)$ the line is lower than $\frac34s$; if $r(y)\ge s$, it is higher than $\frac34s$.
\end{proof}

\subsection{Labels: the lines are read in groups}\label{ss:labels}
\noindent\emph{Why groups.} Let $k(I)$ be the number of the lines that do \emph{not} pass below $I$: thus $I$ lies above the lines $k(I)+1,\,k(I)+2,\dots$, and by Lemma~\ref{lem:decision} its tri-tiles read, near $I$, the points on all these lines: \emph{all} those with $z(y)>k(I)$. Two simple ways to make fixed functions of this both fail.
\begin{itemize}[leftmargin=1.6em,itemsep=1pt,topsep=2pt]
\item \emph{One label for each line $b$,} with the component $f\one_{\{z=b\}}$: the components are disjoint, but a tri-tile would have many labels, and \eqref{eq:reads} admits one.
\item \emph{One label for each value $k$ of $k(I)$,} with the component $f\one_{\{z>k\}}$: a tri-tile has one label, but a point lies in $z(y)$ of the components, and its energy is counted as many times.
\end{itemize}
\emph{Dyadic groups reconcile the two.} They come from the device that separates $\xi$ from the linearizing function $N(x)$ in the condition $\xi<N(x)$ of Carleson's theorem \cite{LT00}; here the number $z(y)$ of the line plays the part of $N(x)$. \emph{The smallest dyadic interval that contains two integers $0\le k<z$ has $k$ in its left half and $z$ in its right half.} If $b$ is its midpoint and $2^{\ell+1}$ its length, then $k\in[b-2^\ell,b)$ and $z\in[b,b+2^\ell)$. The midpoints of the dyadic intervals of length $2^{\ell+1}$ are the odd multiples of $2^\ell$; so
\begin{equation}\label{eq:digits}
\one_{\{k<z\}}=\sum_{\ell\ge0}\ \sum_{b\in2^\ell(2\Z+1)}\ \underbrace{\one_{[b-2^\ell,\,b)}(k)}_{\text{the tri-tile alone}}\ \ \underbrace{\one_{[b,\,b+2^\ell)}(z)}_{\text{the point alone}}\qquad(k,z\in\Z,\ k,z\ge0) .
\end{equation}

\begin{definition}[Labels and components]\label{def:labels}
Fix $\ell\ge0$, the \emph{order}. The \emph{label} of a dyadic interval $I$ with $L\le\abs I\le T$, and of all the tri-tiles above it, is the odd multiple $b=b(I)$ of $2^\ell$ with $k(I)\in[b-2^\ell,b)$, if there is one. The \emph{component} of $b$ is the input on the lines $b,\,b+1,\dots,b+2^\ell-1$:
\[
w_b:=f\,\one_{Y_b},\qquad Y_b:=\big\{y\in S:\ r(y)<T,\ \ z(y)\in[b,\,b+2^\ell)\big\} .
\]
\end{definition}

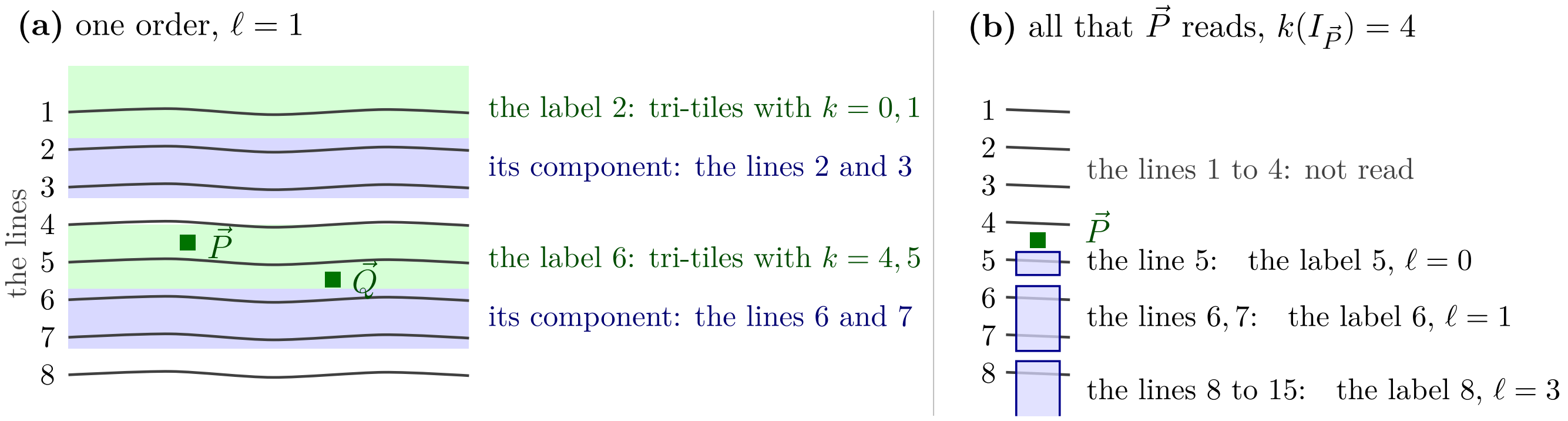
\begin{figure}[!ht]
\centering
\resizebox{\textwidth}{!}{\frontsizes%
\begin{tikzpicture}[x=1cm,y=1cm,>=Stealth,
  tt/.style={rectangle,fill=green!45!black,inner sep=2.6pt}]
\def\st{0.44}
\def\W{4.7}
\node[font=\small,anchor=west] at (-0.75,0.56) {\textbf{(a)} one order, $\ell=1$};
\fill[green!16] (0,0.10) rectangle (\W,{-2*\st+0.13});
\fill[blue!15]  (0,{-2*\st+0.13}) rectangle (\W,{-3*\st-0.13});
\fill[green!16] (0,{-4*\st+0.0}) rectangle (\W,{-6*\st+0.13});
\fill[blue!15]  (0,{-6*\st+0.13}) rectangle (\W,{-7*\st-0.13});
\foreach \b in {1,...,8}{
  \draw[black!75,line width=0.9pt] plot[smooth] coordinates {(0,{-\b*\st}) (1.2,{-\b*\st+0.04}) (2.4,{-\b*\st-0.03}) (3.7,{-\b*\st+0.03}) (\W,{-\b*\st-0.01})};
  \node[font=\footnotesize,anchor=east,inner sep=2pt] at (-0.08,{-\b*\st}) {$\b$};}
\node[font=\footnotesize,rotate=90,black!75] at (-0.62,{-4.5*\st}) {the lines};
\node[tt] at (1.4,{-4.47*\st}) {}; \node[font=\small,green!30!black,anchor=west,inner sep=4.5pt] at (1.46,{-4.47*\st}) {$\vP$};
\node[tt] at (3.1,{-5.47*\st}) {}; \node[font=\small,green!30!black,anchor=west,inner sep=4.5pt] at (3.16,{-5.47*\st}) {$\vec Q$};
\node[font=\footnotesize,green!30!black,anchor=west,align=left] at (\W+0.08,{-0.93*\st}) {the label $2$: tri-tiles with $k=0,1$};
\node[font=\footnotesize,blue!45!black,anchor=west,align=left] at (\W+0.08,{-2.5*\st}) {its component: the lines $2$ and $3$};
\node[font=\footnotesize,green!30!black,anchor=west,align=left] at (\W+0.08,{-4.93*\st}) {the label $6$: tri-tiles with $k=4,5$};
\node[font=\footnotesize,blue!45!black,anchor=west,align=left] at (\W+0.08,{-6.5*\st}) {its component: the lines $6$ and $7$};
\draw[black!25] (10.15,-4.0)--(10.15,0.75);
\begin{scope}[xshift=11.0cm]
\node[font=\small,anchor=west] at (-0.6,0.56) {\textbf{(b)} all that $\vP$ reads, $k(I_{\vP})=4$};
\foreach \b in {1,...,8}{\draw[black!75,line width=0.9pt] (0,{-\b*\st+0.03})--(0.75,{-\b*\st});
  \node[font=\footnotesize,anchor=east,inner sep=2pt] at (-0.04,{-\b*\st+0.02}) {$\b$};}
\node[font=\footnotesize,anchor=west,black!75] at (0.8,{-2.5*\st}) {the lines $1$ to $4$: not read};
\draw[fill=blue!15,fill opacity=0.75,draw=blue!55!black,line width=0.7pt] (0.12,{-5*\st+0.12}) rectangle (0.63,{-5*\st-0.15});
\draw[fill=blue!15,fill opacity=0.75,draw=blue!55!black,line width=0.7pt] (0.12,{-6*\st+0.16}) rectangle (0.63,{-7*\st-0.16});
\fill[blue!15,fill opacity=0.75] (0.12,{-8*\st+0.16}) rectangle (0.63,{-9.1*\st});
\draw[blue!55!black,line width=0.7pt] (0.12,{-9.1*\st})--(0.12,{-8*\st+0.16})--(0.63,{-8*\st+0.16})--(0.63,{-9.1*\st});
\node[tt] at (0.375,{-4.42*\st}) {}; \node[font=\small,green!30!black,anchor=west,inner sep=1pt] at (0.88,{-4.05*\st}) {$\vP$};
\node[font=\footnotesize,anchor=west] at (0.8,{-5*\st}) {the line $5$:\quad the label $5$, $\ell=0$};
\node[font=\footnotesize,anchor=west] at (0.8,{-6.5*\st}) {the lines $6,7$:\quad the label $6$, $\ell=1$};
\node[font=\footnotesize,anchor=west] at (0.8,{-8.45*\st}) {the lines $8$ to $15$:\quad the label $8$, $\ell=3$};
\end{scope}
\end{tikzpicture}%
}
\caption{\textbf{The lines are read in groups.} The resolution lines, numbered from the top; a tri-tile between the lines $k$ and $k+1$ has $k(I)=k$. (a) The tri-tiles of a green strip have one label, the number of the line just below the strip, and read as one function the points on the lines of the blue group. (b) All the orders together: the points on all the lines that pass below $\vP$, in groups.}\label{fig:groups}
\end{figure}

\noindent \emph{The $b$-th line separates the two:} the tri-tiles with the label $b$ lie above it, and the points of their component lie on it or below it (Figure~\ref{fig:groups}). The points with $r(y)\ge T$, which no tri-tile of the scales $s\le T$ reads, are left out. For each order a tri-tile has at most one label, the sets $Y_b$ are disjoint, and by \eqref{eq:digits} the orders together give all the points that the tri-tile reads near it (Lemma~\ref{lem:decision}). \emph{The functions are fixed.}

\noindent\emph{How many orders?} Their number enters the bound, so the number of the lines must be bounded. This is why the lines are drawn through the stopping intervals, and not scale by scale: \emph{the stopping intervals are few.} The tent over $J$ has a positive height above an interval of length at most $3\Gamma\abs J$; so, counting the tents of positive height,
\[
\int\#\{\text{tents above }v\}\,dv\ \le\ 3\,\Gamma\sum_{J\in\cI}\abs J\ \le\ \Gamma^2,\qquad\text{and}\qquad Z:=\big\{v:\ \#\{\text{tents above }v\}>\Gamma^4\big\}
\]
has measure at most $\Gamma^{-2}$. \emph{We remove $Z$ from the two inputs,} replacing $f_i$ by $f_i\one_{\R\setminus Z}$. By \eqref{eq:banach} with $p=2$ the form $\Lambda$ changes by at most $C\abs Z^{1/2}\le C\,\mm$; and the construction of Section~\ref{sec:stopping}, which depends on the sets $E_1,E_2$ only, does not change. \emph{From now on both inputs vanish on $Z$.} Then, for either input, $z(y)\le\Gamma^4+1$ wherever $f(y)\ne0$: the components of the higher orders vanish, and only the orders $\ell\le\log_2(\Gamma^4+1)\le CR$ occur.

\subsection{Cells: as long as the line is high}\label{ss:cells}
\noindent\emph{For each label we are back to the model.} The $b$-th line is nearly horizontal, with the tri-tiles of the label above it, and the points of the component on it or below it. So the cells should be as long as the line is high: not longer, for the property \textup{(2)} of \S\ref{ss:oneline}, and not shorter, for \textup{(3)}.

\begin{definition}[Cells]\label{def:cells}
The \emph{cells} of a label $b$ are the maximal dyadic intervals $I$ with $L\le\abs I\le T$ such that
\begin{equation}\label{eq:cellrule}
\abs I=L ,\qquad\text{or}\qquad\abs I\le3\,\cL_b(v)\ \text{ for all }v\in I .
\end{equation}
\end{definition}

\begin{lemma}[The cells of a label]\label{lem:cells}
Let $b$ be a label.
\begin{enumerate}[label=\textup{(\alph*)},leftmargin=2em,itemsep=1pt,topsep=2pt]
\item The cells of $b$ partition $\R$, and their doubles overlap at most $C$ times.
\item \textup{They are not too long:} the hypothesis \eqref{eq:cells} holds, that is, $\abs{I'}>\frac14\abs I$ for every interval $I'$ with the label $b$ that meets $4I$, where $I$ is a cell of $b$.
\item \textup{They are not too short:} $r<\abs I$ on $Y_b\cap I$ for every cell $I$ of $b$. Hence, for a cell $I'$ of any label, the sets $Y_b\cap I$, over all the labels $b$ of one order and all the cells $I\subset I'$ of $b$, are disjoint subsets of $S\cap I'\cap\{r<\abs{I'}\}$, a set uniform at $(\Delta,\kappa)$ on $I'$.
\end{enumerate}
\end{lemma}

\begin{figure}[!ht]
\centering
\resizebox{\textwidth}{!}{\frontsizes%
\begin{tikzpicture}[x=0.86cm,y=2.06cm,>=Stealth,
  tt/.style={rectangle,fill=green!45!black,inner sep=2.1pt},
  ti/.style={green!45!black,line width=1.0pt},
  cellb/.style={fill=blue!11,draw=blue!50!black,line width=0.5pt}]
\begin{scope}
\clip (2,-0.02) rectangle (13.25,1.72);
\fill[orange!14] (-5.8,0)--(3,1)--(4,1)--(12.8,0)--cycle;
\draw[black!88,line width=1.5pt] (-5.8,0)--(3,1)--(4,1)--(12.8,0);
\foreach \a in {2,4,...,12}{\draw[ti] (\a+0.05,1.5)--(\a+1.95,1.5); \node[tt] at (\a+1,1.5) {};}
\foreach \a in {6,7,...,12}{\draw[ti] (\a+0.04,0.75)--(\a+0.96,0.75); \node[tt] at (\a+0.5,0.75) {};}
\foreach \a in {9.5,10,...,12.5}{\draw[ti] (\a+0.03,0.375)--(\a+0.47,0.375); \node[tt,inner sep=1.7pt] at (\a+0.25,0.375) {};}
\foreach \a in {11.25,11.5,...,12.75}{\draw[ti] (\a+0.02,0.1875)--(\a+0.23,0.1875); \node[tt,inner sep=1.3pt] at (\a+0.125,0.1875) {};}
\end{scope}
\foreach \x in {3.28,3.72}{\fill[orange!85!red] (\x-0.05,0) rectangle (\x+0.05,1); \fill (\x,1) circle (2.3pt);}
\draw[line width=0.8pt,fill=white] (5.2,0) circle (2.3pt);
\draw[->,black!70] (2,0)--(13.6,0) node[right,font=\small,black!85,inner sep=2pt]{$v$};
\draw[->,black!70] (2,0)--(2,1.82) node[left,font=\footnotesize,black!80,inner sep=3pt]{scale};
\draw[line width=3pt,orange!80!black] (3,-0.035)--(4,-0.035); \node[font=\small,orange!55!black,anchor=east,inner sep=2pt] at (2.98,-0.07) {$J$};
\node[font=\small,anchor=south west,inner sep=2pt] at (4.3,0.97) {the first line};
\foreach \a/\l in {2/2,4/2,6/1,7/1,8/1,9/0.5,9.5/0.5,10/0.5,10.5/0.5,11/0.25,11.25/0.25,11.5/0.25,11.75/0.25,12/0.25,12.25/0.25,12.5/0.25,12.75/0.25}{
  \draw[cellb] (\a+0.03,-0.3) rectangle (\a+\l-0.03,-0.17);}
\node[font=\footnotesize,anchor=north,inner sep=2pt] at (4.0,-0.31) {cells of length $2$};
\node[font=\footnotesize,anchor=north,inner sep=2pt] at (7.5,-0.31) {of length $1$};
\node[font=\footnotesize,anchor=north,inner sep=2pt] at (10.0,-0.31) {of length $\frac12$}; \node[font=\footnotesize,anchor=north,inner sep=2pt] at (12.05,-0.31) {$\frac14$};
\begin{scope}[every node/.style={font=\footnotesize,anchor=west,align=left,inner sep=1pt}]
\node[tt,anchor=center] at (14.45,1.52) {};
\node at (14.8,1.44) {the tri-tiles with the label:\\ they lie above the line};
\fill (14.45,0.98) circle (2.3pt);
\node at (14.8,0.9) {the points of the component:\\ on the line, or below it};
\draw[cellb] (14.2,0.4) rectangle (14.7,0.47);
\node at (14.8,0.28) {the cells: as long as the line is high,\\ up to a constant};
\end{scope}
\end{tikzpicture}%
}
\caption{\textbf{The cells of a label} (Definition~\ref{def:cells}), drawn for one tent and the label $b=1$ of the order $\ell=0$: the tri-tiles above the first line read the points on it. The white point, with $r=0$, lies on the second line: it belongs to a label of the order $\ell=1$. The cell above $J$ has the length $2\abs J$. (The slope is exaggerated.)}\label{fig:cellsfig}
\end{figure}
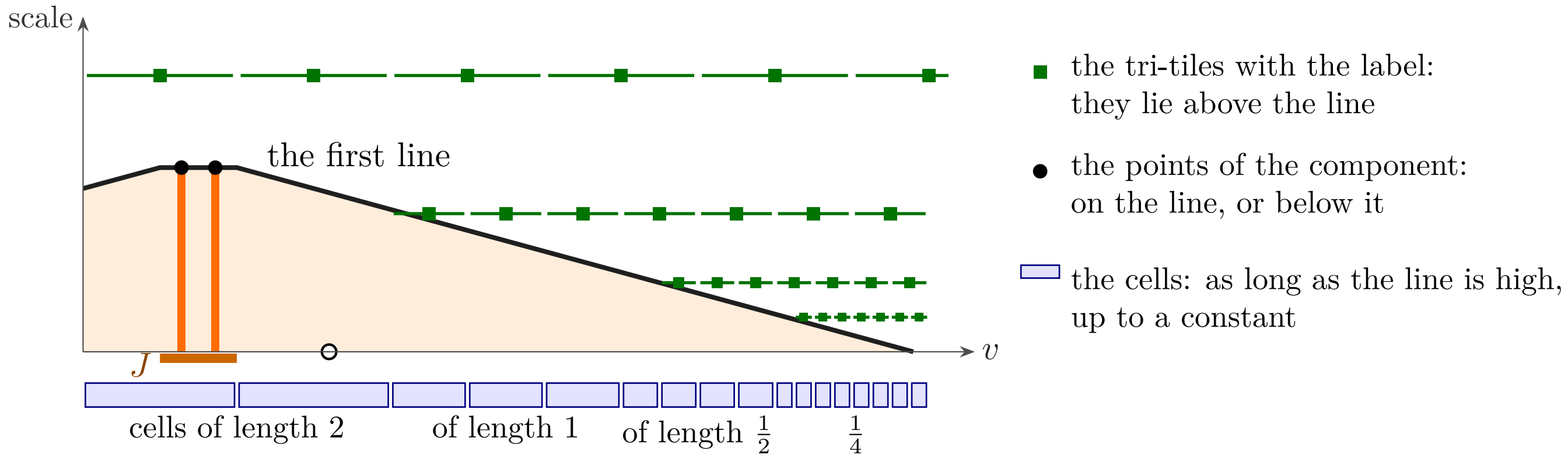

\noindent Figure~\ref{fig:cellsfig} shows one line, with its tri-tiles, its points and its cells.

\begin{proof}
On $8I$ a line changes its height by at most $8\abs I/\Gamma$, a small part of $\abs I$. In particular, \emph{for a cell $I$ with $\abs I>L$ we have $\cL_b\ge\frac13\abs I$ on $I$, hence $\cL_b\ge\frac14\abs I$ on $8I$.}

\textup{(a)} The condition \eqref{eq:cellrule} passes from an interval to its two halves, and every interval of length $L$ satisfies it; so the cells partition $\R$. Let the doubles of two cells $I$, $I''$ meet, and suppose that $\abs{I''}\le\frac18\abs I$. Then the parent of $I''$, the dyadic interval of length $2\abs{I''}\le\frac14\abs I$ that contains it, lies in $8I$, where $\cL_b\ge\frac14\abs I$; so it satisfies \eqref{eq:cellrule}, against the maximality of $I''$. Thus cells whose doubles meet have lengths within a factor $4$; as the cells are disjoint, at most $C$ doubles contain a point.

\textup{(b)} This is clear if $\abs I=L$. Let $\abs I>L$, and let $I'$ meet $4I$ with $\abs{I'}\le\frac14\abs I$. Then $c(I')\in8I$, so that $\cL_b(c(I'))\ge\frac14\abs I\ge\abs{I'}$: the interval $I'$ is not above the $b$-th line, and its label is not $b$.

\textup{(c)} Let $y\in Y_b\cap I$. If $\abs I=T$, then $r(y)<\abs I$ by the definition of $Y_b$. If $\abs I<T$, the parent of $I$, of length $2\abs I$, does not satisfy \eqref{eq:cellrule}: at one of its points $\cL_b<\frac23\abs I$, hence $\cL_b(y)<\abs I$. As $y$ lies on the $b$-th line or below it, $r(y)=\cL_{z(y)}(y)\le\cL_b(y)<\abs I$. For the last assertion: the sets $Y_b$ of one order are disjoint, $r<\abs I\le\abs{I'}$ on $Y_b\cap I$, and \textup{(S3)} applies to $I'$, as $s_0\le\abs{I'}\le T\le\rho_S$.
\end{proof}

\noindent\emph{The labels leave no trace in the three numbers} \eqref{eq:three}: all the components of one order, taken together, have those of \emph{one} uniform input. We state this for the components multiplied by a weight $W\ge0$: in the next section $W=1$, with the Lebesgue measure, or $W=W_a$, with the measure $\nu_a$ of \textup{(W3)}.

\begin{lemma}[The three numbers of the components]\label{lem:numbers}
Let $W\ge0$ be a bounded function and $\nu$ a positive measure such that, for every set $Y$ that is uniform at $(\Delta,\kappa)$ on a dyadic interval $I$ with $L\le\abs I\le T$,
\begin{equation}\label{eq:weighthyp}
\cC_I\big(W\one_Y\big)\le C\,\Delta\,\nu(Y)\qquad\text{and}\qquad\nu(Y)\le C\,\Delta\,\abs I .
\end{equation}
Then the components $Ww_b$ of one order, read on the cells of their labels, have $\ \cC\le C\,\Delta\,\nu(S)$ and $\ \delta\le C\,\Delta^2$; and $\cE\le\int_S\abs{fW}^2$, as the sets $Y_b$ are disjoint.
\end{lemma}

\begin{proof}
On a cell $I$ of $b$ we have $\abs{Ww_b}\le W\one_{Y_b\cap I}$, where $Y_b\cap I$ is uniform on $I$, by Lemma~\ref{lem:cells}\,(c); so $\cC_{b,I}\le C\Delta\,\nu(Y_b\cap I)$, by \textup{(q1)} of \S\ref{ss:theta}. The sets $Y_b\cap I$ are disjoint: this is the first bound. For the second, let $V$ be an interval, and let $I'$ run over the maximal intervals among the cells, of all the labels, in $V$; they are disjoint. By Lemma~\ref{lem:cells}\,(c) the sets $Y_b\cap I$ with $I\subset I'$ are disjoint parts of one set $Y'$, uniform on $I'$; so they contribute at most $C\Delta\,\nu(Y')\le C\Delta^2\abs{I'}$, and all of them to at most $C\Delta^2\abs V$.
\end{proof}

\subsection{The result: a tri-tile reads one fixed component}\label{ss:errors}
\noindent The two inputs are now taken together, and the index $i$ returns. The lines and the integers $k(I)$ are common to both inputs; the number $z_i(y)$ of the line of a point, the order $\ell_i$, the labels $b_i(I)$, the components and the cells depend on $i$.

\smallskip\noindent\emph{The blocks.} By Proposition~\ref{prop:retained}(a) the product is
\begin{equation}\label{eq:bypieces}
\sum_{S_1\in\cF_1}\ \sum_{S_2\in\cF_2}\ \sum_{s_0\le s\le\min(\rho_{S_1},\rho_{S_2})}\Lambda_s\big(f_1\one_{S_1}\one_{\{r_1<s\}},\ f_2\one_{S_2}\one_{\{r_2<s\}},\ h\big) .
\end{equation}
For each pair of pieces the scales are divided into blocks $[L,T]$: if at least one of the two is a sparse piece, the blocks of the pair (Definition~\ref{def:blocks}); for the pair $(E_1,E_2)$, the single block $[s_0,s_1]$. For a pair of orders $(\ell_1,\ell_2)$ the \emph{form of the block} is the right side of the identity \eqref{eq:onebump}, summed over the scales of the block, in which each interval $I$ reads the components of its two labels:
\begin{equation}\label{eq:blockform}
-i\pi\sum_{\epsilon=\pm1}\epsilon\int_1^2\ \sum_{L\le s\le T}\ \sum_{\abs I=s}\frac1s\int J_{-2\epsilon/(\lambda s)}\big(w_{b_1(I)}\varphi_I,\,w_{b_2(I)}\varphi_I\big)(x)\,(h\varphi_I)(x)\,dx\,\frac{d\lambda}\lambda ,
\end{equation}
without the intervals $I$ with a missing label. Its tri-tiles have the coefficients \eqref{eq:reads}, $a_{\vP}=\ip{w_{b(\vP)}}{\varphi_{P_i}}$.

\begin{proposition}[A tri-tile reads one fixed component]\label{prop:reads}
Let $f_i=0$ on $Z$, and let $h\in L^2$ with $\norm h_\infty\le1$. Up to an error of at most $C\,(\mm)^5$, each product of Proposition~\ref{prop:retained} is the sum of the forms of its blocks, over the pairs of pieces $(S_1,S_2)\in\cF_1\times\cF_2$, the blocks $[L,T]$ of each pair, and the pairs of orders $(\ell_1,\ell_2)$ with $\ell_i\le CR$. To every form of a block, with the cells of Definition~\ref{def:cells}, the count of trees \textup{(Corollary~\ref{cor:count})} applies.
\end{proposition}

\noindent Of the stopping scales, Section~\ref{sec:assembly} uses only this and Lemma~\ref{lem:numbers}. The error comes from the tails: a wave packet also reads points farther than $\Gamma s/4$ from its center, out of the reach of Lemma~\ref{lem:decision}.

\begin{proof}
The count applies by Lemma~\ref{lem:cells}\,(a), (b). In the term of an interval $I$ of length $s$ in \eqref{eq:onebump} we replace, for $i=1,2$, the factor $\one_{\{r_i(y)<s\}}$ by
\[
\one_{\{r_i(y)<T\}}\,\one_{\{k(I)<z_i(y)\}}\;=\;\sum_{\ell\ge0}\ \sum_{b\in2^\ell(2\Z+1)}\one_{[b-2^\ell,\,b)}\big(k(I)\big)\;\one_{Y_b}(y)\qquad(y\in S_i) ,
\]
where $[L,T]$ is the block of $s$; the second factor says that $I$ lies above the line of $y$, and the equality is \eqref{eq:digits}. For each order only the label $b=b_i(I)$ contributes, and we obtain the forms of the blocks. It remains to bound the change, made in one input at a time.

\step{1}{where the factors differ, the line of $y$ crosses the height $\frac34s$ between $y$ and $c(I)$.} As $s\le T$, the factors differ only if one of the two statements $r_i(y)<s$ and ``$I$ lies above the line of $y$'' holds and the other does not. Then $\abs{c(I)-y}\ge\Gamma s/4$, by Lemma~\ref{lem:decision}; and the line of $y$, whose height at $y$ is $r_i(y)$, is lower than $\frac34s$ at one of the two locations $y$, $c(I)$ and not at the other. So at some location between them this line, and hence one of the tents, has exactly the height $\frac34s$. The tent over $J$ has this height at two locations if $\abs J\ge s$, and at none if $\abs J<s$.

\step{2}{the sum.} \emph{No factor arises for the number of the pairs of pieces, of the blocks or of the orders:} at a fixed scale a point of one input lies in at most one piece of its family, and this scale lies in one block of each pair; the pieces of the other input are disjoint; and, summed over the orders, the new factor is again $0$ or $1$, by \eqref{eq:digits}. So the entries stay bounded by one, and in the term of $I$ a point $y$ of one input contributes at most $C\big(1+\abs{c(I)-y}/s\big)^{-8}$, the integral over the other variable of the three bump functions, with the factor $\frac1s$. For one $J\in\cI$, one scale $s\le\abs J$ and one of its two locations $e$, the pairs $(I,y)$ with $\abs{c(I)-y}\ge\Gamma s/4$ and $e$ between $y$ and $c(I)$ contribute therefore at most $C\,s\,\Gamma^{-6}$: in all, at most
\[
C\,\Gamma^{-6}\sum_{J\in\cI}\ \sum_{s\le\abs J}s\ \le\ C\,\Gamma^{-6}\sum_{J\in\cI}\abs J\ \le\ C\,\Gamma^{-5}\ \le\ C\,(\mm)^5 ,
\]
without a factor for the number of scales.
\end{proof}

\noindent\textbf{Where we stand.} Key Heuristic~\ref{kh:res} is a theorem: the inputs have selected the resolution, and the tri-tiles read it line by line, through fixed components. Every product is a sum of forms of blocks, and to each of them the count of trees applies, with the three numbers of one uniform input.\leads{What is the bound of a product? (Section~\ref{sec:assembly})}
\section{From Rank II back to Rank I: the restricted estimate}\label{sec:assembly}

\begin{goal}
\textbf{The heuristic} (\S\ref{ss:return}): \emph{inside the hulls of its pieces a sparse input is uniform, at a higher density.} The localizing pair shows it so to the model of Rank~I, and its normalization is returned \emph{exactly}.

\textbf{Proved here:} Theorem~\ref{thm:restricted}. We write $A\lessapprox B$ if $A\le C_KR^{C_K}B$, that is, by Proposition~\ref{prop:retained}\,(c), \emph{up to logarithms.} For $\abs{f_i}\le\one_{E_i}$ and $\abs h\le\one_G$, $\norm h_2\le1$,
\[
\boxed{\ \abs{\Lambda(f_1,f_2,h)}\ \lessapprox\ (\mm)^{1-\frac1K} .\ }
\]
\begin{itemize}[leftmargin=1.5em,itemsep=0pt,topsep=2pt]
\item \emph{The product of the sets} $E_1,E_2$ (\S\ref{ss:first}) has no sparse piece: the fourth power gives $(\mm)^{1-\frac3{4K}}$.
\item \emph{One pair of pieces, one block} (Proposition~\ref{prop:block}): in every other product each pair of translations contributes $T^3\cdot\Delta_1\Delta_2\,\cK_T(a_1-a_2)$ --- the normalization, the densities of the two remainders, and a kernel that keeps the translations close.
\item \emph{The hulls} (\S\ref{ss:hulls}): those of one input are integrated by measure, those of the other are seen through the kernel from the major set $G$, chosen for this purpose: $\Delta_1\Delta_2\,\frac{m_1}{d_1}\,\frac{m_2}{d_2}=(\mm)^{1-\frac1K}$.
\end{itemize}
\end{goal}

\subsection{The product of the sets themselves}\label{ss:first}
It is the product $(0,0)$ of Proposition~\ref{prop:retained}: its entries are the uniform remainders of $E_1$, $E_2$ themselves, at the densities $\Delta_i=m_i^{1-1/K}$, and no localizing pair is needed. By Proposition~\ref{prop:reads} it is, up to the error $C(\mm)^5$, the sum of the forms of the single block $[s_0,s_1]$, over at most $(CR)^2$ pairs of orders. For $W=1$ and the Lebesgue measure the hypothesis \eqref{eq:weighthyp} is \eqref{eq:fourth}, at the level of Proposition~\ref{prop:retained}\,(b), with (ii) of \S\ref{ss:uniformdef}; so by Lemma~\ref{lem:numbers} the components of $f_i$ have the numbers
\[
\cE_i\le m_i,\qquad\cC_i\le C\,\Delta_i\,m_i,\qquad\delta_i\le C\,\Delta_i^2
\]
of Corollary~\ref{cor:uniform}, and as there
\begin{equation}\label{eq:first}
\Big|\sum_s\Lambda_s\big(U^{(0)}_{1,s},\,U^{(0,0)}_{2,s},\,h\big)\Big|\ \lessapprox\ \prod_{i=1,2}\big(\Delta_i^3\,m_i\big)^{1/4}\ =\ (\mm)^{1-\frac3{4K}} :
\end{equation}
up to logarithms $X\lesssim m_i^{1-\frac3{4K}}$ for each input, against the classical $m_i^{3/4}$ of \eqref{eq:Xgoal}. \emph{The selection of the resolution extends the first theorem of Section~\ref{sec:uniform} to all inputs, off their sparse pieces.}

\subsection{One pair of pieces on one block}\label{ss:block}
In every other product the pieces of at least one of the two inputs are sparse. The data: a pair of pieces $S_1\in\cF_1$, $S_2\in\cF_2$; a block $[L,T]$ of the pair with its localizing pair $W$ and its measure $\nu$ (Proposition~\ref{prop:pair}); the kernel $\cK_T(x):=T/(T^2+x^2)$; and a closed set $G$ with $\abs h\le\one_G$, chosen in \S\ref{ss:hulls}. A set $E_i$ has no hull, and nothing restricts the translations on it: \emph{in this section} $D_{E_i}:=\R$.

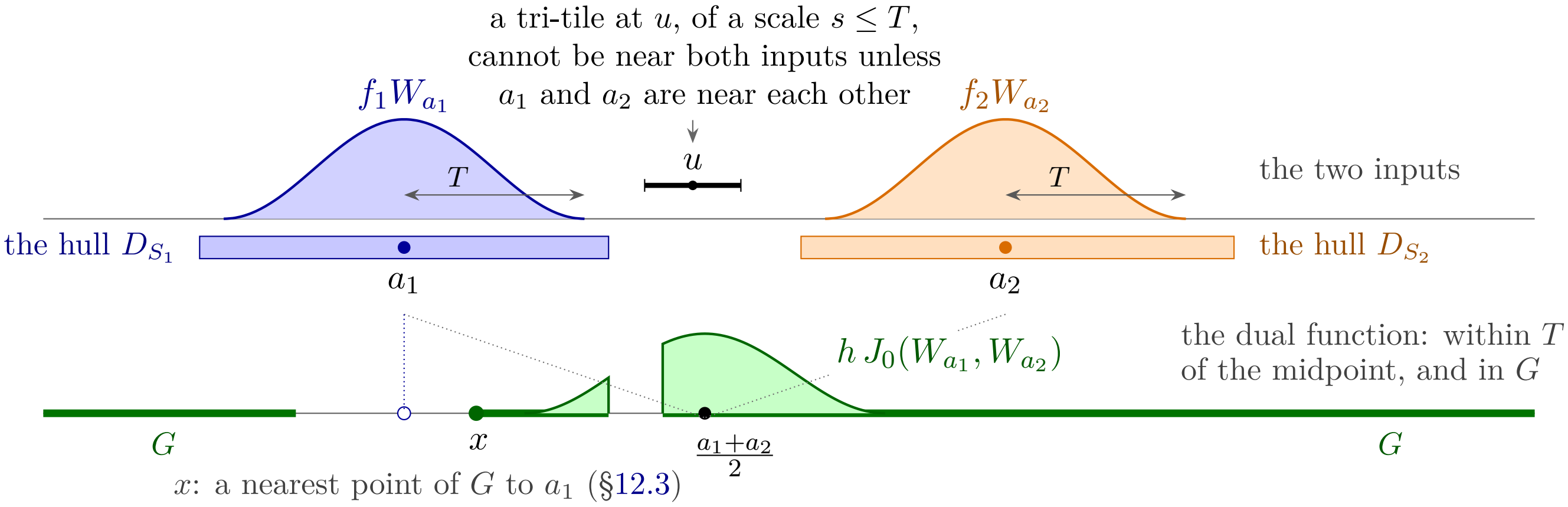
\begin{figure}[!ht]
\centering
\resizebox{\textwidth}{!}{\frontsizes%
\begin{tikzpicture}[x=1.33cm,y=0.88cm,>=Stealth]
\draw[black!60] (0,0)--(12.4,0);
\fill[blue!18] plot[smooth,domain=1.5:4.5,samples=40] (\x,{1.25*(cos(deg((\x-3)*3.14159/3)))^2})--(4.5,0)--(1.5,0)--cycle;
\draw[blue!60!black,thick] plot[smooth,domain=1.5:4.5,samples=40] (\x,{1.25*(cos(deg((\x-3)*3.14159/3)))^2});
\fill[orange!22] plot[smooth,domain=6.5:9.5,samples=40] (\x,{1.25*(cos(deg((\x-8)*3.14159/3)))^2})--(9.5,0)--(6.5,0)--cycle;
\draw[orange!85!black,thick] plot[smooth,domain=6.5:9.5,samples=40] (\x,{1.25*(cos(deg((\x-8)*3.14159/3)))^2});
\node[font=\small,blue!55!black] at (3,1.55) {$f_1W_{a_1}$};
\node[font=\small,orange!65!black] at (8,1.55) {$f_2W_{a_2}$};
\draw[<->,black!65] (3,0.3)--(4.5,0.3) node[pos=0.3,above=-1.5pt,font=\scriptsize,black]{$T$};
\draw[<->,black!65] (8,0.3)--(9.5,0.3) node[pos=0.3,above=-1.5pt,font=\scriptsize,black]{$T$};
\fill[blue!22] (1.3,-0.5) rectangle (4.7,-0.22); \draw[blue!55!black] (1.3,-0.5) rectangle (4.7,-0.22);
\fill[orange!25] (6.3,-0.5) rectangle (9.9,-0.22); \draw[orange!85!black] (6.3,-0.5) rectangle (9.9,-0.22);
\fill[blue!60!black] (3,-0.36) circle (2pt);
\fill[orange!85!black] (8,-0.36) circle (2pt);
\node[font=\small,anchor=north] at (3,-0.52) {$a_1$};
\node[font=\small,anchor=north] at (8,-0.52) {$a_2$};
\node[font=\footnotesize,blue!50!black,anchor=east] at (1.22,-0.36) {the hull $D_{S_1}$};
\node[font=\footnotesize,orange!60!black,anchor=west] at (10.0,-0.36) {the hull $D_{S_2}$};
\node[font=\footnotesize,black!75,anchor=west] at (10.0,0.6) {the two inputs};
\draw[line width=1.6pt,black] (5.0,0.42)--(5.8,0.42);
\draw[black] (5.0,0.34)--(5.0,0.5) (5.8,0.34)--(5.8,0.5);
\fill (5.4,0.42) circle (1.5pt);
\node[font=\small,anchor=south] at (5.4,0.46) {$u$};
\node[font=\footnotesize,anchor=south,align=center] at (5.5,1.22) {a tri-tile at $u$, of a scale $s\le T$,\\ cannot be near both inputs unless\\ $a_1$ and $a_2$ are near each other};
\draw[->,black!60,thin] (5.4,1.24)--(5.4,0.95);
\begin{scope}[yshift=-2.15cm]
\draw[black!60] (0,0)--(12.4,0);
\draw[line width=2.4pt,green!45!black] (0,0)--(2.1,0) (3.6,0)--(4.7,0) (5.15,0)--(12.4,0);
\node[font=\footnotesize,green!35!black,anchor=north] at (1.0,-0.08) {$G$};
\node[font=\footnotesize,green!35!black,anchor=north] at (11.2,-0.08) {$G$};
\fill[green!22] plot[smooth,domain=4.0:4.7,samples=20] (\x,{1.0*(cos(deg((\x-5.5)*3.14159/3)))^2})--(4.7,0)--(4.0,0)--cycle;
\draw[green!40!black,thick] plot[smooth,domain=4.0:4.7,samples=20] (\x,{1.0*(cos(deg((\x-5.5)*3.14159/3)))^2})--(4.7,0);
\fill[green!22] (5.15,0)--plot[smooth,domain=5.15:7.0,samples=30] (\x,{1.0*(cos(deg((\x-5.5)*3.14159/3)))^2})--(7.0,0)--cycle;
\draw[green!40!black,thick] (5.15,0)--plot[smooth,domain=5.15:7.0,samples=30] (\x,{1.0*(cos(deg((\x-5.5)*3.14159/3)))^2});
\fill (5.5,0) circle (2pt);
\node[font=\small,anchor=north] at (5.75,-0.1) {$\frac{a_1+a_2}2$};
\node[font=\footnotesize,black!75,anchor=west,align=left] at (9.35,0.74) {the dual function: within $T$\\[-1pt] of the midpoint, and in $G$};
\draw[blue!60!black,fill=white] (3,0) circle (2pt);
\fill[green!40!black] (3.6,0) circle (2.4pt);
\node[font=\small,anchor=north] at (3.62,-0.1) {$x$};
\node[font=\footnotesize,black!75,anchor=north] at (3.2,-0.55) {$x$: a nearest point of $G$ to $a_1$ (\S\ref{ss:hulls})};
\end{scope}
\draw[densely dotted,black!55] (3,-1.2)--(5.5,-2.5) (8,-1.2)--(5.5,-2.5);
\draw[densely dotted,blue!60!black] (3,-1.2)--(3,-2.42);
\node[font=\small,green!35!black,anchor=west,fill=white,inner sep=1.5pt] at (6.55,-2.15cm+0.75*0.88cm) {$h\,J_0(W_{a_1},W_{a_2})$};
\end{tikzpicture}%
}
\caption{\textbf{One pair of translations $(a_1,a_2)$: the time correlation at the scale $T$.} The localized inputs live within $T$ of $a_1,a_2$, which range over the hulls; the dual function within $T$ of their midpoint, and in $G$: the three locations of Figure~\ref{fig:rankI}(b). A tri-tile reads both inputs: translations far from each other, compared with $T$, contribute little.}\label{fig:translations}
\end{figure}

\smallskip\noindent The localizing pair replaces $f_i$ by $f_iW_{a_i}$ and $h$ by $h\,J_0(W_{a_1},W_{a_2})$, for each pair of translations $(a_1,a_2)$. Figure~\ref{fig:translations} shows what these three functions see of the hulls and of $G$.

\noindent The next proposition makes the numerology of \S\ref{ss:return} exact. \textup{(i)} is the identity \eqref{eq:pair}: nothing is lost, and the normalization $T^{-3}$ waits to be returned. \textup{(ii)} returns it: what is left is \eqref{eq:numerology}, with $\cK_T(a_1-a_2)$ in the place of $\frac1T=\cK_T(0)$. \textup{(iii)} says where the translations range: over the hulls, with their midpoint within $T$ of the major set.

\begin{proposition}[One pair of pieces, one block]\label{prop:block}
For $a_1,a_2\in\R$ let $\Lambda_{a_1,a_2}$ be the sum, over the pairs of orders, of the forms of the block in which $f_i$ is replaced by $f_iW_{a_i}$ and $h$ by $h\,J_0(W_{a_1},W_{a_2})$: the forms of the block \emph{localized at} $(a_1,a_2)$. Then:
\begin{enumerate}[label=\textup{(\roman*)},leftmargin=2.2em,itemsep=1pt,topsep=3pt]
\item \emph{The localizing pair is inserted:} the forms of the block, summed over the pairs of orders, are equal to $\ T^{-3}\iint\Lambda_{a_1,a_2}\,da_1\,da_2$.
\item \emph{The numerology, for each pair of translations:} $\ \abs{\Lambda_{a_1,a_2}}\lessapprox T^3\cdot\Delta_1\Delta_2\;\cK_T(a_1-a_2)$.
\item \emph{The supports:} $\Lambda_{a_1,a_2}=0$ unless $a_1\in D_{S_1}$, $a_2\in D_{S_2}$ and $\dist\big(\frac{a_1+a_2}2,\,G\big)\le T$.
\end{enumerate}
Consequently the forms of the block, added over the pairs of orders, are bounded by
\begin{equation}\label{eq:blockbound}
C_KR^{C_K}\,\Delta_1\Delta_2\int_{D_{S_1}}\int_{D_{S_2}}\one_{\{\dist(\frac{a_1+a_2}2,\,G)\le T\}}\;\cK_T(a_1-a_2)\,da_2\,da_1 .
\end{equation}
\end{proposition}

\begin{proof}
\textup{(i)} The labels depend on the spatial location of a tri-tile, not on its frequency; so the passage to the components has changed the two functions multiplied by $\varphi_I$ in \eqref{eq:onebump}, and not their signed superposition. In the term of an interval $I$ apply \eqref{eq:pair} to the pair of these functions: the components are multiplied by $W_{a_1}$ and $W_{a_2}$, and $h$ by $J_0(W_{a_1},W_{a_2})$ --- the same function for all the intervals and all the scales of the block --- with the factor $1/q(W)=T^{-3}$.

\textup{(ii)} Fix $a_1,a_2$ and one of the at most $(CR)^2$ pairs of orders; the entry $i$ then reads the components $w_b:=f_i\,\one_{Y_b}\,W_{a_i}$. Step~1 finds their three numbers; Steps~2 and~3 treat near and far translations.

\step{1}{a localized input is a uniform input on an interval of length $T$.} Let $a:=a_i$. By \textup{(W3)}, at the level that it asks (Proposition~\ref{prop:retained}\,(b)), the hypothesis \eqref{eq:weighthyp} holds for the weight $W_a$ and the measure $\nu_a$; so $\delta_i\le C\Delta_i^2$, by Lemma~\ref{lem:numbers}. By \textup{(W2)} the components vanish outside $[a-T,a+T]$, which three dyadic intervals of length $T$ cover; with these for $V$ in \eqref{eq:three}, $\cC_i\le C\Delta_i^2\,T$. The energy is $\cE_i\le\norm W_2^2\le2T/\theta_T\le e^{CR}\,T$, by \eqref{eq:block}. In the same way the \emph{whole} localized input $f_{i,a}:=\abs{f_i}\,W_a\,\one_{S_i\cap\{r_i<T\}}$, which dominates its components, has on each of the three intervals a concentrated energy of at most $C\Delta_i^2\,T$; by the triangle inequality in $L^4$ for the Fourier transforms of its three parts,
\begin{equation}\label{eq:gain}
q\big(f_{i,a}\big)^{1/4}\le C\,\Delta_i\,T^{3/4} .
\end{equation}

\step{2}{near translations, $\abs{a_1-a_2}\le4T$: a form of Rank~I, and the count of trees.} Fix a class of tri-tiles \eqref{eq:model}. By \eqref{eq:third}, $\norm{h\,J_0(W_{a_1},W_{a_2})}_2\le T^{3/2}$. In Corollary~\ref{cor:count} we insert the upper bounds of Step~1 in place of the three numbers, as its proof allows: $(\cC_i\delta_i)^{1/4}$ becomes $C\Delta_iT^{1/4}$, and each logarithm becomes $\log\big(e^{CR}/\Delta_i^2\big)\le CR$. As $\cK_T(x)\ge\frac1{17T}$ for $\abs x\le4T$, the form is at most
\[
CR^2\cdot\underbrace{T^{3/2}}_{\textup{dual function}}\cdot\underbrace{\Delta_1T^{1/4}\cdot\Delta_2T^{1/4}}_{\textup{the two inputs}}\ =\ CR^2\;T^2\,\Delta_1\Delta_2\ \le\ 17\,CR^2\;T^3\,\Delta_1\Delta_2\,\cK_T(a_1-a_2) .
\]

\step{3}{far translations, $\abs{a_1-a_2}>4T$: no trees are needed.} A tri-tile of a scale $s\le T$ cannot be near both inputs: it reads one of them through the tail of its wave packet. We take absolute values in \eqref{eq:blockform}. Where $f_{1,a_1}(x-t)\,f_{2,a_2}(x+t)\ne0$, the points $x-t$, $x+t$ are within $T$ of $a_1$, $a_2$; so $\abs t\ge\frac14\abs{a_1-a_2}$, and $\sum_{\abs I=s}\abs{\varphi_I(x-t)\varphi_I(x+t)\varphi_I(x)}\le C\,(s/\abs t)^2$. So the scale $s$ contributes at most
\[
\frac{C\,s}{\abs{a_1-a_2}^2}\iint f_{1,a_1}(x-t)\,f_{2,a_2}(x+t)\,J_0(W_{a_1},W_{a_2})(x)\,dt\,dx\;\le\;\frac{C\,s}{\abs{a_1-a_2}^2}\;\ip{f_{1,a_1}*f_{2,a_2}}{W_{a_1}*W_{a_2}} :
\]
\emph{a pairing of four functions, the two localized inputs and the localizing pair itself.} By \textup{(q2)} of \S\ref{ss:theta}, by \eqref{eq:gain} and by $q(W)=T^3$ it is at most $C\,\Delta_1T^{3/4}\cdot\Delta_2T^{3/4}\cdot T^{3/2}=C\,T^3\Delta_1\Delta_2$. Finally $\sum_{s\le T}s\le2T$, and $T/\abs{a_1-a_2}^2\le2\,\cK_T(a_1-a_2)$.

\textup{(iii)} For a set $E_i$ there is nothing to prove. Let $S_i$ be a sparse piece. If $f_iW_{a_i}\ne0$ on $S_i$, some $y\in S_i$ has $W(y-a_i)\ne0$; by \textup{(W1)}, $a_i\in S_i-(2B_{S_i}-2B_{S_i})=D_{S_i}$. If $h\,J_0(W_{a_1},W_{a_2})\ne0$, some $x\in G$ has $(W*W)(2x-a_1-a_2)\ne0$; so $\abs{2x-a_1-a_2}\le2T$, by \textup{(W2)}.
\end{proof}

\noindent\emph{The far translations, tri-tile by tri-tile.} In Step~3 the absolute values are taken after the integration over the frequencies. They may also be taken on the single tri-tiles, as in Step~2. The proof does not need this; but it shows that \emph{for every pair of translations the model of the localized inputs is absolutely summable.} Fix a class, and an interval $I$ of length $s\le T$; let $A_i:=[a_i-T,a_i+T]$, the interval on which the localized input $f_{i,a_i}$ lives.
\begin{itemize}[leftmargin=1.6em,itemsep=2pt,topsep=2pt]
\item \emph{An input, in $\ell^4$.} For the tri-tiles above $I$ the coefficients of the entry $i\in\{1,2\}$ are $s^{-1/2}$ times the values of the Fourier transform of $u\varphi_I$ on a lattice of spacing $8/s$, where $u$ is the component that $I$ reads, and $\abs u\le f_{i,a_i}$. Let $v$ be the part of $u\varphi_I$ on an interval of length $s/32$. Then $v*v$ lives on an interval of length $s/16$, shorter than the period $s/8$ of the lattice; so Parseval's identity for the periodization of $v*v$ gives $\sum_k\abs{\wh v(\xi_k)}^4=\frac s8\,q(v)$ over the points $\xi_k$ of the lattice, and $q(v)\le\sup\abs{\varphi_I}^4\,q(f_{i,a_i})$ by \textup{(q1)}, with the supremum over that interval. We add the parts by Minkowski's inequality; as $\varphi_I$ decays away from $I$, the $\ell^4$ norm of the coefficients is at most $C\,s^{-1/4}\big(1+\dist(I,A_i)/s\big)^{-4}\,q(f_{i,a_i})^{1/4}$.
\item \emph{The dual function, in $\ell^2$.} As in \S\ref{ss:tiles}, the coefficients of the third entry have an $\ell^2$ norm of at most $C\norm{h\,J_0(W_{a_1},W_{a_2})}_2$.
\item \emph{The tri-tiles above $I$.} By H\"older's inequality (exponents $4,4,2$), with the factor $s^{-1/2}$ of a class (\S\ref{ss:tiles}), and by \eqref{eq:gain} and \eqref{eq:third}, they contribute at most $C\,T^3\Delta_1\Delta_2\,s^{-1}$ times the two factors of decay.
\item \emph{The sum.} As $\abs{a_1-a_2}>4T$, one of the two factors is at most $C(s/\abs{a_1-a_2})^4$, and the other sums over $I$ to at most $C\,T/s$. So the sum over $I$ and over the scales $s\le T$ is at most $C\,T^6\Delta_1\Delta_2/\abs{a_1-a_2}^4\le C\,T^3\Delta_1\Delta_2\,\cK_T(a_1-a_2)$.
\end{itemize}

\subsection{The hulls, and the choice of the major set}\label{ss:hulls}
Every product other than $(0,0)$ is, up to the error of Proposition~\ref{prop:reads}, at most the sum of \eqref{eq:blockbound} over the pairs of pieces and their blocks. \emph{The first translation will be integrated by measure; the second will be seen from the major set,} through the kernel: $G$ has to be chosen for it.

\smallskip\noindent\emph{What must $G$ avoid?} Classically, the region where the maximal function of $\one_{E_i}$ exceeds $Cm_i$. Here the stopping itself controls the density of an input; what is new is \emph{the hulls}. At the scale $T$ of a block, a point $x\in G$ sees a hull $D_S$ through $\int_{D_S}\cK_T(x-a)\,da$. As $T\le\rho_S$, the hull enters through
\[
\text{its \emph{maximal average}}\quad\cM_{\rho_S}\one_{D_S}(x),\qquad\text{where}\qquad\cM_\rho w:=\sup_{0<T\le\rho}\cK_T*\abs w .
\]
By \eqref{eq:hulls} the hulls of a family $\cF$ of sparse pieces of the input $i$, weighted by its density $d$, have at most the mass of the set: $\int\sum_{S\in\cF}d\,\one_{D_S}\le m_i$. \emph{We ask of $G$ that their maximal averages, with the same weight, also add up to at most $m_i$,} up to a logarithm.

\begin{lemma}[The maximal average of a hull]\label{lem:logmax}
If $D\subset2I$, $\abs D>0$ and $\abs I=\rho$, then $\int\cM_\rho\one_D\le C\abs D\big(1+\log(4\rho/\abs D)\big)$.
\end{lemma}

\begin{proof}
On $4I$ the function $\cM_\rho\one_D$ is at most $\pi$, and at most a constant times the Hardy--Littlewood maximal function of $\one_D$; integrate the smaller of $4\rho$ and $C\abs D/u$ over the heights $0<u\le\pi$. Off $4I$, $\cM_\rho\one_D(x)\le4\rho\abs D/\abs{x-c(I)}^2$.
\end{proof}

\noindent\emph{The choice of $G$.} Let $\cF$ be a family of the construction of Section~\ref{sec:stopping}, of the input $i$ and of a generation $j\ge1$, with the density $d$. By Definition~\ref{def:sparse} and Proposition~\ref{prop:retained}\,(c), $D_S\subset2I_S$ and $\abs{D_S}\ge\abs S\ge e^{-R}\rho_S$; so Lemma~\ref{lem:logmax} gives $\int\sum_{S\in\cF}d\,\cM_{\rho_S}\one_{D_S}\le CR\,m_i$. The construction has at most $C_K$ families. Hence there is a set $G$ with $\abs{\R\setminus G}<\frac18$ on which
\begin{equation}\label{eq:G}
\sum_{S\in\cF}d\,\cM_{\rho_S}\one_{D_S}\le C_KR\,m_i
\end{equation}
for all of them; the left sides are lower semicontinuous, so $G$ is closed. \emph{This is the set $G$ of Theorem~\ref{thm:restricted}:} it depends on the hulls only, hence on $E_1,E_2$, on $K$ and on the scales $s_0,s_1$.

\smallskip\noindent\emph{The integral over the hulls.} Let $\cF_1$ consist of sparse pieces, interchanging the inputs if necessary.
\begin{itemize}[leftmargin=1.6em,itemsep=2pt,topsep=2pt]
\item \emph{A point of $G$ near $a_1$.} Fix $S_1$ and $a_1\in D_{S_1}$, and let $x$ be a nearest point of the closed set $G$ to $a_1$; it depends on $a_1$ only, not on the block or on $a_2$. Where the integrand of \eqref{eq:blockbound} does not vanish, the midpoint of $a_1,a_2$ is within $T$ of $G$, so $\abs{x-a_1}\le T+\frac12\abs{a_1-a_2}$ and $\abs{x-a_2}\le T+\frac32\abs{a_1-a_2}$; hence $\cK_T(a_1-a_2)\le5\,\cK_T(x-a_2)$.
\item \emph{The hulls of the second input, seen from $x$.} Every block of a pair $(S_1,S_2)$ has $T\le\rho_{S_2}$, so that $\int_{D_{S_2}}\cK_T(x-a_2)\,da_2\le\cM_{\rho_{S_2}}\one_{D_{S_2}}(x)$; and a pair has at most $R$ blocks. By \eqref{eq:G} at $x\in G$,
\[
\sum_{S_2\in\cF_2}\ \sum_{\text{blocks}}\ \int_{D_{S_2}}\cK_T(x-a_2)\,da_2\ \le\ R\sum_{S_2\in\cF_2}\cM_{\rho_{S_2}}\one_{D_{S_2}}(x)\ \lessapprox\ \frac{m_2}{d_2} ,
\]
uniformly in $a_1$ and $S_1$. If $\cF_2=\{E_2\}$, there is no hull to see: the kernel has the integral $\pi$, the left side is at most $\pi R$, and $d_2=m_2$.
\item \emph{The hulls of the first input.} By \eqref{eq:hulls} the integral in $a_1$ and the sum over $S_1$ give at most $m_1/d_1$.
\end{itemize}
So for every product other than $(0,0)$
\begin{equation}\label{eq:others}
\Big|\sum_s\Lambda_s\big(U_{1,s},\,U_{2,s},\,h\big)\Big|\ \lessapprox\ \Delta_1\Delta_2\cdot\frac{m_1}{d_1}\cdot\frac{m_2}{d_2}\ =\ \frac{\Delta_1}{d_1}\cdot\frac{\Delta_2}{d_2}\cdot\mm\ =\ (\mm)^{1-\frac1K} .
\end{equation}

\subsection{Conclusion: the proof of Theorem~\ref{thm:restricted}}\label{ss:conclusion}
Up to an error of $C_K\,\mm$, from the set $Z$ (\S\ref{ss:labels}) and from the tails, $\Lambda(f_1,f_2,h)$ is the sum of $K^2$ products: $(0,0)$ is bounded by \eqref{eq:first}, every other one by \eqref{eq:others}. Since $R\le C_K(1+\log\frac1{\mm})^{C_K}$,
\[
\abs{\Lambda(f_1,f_2,h)}\ \le\ C_KR^{C_K}\,(\mm)^{1-\frac1K}\ \le\ C_\varepsilon\,(\mm)^{1-\varepsilon}\qquad\text{for a fixed }K=K(\varepsilon)>1/\varepsilon ,
\]
with constants that do not depend on $s_0$ and $s_1$. This proves Theorem~\ref{thm:restricted}. \emph{The exponent of each set has passed from the $\frac34$ of Rank~I, which is the line $r=\frac23$, to $1-\varepsilon$, which is the whole range $r>\frac12$:} this is the gain \eqref{eq:Xgoal}, for the localized inputs. The time correlation is at work in it twice: read on each input, it is the fourth power, which counts the trees; imposed on the pair, before the absolute values, it is the localizing pair. \emph{What Rank~I loses, Rank~II recovers:} \hyperref[front:picture]{the opening picture} is now a theorem.
\section{From the restricted estimate to the Main Theorem}\label{sec:main}

\begin{goal}
\textbf{The last step.} Below the exponent one the Main Theorem is tested on sets (\S\ref{ss:X}). \textbf{Proved here:} the passage from sets to functions, which uses only Theorem~\ref{thm:restricted} and the Banach estimate \eqref{eq:banach}.
\begin{itemize}[leftmargin=1.5em,itemsep=0pt,topsep=2pt]
\item \emph{Sets} (Proposition~\ref{prop:rearr}): the bound of the Main Theorem, \emph{with a gain when the two measures differ}.
\item \emph{Functions} (Proposition~\ref{prop:strong}): the inputs are cut by their heights into pieces that live on sets; by the gain, pieces of very different sizes interact little.
\item \emph{The limit} (\S\ref{ss:limit}): Fatou's lemma passes to all the functions and to all the scales.
\end{itemize}
\end{goal}

\begin{itemize}[leftmargin=1.6em,itemsep=1pt,topsep=2pt]
\item \emph{The operator.} Let $\BHT_{[s_0,s_1]}(f,g)(x):=\int f(x-t)\,g(x+t)\sum_{s_0\le s\le s_1}\psi_s(t)\,dt$, so that $\Lambda(f,g,h)=\int\BHT_{[s_0,s_1]}(f,g)\,h$ (\S\ref{ss:kernel}). All the bounds below are uniform in $s_0,s_1$.
\item \emph{The rearrangement.} Let $H^*(t):=\inf\{\gamma>0:\ \abs{\{\abs H>\gamma\}}\le t\}$, $t>0$, be the decreasing rearrangement of a function $H$. Then
\begin{equation}\label{eq:rearrfacts}
\big|\{\abs H>H^*(t)\}\big|\le t,\qquad\text{and}\qquad\norm H_r^r=\int_0^\infty H^*(t)^r\,dt\quad(0<r<\infty) .
\end{equation}
\item \emph{The exponents.} Let $\alpha_i:=1/p_i$, so that $\alpha_1+\alpha_2=\frac1r$. For $\frac1r\le1$ the Main Theorem is the theorem of Lacey and Thiele \cite{LT97,LT99}. Let $\frac1r>1$, and fix $\varepsilon>0$ so small that
\begin{equation}\label{eq:fourpairs}
\eta:=(1-\varepsilon)-\max(\alpha_1,\alpha_2)>0 ;\qquad\text{then}\qquad1\ <\ \tfrac1r\ <\ 2(1-\varepsilon) .
\end{equation}
\end{itemize}

\subsection{Sets: a gain when the two measures differ}\label{ss:rearr}
\begin{proposition}[Sets]\label{prop:rearr}
For bounded measurable sets $E,F$ of positive measure and functions $\abs f\le\one_E$, $\abs g\le\one_F$,
\begin{equation}\label{eq:rearr}
\norm{\BHT_{[s_0,s_1]}(f,g)}_r\ \le\ C\,\abs E^{\alpha_1}\,\abs F^{\alpha_2}\,\Big(\frac{\underline m}{\overline m}\Big)^{\eta},\qquad\underline m:=\min(\abs E,\abs F),\quad\overline m:=\max(\abs E,\abs F) .
\end{equation}
\end{proposition}

\noindent\emph{Where the gain comes from.} Our two estimates on sets are \emph{both stronger than the Main Theorem asks:} the Banach estimate, on the line $r=1$, may favor the smaller set with the exponent $1-\varepsilon>\alpha_i$, and the restricted estimate has this exponent on both sets. Each governs one range of the output $H:=\BHT_{[s_0,s_1]}(f,g)$ (Figure~\ref{fig:rearr}):
\begin{equation}\label{eq:tworanges}
H^*(t)\ \le\ C\,\frac{\underline m^{\,1-\varepsilon}\;\overline m^{\,\varepsilon}}t\quad(t>0),\qquad\qquad H^*(t)\ \le\ C\,\frac{(\abs E\,\abs F)^{1-\varepsilon}}{t^{2(1-\varepsilon)}}\quad(t\ge\overline m) .
\end{equation}
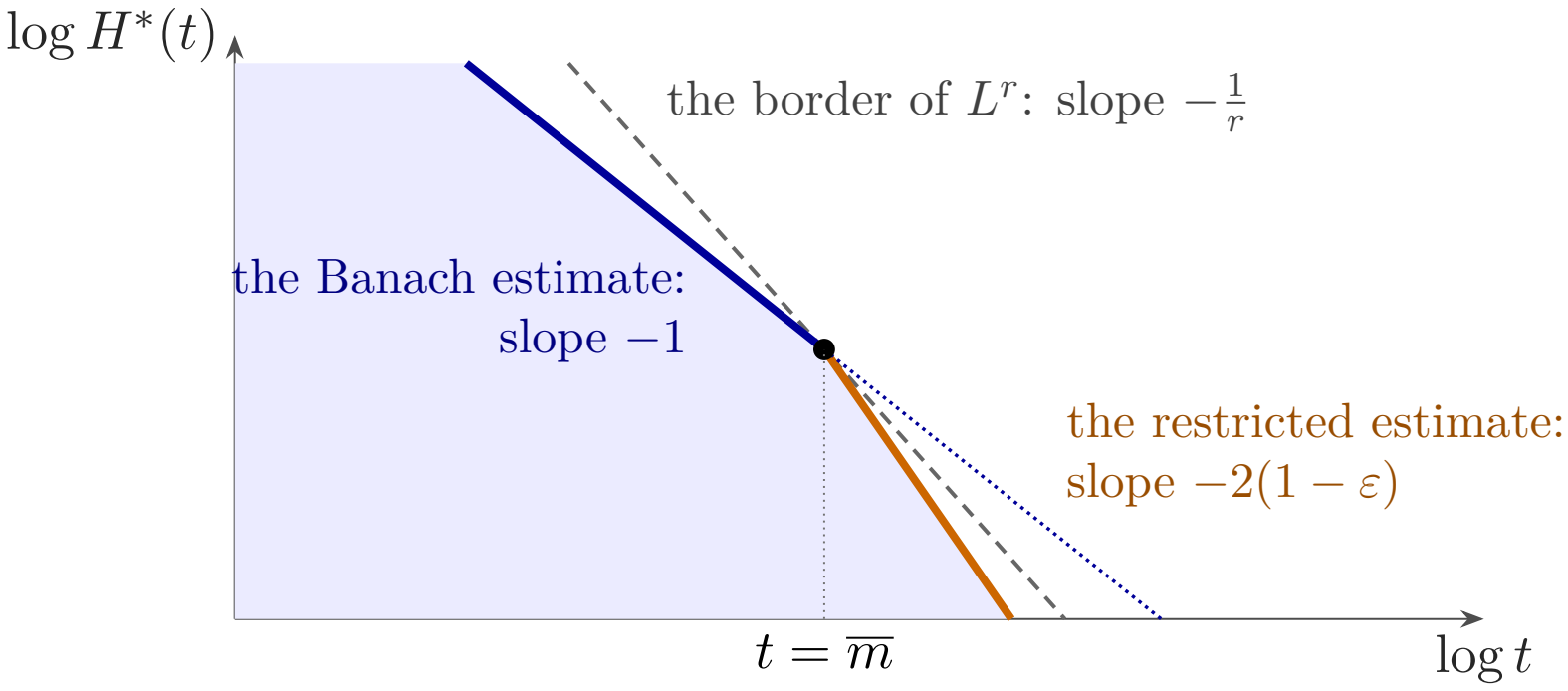
\begin{figure}[!ht]
\centering
\resizebox{\textwidth}{!}{\frontsizes%
\begin{tikzpicture}[x=1cm,y=0.8cm,>=Stealth]
\draw[->,black!70] (0,0)--(8.9,0) node[below,font=\small,black!85,inner sep=3pt]{$\log t$};
\draw[->,black!70] (0,0)--(0,5.2) node[left,font=\small,black!85,inner sep=3pt]{$\log H^*(t)$};
\fill[blue!8] (0,0)--(0,4.95)--(1.65,4.95)--(4.2,2.4)--(5.533,0)--cycle;
\draw[densely dashed,black!60,line width=0.8pt] (2.379,4.95)--(5.914,0);
\draw[blue!60!black,line width=1.6pt] (1.65,4.95)--(4.2,2.4);
\draw[orange!80!black,line width=1.6pt] (4.2,2.4)--(5.533,0);
\draw[blue!60!black,line width=0.7pt,densely dotted] (4.2,2.4)--(6.6,0);
\fill (4.2,2.4) circle (2.2pt);
\draw[densely dotted,black!55] (4.2,0)--(4.2,2.4);
\node[font=\small,anchor=north,inner sep=3pt] at (4.2,0) {$t=\overline m$};
\node[font=\footnotesize,blue!50!black,anchor=east,align=right,inner sep=2pt] at (3.3,2.75) {the Banach estimate:\\ slope $-1$};
\node[font=\footnotesize,orange!60!black,anchor=west,align=left,inner sep=2pt] at (5.85,1.45) {the restricted estimate:\\ slope $-2(1-\varepsilon)$};
\node[font=\footnotesize,black!75,anchor=west,align=left,inner sep=2pt] at (3.0,4.6) {the border of $L^r$: slope $-\frac1r$};
\begin{scope}[every node/.style={font=\footnotesize,anchor=west,align=left,inner sep=1pt}]
\node at (9.6,4.3) {\emph{Near zero,} $t\le\overline m$: the Banach estimate, with the\\ exponent $1-\varepsilon$ on the smaller set. It decays more\\ slowly than the border: $H^*$ is in $L^r$ near zero.};
\node at (9.6,2.45) {\emph{Near infinity,} $t\ge\overline m$: the restricted estimate.\\ It decays faster than the border: $H^*$ is in $L^r$\\ near infinity.};
\node at (9.6,0.75) {\emph{The corner,} $t=\overline m$: both bounds are equal to\\ $C(\underline m/\overline m)^{1-\varepsilon}$; this is the gain.};
\end{scope}
\end{tikzpicture}%
}
\caption{\textbf{The two bounds \eqref{eq:tworanges},} in logarithmic coordinates. The Banach estimate alone (dotted) gives the line $r=1$; the restricted estimate, used where the output is small, gives $r<1$.}\label{fig:rearr}
\end{figure}

\begin{proof}
\emph{The first bound of \eqref{eq:tworanges}: the Banach estimate.} Suppose that $\abs H>\gamma$ on a set of measure greater than $t$; let $\Omega$ be a subset of it of measure $t$, and $h$ the conjugate phase of $H$ on $\Omega$, and zero elsewhere. Then $\gamma\,t\le\Lambda(f,g,h)\le C\,\underline m^{\,1-\varepsilon}\,\overline m^{\,\varepsilon}$, by \eqref{eq:banach} with the exponent $1-\varepsilon$ on the smaller set and $\varepsilon$ on the larger.

\emph{The second bound: the restricted estimate.} A dilation of the line by a dyadic number $\lambda$ replaces $s_0,s_1,t,\abs E,\abs F$ by their multiples by $\lambda$ and leaves both sides unchanged, as $\BHT$ commutes with dilations. So let $\frac12\le t\le1$; then $\abs E,\abs F\le t\le1$. With $\gamma$ and $\Omega$ as before, let $G$ be the set of Theorem~\ref{thm:restricted} for $E,F$ and $\varepsilon$, and let $h$ be the conjugate phase of $H$ on $\Omega\cap G$, and zero elsewhere. Then $\abs h\le\one_G$, $\norm h_2\le1$ and $\abs{\Omega\cap G}\ge\frac12-\frac18$, so that $\frac38\gamma\le\Lambda(f,g,h)\le C_\varepsilon(\abs E\,\abs F)^{1-\varepsilon}$.

\emph{The norm.} By \eqref{eq:rearrfacts} and \eqref{eq:tworanges}, as $r<1<2(1-\varepsilon)\,r$,
\[
\norm H_r^r\ \le\ C\int_0^{\overline m}\Big(\frac{\underline m^{\,1-\varepsilon}\;\overline m^{\,\varepsilon}}t\Big)^r\,dt+C\int_{\overline m}^\infty\Big(\frac{(\underline m\;\overline m)^{1-\varepsilon}}{t^{2(1-\varepsilon)}}\Big)^r\,dt\ \le\ C\,\Big(\underline m^{\,1-\varepsilon}\;\overline m^{\,\frac1r-(1-\varepsilon)}\Big)^r .
\]
If $\alpha$ is the exponent, $\alpha_1$ or $\alpha_2$, of the smaller set, the right side of \eqref{eq:rearr} is $C\,\underline m^{\,\alpha+\eta}\;\overline m^{\,\frac1r-\alpha-\eta}$; and $\alpha+\eta\le1-\varepsilon$, while $\underline m\le\overline m$.
\end{proof}

\subsection{Functions: the decomposition by heights}\label{ss:ranks}
\begin{proposition}[Simple functions]\label{prop:strong}
For simple $f,g$ of bounded support, uniformly in $s_0,s_1$:
\[\norm{\BHT_{[s_0,s_1]}(f,g)}_r\le C_{p_1,p_2}\,\norm f_{p_1}\norm g_{p_2} .\]
\end{proposition}

\begin{proof}
\step{1}{the decomposition by heights.} We cut $f$ at the heights $f^*(2^i)$, $i\in\Z$:
\[
f_i:=\sgn(f)\,\Big[\min\big(\abs f,\,f^*(2^i)\big)-\min\big(\abs f,\,f^*(2^{i+1})\big)\Big]\qquad(i\in\Z) .
\]
As $f$ is simple and of bounded support, $f^*(2^i)=\norm f_\infty$ for $i$ near $-\infty$ and $f^*(2^i)=0$ for $i$ near $+\infty$; so $f=\sum_if_i$, a finite sum. Moreover $\abs{f_i}\le f^*(2^i)$, and $f_i$ vanishes outside $\{\abs f>f^*(2^{i+1})\}$, a set of measure at most $2^{i+1}$ by \eqref{eq:rearrfacts}; we enlarge it to a bounded set $E_i$ of measure exactly $2^{i+1}$. Likewise $g=\sum_jg_j$, with sets $F_j$. With $u_i:=2^{\alpha_1i}f^*(2^i)$ and $v_j:=2^{\alpha_2j}g^*(2^j)$,
\begin{equation}\label{eq:rankpieces}
\abs{f_i}\le f^*(2^i)\,\one_{E_i},\quad\ \abs{E_i}=2^{i+1};\qquad\norm u_{\ell^{p_1}}^{p_1}=\sum_{i\in\Z}2^i\,f^*(2^i)^{p_1}\le2\,\norm f_{p_1}^{p_1} ,
\end{equation}
because $f^*$ decreases: $2^{i-1}f^*(2^i)^{p_1}\le\int_{2^{i-1}}^{2^i}(f^*)^{p_1}$.

\step{2}{one pair of pieces.} The measures of $E_i$ and $F_j$ have the ratio $2^{-\abs{i-j}}$; so by Proposition~\ref{prop:rearr}
\begin{equation}\label{eq:onepairranks}
\norm{\BHT_{[s_0,s_1]}(f_i,g_j)}_r\ \le\ C\,u_i\,v_j\;2^{-\eta\abs{i-j}} .
\end{equation}
\emph{Without the gain $2^{-\eta\abs{i-j}}$ the sum over the pairs would not be controlled;} with it, the pairs of very different sizes are geometrically small, and the sum is a convolution.

\step{3}{the sum over the pairs.} As $r<1$, $\norm{\sum_nH_n}_r^r\le\sum_n\norm{H_n}_r^r$. By \eqref{eq:onepairranks}, by H\"older's inequality with the exponents $\frac{p_1}r,\frac{p_2}r$, by Young's inequality and by \eqref{eq:rankpieces},
\[
\norm{\BHT_{[s_0,s_1]}(f,g)}_r^r\ \le\ C\sum_{i,j}u_i^r\,v_j^r\;2^{-\eta r\abs{i-j}}\ \le\ C\,\norm u_{\ell^{p_1}}^r\,\norm v_{\ell^{p_2}}^r\ \le\ C\,\norm f_{p_1}^r\,\norm g_{p_2}^r .\qedhere
\]
\end{proof}

\subsection{The limit}\label{ss:limit}
\begin{itemize}[leftmargin=1.6em,itemsep=1pt,topsep=2pt]
\item \emph{From simple to Schwartz functions.} Let simple functions of bounded support converge to Schwartz functions $f,g$ in $L^{p_1}\cap L^2$ and in $L^{p_2}\cap L^2$. By \eqref{eq:banach} with $p=2$ the outputs converge in $L^1$, hence almost everywhere along a subsequence; Fatou's lemma gives Proposition~\ref{prop:strong} for $f,g$.
\item \emph{From finitely many scales to all the scales.} The multiplier of $\BHT_{[s_0,s_1]}$ is bounded by $\pi$ and converges to that of $\BHT$, $-i\pi\,\sgn(\xi_1-\xi_2)$, as $s_0\to0$ and $s_1\to\infty$ (\S\ref{ss:kernel}). So $\BHT_{[s_0,s_1]}(f,g)\to\BHT(f,g)$ pointwise, by Fourier inversion; by Fatou's lemma, the Main Theorem holds for $f,g$.
\item \emph{From Schwartz functions to $L^{p_1}\times L^{p_2}$:} by density, and as $L^r$ is complete, the operator extends to a bounded bilinear operator. This is the Main Theorem.\qed
\end{itemize}
\appendix
\section{From a failure of uniformity to a sparse piece}\label{app:sparse}

\begin{goal}
\textbf{The goal} is the structure theorem, Proposition~\ref{prop:sparse}. \emph{Where it enters:} each time a test of Section~\ref{sec:stopping} fails on a cell, it supplies the sparse pieces, with the translations on which the localizing pair is built (Section~\ref{sec:pair}) and the hulls over which it is translated (Section~\ref{sec:assembly}). It reduces to Proposition~\ref{prop:onepiece}: \emph{a set that fails the test of Definition~\ref{def:uniform} contains a sparse piece.}

\textbf{The difficulty.} \emph{Given: an excess on average,} of the small size $d$ --- for one set of points and one set of translations, the translates of $Y$ cover on average more than the proportion $8d$ of the points. \emph{Asked: a statement about every translation of a set} --- each $b\in2B_S-2B_S$ keeps the piece $S$ inside one set, of measure at most $\abs S/d$.

\textbf{The route.} The piece is the part of $Y$ on which a function $H$, the \emph{profile}, is high. The table below leads from what is given to what is asked: \S\ref{ss:Aproof} proves Proposition~\ref{prop:onepiece} from three lemmas, and \S\ref{ss:Alevels}--\S\ref{ss:Aperiods} prove the lemmas.
\end{goal}

\noindent\emph{Each row of the table is obtained from the one above it; the second and the third follow the scheme of \cite{KM23,BS23,CS10}.}

\smallskip\noindent{\small\renewcommand{\arraystretch}{1.16}\setlength{\tabcolsep}{0pt}%
\begin{tabular}{@{}>{\raggedright\arraybackslash}p{0.345\linewidth}@{\hspace{0.02\linewidth}}>{\raggedright\arraybackslash}p{0.345\linewidth}@{\hspace{0.02\linewidth}}>{\raggedright\arraybackslash}p{0.27\linewidth}@{}}
\toprule
\emph{the object} & \emph{what is known of it} & \emph{obtained by}\\\midrule
$\one_Y*g$: the proportion of the translations that lead from a point into $Y$ & above $8d$ on average on a set $A_0$: \emph{an excess, of the size $d$} & the hypothesis \eqref{eq:hyp}\\
$F$: the proportion, for a new weight $v$, that leads into the set where $\one_Y*g\ge4d$ & above $\frac9{10}$ on average on a set $A$: \emph{a proportion of the size one} & Lemma~\ref{lem:average}: several translations at once\\
$B$: a set of translations & they change $F$ little, \emph{in $L^p$} & Lemma~\ref{lem:periods}: one mean for many translates\\
$H$: the profile, an average of the translates of $F$ & they change $H$ little \emph{at every point}; $Y$ is dense where $H$ is high & the formula \eqref{eq:profile}: one more average\\
$S$: the piece, the part of\/ $Y$ above a level of $H$; $B_S:=B$ & its hull lies above a slightly lower level: \textup{(i)}--\textup{(iii)} & Lemma~\ref{lem:levels}: the choice of a level\\\bottomrule
\end{tabular}}

\subsection{The statement}\label{ss:Astatement}
\begin{proposition}[One sparse piece]\label{prop:onepiece}
Let $I$ be an interval, $0<d\le1$ and $\kappa\ge1+\log(1/d)$. A measurable set $Y\subset I$ that is not uniform at $(d,\kappa)$ on $I$ contains a sparse piece of the density $d$ in $I$, whose thinness is at most $C\kappa^8$: a set $S\subset Y$ with a compact set $B_S\subset[0,\abs I]$ and the hull $D_S=S-(2B_S-2B_S)$, such that
\[
\textup{(i)}\ \ d\,\abs{D_S}\le\abs S,\qquad\textup{(ii)}\ \ D_S\subset2I,\qquad\textup{(iii)}\ \ \min(\abs S,\abs{B_S})\ge\abs I\,e^{-C\kappa^8}.
\]
\end{proposition}

\noindent\emph{Proposition~\ref{prop:sparse} follows} by removing the pieces one at a time: as long as what is left of $Y$ is not uniform at $(d,\kappa)$ on $I$, Proposition~\ref{prop:onepiece} provides a piece, which we remove. This stops, as the pieces are disjoint and by \textup{(iii)} not too small; and \textup{(i)}--\textup{(iii)} do not refer to the set in which a piece is found.

\smallskip\noindent\emph{What is given.} By invariance under translations and dilations, \emph{from now on $I=[-\frac12,\frac12]$, and $Y\subset I$ is not uniform at $(d,\kappa)$ on $I$}: there are sets $A_0\subset I$ and $B_0\subset[-1,1]$, of measure at least $e^{-\kappa}$, for which the left side of \eqref{eq:unitest} exceeds $8d$. Let $g:=\one_{-B_0}/\abs{B_0}$, a weight on the translations with $\int g=1$ and $0\le g\le e^\kappa$: $(\one_Y*g)(x)$ is the proportion of the $t\in B_0$ that lead from $x$ into $Y$, and
\begin{equation}\label{eq:hyp}
(\one_Y*g)(x)=\frac{\abs{\{t\in B_0:\ x+t\in Y\}}}{\abs{B_0}} ,\qquad\text{and}\qquad\frac1{\abs{A_0}}\int_{A_0}\one_Y*g\ >\ 8d .
\end{equation}

\subsection{The proof of Proposition~\ref{prop:onepiece}, from three lemmas}\label{ss:Aproof}
\noindent\textbf{The idea: the piece is where a profile is high.} \emph{The model is an interval.} If $Y$ has density at least $2d$ in an interval $c+[-\rho,\rho]\subset I$, its part there is a sparse piece: with the translations $[0,\frac\rho4]$ its hull lies in $c+[-2\rho,2\rho]$, where its density is at least $d$. \emph{But such an interval, of a length that \textup{(iii)} allows, need not exist:} in a variant of the archetype (b) of \S\ref{ss:uniformdef} the short intervals fill only the proportion $\frac d2$ of $I$, however small their spacing is, and the set may still fail the test (Figure~\ref{fig:archetypes}).

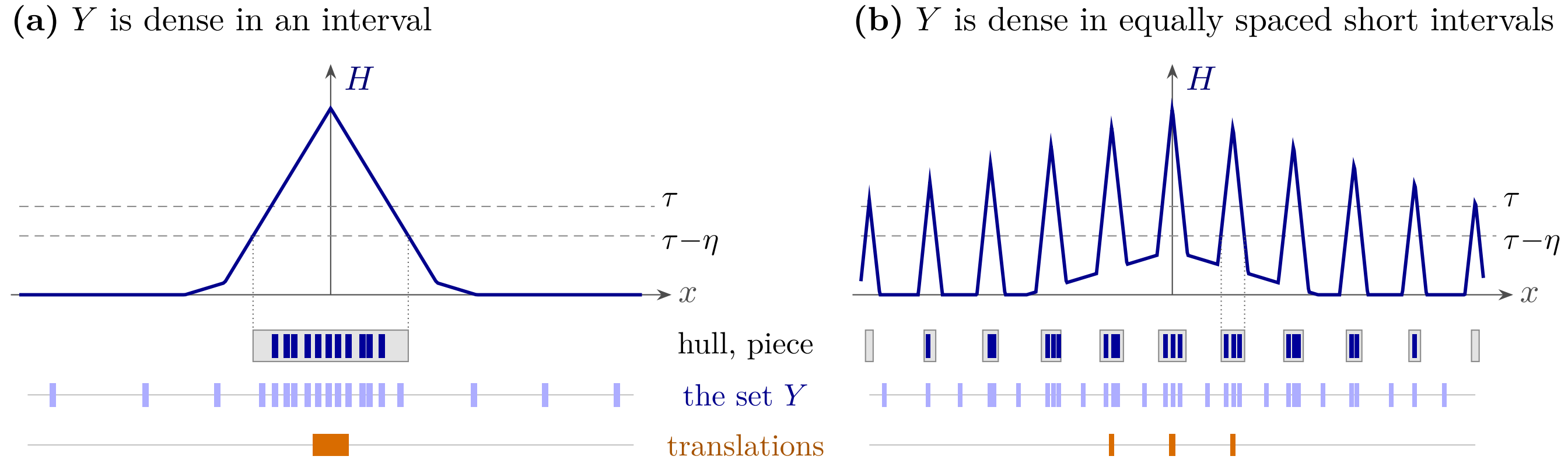
\begin{figure}[!ht]
\centering
\resizebox{\textwidth}{!}{\frontsizes%
\begin{tikzpicture}[x=0.96cm,y=1.12cm,>=Stealth,
  hull/.style={fill=black!11,draw=black!45,line width=0.4pt},
  graph/.style={blue!55!black,line width=1.1pt}]
\newcommand{\heights}{%
  \draw[->,black!70] (-3.8,0)--(4.05,0) node[right,font=\small,inner sep=2pt]{$x$};
  \draw[->,black!70] (0,0)--(0,2.35);
  \foreach \h in {0.6,0.9}{\draw[densely dashed,black!45,line width=0.4pt] (-3.7,\h)--(3.85,\h);}
  \node[font=\footnotesize,anchor=west,inner sep=1.5pt] at (3.87,0.53) {$\tau{-}\eta$};
  \node[font=\footnotesize,anchor=west,inner sep=1.5pt] at (3.87,0.97) {$\tau$};
  \node[font=\small,anchor=south west,inner sep=2pt,blue!45!black] at (0.08,2.02) {$H$};}
\begin{scope}
\node[font=\small,anchor=west] at (-3.95,2.78) {\textbf{(a)} $Y$ is dense in an interval};
\heights
\draw[graph] plot[domain=-3.7:3.7,samples=297] (\x,{max(0,1.9-0.26*abs(\x)-min(1.45,1.15*abs(\x)))});
\draw[densely dotted,black!60] (-0.922,0.6)--(-0.922,-0.36) (0.922,0.6)--(0.922,-0.36);
\draw[hull] (-0.922,-0.68) rectangle (0.922,-0.36);
\foreach \a in {-0.66,-0.52,-0.43,-0.27,-0.15,-0.02,0.09,0.21,0.38,0.46,0.61}{\fill[blue!60!black] (\a-0.035,-0.64) rectangle (\a+0.035,-0.40);}
\foreach \y in {-1.02,-1.53}{\draw[black!30,line width=0.3pt] (-3.6,\y)--(3.6,\y);}
\foreach \a in {-3.3,-2.2,-1.35,-0.81,-0.66,-0.52,-0.43,-0.27,-0.15,-0.02,0.09,0.21,0.38,0.46,0.61,0.83,1.7,2.55,3.4}{\fill[blue!32] (\a-0.035,-1.14) rectangle (\a+0.035,-0.90);}
\fill[orange!85!black] (-0.213,-1.64) rectangle (0.213,-1.42);
\end{scope}
\begin{scope}[xshift=9.6cm]
\node[font=\small,anchor=west] at (-3.95,2.78) {\textbf{(b)} $Y$ is dense in equally spaced short intervals};
\heights
\draw[graph] plot[domain=-3.7:3.7,samples=741] (\x,{max(0,1.9-0.26*abs(\x)-min(1.45,8*abs(\x-0.72*round(\x/0.72))))});
\draw[densely dotted,black!60] (0.581,0.6)--(0.581,-0.36) (0.859,0.6)--(0.859,-0.36);
\foreach \j in {-5,...,5}{\pgfmathsetmacro{\w}{(1.3-0.1872*abs(\j))/8}\draw[hull] ({0.72*\j-\w},-0.68) rectangle ({0.72*\j+\w},-0.36);}
\foreach \a in {-2.90,-2.17,-2.12,-1.48,-1.41,-1.35,-0.79,-0.70,-0.65,-0.08,0.01,0.09,0.64,0.73,0.80,1.38,1.45,1.50,2.13,2.19,2.88}{\fill[blue!60!black] (\a-0.026,-0.64) rectangle (\a+0.026,-0.40);}
\foreach \y in {-1.02,-1.53}{\draw[black!30,line width=0.3pt] (-3.6,\y)--(3.6,\y);}
\foreach \a in {-3.42,-2.90,-2.52,-2.17,-2.12,-1.83,-1.48,-1.41,-1.35,-1.06,-0.79,-0.70,-0.65,-0.33,-0.08,0.01,0.09,0.42,0.64,0.73,0.80,1.12,1.38,1.45,1.50,1.79,2.13,2.19,2.60,2.88,3.23}{\fill[blue!32] (\a-0.026,-1.14) rectangle (\a+0.026,-0.90);}
\foreach \j in {-1,0,1}{\pgfmathsetmacro{\w}{max(0.03,(0.3-0.1872*abs(\j))/8)}\fill[orange!85!black] ({0.72*\j-\w},-1.64) rectangle ({0.72*\j+\w},-1.42);}
\end{scope}
\node[font=\footnotesize,anchor=center] at (4.93,-0.52) {hull, piece};
\node[font=\footnotesize,anchor=center,blue!55!black] at (4.93,-1.02) {the set $Y$};
\node[font=\footnotesize,anchor=center,orange!65!black] at (4.93,-1.53) {translations};
\end{tikzpicture}%
}
\caption{\textbf{The piece is where the profile is high} (schematic), in the two archetypes of \S\ref{ss:uniformdef}: the piece $Y\cap\{H>\tau\}$ (dark), its hull inside $\{H>\tau-\eta\}$ (light), and the translations that change $H$ by at most~$\eta$.}\label{fig:levels}
\end{figure}

\noindent\emph{The remedy: keep the argument, change the function.} The interval is where the function $-\abs{x-c}$ is high, and a translation $b$ changes this function by at most $\abs b$: the argument used nothing else. So let $H\ge0$ be a function, the \emph{profile}, and $B$ a set of translations that change it little \emph{at every point}:
\begin{equation}\label{eq:almostinv}
\abs{H(x-b)-H(x)}\ \le\ \eta\qquad\text{for all }x\in\R\text{ and all }b\in2B-2B .
\end{equation}
Then $\{H>\tau\}-(2B-2B)\subset\{H>\tau-\eta\}$ for every level $\tau$: \emph{the part of\/ $Y$ above a level has its hull above a slightly lower level} (Figure~\ref{fig:levels}). \emph{A translation is now short if it changes the profile little:} in the archetype (b), the translations near the multiples of the spacing.

\noindent For this part of $Y$ to be a sparse piece, enough of the profile must lie on $Y$, and the level must be well chosen: the last row of the route.

\begin{lemma}[From a profile to a sparse piece]\label{lem:levels}
Let $p\ge1$ and $0<\eta\le\frac1{8p}$. Let $H:\R\to[0,1]$ be a continuous function and $B\subset[0,\frac18]$ a compact set such that
\begin{enumerate}[label=\textup{(\alph*)},leftmargin=2.2em,itemsep=1pt,topsep=2pt]
\item the profile is of the size one: $\norm H_p\ge\frac12$;
\item the translations change it little at every point: \eqref{eq:almostinv} holds;
\item $Y$ is dense where it is high: $\int_YH^p\ge2d\int_{\R}H^p$.
\end{enumerate}
Then, for some level $0<\tau<1$, the set $S:=Y\cap\{H>\tau\}$ with the translations $B_S:=B$ has the properties \textup{(i)} and \textup{(ii)}, and $\abs S\ge\frac d4\int H^p$.
\end{lemma}

\noindent\emph{Why this formulation.} \textup{(b)} is the property of the model: it places the hull of $Y\cap\{H>\tau\}$ above the level $\tau-\eta$. \textup{(c)} says that $Y$ holds the proportion $2d$ of the profile, twice what \textup{(i)} asks: the room for lowering the level. \textup{(a)} and the exponent $p$ make this lowering harmless: a profile of the size one in $L^p$ is changed little, in $L^p(2I)$, when $\eta\le\frac1{8p}$ is added to it. \emph{What remains is to build the profile:} $H$ and $B$ with \textup{(a)}, \textup{(b)}, \textup{(c)} and, for \textup{(iii)}, with $\int H^p$ and $\abs B$ not too small. It is built from the proportion $\one_Y*g$, in three steps.

\smallskip\noindent\textbf{Step 1: from the size $d$ to the size one.} \emph{Why not $\one_Y*g$ itself as the profile?} Its values may be of the size $d$: the translations would have to change it by far less than $d$, and the thinness would be a power of $1/d$, where \textup{(iii)} allows only a power of $\kappa$. \emph{The small number $d$ must disappear first.} We pass to the set where $\one_Y*g$ is at least $4d$, half of the threshold of the test, and to the proportion of the translations that lead into it:
\begin{equation}\label{eq:Omega}
\Omega:=\{x\in\R:\ (\one_Y*g)(x)\ge4d\} .
\end{equation}

\begin{lemma}[A proportion close to one]\label{lem:average}
There are a function $v\ge0$ on $[-1,1]$ with $\int v=1$ and a set $A\subset I$ such that, with the exponent $p:=C_2\,\kappa^2$ for a large absolute constant $C_2\ge10$,
\begin{equation}\label{eq:close}
F:=\one_\Omega*v\quad\text{satisfies}\quad\frac1{\abs A}\int_AF\ \ge\ \frac9{10},\qquad\text{and}\qquad\abs A\ge\big(\tfrac9{10}\big)^p,\quad\norm v_\infty\le e^p .
\end{equation}
\end{lemma}

\noindent\emph{Why this formulation.} $F(x)$ is the proportion of the translations, with the weight $v$, that lead from $x$ into $\Omega$. It is close to one, on average, on a set $A$ that an exponent $p\approx\kappa^2$ can see, $\abs A\ge(\frac9{10})^p$: this will give \textup{(a)}. From $\Omega$ the translations lead back into $Y$ in a proportion of at least $4d$: this will give \textup{(c)}. And the weight is bounded, $\norm v_\infty\le e^p$: Lemma~\ref{lem:periods} needs this to find many translations, and Step~3 to pass from $L^p$ to every point. From here on $v$, $F$, $A$ and $p$ are fixed.

\smallskip\noindent\textbf{Step 2: from one average to many translations.} The profile needs a set $B$ of translations that change it little; and \textup{(iii)} asks that $B$ be not too small. For the average $F$ such a set exists, at first with the change measured in $L^p$, at the exponent $p$ of Lemma~\ref{lem:average}:

\begin{lemma}[Many translations change the average little]\label{lem:periods}
For every $0<\rho\le1$ there is a compact set $B\subset[0,\rho]$ such that
\[
\abs B\ \ge\ e^{-C\kappa^4/\rho^2}\qquad\text{and}\qquad\norm{F(\cdot-b)-F}_p\le\rho\quad\text{for all }b\in2B-2B .
\]
\end{lemma}

\smallskip\noindent\textbf{Step 3: from the average to the profile.} Two things are missing. The translations of Lemma~\ref{lem:periods} change $F$ little \emph{in $L^p$,} and \eqref{eq:almostinv} asks for every point; and $F$ is built from $\Omega$, while Lemma~\ref{lem:levels} concerns $Y$. One more average repairs both: \emph{the average in $L^p$ of the translates of $F$, with the weight of the translations that lead back to $Y$,}
\begin{equation}\label{eq:profile}
H(x):=\Big(\int F(x+z)^p\,K(z)\,dz\Big)^{1/p} ,\qquad\text{where}\quad K:=g*v .
\end{equation}
The high power makes it forget the points at which $F$ is small. As $K\ge0$, $\int K=1$ and $0\le F\le1$, we have $0\le H\le1$ and $\int H^p=\int F^p$; and $H$ is continuous, by \textup{(b)} below. \emph{This profile has the three properties that Lemma~\ref{lem:levels} asks for.}
\begin{enumerate}[label=\textup{(\alph*)},leftmargin=2.2em,itemsep=2pt,topsep=2pt]
\item \emph{It is of the size one.} By \eqref{eq:close} and Jensen's inequality, $\int F^p\ge\int_AF^p\ge\abs A\,(\frac9{10})^p\ge(\frac9{10})^{2p}$. So $\norm H_p=\norm F_p\ge(\frac9{10})^2\ge\frac45$, and $\int H^p\ge e^{-C\kappa^2}$.
\item \emph{Many translations change it little at every point.} By Minkowski's inequality in $L^p(K\,dz)$, and as $\norm K_\infty\le\norm v_\infty\le e^p$, for all $x$ and $b$
\[
\abs{H(x-b)-H(x)}\ \le\ \Big(\int\abs{F(x-b+z)-F(x+z)}^p\,K(z)\,dz\Big)^{1/p}\ \le\ e\,\norm{F(\cdot-b)-F}_p .
\]
\item \emph{$Y$ is dense where it is high.} As $\one_Y*g\ge4d\,\one_\Omega$, we have $\one_Y*K\ge4d\,F$: with the weight $K$, the translations lead from $x$ into $Y$ in a proportion of at least $4d\,F(x)$ (Figure~\ref{fig:chain}). Hence, by Fubini's theorem,
\[
\int_YH^p\;=\;\int F^p\cdot(\one_Y*K)\ \ge\ 4d\int F^{p+1}\ \ge\ 2d\int H^p .
\]
For the last step: $F$ lives on an interval of length $5$, so $\int F^p\le5^{\frac1{p+1}}\big(\int F^{p+1}\big)^{\frac p{p+1}}$ by H\"older's inequality; that is, $\int F^{p+1}\ge5^{-1/p}\,\norm F_p\int F^p\ge\frac12\int F^p$.
\end{enumerate}
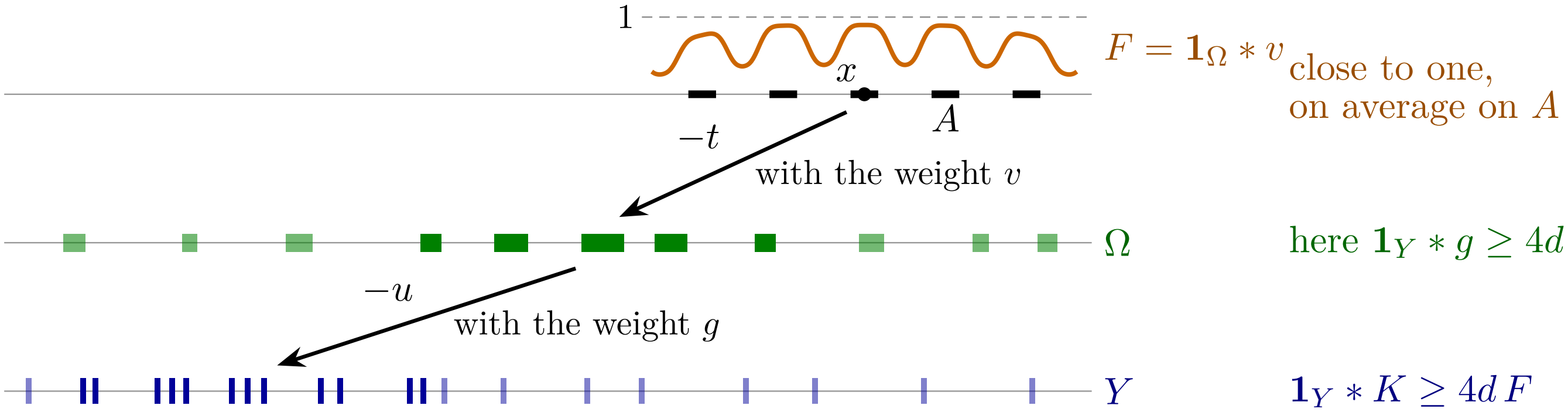
\begin{figure}[!ht]
\centering
\resizebox{\textwidth}{!}{\frontsizes%
\begin{tikzpicture}[x=1cm,y=1cm,>=Stealth]
\foreach \y in {3.0,1.5,0}{\draw[black!40,line width=0.4pt] (1.9,\y)--(12.9,\y);}
\draw[densely dashed,black!45,line width=0.4pt] (8.35,3.78)--(12.9,3.78); \node[font=\footnotesize,anchor=east,inner sep=2pt] at (8.35,3.78) {$1$};
\draw[orange!80!black,line width=1.3pt] plot[domain=8.45:12.75,samples=161,smooth] (\x,{3.0+0.70*exp(-((\x-10.6)/2.6)^4)*(0.42+0.58*exp(-((mod(\x-10.6+4.51,0.82)-0.41)/0.27)^4))});
\foreach \u in {-1.64,-0.82,0,0.82,1.64}{\draw[black,line width=2.2pt] (10.6+\u-0.14,3.0)--(10.6+\u+0.14,3.0);}
\node[font=\small,anchor=north,inner sep=3pt] at (11.42,3.0) {$A$};
\node[font=\small,orange!60!black,anchor=west,inner sep=1pt] at (12.98,3.45) {$F=\one_\Omega*v$};
\foreach \u/\a/\b in {-1.64/-0.15/0.06,-0.82/-0.22/0.12,0/-0.16/0.27,0.82/-0.24/0.09,1.64/-0.05/0.16}{\fill[green!50!black] (7.9+\u+\a,1.41) rectangle (7.9+\u+\b,1.59);}
\foreach \a/\b in {2.5/2.72,3.7/3.85,4.75/5.02,10.55/10.8,11.7/11.86,12.35/12.55}{\fill[green!50!black,opacity=0.55] (\a,1.41) rectangle (\b,1.59);}
\node[font=\small,green!40!black,anchor=west,inner sep=1pt] at (12.98,1.5) {$\Omega$};
\foreach \u in {-1.70,-1.58,-0.95,-0.80,-0.66,-0.20,-0.04,0.13,0.70,0.90,1.60,1.74}{\fill[blue!60!black] (4.4+\u-0.028,-0.13) rectangle (4.4+\u+0.028,0.13);}
\foreach \x in {2.15,6.35,6.95,7.8,8.35,9.4,10.1,11.2,12.3}{\fill[blue!60!black,opacity=0.5] (\x-0.028,-0.13) rectangle (\x+0.028,0.13);}
\node[font=\small,blue!50!black,anchor=west,inner sep=1pt] at (12.98,0) {$Y$};
\fill (10.6,3.0) circle (2pt); \node[font=\small,anchor=south,inner sep=3pt] at (10.42,3.02) {$x$};
\draw[->,line width=1.1pt] (10.42,2.82)--(8.12,1.76) node[pos=0.5,above left=-1pt,font=\small]{$-t$};
\draw[->,line width=1.1pt] (7.68,1.24)--(4.66,0.26) node[pos=0.5,above left=-1pt,font=\small]{$-u$};
\node[font=\footnotesize,anchor=west,align=left] at (9.35,2.18) {with the weight $v$};
\node[font=\footnotesize,anchor=west,align=left] at (6.3,0.66) {with the weight $g$};
\node[font=\small,anchor=west,orange!60!black,align=left] at (14.75,3.05) {close to one,\\[-2pt] on average on $A$};
\node[font=\small,anchor=west,green!40!black] at (14.75,1.5) {here $\one_Y*g\ge4d$};
\node[font=\small,anchor=west,blue!50!black] at (14.75,0) {$\one_Y*K\ge4d\,F$};
\end{tikzpicture}%
}
\caption{\textbf{From the average back to the set $Y$:} from $x$ into $\Omega$ by the translations $-t$ (weight $v$), in the proportion $F(x)$; from $\Omega$ into $Y$ by the translations $-u$ (weight $g$), in a proportion of at least $4d$.}\label{fig:chain}
\end{figure}

\begin{proof}[Proof of Proposition~\ref{prop:onepiece}, given the three lemmas]
Let $v$, $F$ and $p$ be those of Lemma~\ref{lem:average}, and $H$ the profile \eqref{eq:profile}. Let $\eta:=\frac1{8p}$, and let $B$ be the set of Lemma~\ref{lem:periods} for $\rho:=\eta/e$. It lies in $[0,\frac18]$, and by \textup{(b)} it satisfies \eqref{eq:almostinv}; with \textup{(a)} and \textup{(c)}, Lemma~\ref{lem:levels} applies: there is a level $\tau$ for which $S:=Y\cap\{H>\tau\}$ and $B_S:=B$ have \textup{(i)} and \textup{(ii)}. And \textup{(iii)} holds: $\abs S\ge\frac d4\int H^p\ge e^{-C\kappa^2}$, by \textup{(a)} and $d\ge e^{1-\kappa}$; and $\abs B\ge e^{-C\kappa^4/\rho^2}\ge e^{-C\kappa^8}$, since $\rho$ is of the order $\kappa^{-2}$: \emph{the exponent $p\approx\kappa^2$ forces $\rho\approx\frac1p$, and this gives the eighth power.}
\end{proof}

\subsection{The choice of a level: proof of Lemma~\ref{lem:levels}}\label{ss:Alevels}
\begin{proof}[Proof of Lemma~\ref{lem:levels}]
\emph{No single level is known to be good: we average over all of them,} with the weight $p\,\tau^{p-1}d\tau$ of total mass one on $(0,1)$, under which the measure of $\{H>\tau\}$ becomes $\int H^p$. For $0<\tau<1$ let $S_\tau:=Y\cap\{H>\tau\}$ and $D_\tau:=2I\cap\{H>\tau-\eta\}$. The translations $b\in2B-2B$ have $\abs b\le\frac14$, so they keep $S_\tau\subset I$ inside $2I$; by \textup{(b)} \emph{the hull of $S_\tau$ lies in $D_\tau$.} By the layer cake formula, as $H\le1$,
\[
\int_0^1\big(\abs{S_\tau}-d\,\abs{D_\tau}\big)\,p\,\tau^{p-1}\,d\tau\ \ge\ \int_YH^p-d\int_{2I}(H+\eta)^p\ \ge\ \big(2-e^{1/2}\big)\,d\int H^p\ \ge\ \frac d4\int H^p .
\]
The second inequality is \textup{(c)} for the part of $Y$, and \textup{(a)} for the lower level: $\norm{H+\eta}_{L^p(2I)}\le\norm H_p+2\eta\le(1+4\eta)\norm H_p$, where $(1+4\eta)^p\le e^{1/2}$. So some level $\tau$ has $\abs{S_\tau}-d\,\abs{D_\tau}\ge\frac d4\int H^p$: this is \textup{(i)}, with the bound for $\abs S$; and \textup{(ii)} holds because $D_\tau\subset2I$.
\end{proof}

\subsection{Several translations at once: proof of Lemma~\ref{lem:average}}\label{ss:Aaverage}
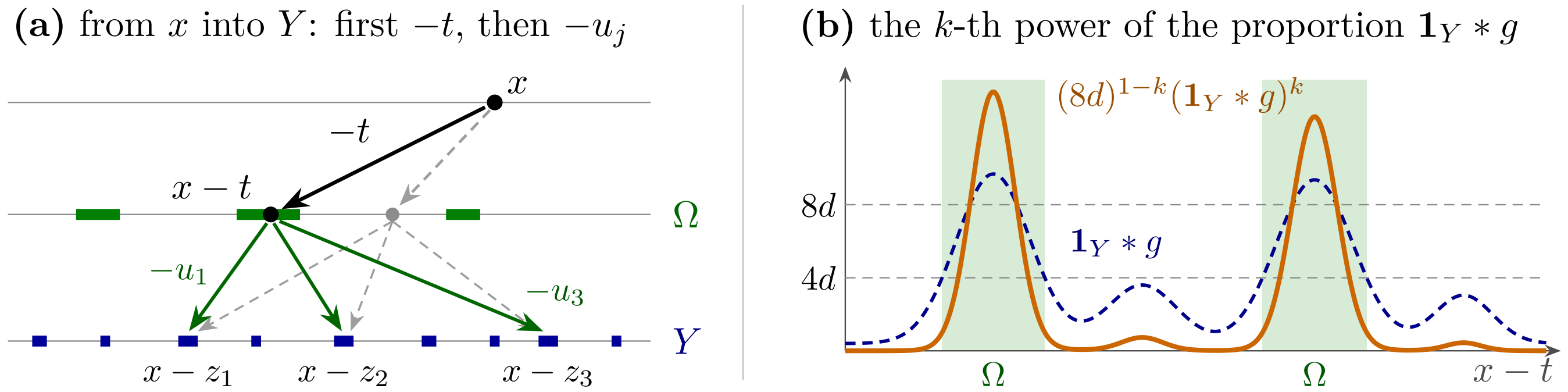
\begin{figure}[!ht]
\centering
\resizebox{\textwidth}{!}{\frontsizes%
\begin{tikzpicture}[x=1cm,y=1cm,>=Stealth]
\node[font=\small,anchor=west] at (-0.1,3.32) {\textbf{(a)} from $x$ into $Y$: first $-t$, then $-u_j$};
\foreach \y/\l in {2.55/{},1.40/{},0.1/{}}{\draw[black!45] (0,\y)--(6.6,\y);}
\node[font=\small,anchor=south west,inner sep=2.5pt] at (5.03,2.55) {$x$}; \node[font=\small,anchor=south east,inner sep=3pt] at (2.62,1.42) {$x-t$};
\foreach \a/\b in {0.7/1.15,2.35/3.0,4.5/4.85}{\draw[line width=3.2pt,green!50!black] (\a,1.40)--(\b,1.40);}
\foreach \a/\b in {0.25/0.4,0.95/1.05,1.75/1.95,2.5/2.6,3.35/3.55,4.25/4.4,4.95/5.05,5.45/5.65,6.2/6.3}{\draw[line width=3.2pt,blue!60!black] (\a,0.1)--(\b,0.1);}
\node[font=\small,green!40!black,anchor=west] at (6.68,1.40) {$\Omega$}; \node[font=\small,blue!50!black,anchor=west] at (6.68,0.1) {$Y$};
\foreach \e in {1.95,3.52,5.44}{\draw[->,black!38,densely dashed,line width=0.6pt] (3.95,1.33)--(\e,0.2);}
\draw[->,black!38,densely dashed,line width=0.8pt] (4.95,2.47)--(4.02,1.49);
\fill[black!45] (3.95,1.40) circle (2pt);
\fill (5.0,2.55) circle (2.3pt); \fill (2.7,1.40) circle (2.3pt);
\draw[->,line width=1.1pt,black] (4.90,2.50)--(2.81,1.455) node[pos=0.5,above left=-1pt,font=\small]{$-t$};
\draw[->,green!40!black,line width=1pt] (2.66,1.31)--(1.86,0.2) node[pos=0.45,left=2pt,font=\footnotesize,green!35!black]{$-u_1$};
\draw[->,green!40!black,line width=1pt] (2.73,1.31)--(3.43,0.2);
\draw[->,green!40!black,line width=1pt] (2.79,1.33)--(5.50,0.2) node[pos=0.88,above right=-1pt,font=\footnotesize,green!35!black]{$-u_3$};
\foreach \e/\j in {1.86/1,3.45/2,5.55/3}{\node[font=\footnotesize,anchor=north,inner sep=2pt] at (\e,-0.03) {$x-z_\j$};}
\draw[black!25] (7.55,-0.3)--(7.55,3.55);
\begin{scope}[xshift=8.6cm]
\node[font=\small,anchor=west] at (-0.62,3.32) {\textbf{(b)} the $k$-th power of the proportion $\one_Y*g$};
\fill[green!50!black,opacity=0.16] (0.995,0) rectangle (2.051,2.78);
\fill[green!50!black,opacity=0.16] (4.285,0) rectangle (5.356,2.78);
\draw[->,black!70] (0,0)--(7.35,0) node[below left,font=\small,inner sep=2pt]{$x-t$};
\draw[->,black!70] (0,0)--(0,2.92);
\draw[densely dashed,black!45,line width=0.4pt] (0,1.5)--(7.2,1.5) (0,0.75)--(7.2,0.75);
\node[font=\footnotesize,anchor=east,inner sep=2pt] at (-0.02,1.5) {$8d$}; \node[font=\footnotesize,anchor=east,inner sep=2pt] at (-0.02,0.75) {$4d$};
\draw[blue!55!black,line width=1pt,densely dashed] plot[domain=0:7.2,samples=181,smooth] (\x,{1.5*(1.16*exp(-((\x-1.52)/0.54)^2)+0.40*exp(-((\x-3.05)/0.5)^2)+1.12*exp(-((\x-4.82)/0.56)^2)+0.33*exp(-((\x-6.35)/0.42)^2)+0.05)});
\draw[orange!80!black,line width=1.4pt] plot[domain=0:7.2,samples=241,smooth] (\x,{1.5*(1.16*exp(-((\x-1.52)/0.54)^2)+0.40*exp(-((\x-3.05)/0.5)^2)+1.12*exp(-((\x-4.82)/0.56)^2)+0.33*exp(-((\x-6.35)/0.42)^2)+0.05)^3});
\node[font=\footnotesize,blue!45!black,anchor=west,inner sep=1pt] at (2.26,1.10) {$\one_Y*g$};
\node[font=\footnotesize,orange!60!black,anchor=west,inner sep=1pt] at (2.12,2.62) {$(8d)^{1-k}(\one_Y*g)^k$};
\node[font=\footnotesize,green!35!black] at (1.52,-0.24) {$\Omega$}; \node[font=\footnotesize,green!35!black] at (4.82,-0.24) {$\Omega$};
\end{scope}
\end{tikzpicture}%
}
\caption{\textbf{Several translations at once.} (a) The ways from $x$ to the points $x-z_j$ of\/ $Y$: for fixed $z_j=t+u_j$, only the point $x-t$ varies with $t$. (b) In the $k$-th power, nearly all the ways lead through $\Omega$.}\label{fig:total}
\end{figure}

\noindent\emph{The heuristic.} On $A_0$ the proportion $\one_Y*g$ is on average above $8d$, and outside $\Omega$ it is below $4d$. This is only a factor of two; but \emph{in the $k$-th power it becomes $2^k$.} And the $k$-th power of the proportion is again a proportion, that of $k$ translations at once: $(\one_Y*g)(x-t)^k$ measures the $(u_1,\dots,u_k)$, with the weights $g(u_j)$, for which \emph{all} the points $x-t-u_j$ lie in $Y$ (Figure~\ref{fig:total}). \emph{The plan:} Step~1 writes this power as a superposition of products $\one_{A_{\vec z}}(x)\,v_{\vec z}(t)$, each a candidate for the pair $(A,v)$ of the lemma; Step~2 chooses one of them, in which nearly all the translations lead into $\Omega$.

\begin{proof}[Proof of Lemma~\ref{lem:average}]
\step{1}{$k$ translations at once.} Fix the total translations $z_j:=t+u_j$. The condition $x-z_j\in Y$ then involves the point $x$ alone, and the weight $g(z_j-t)$ the translation $t$ alone: \emph{each $\vec z=(z_1,\dots,z_k)$ gives a set of points and a weight on the translations,} as the lemma asks,
\[
A_{\vec z}:=\{x\in I:\ x-z_j\in Y\text{ for }j=1,\dots,k\},\qquad v_{\vec z}(t):=\prod_{j=1}^kg(z_j-t),\quad\abs t\le1 .
\]
The set $A_{\vec z}$ is empty unless $\vec z\in[-1,1]^k$. So, by Fubini's theorem, for $x\in I$ and $\abs t\le1$,
\begin{equation}\label{eq:kpower}
\int_{[-1,1]^k}\one_{A_{\vec z}}(x)\,v_{\vec z}(t)\,d\vec z\;=\;\prod_{j=1}^k\int\one_Y(x-z_j)\,g(z_j-t)\,dz_j\;=\;(\one_Y*g)(x-t)^k .
\end{equation}

\step{2}{one choice of $\vec z$.} Let $k:=\lceil8\kappa\rceil$, and integrate \eqref{eq:kpower} over the pairs $(x,t)\in I\times[-1,1]$. \emph{All the pairs give at least $e^{-\kappa}(8d)^k$:} for every $x\in I$ the points $x-t$ cover $A_0$, and $\int_{A_0}(\one_Y*g)^k\ge\abs{A_0}\,(8d)^k$ by \eqref{eq:hyp} and Jensen's inequality. \emph{The pairs with $x-t\notin\Omega$ give at most $2\,(4d)^k$,} which is at most $\frac1{20}$ of this, because $2^k\ge40\,e^{\kappa}$. Hence
\[
\int_{[-1,1]^k}\Big(\abs{A_{\vec z}}\!\int\!v_{\vec z}\;-\;10\iint_{x-t\notin\Omega}\one_{A_{\vec z}}(x)\,v_{\vec z}(t)\,dt\,dx\Big)\,d\vec z\ \ge\ \tfrac12\,e^{-\kappa}\,(8d)^k ,
\]
and, as the cube has the measure $2^k$, for some $\vec z$ the integrand is at least $\frac12\,e^{-\kappa}(4d)^k\ge e^{-C\kappa^2}$. Let $A:=A_{\vec z}$ and $v:=v_{\vec z}/\int v_{\vec z}$. As the integrand is positive, the average of $1-F$ over $A$ is at most $\frac1{10}$; the bounds for $\abs A$, $\norm v_\infty$ follow, for large $C_2$, from $\abs{A_{\vec z}}\int v_{\vec z}\ge e^{-C\kappa^2}$, $\abs{A_{\vec z}}\le1$ and $0\le v_{\vec z}\le e^{\kappa k}$.
\end{proof}

\subsection{One mean for many translates: proof of Lemma~\ref{lem:periods}}\label{ss:Aperiods}
\begin{figure}[!ht]
\centering
\resizebox{\textwidth}{!}{\frontsizes%
\begin{tikzpicture}[x=1cm,y=1cm,>=Stealth]
\node[font=\small,anchor=west] at (-0.55,3.12) {\textbf{(a)} an average is nearly a mean};
\draw[->,black!70] (0,0)--(6.75,0) node[below left,font=\small,inner sep=2pt]{$x$};
\draw[->,black!70] (0,0)--(0,2.75);
\draw[orange!80!black,line width=1pt] (0,0)--(0.55,0)--(0.55,0.34)--(0.95,0.34)--(0.95,0.68)--(1.2,0.68)--(1.2,1.02)--(1.62,1.02)--(1.62,1.36)--(1.85,1.36)--(1.85,1.70)--(2.35,1.70)--(2.35,2.04)--(2.95,2.04)--(2.95,1.70)--(3.25,1.70)--(3.25,2.04)--(3.6,2.04)--(3.6,1.70)--(3.95,1.70)--(3.95,1.36)--(4.4,1.36)--(4.4,1.02)--(4.62,1.02)--(4.62,0.68)--(5.05,0.68)--(5.05,0.34)--(5.6,0.34)--(5.6,0)--(6.5,0);
\draw[blue!55!black,line width=1.4pt] plot[domain=0:6.5,samples=121,smooth] (\x,{2.02/(1+exp(-3.1*(\x-1.3)))/(1+exp(2.75*(\x-4.42)))});
\node[font=\footnotesize,blue!45!black,anchor=south east,align=left,inner sep=1pt] at (6.95,2.12) {the average $F=\one_\Omega*v$};
\node[font=\footnotesize,orange!60!black,anchor=south west,inner sep=1pt] at (0.16,2.36) {the mean $\langle\one_\Omega\rangle_{\vec t}$};
\draw[black!25] (7.2,-0.35)--(7.2,3.35);
\begin{scope}[xshift=7.8cm]
\node[font=\small,anchor=west] at (-0.25,3.12) {\textbf{(b)} one mean serves for many translates};
\draw[black!65,line width=0.7pt,fill=black!3] (0,0.62) rectangle (4.7,2.84);
\foreach \x/\y/\a/\b/\r in {1.28/1.24/0.36/0.5/35,2.36/1.7/0.42/0.56/-20,3.5/2.0/0.3/0.46/25}{\draw[blue!55!black,line width=0.9pt,fill=blue!10,rotate around={\r:(\x,\y)}] (\x,\y) ellipse (\a cm and \b cm);}
\node[font=\small,blue!45!black] at (1.72,2.34) {$T$};
\draw[black!55,line width=0.6pt] (0.55,1.00)--(4.15,2.28);
\foreach \a/\b/\c/\d in {0.927/1.134/1.616/1.379,1.931/1.491/2.799/1.800,3.200/1.942/3.764/2.143}{\draw[orange!85!black,line width=2pt] (\a,\b)--(\c,\d);
  \draw[densely dotted,black!45,line width=0.4pt] (\a,\b)--(\a,0) (\c,\d)--(\c,0);
  \draw[orange!85!black,line width=2.4pt] (\a,0)--(\c,0);}
\fill (0.55,1.00) circle (2.1pt); \node[font=\small,anchor=south,inner sep=3pt] at (0.55,1.00) {$\vec t$};
\fill[black!60] (4.15,2.28) circle (1.6pt); \node[font=\footnotesize,anchor=south,inner sep=2.5pt] at (4.10,2.29) {$\vec t+\frac\rho2$};
\draw[black!70] (0.55,0)--(4.15,0); \foreach \x in {0.55,4.15}{\draw[black!70] (\x,-0.09)--(\x,0.09);}
\node[font=\footnotesize,anchor=north] at (0.55,-0.1) {$s=0$}; \node[font=\footnotesize,anchor=north] at (4.15,-0.1) {$\rho/2$};
\node[font=\footnotesize,orange!60!black,anchor=north] at (2.37,-0.08) {$B$};
\node[font=\footnotesize,anchor=west,align=left,blue!45!black] at (4.95,2.22) {$T$: the $\vec t$ whose mean is close to $F$;\\ of measure at least $\frac12\norm v_\infty^{-m}$};
\node[font=\footnotesize,anchor=west,align=left] at (4.95,1.25) {the line $\vec t+s$, $0\le s\le\frac\rho2$, in a cube\\ of measure $3^m$};
\node[font=\footnotesize,orange!60!black,anchor=west,align=left] at (4.95,0.12) {$B$: the $s$ for which $\vec t+s$ lies in $T$};
\end{scope}
\end{tikzpicture}%
}
\caption{\textbf{One mean for many translates.} (a) For the $\vec t$ in a set $T$, the average $F$ is nearly the mean $\langle\one_\Omega\rangle_{\vec t}$. (b) Moving the points $t_j$ by $s$ translates the mean by $s$: one mean is close to all the $F(\cdot+s)$, $s\in B$.}\label{fig:means}
\end{figure}
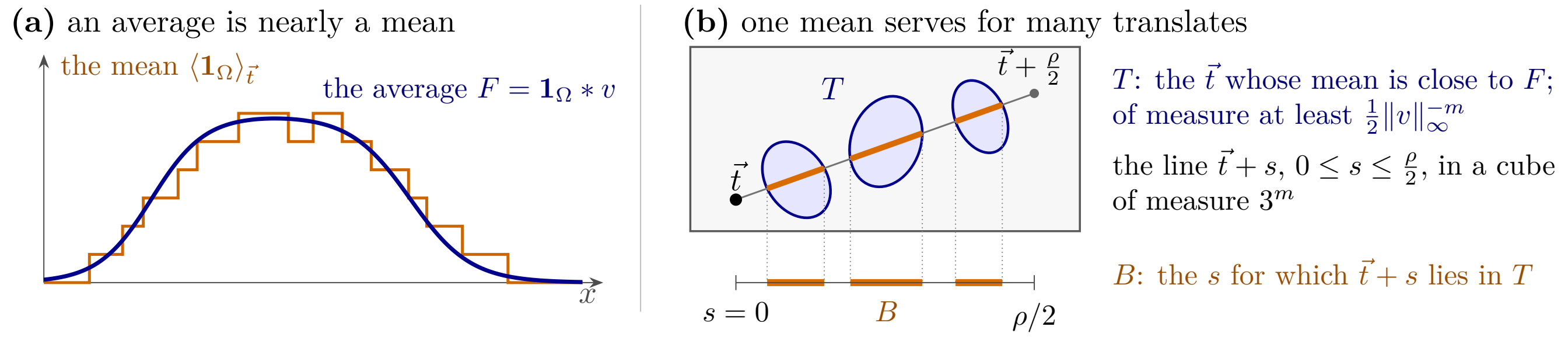

\noindent\emph{The heuristic.} The average $F$ is made of the functions $\one_\Omega(\cdot-t)$, with the weight $v(t)$; and an average of functions with values in $[0,1]$ is nearly the mean of finitely many of them,
\[
\langle\one_\Omega\rangle_{\vec t}:=\frac1m\sum_{j=1}^m\one_\Omega(\cdot-t_j),\qquad\vec t=(t_1,\dots,t_m) ,
\]
for most $\vec t$, weighted by the product of the weights $v(t_j)$: for all $\vec t$ in a set $T$ that is not too small. Now \emph{to translate a mean is to move its points:} $\langle\one_\Omega\rangle_{\vec t}(\cdot-s)=\langle\one_\Omega\rangle_{\vec t+s}$, where $\vec t+s:=(t_1+s,\dots,t_m+s)$. So if $\vec t$ and $\vec t+s$ both lie in $T$, the translation by $s$ changes $F$ little; and a set that is not too small contains the points $\vec t+s$ of one line for many $s$ (Figure~\ref{fig:means}). \emph{The plan:} Step~1 is the estimate for the mean of $m$ values; Step~2 finds the set $T$; Step~3 finds the line, and on it the set $B$.

\begin{proof}[Proof of Lemma~\ref{lem:periods}]
\step{1}{the mean of $m$ values.} Let $w\ge0$, $\int w=1$, let $\zeta$ be real, $\abs\zeta\le1$, $\int\zeta w=0$, and let $1\le p\le m$. Then
\begin{equation}\label{eq:means}
\int_{\R^m}\Big|\frac1m\sum_{j=1}^m\zeta(t_j)\Big|^p\;\prod_{j=1}^mw(t_j)\,d\vec t\ \le\ 2\,\Big(\frac pm\Big)^{p/2} .
\end{equation}
Indeed, let $a:=(p/m)^{1/2}\le1$. Since $e^r\le1+r+r^2$ for $\abs r\le1$ and $\int\zeta w=0$, we have $\int e^{\pm a\zeta}w\le1+a^2\le e^{a^2}$; and the exponential turns the sum into a product: $\int e^{\pm a\sum_j\zeta(t_j)}\prod_jw(t_j)\,d\vec t\le e^{ma^2}=e^p$. Now let $a\,y$ be the absolute value of the mean, $y:=\frac1{am}\abs{\sum_j\zeta(t_j)}$. As $y\le e^{y-1}$ and $p\,y=a\,\abs{\sum_j\zeta(t_j)}$, we have $y^p\le e^{-p}e^{py}\le e^{-p}\big(e^{a\sum_j\zeta(t_j)}+e^{-a\sum_j\zeta(t_j)}\big)$, whose integral is at most $2$: this is \eqref{eq:means}.

\step{2}{the average is nearly a mean.} Let $m:=\lceil64p/\rho^2\rceil$, so that $(p/m)^{1/2}\le\frac\rho8$. For each $x$ we apply \eqref{eq:means} to the weight $w:=v$ and to $\zeta(t):=\one_\Omega(x-t)-F(x)$, for which $\int\zeta v=0$. Since $v$ lives on $[-1,1]$ and $\Omega\subset[-\frac32,\frac32]$, all terms vanish when $x$ lies outside an interval of length $5$. So
\[
\int_{[-1,1]^m}\norm{\langle\one_\Omega\rangle_{\vec t}-F}_p^p\;\prod_{j=1}^mv(t_j)\,d\vec t\ \le\ 10\,\Big(\frac\rho8\Big)^p\ \le\ \frac12\,\Big(\frac\rho4\Big)^p .
\]
Let $T$ be the set of the $\vec t\in[-1,1]^m$ with $\norm{\langle\one_\Omega\rangle_{\vec t}-F}_p\le\frac\rho4$. At least half of the mass of the product lies on $T$, and the product is at most $\norm v_\infty^m$: so $\abs T\ge\frac12\norm v_\infty^{-m}$.

\step{3}{one mean for many translates.} For $0\le s\le\frac\rho2$ the points $\vec t$ with $\vec t+s\in T$ lie in the cube $[-2,1]^m$, of measure $3^m$, and form a set of measure $\abs T$. By Fubini's theorem there is one $\vec t$ for which the set $B:=\{s\in[0,\frac\rho2]:\ \vec t+s\in T\}$ has
\[
\abs B\ \ge\ \frac\rho2\cdot\frac{\abs T}{3^m}\ \ge\ \frac\rho4\,\big(3\norm v_\infty\big)^{-m}\ \ge\ e^{-C\kappa^4/\rho^2} ,
\]
because $\norm v_\infty\le e^p$ and $m\le65\,p/\rho^2$; and $B$ is closed, because $T$ is: translations are continuous in $L^p$. For $s\in B$ the mean $\langle\one_\Omega\rangle_{\vec t}$, translated by $s$, is within $\frac\rho4$ of $F$ in $L^p$: \emph{one and the same mean is within $\frac\rho4$ of all the translates $F(\cdot+s)$, $s\in B$.} So a translation $b\in B-B$ changes $F$ by at most $\frac\rho2$ in $L^p$, and one in $2B-2B$, the sum of two of them, by at most $\rho$.
\end{proof}

\noindent This proves the three lemmas, hence Propositions~\ref{prop:onepiece} and~\ref{prop:sparse}, and completes the proof of the Main Theorem.

\FloatBarrier
\section*{Acknowledgments}\label{sec:ack}
\noindent The author was partially supported by the NSF grant DMS-2400238 and by the Simons Travel grant MPS-TSM-00008072.

\section*{AI disclosure}\label{sec:AI}
\noindent This section continues the note \hyperref[note:reader]{\emph{To the reader}}: it sets out, stage by stage, the part of the author and that of artificial intelligence (AI) in the present work.
\begin{enumerate}[label=\textbf{(\arabic*)},ref=(\arabic*),leftmargin=2.2em,itemsep=4pt,topsep=4pt,beginpenalty=10000,midpenalty=0]
\item \emph{The origin of the note.} Unusual in a research article, it was prompted by a general shift, now emerging: more and more of the preprints posted on arXiv are produced with the help of AI. The author's own way of working evolves with it, marked by the profound change of an environment to which mathematics is still learning to adapt. In~\cite{BBL26}, AI was kept out, from the conception to the writing, on a principle agreed upon by all the authors. In~\cite{Lie26}, it came in as an assistant, once the main ideas had been found without it: to refine estimates, settle technical points and polish the \mbox{write-up}. Here it had the role of a collaborator. The present paper is a stage on this path, not its destination.
\item \emph{What was in place.} The overarching philosophy, the guiding principles to follow and what to search for came from the author, and were in place from the beginning. They rest on two concepts, the pillars of \S\ref{ss:pillars}, and called for:
\begin{itemize}[leftmargin=1.4em,itemsep=1pt,topsep=2pt]
\item a Rank~II model, built on the joint Fourier coefficient, to capture the cancellation within one and the same scale;
\item the analysis of the \mbox{sparse--uniform} dichotomy of the energy via the $L^4$ norm;
\item the return to Rank~I, once both the time and the frequency correlations are exploited (Section~\ref{sec:assembly}).
\end{itemize}
All his previous work on the LGC method, including the recent unified theory \cite{LieLGC}, was communicated to the AI: on this ground the dialogue began, and on it the proof was found.
\item\label{disc:proof} \emph{From the concepts to the proof.} The heart of the dialogue was the question of how to capture the time correlation quantitatively. The AI made an essential contribution to the answer: it suggested the key connection between the time correlation, the set of translations that keep much of an input in place (Section~\ref{sec:uniform}), and the localizing pair (Section~\ref{sec:pair}). The $L^4$ norm, read in space, measures the correlation through these translations, and the localizing pair is built on them. The AI also suggested the additive combinatorics~\cite{KM23,BS23,CS10}, which describes the structure of a set that is not uniform (Appendix~\ref{app:sparse}). From there the rest of the proof grew naturally, within the LGC paradigm, out of the interaction between the author and the AI, each step calling for the next. Read in frequency, the $L^4$ norm gave the count of the trees (Section~\ref{sec:count}). The localizing pair led to the stopping scales (Section~\ref{sec:stopping}) and to the tents through which they are read (Section~\ref{sec:counts}). With both correlations exploited, the proof returned to Rank~I (Section~\ref{sec:assembly}). Throughout, the author set the direction, and adjusted and assimilated what the exchange produced.
\item \emph{From the proof to the paper.} A first complete proof was obtained in early December 2026. In the time elapsed since then, the author's main focus was to enrich the intuition behind the proof and to refine the quality of its presentation. He conceived the exposition~--- its structure, the antithesis between the classical theory and the new ideas, its language, the role of the pictures~--- and laid it down in his plans, notes and write-ups; the text and the figures were drafted with the help of AI, and reworked through successive rounds of his \mbox{line-by-line} annotations.
\item \emph{The systems.} The dialogue was held with GPT-6.2 Astra and, after its release, GPT-6.3 Astra of OpenAI, and with Claude Fable~5.2 and Claude Opus~5.6 of Anthropic.
\end{enumerate}

\smallskip
\noindent The author has verified the correctness of the whole proof, and takes full responsibility for the content of the paper.

\end{document}